\documentclass[11pt,reqno,a4paper]{amsart}

\usepackage{amsmath,amssymb,amsthm,mathtools}
\usepackage{dsfont}
\usepackage[margin=1in]{geometry}
\usepackage[all,cmtip]{xy}
\usepackage{hyperref}
\expandafter\def\expandafter\UrlBreaks\expandafter{\UrlBreaks\do\/\do-}
\allowdisplaybreaks[1]
\numberwithin{equation}{section}
\NewCommandCopy{\amsmathbb}{\mathbb}
\RenewDocumentCommand{\mathbb}{m}{%
  \ifnum\pdfstrcmp{\unexpanded{#1}}{1}=0 \mathds{1}%
  \else\ifnum\pdfstrcmp{\unexpanded{#1}}{k}=0 \Bbbk%
  \else\amsmathbb{#1}\fi\fi
}
\newtheorem{mthm}{Theorem}

\newtheorem{theorem}{Theorem}[section]
\newtheorem{proposition}[theorem]{Proposition}
\newtheorem{lemma}[theorem]{Lemma}
\newtheorem{corollary}[theorem]{Corollary}

\theoremstyle{definition}
\newtheorem{definition}[theorem]{Definition}

\theoremstyle{remark}
\newtheorem{remark}[theorem]{Remark}

\title{Prisms, logarithmic prisms, and $\Lambda$-prisms in stable $\infty$-categories}
\author{Yuki Kato}
\address{National Institute of Technology, Kurume College,
1-1-1 Komorino, Kurume, Fukuoka 830-8555, Japan}
\email{kato\_051@kurume-nct.ac.jp}
\thanks{The author was supported by Grants-in-Aid for Scientific Research No.~23K03080, Japan Society for the Promotion of Science.}
\begin{document}

\begin{abstract}
We develop a theory of prisms, logarithmic prisms, and $\Lambda$-prisms in a presentably symmetric monoidal stable $\infty$-category $\mathcal{C}$. Rational perfection of fine saturated monoids produces boundary commutative Smith ideals in $\mathcal{C}$ independent of any prime, while at a fixed prime $p$, an internal Cuntz--Deninger Witt functor constructs prisms and logarithmic prisms over an algebra of characteristic $p$ in $\mathcal{C}$ without a $t$-structure or truncated Witt vectors $W_2$, establishing universal perfection and rigidity of distinguished ideals. Over the $\infty$-category $\mathrm{Sp}$ of spectra, linear quotients of perfect prisms with nonzero discrete tilt admit no $\mathbb{E}_2$-algebra structure over the prism; replacing linear quotients by $p$-complete free $\mathbb{E}_2$-quotients establishes perfectoid and almost finite \'etale tilting equivalences uniformly over both $\mathcal{D}(\mathbb{Z})$ and $\mathrm{Sp}$.
Across all primes, we define a $\Lambda$-prism as a commutative algebra in $\mathcal{C}$ with commuting Adams operations for all positive integers, glued via its arithmetic fracture square, whose $p$-adic completions carry descendable prism structures preserved by the Adams operations for all primes $\ell \neq p$. We prove that the logarithmic Habiro ring defines a logarithmic $\Lambda$-prism over $\mathcal{D}(\mathbb{Z})$ and $\mathrm{Sp}$ with discrete spherical $\mathbb{E}_2$-quotients, and establish global Kummer purity, dividing invariance, and arithmetic fracture excision for continuous $K$-theory.
\end{abstract}

\maketitle

\section{Introduction}
\label{sec:introduction}

\subsection{Overview}
The theory of prisms and prismatic cohomology introduced by Bhatt and Scholze \cite{BS22} organizes $p$-adic cohomology theories over $\mathbb{Z}_p$ around pairs $(A, I)$ consisting of a $\delta$-ring $A$ and a distinguished Cartier divisor $I \subset A$, and relates perfect prisms to perfectoid rings through the tilting correspondence $A/I \leftarrow A \to A/p$. Its logarithmic extension by Koshikawa \cite{Kos22} and Koshikawa--Yao \cite{KY23} incorporates fine saturated monoids and dividing covers from logarithmic geometry \cite{Ogu18}. Over commutative rings, $\delta$-structures are defined as sections of the ring $W_2$ of Witt vectors of length $2$ governed by the Verschiebung exact sequence, and the quotient $A/I$ of a prism by its distinguished ideal is a commutative ring.

Several arithmetic and homotopical invariants, including spherical Witt vectors \cite{Lur18}, algebraic cobordism spectra built from the complex cobordism spectrum $\mathrm{MU}$, and continuous $K$-theory $\mathbb{K}^{\mathrm{cont}}$ of dualizable stable $\infty$-categories \cite{Efi24}, live over the sphere spectrum $\mathbb{S}$ in the $\infty$-category $\mathrm{Sp}$ of spectra. In $\mathrm{Sp}$, or in an arbitrary presentably symmetric monoidal stable $\infty$-category $\mathcal{C}$, neither a $W_2$-functor with a Verschiebung exact sequence nor a $t$-structure is available in general. An approach to Witt vectors without $W_2$ originates in the construction of Cuntz and Deninger \cite{CD14}, who obtain $W(R)$ by completing the monoid ring $\mathbb{Z}[R]$, and its lift to spectra by Nikolaus and Yakerson \cite{NY24}, who reconstruct the spherical Witt vectors of \cite{Lur18} as a monoid ring completion over $\mathbb{S}$. Since the $\infty$-category $\mathcal{S}$ of spaces is initial in $\mathrm{CAlg}(\mathrm{Pr}^L)$, any $\mathcal{C} \in \mathrm{CAlg}(\mathrm{Pr}^{L,\mathrm{st}})$ with monoidal unit $\mathbb{1}$ carries a free--forgetful adjunction $\mathbb{1}[-] \colon \mathrm{CMon}(\mathcal{S}) \rightleftarrows \mathrm{CAlg}(\mathcal{C}) \colon \Omega^\infty_{\mathcal{C}}$. Combining $\Omega^\infty_{\mathcal{C}}$ with the tilting right adjoint $(-)^\flat = \varprojlim_{\psi_p}$ on $\mathrm{CMon}(\mathcal{S})$ and Amitsur completion defines an internal Cuntz--Deninger Witt functor $W_{\mathbb{k}}$ over any $\mathbb{k} \in \mathrm{CAlg}(\mathcal{C})$ of characteristic $p$. Axiomatizing the subcategories on which $W_{\mathbb{k}}$ is fully faithful leads to the notion of a prismatic base $(\mathcal{C}, \mathbb{k})$, isolating common structure shared by $\mathrm{Sp}$ and $\mathcal{D}(\mathbb{Z})$ without assuming $W_2$ or a $t$-structure. We formulate general prism objects over $(\mathcal{C}, \mathbb{k})$ via fibrations of invertible module morphisms $j \colon J \to A$ over perfect $\delta$-objects, obtaining morphism rigidity and universal perfection.

Logarithmic prisms and boundary Smith ideals admit a parallel formulation without $W_2$ or a $t$-structure. Following the pre-logarithmic viewpoints of topological logarithmic structures \cite{Rog09} and pre-log prisms \cite{Kos22, KY23}, logarithmic structures in $\mathcal{C}$ are encoded at the level of pre-logarithmic charts in the comma $\infty$-category associated with $\mathbb{1}[-] \dashv \Omega^\infty_{\mathcal{C}}$. Sharp fine saturated monoids $P$, viewed in $\mathrm{CMon}(\mathcal{S})$, induce commutative algebras and commutative Smith ideals in $\mathcal{C}$ independently of any prime $p$. For a nontrivial sharp fine saturated monoid $P$, its rational perfection $P_{\mathbb{Q}} = \varinjlim_{n \in (\mathbb{N}_{\ge 1}, |)} P$ carries a boundary ideal $\mathfrak{m}_{\partial, \mathbb{Q}} \to \mathbb{1}[P_{\mathbb{Q}}]$ forming a smashing idempotent commutative Smith ideal \cite{Smith-ideals, WY2024} independent of $p$ and governed globally by dividing subdivisions of the dual cone $\sigma_P = \mathrm{Hom}_{\mathrm{CMon}}(P, \mathbb{R}_{\ge 0})$. At a fixed prime $p$, multiplicative compatibility of a chart $P \to \Omega^\infty_{\mathcal{C}}(A)$ with the Frobenius lift $\phi_A$ is encoded without $W_2$ through the $\mathbb{E}_\infty$-group $U_{\mathbb{k}}(A) = \mathrm{fib}(\mathrm{GL}_1(A) \to \mathrm{GL}_1(A \otimes_{\mathbb{1}} \mathbb{k}))$ of units congruent to $1$ modulo $\mathbb{k}$. Extending the formulation of homotopical almost mathematics via Smith ideals \cite{kato2023mathematics} from model categories to stable $\infty$-categories connects these logarithmic boundaries to almost ring theory \cite{GR03}.

Specializing to local prisms at a fixed prime $p$ over $\mathrm{Sp}$, for any perfect spherical prism $(A, J)$ with nonzero discrete tilt, the linear cofiber $A/J$ admits no $\mathbb{E}_2$-algebra structure in $\mathrm{Mod}_A(\mathrm{Sp})$, and $A/J^{\otimes_A q}$ admits no $\mathbb{E}_\infty$-algebra structure for any $q \ge 1$; see Theorem~\ref{mthm:C}\textup{(1)}. Prismatic ideals $j \colon J \to A$ in $\mathcal{C}$ cannot, therefore, be modeled in general as commutative Smith ideals. Replacing the linear cofiber $A/J$ with the universal $p$-complete free $\mathbb{E}_2$-quotient $S = A /\!/_{\mathbb{E}_2}^\wedge J$, building on the universal property of Thom ring spectra of Antol\'in-Camarena--Barthel \cite{ACB19} and the realization of perfectoid rings as Thom spectra by Mao \cite{Mao23}, establishes perfectoid and almost finite \'etale tilting equivalences over $\mathrm{Sp}$, as well as over $\mathcal{D}(\mathbb{Z})$.

Finally, following \cite{Bor09}, where $\Lambda$-rings are viewed as commutative rings equipped with commuting Frobenius lifts for all primes, we integrate $p$-local prism structures across all primes together with the rational locus. Since monoid-ring kernel completions do not in general realize big Witt vectors (Proposition~\ref{prop:no-big-witt-CD}) and the distinguished condition is $p$-local, we define a $\Lambda$-prism as a commutative algebra $A \in \mathrm{Fun}(B\mathbb{N}_{\ge 1}^\times, \mathrm{CAlg}(\mathcal{C}))$ glued from its rationalization $A_{\mathbb{Q}}$ and its profinite completion $\widehat{A} = \prod_p A^\wedge_p$ via its arithmetic fracture square, whose $p$-adic completions carry descendable prism structures preserved by the commuting Adams operations $\psi^\ell$ for all primes $\ell \neq p$. In the logarithmic setting, these $p$-local prism structures share a $B\mathbb{N}_{\ge 1}^\times$-equivariant chart $\mathbb{1}[P_{\mathbb{Q}}] \to A$ and the boundary Smith ideal $\mathfrak{m}_{\partial, \mathbb{Q}}$ independent of $p$. The logarithmic Habiro ring, extending the cyclotomic completion of \cite{Hab04} by $P_{\mathbb{Q}}$, gives a logarithmic $\Lambda$-prism over $\mathrm{Sp}$, and over $\mathcal{D}(\mathbb{Z})$, whose $p$-adic completions are not perfect and have discrete spherical $\mathbb{E}_2$-quotients, while the global boundary ideal governs Kummer purity, dividing invariance, and arithmetic fracture excision for spectral invariants including continuous $K$-theory.

\subsection{Main results}
Fix a prime $p$, $\mathcal{C} \in \mathrm{CAlg}(\mathrm{Pr}^{L,\mathrm{st}})$ with monoidal unit $\mathbb{1}$, and $\mathbb{k} \in \mathrm{CAlg}(\mathcal{C})$ equipped with a nullhomotopy of $p \cdot \mathrm{id}_{\mathbb{k}}$. The \emph{internal Cuntz--Deninger Witt functor} is defined by Amitsur completion of the tilted monoid algebra:
\[
  W_{\mathbb{k}} \colon \mathrm{CAlg}_{\mathbb{k}}(\mathcal{C}) \longrightarrow \mathrm{CAlg}(\mathcal{C}), \qquad W_{\mathbb{k}}(R) = \mathrm{Tot}\!\left(R^{\otimes_{\mathbb{1}[\Omega^\infty_{\mathcal{C}}(R)^\flat]}(\bullet+1)}\right).
\]
A \emph{prismatic base} for $p$ equips $(\mathcal{C}, \mathbb{k})$ with a full subcategory $\mathcal{R}_{\mathrm{perf}} \subset \mathrm{Fun}(B\mathbb{Z}, \mathrm{CAlg}_{\mathbb{k}}(\mathcal{C}))$ of $\mathbb{k}$-perfect objects compatible with $\psi_p$ on which $W_{\mathbb{k}}$ is fully faithful; see Definitions~\ref{def:internal-CD-witt} and~\ref{def:prismatic-base}. Taking connective objects over $(\mathrm{Sp}, \mathrm{H}\mathbb{F}_p)$ and over $(\mathcal{D}(\mathbb{Z}), \mathbb{F}_p)$ recovers spherical Witt vectors $\mathbb{S}W(R_0)$ and $p$-typical Witt vectors $\mathrm{H}W(R_0)$ \cite{CD14, Lur18, NY24}, while the same axioms accommodate $\mathcal{D}(\mathbb{F}_p)$, totally ramified bases of mixed characteristic, and multivariable parameter bases; see Proposition~\ref{prop:concrete-prismatic-bases} and Remark~\ref{rem:prismatic-base-examples}.

Equipping a perfect $\delta$-object $(A, \phi_A)$ with a morphism $j \colon J \to A$ from an invertible $A$-module such that $A$ is $(p, J)$-complete and $A/(p, J)$ and $A/(p, \phi_A^*(J))$ generate the same thick tensor ideal, together with a distinguished factorization of $p$ modulo $J$ given by a morphism $\bar{u}_A \colon \phi_A^*(J) \to A/J = \mathrm{cofib}(j)$ lifting along $\pi_A \colon A \to A/J$ to an equivalence $u_A \colon \phi_A^*(J) \to A$ and a homotopy $\sigma_A \colon \pi_A \circ \phi_A^*(j) \simeq p \circ \bar{u}_A$, defines the $\infty$-category $\mathrm{PerfPrism}^{\mathrm{str}}(\mathcal{C}, \mathbb{k})$ of perfect prism objects. General descendable prism objects $\mathrm{Prism}^{\mathrm{desc}}(\mathcal{C}, \mathbb{k})$ are characterized by $\psi_p$-compatibility modulo $\mathbb{k}$ and $(p, J)$-complete descendability of their perfection $A \to A_{\mathrm{perf}} = (\varinjlim_{\phi_A} A)^\wedge_{(p, J_\infty)}$, where $J_\infty = J \otimes_A (\varinjlim_{\phi_A} A)$; see Definitions~\ref{def:perf-prism-str} and~\ref{def:descendable-prism}. Section~\ref{sec:bases} proves the following theorem without assuming a $t$-structure or $W_2$, combining Theorems~\ref{thm:uncond-rigidity} and~\ref{thm:desc-rigidity}.

\begin{mthm}
\label{mthm:A}
Let $(\mathcal{C}, \mathbb{k})$ be a prismatic base for a prime $p$. Perfection defines a left adjoint
\[
  L_{\mathrm{perf}} \colon \mathrm{Prism}^{\mathrm{desc}}(\mathcal{C}, \mathbb{k}) \longrightarrow \mathrm{PerfPrism}^{\mathrm{str}}(\mathcal{C}, \mathbb{k})
\]
to the inclusion. For each object $(A, J)$ of $\mathrm{Prism}^{\mathrm{desc}}(\mathcal{C}, \mathbb{k})$, any lift $u_A \colon \phi_A^*(J) \to A$ of $\bar{u}_A \colon \phi_A^*(J) \to A/J$ is an equivalence, and for any morphism $(A, J) \to (B, K)$ in $\mathrm{Prism}^{\mathrm{desc}}(\mathcal{C}, \mathbb{k})$, the induced morphism $J \otimes_A B \to K$ is an equivalence in $\mathrm{Mod}_B(\mathcal{C})$.
\end{mthm}

For any $\mathcal{C} \in \mathrm{CAlg}(\mathrm{Pr}^{L,\mathrm{st}})$ with monoidal unit $\mathbb{1}$ and any nontrivial sharp fine saturated monoid $P$ with dual cone $\sigma_P$, rational perfection $P_{\mathbb{Q}}$, interior $\mathrm{int}(P_{\mathbb{Q}}) = \{y \in P_{\mathbb{Q}} \mid \psi(y) > 0 \text{ for all } \psi \in \sigma_P \setminus \{0\}\}$, and boundary $\partial P_{\mathbb{Q}} = P_{\mathbb{Q}} \setminus \mathrm{int}(P_{\mathbb{Q}})$, fixing $x_{\mathrm{tot}} \in \mathrm{int}(P) = P \cap \mathrm{int}(P_{\mathbb{Q}})$ equips $P_{\mathbb{Q}}$ with the $\mathbb{Q}_{\ge 0}$-action $q \cdot y = y + q x_{\mathrm{tot}}$. The Rees quotient $(P_{\mathbb{Q}})_+ \to (\partial P_{\mathbb{Q}})_+$ defines the boundary commutative Smith ideal $\mathfrak{m}_{\partial, \mathbb{Q}} = \mathrm{fib}(\mathbb{1}[P_{\mathbb{Q}}] \to \mathbb{1}[\partial P_{\mathbb{Q}}])$, with $\mathfrak{m}_{\partial, \{0\}, \mathbb{Q}} = \mathbb{1}$ when $P = \{0\}$. For each prime $\ell$ with $\ell$-perfection $P_{\ell\text{-}\mathrm{perf}} = \varinjlim_{\times \ell} P$ and boundary ideal $\mathfrak{m}_{\partial, P, \ell} = \mathrm{fib}(\mathbb{1}[P_{\ell\text{-}\mathrm{perf}}] \to \mathbb{1}[\partial P_{\ell\text{-}\mathrm{perf}}])$, write $\mathfrak{m}_{\partial, \ell} = \mathfrak{m}_{\partial, P, \ell} \otimes_{\mathbb{1}[P_{\ell\text{-}\mathrm{perf}}]} \mathbb{1}[P_{\mathbb{Q}}]$, and for any finite rational polyhedral fan $\Sigma$ subdividing $\sigma_P$ with finite \v{C}ech poset $\mathcal{I}$ of dividing cone monoids $Q_{\tau_F} = \tau_F^\vee \cap P^{\mathrm{gp}}$, write $\mathrm{R}\Gamma(X_\Sigma^{\mathbb{Q}}, \mathcal{O}) = \varprojlim_{F \in \mathcal{I}} \mathbb{1}[Q_{\tau_F, \mathbb{Q}}]$ and $\mathrm{R}\Gamma(X_\Sigma^{\mathbb{Q}}, \mathfrak{m}_{\partial, \mathbb{Q}}) = \varprojlim_{F \in \mathcal{I}} (\mathfrak{m}_{\partial, \mathbb{Q}} \otimes_{\mathbb{1}[P_{\mathbb{Q}}]} \mathbb{1}[Q_{\tau_F, \mathbb{Q}}])$. Over a prismatic base $(\mathcal{C}, \mathbb{k})$ for a prime $p$, logarithmic prism objects $\mathrm{LogPrism}^{\mathrm{desc}}(\mathcal{C}, \mathbb{k})$ adjoin sharp fine saturated monoid charts multiplicative up to units in $U_{\mathbb{k}}(A)$. Sending $(A, J; P)$ to $(A_{\mathrm{perf}}, J_{\mathrm{perf}}; P_{\mathrm{perf}})$ with the induced Teichm\"uller chart $\mathbb{1}[P_{\mathrm{perf}}] \to A_{\mathrm{perf}}$ on $P_{\mathrm{perf}} = P_{p\text{-}\mathrm{perf}}$ defines a logarithmic perfection functor $L_{\mathrm{perf}}^{\log} \colon \mathrm{LogPrism}^{\mathrm{desc}}(\mathcal{C}, \mathbb{k}) \to \mathrm{LogPerfPrism}^{\mathrm{str}}(\mathcal{C}, \mathbb{k})$ and, when $P \neq \{0\}$, the base-changed boundary ideal $\mathfrak{m}_{\partial, A_{\mathrm{perf}}} = \mathfrak{m}_{\partial, P, p} \otimes_{\mathbb{1}[P_{\mathrm{perf}}]} A_{\mathrm{perf}}$. A morphism $\theta \colon P \to Q$ of nontrivial sharp fine saturated monoids is \emph{interior} if the dual cone map $\theta^* \colon \sigma_Q \to \sigma_P$ has trivial kernel, a class that includes all strict morphisms, all Kummer morphisms, and the sharpifications $P \to Q_\tau / Q_\tau^\times$ for all nonzero cones $\tau \in \Sigma \setminus \{0\}$ of a dividing subdivision $\Sigma$. Section~\ref{sec:rational-perf} proves the following theorem, combining Propositions~\ref{prop:rational-perfection}, \ref{prop:global-boundary-ideal}, and~\ref{prop:dividing-descent-O} with Theorem~\ref{thm:boundary-rigidity}.

\begin{mthm}
\label{mthm:B}
\begin{enumerate}
  \item[\textup{(1)}] Let $\mathcal{C} \in \mathrm{CAlg}(\mathrm{Pr}^{L,\mathrm{st}})$ have monoidal unit $\mathbb{1}$, and let $P$ be a nontrivial sharp fine saturated monoid with $x_{\mathrm{tot}} \in \mathrm{int}(P)$. Addition induces an isomorphism $\partial P_{\mathbb{Q}} \times \mathbb{Q}_{\ge 0} \to P_{\mathbb{Q}}$ of $\mathbb{Q}_{\ge 0}$-sets, the map $\mathbb{1}[P] \to \mathbb{1}[P_{\mathbb{Q}}]$ is a split monomorphism in $\mathrm{Mod}_{\mathbb{1}[P]}(\mathcal{C})$, and $\mathfrak{m}_{\partial, \mathbb{Q}}$ is a smashing idempotent commutative Smith ideal satisfying $\mathfrak{m}_{\partial, \ell} \xrightarrow{\sim} \mathfrak{m}_{\partial, \mathbb{Q}}$ at each prime $\ell$ together with dividing descent $\mathbb{1}[P_{\mathbb{Q}}] \xrightarrow{\sim} \mathrm{R}\Gamma(X_\Sigma^{\mathbb{Q}}, \mathcal{O})$ and $\mathfrak{m}_{\partial, \mathbb{Q}} \xrightarrow{\sim} \mathrm{R}\Gamma(X_\Sigma^{\mathbb{Q}}, \mathfrak{m}_{\partial, \mathbb{Q}})$ for any finite rational polyhedral fan $\Sigma$ subdividing $\sigma_P$.
  \item[\textup{(2)}] Let $(\mathcal{C}, \mathbb{k})$ be a prismatic base for a prime $p$. For any morphism $(f, \theta) \colon (A, J; P) \to (B, K; Q)$ in $\mathrm{LogPrism}^{\mathrm{desc}}(\mathcal{C}, \mathbb{k})$ between nontrivial sharp fine saturated monoids with $\theta \colon P \to Q$ interior, logarithmic perfection $L_{\mathrm{perf}}^{\log}$ induces an equivalence $\mathfrak{m}_{\partial, A_{\mathrm{perf}}} \otimes_{A_{\mathrm{perf}}} B_{\mathrm{perf}} \to \mathfrak{m}_{\partial, B_{\mathrm{perf}}}$.
\end{enumerate}
\end{mthm}

At a fixed prime $p$ in $\mathrm{Sp}$ with monoidal unit $\mathbb{S}$ and $\mathbb{k} = \mathrm{H}\mathbb{F}_p$, let $\underline{A} = (A, \phi_A, j \colon J \to A, u_A, \sigma_A) \in \mathrm{PerfPrism}^{\mathrm{str}}(\mathrm{Sp}, \mathrm{H}\mathbb{F}_p)$ be a perfect spherical prism object with discrete tilt $R = A \otimes_{\mathbb{S}} \mathrm{H}\mathbb{F}_p \simeq \mathrm{H}R_0$, so that $R_0$ is a perfect $\mathbb{F}_p$-algebra, $A \simeq \mathbb{S}W(R_0)$ has $\pi_0(A) \cong W(R_0)$, and $j \colon J \to A$ plays the role of a distinguished prism ideal. Define:
\begin{itemize}
  \item the universal $p$-complete free $\mathbb{E}_2$-quotient $S = A /\!/_{\mathbb{E}_2}^\wedge J \in \mathrm{Alg}_{\mathbb{E}_2}(\mathrm{Mod}_A(\mathrm{Sp})^\wedge_p)$, with $S_0 = \pi_0(S)$ and tilting cospan $S \leftarrow A \to R$;
  \item the prism ideal $I_A = \mathrm{im}(\pi_0(j) \colon \pi_0(J) \to W(R_0)) \subset W(R_0)$, its image ideal $I_{R_0} = \mathrm{im}(\pi_0(j \otimes_{\mathbb{S}} \mathrm{id}_{\mathrm{H}\mathbb{F}_p}) \colon \pi_0(J \otimes_{\mathbb{S}} \mathrm{H}\mathbb{F}_p) \to R_0) \subset R_0$, and the base-changed map $j_R = j \otimes_{\mathbb{S}} \mathrm{id}_{\mathrm{H}\mathbb{F}_p} \colon J_R = J \otimes_{\mathbb{S}} \mathrm{H}\mathbb{F}_p \to R$;
  \item the slice $\infty$-category $\mathrm{PerfPrism}^{\mathrm{str}, \mathrm{disc}}_{\underline{A}}(\mathrm{Sp}, \mathrm{H}\mathbb{F}_p)$ of perfect spherical prism objects under $\underline{A}$ with discrete tilt, the category $\mathrm{Perf}_{R_0}^{I_{R_0}\text{-}\mathrm{comp}}$ of $I_{R_0}$-adically complete perfect $R_0$-algebras, and the essential image $\mathrm{Perfd}_S^{\mathbb{E}_2} \subset \mathrm{Alg}_{\mathbb{E}_1}(\mathrm{LMod}_S(\mathrm{Mod}_A(\mathrm{Sp})^\wedge_p))$ of $L_{\mathbb{E}_2}(B, K) = B \widehat{\otimes}_A S = (B \otimes_A S)^\wedge_p$, equivalent via $\pi_0$ to the category $\mathrm{Perfd}_{S_0}$ of integral perfectoid $S_0$-algebras.
\end{itemize}
Writing $U_S \colon \mathrm{Alg}_{\mathbb{E}_1}(\mathrm{LMod}_S(\mathrm{Mod}_A(\mathrm{Sp})^\wedge_p)) \to \mathrm{Alg}_{\mathbb{E}_1}(\mathrm{Mod}_A(\mathrm{Sp})^\wedge_p)$ for the forgetful functor, set $A_{\mathrm{inf}, \mathrm{H}\mathbb{F}_p}(Q) = W_{\mathrm{H}\mathbb{F}_p}((\tau_{\le 0}(U_S(Q) \otimes_{\mathbb{S}} \mathrm{H}\mathbb{F}_p))^\flat)$ on $\mathrm{Perfd}_S^{\mathbb{E}_2}$, where $(-)^\flat = \varprojlim_{\varphi}$ denotes tilting of discrete commutative $\mathbb{F}_p$-algebras along $\varphi(x) = x^p$. An \emph{almost setup} $(A, \mathfrak{m}_\partial)$ in $\mathrm{Sp}$, such as $(A, \mathfrak{m}_{\partial, \mathbb{Q}})$ or $(A, A)$, equips a connective commutative ring spectrum $A$ with a smashing idempotent commutative Smith ideal $\mathfrak{m}_\partial \to A$ expressible as a sequential colimit of retracts of finite free $A$-modules, inducing idempotent ideals $\bar{\mathfrak{m}}_{\partial, R} = \mathrm{im}(\pi_0(\mathfrak{m}_\partial \otimes_A R) \to R_0) \subset R_0$ and $\bar{\mathfrak{m}}_{\partial, S} = \mathrm{im}(\pi_0(\mathfrak{m}_\partial \otimes_A S) \to S_0) \subset S_0$. Let $\mathrm{AF\acute{E}t}(A, \mathfrak{m}_\partial)$ denote the $\infty$-category of connective flat, dualizable, separable commutative $A^a$-algebras in $\mathrm{Mod}_A^{\mathrm{alm}}(\mathrm{Sp})$, let $\mathrm{AF\acute{E}t}^{\mathbb{E}_1}(S, \mathfrak{m}_\partial)$ denote its associative analogue in $\mathrm{LMod}_{S^a}(\mathrm{Mod}_A^{\mathrm{alm}}(\mathrm{Sp}))$ with commutative $\pi_0$, and define the pro-nilpotent limits
\begin{align*}
  \mathrm{AF\acute{E}t}^{\wedge_{(p, J)}}\!\left(A, \mathfrak{m}_\partial\right) &= \varprojlim_{m, n \ge 1} \mathrm{AF\acute{E}t}\!\left(\mathrm{H}(W(R_0)/(p^m, I_A^n)), \mathfrak{m}_\partial\right), \\
  \mathrm{AF\acute{E}t}^{\wedge_p, \mathbb{E}_1}\!\left(S, \mathfrak{m}_\partial\right) &= \varprojlim_{m \ge 1} \mathrm{AF\acute{E}t}^{\mathbb{E}_1}\!\left(\mathrm{H}(S_0/p^m S_0), \mathfrak{m}_\partial\right), \\
  \mathrm{AF\acute{E}t}^{\wedge_{J_R}}\!\left(R, \mathfrak{m}_\partial\right) &= \varprojlim_{n \ge 1} \mathrm{AF\acute{E}t}\!\left(\mathrm{H}(R_0/I_{R_0}^n), \mathfrak{m}_\partial\right).
\end{align*}
Parts~\textup{(1)}, \textup{(2)}, and~\textup{(3)} of the following theorem are proved in Section~\ref{sec:tilting} as Theorems~\ref{thm:E2-nogo}, \ref{thm:unified-tilting}, and~\ref{thm:unified-AFEt-tilting}, respectively.

\begin{mthm}
\label{mthm:C}
Let $\underline{A} = (A, \phi_A, j \colon J \to A, u_A, \sigma_A) \in \mathrm{PerfPrism}^{\mathrm{str}}(\mathrm{Sp}, \mathrm{H}\mathbb{F}_p)$ have discrete tilt $R \simeq \mathrm{H}R_0$, and set $S = A /\!/_{\mathbb{E}_2}^\wedge J$.
\begin{enumerate}
  \item[\textup{(1)}] If $R_0 \neq 0$, then the linear cofiber $A/J$ admits no $\mathbb{E}_2$-algebra structure in $\mathrm{Mod}_A(\mathrm{Sp})$, and $A/J^{\otimes_A q}$ admits no $\mathbb{E}_\infty$-algebra structure in $\mathrm{Mod}_A(\mathrm{Sp})$ for any $q \ge 1$.
  \item[\textup{(2)}] Completed base change along $A \to S$ and base change along $A \to R$ induce equivalences of $\infty$-categories
  \[
    \mathrm{Perfd}_S^{\mathbb{E}_2} \;\xleftarrow{\;L_{\mathbb{E}_2}\;}\; \mathrm{PerfPrism}^{\mathrm{str}, \mathrm{disc}}_{\underline{A}}(\mathrm{Sp}, \mathrm{H}\mathbb{F}_p) \;\xrightarrow{\;R_{\mathrm{tilt}}\;}\; \mathrm{Perf}_{R_0}^{I_{R_0}\text{-}\mathrm{comp}},
  \]
  and $A_{\mathrm{inf}, \mathrm{H}\mathbb{F}_p}$ defines a quasi-inverse to $L_{\mathbb{E}_2}$.
  \item[\textup{(3)}] For any almost setup $(A, \mathfrak{m}_\partial)$ in $\mathrm{Sp}$, base change induces equivalences of pro-nilpotent almost finite \'etale $\infty$-categories
  \[
    \mathrm{AF\acute{E}t}^{\wedge_p, \mathbb{E}_1}\!\left(S, \mathfrak{m}_\partial\right) \;\xleftarrow{\;L_{\mathrm{AF\acute{E}t}}^\wedge\;}\; \mathrm{AF\acute{E}t}^{\wedge_{(p, J)}}\!\left(A, \mathfrak{m}_\partial\right) \;\xrightarrow{\;R_{\mathrm{AF\acute{E}t}}^\wedge\;}\; \mathrm{AF\acute{E}t}^{\wedge_{J_R}}\!\left(R, \mathfrak{m}_\partial\right).
  \]
  Whenever $I_{R_0} \subset \sqrt{\bar{\mathfrak{m}}_{\partial, R}}$, the completion functor $\mathrm{AF\acute{E}t}(R, \mathfrak{m}_\partial) \to \mathrm{AF\acute{E}t}^{\wedge_{J_R}}(R, \mathfrak{m}_\partial)$ is an equivalence; whenever $p \in \sqrt{\bar{\mathfrak{m}}_{\partial, S}}$, the completion functor $\mathrm{AF\acute{E}t}^{\mathbb{E}_1}(S, \mathfrak{m}_\partial) \to \mathrm{AF\acute{E}t}^{\wedge_p, \mathbb{E}_1}(S, \mathfrak{m}_\partial)$ is an equivalence.
\end{enumerate}
\end{mthm}

Parts~\textup{(2)} and~\textup{(3)} of Theorem~\ref{mthm:C} hold equally over $(\mathcal{D}(\mathbb{Z}), \mathbb{F}_p)$ with $\mathcal{D}(\mathbb{Z})$, $\mathbb{Z}$, and $\mathbb{F}_p$ in place of $\mathrm{Sp}$, $\mathbb{S}$, and $\mathrm{H}\mathbb{F}_p$; although $S \simeq \mathrm{H}S_0$ is discrete in $\mathrm{Sp}$ \cite[Thm.~1.13]{Mao23}, over $\mathcal{D}(\mathbb{Z})$ the $\mathbb{E}_2$-quotient $S \simeq (\mathrm{H}S_0 \otimes_{\mathbb{S}} \mathrm{H}\mathbb{Z})^\wedge_p$ retains nontrivial higher homotopy whenever $S_0 \neq 0$, as established in Theorem~\ref{thm:unified-tilting}\textup{(4)}. Remarks~\ref{rem:counterexample-nonliftable} and~\ref{rem:counterexample-nontrivial} provide counterexamples showing that when $p \notin \sqrt{\bar{\mathfrak{m}}_{\partial, S}}$ or $I_{R_0} \not\subset \sqrt{\bar{\mathfrak{m}}_{\partial, R}}$, essential surjectivity fails for both completion functors $\mathrm{AF\acute{E}t}^{\mathbb{E}_1}(S, \mathfrak{m}_\partial) \to \mathrm{AF\acute{E}t}^{\wedge_p, \mathbb{E}_1}(S, \mathfrak{m}_\partial)$ and $\mathrm{AF\acute{E}t}(R, \mathfrak{m}_\partial) \to \mathrm{AF\acute{E}t}^{\wedge_{J_R}}(R, \mathfrak{m}_\partial)$, while fullness fails both on the open torus under $I_{R_0}$-adic completion and under reduction modulo the nonnilpotent radical $\sqrt{I_{R_0}}$. Thus, neither radical hypothesis in Theorem~\ref{mthm:C}\textup{(3)} can be omitted.

To integrate all primes, let $\mathcal{C} \in \mathrm{CAlg}(\mathrm{Pr}^{L,\mathrm{st}})$ have monoidal unit $\mathbb{1}$, and let $\{\mathbb{k}_p\}_p$ be a family of commutative algebras in $\mathcal{C}$ indexed by all primes $p$ such that $(\mathcal{C}, \mathbb{k}_p)$ is a prismatic base for each $p$. Write $\mathbb{N}_{\ge 1}^\times$ for the multiplicative monoid of positive integers and $\widehat{A} = \prod_p A^\wedge_p$ for the profinite completion of $A \in \mathrm{CAlg}(\mathcal{C})$. A \emph{$\Lambda$-prism} over $(\mathcal{C}, \{\mathbb{k}_p\}_p)$ is a tuple $(A, \{\psi^n\}_{n \ge 1}, \{j_p \colon I_p \to A^\wedge_p, u_p, \sigma_p\}_p)$ satisfying three axioms:
\begin{enumerate}
  \item[\textup{(a)}] the pair $(A, \{\psi^n\}_{n \ge 1})$ belongs to $\mathrm{Fun}(B\mathbb{N}_{\ge 1}^\times, \mathrm{CAlg}(\mathcal{C}))$ and its arithmetic fracture square is a pullback, giving an equivalence $A \to A_{\mathbb{Q}} \times_{\widehat{A}_{\mathbb{Q}}} \widehat{A}$ in $\mathrm{CAlg}(\mathcal{C})$;
  \item[\textup{(b)}] for each prime $p$, the tuple $(A^\wedge_p, \psi^p, j_p \colon I_p \to A^\wedge_p, u_p, \sigma_p)$ belongs to $\mathrm{Prism}^{\mathrm{desc}}(\mathcal{C}, \mathbb{k}_p)$;
  \item[\textup{(c)}] for each pair of distinct primes $\ell \neq p$, the commuting endomorphism $\psi^\ell \colon A^\wedge_p \to A^\wedge_p$ lifts to an endomorphism of $(A^\wedge_p, \psi^p, j_p, u_p, \sigma_p)$ in $\mathrm{Prism}^{\mathrm{desc}}(\mathcal{C}, \mathbb{k}_p)$.
\end{enumerate}
Given a sharp fine saturated monoid $P$ with $B\mathbb{N}_{\ge 1}^\times$-action $n \cdot y = ny$ on $P_{\mathbb{Q}}$, a \emph{logarithmic $\Lambda$-prism} with chart $P_{\mathbb{Q}}$ adjoins a morphism $\mathbb{1}[P_{\mathbb{Q}}] \to A$ in $\mathrm{Fun}(B\mathbb{N}_{\ge 1}^\times, \mathrm{CAlg}(\mathcal{C}))$, which induces a logarithmic chart $P \to P_{\mathbb{Q}} \to \Omega^\infty_{\mathcal{C}}(A^\wedge_p)$ with trivial unit factor $e_p = 1$ in $\mathrm{LogPrism}^{\mathrm{desc}}(\mathcal{C}, \mathbb{k}_p)$ at each prime $p$ and shares the boundary ideal $\mathfrak{m}_{\partial, \mathbb{Q}} \simeq \mathfrak{m}_{\partial, p}$. Axiom~\textup{(c)} requires pointwise lifts for each $\ell \neq p$; over $\mathcal{D}(\mathbb{Z})$, these extend uniquely to a coherent action of the submonoid $\mathbb{N}_{(p)}^\times \subset \mathbb{N}_{\ge 1}^\times$ of positive integers prime to $p$ whenever $A^\wedge_p$ is discrete and $(p, d_p)$ is a regular sequence on $\pi_0(A^\wedge_p)$ for a principal ideal $I_p = (d_p)$, whereas over $\mathrm{Sp}$, higher stable stems starting with the Hopf element $\eta \in \pi_1(\mathbb{S}_2)$ enter the vertical homotopy fibers; see Definition~\ref{def:global-lambda-prism} and Remark~\ref{rem:lambda-coherence}.

Specializing to $\mathrm{Sp}$ with monoidal unit $\mathbb{S}$ and $\mathbb{k}_p = \mathrm{H}\mathbb{F}_p$, for a nontrivial sharp fine saturated monoid $P$ define the spherical logarithmic Habiro ring by
\[
  A_{\mathrm{Hab}} = \varprojlim_{n \ge 1} \mathbb{S}[P_{\mathbb{Q}}][q]/((q;q)_n), \qquad (q;q)_n = \prod_{k=1}^n (1 - q^k),
\]
with $\psi^n(q) = q^n$ and $\psi^n$ acting by multiplication by $n$ on $P_{\mathbb{Q}}$. For each prime $p$ and each $m \ge 1$ with $p \nmid m$, let $\Phi_m$ denote the $m$-th cyclotomic polynomial, let $R_m = \mathbb{Z}_p[x]/(\Phi_m(x))$ with reduction $R_{m, \mathbb{F}_p} = R_m/pR_m$, let $\mathbb{S}_m$ be the unique connective finite \'etale lift of $R_m$ over $\mathbb{S}_p$, and set $A_{p, m} = (\mathbb{S}_m[P_{\mathbb{Q}}])^\wedge_p[[q_m - 1]]$ with $q_m = q x^{-1}$, equipped with the $\psi^p$-action sending $x \mapsto x^p$ on $\mathbb{S}_m$, multiplying by $p$ on $P_{\mathbb{Q}}$, and sending $q_m \mapsto q_m^p$. Set $d_p = (\Phi_{pm}(q))_{p \nmid m}$, write $I_{p, \mathrm{Hab}} = (d_p)$ for the principal ideal generated by $d_p$, define the perfections
\[
  A_{\mathrm{perf}, p} = \left(\varinjlim_{\psi^p} {A_{\mathrm{Hab}}}^\wedge_p\right)^{\!\wedge}_{(p, d_p)}, \qquad
  A_{p, m, \mathrm{perf}} = \left(\varinjlim_{\psi^p} A_{p, m}\right)^{\!\wedge}_{(p, \Phi_{pm}(q))},
\]
and set $R_{\mathrm{Hab}, p} = (\varinjlim_r \prod_{p \nmid m} R_{m, \mathbb{F}_p}[P_{\mathbb{Q}}][[q_m^{1/p^r} - 1]])^\wedge_{d_p}$, cut out inside the componentwise tilts by uniform $p$-power root depth across $m$. Section~\ref{sec:global} proves the following theorem, combining Proposition~\ref{prop:habiro-decomp} with Theorems~\ref{thm:habiro-prism} and~\ref{thm:habiro-discrete-landing}.

\begin{mthm}
\label{mthm:D}
Let $P$ be a nontrivial sharp fine saturated monoid.
\begin{enumerate}
  \item[\textup{(1)}] The tuple $(A_{\mathrm{Hab}}, \{\psi^n\}_{n \ge 1}, \{I_{p, \mathrm{Hab}}\}_p; P_{\mathbb{Q}})$ is a logarithmic $\Lambda$-prism over $(\mathrm{Sp}, \{\mathrm{H}\mathbb{F}_p\}_p)$. For each prime $p$, there is a $\psi^p$-equivariant equivalence ${A_{\mathrm{Hab}}}^\wedge_p \to \prod_{p \nmid m} A_{p, m}$, and the perfection map ${A_{\mathrm{Hab}}}^\wedge_p \to A_{\mathrm{perf}, p}$ is a split monomorphism in $\mathrm{Mod}_{{A_{\mathrm{Hab}}}^\wedge_p}(\mathrm{Sp})$.
  \item[\textup{(2)}] For each prime $p$, the ring $R_{\mathrm{Hab}, p}$ is a discrete perfect $\mathbb{F}_p$-algebra satisfying $A_{\mathrm{perf}, p} \xrightarrow{\sim} W_{\mathrm{H}\mathbb{F}_p}(\mathrm{H}R_{\mathrm{Hab}, p}) \simeq \mathbb{S}W(R_{\mathrm{Hab}, p})$ and $\pi_0(A_{\mathrm{perf}, p}) \cong W(R_{\mathrm{Hab}, p}) \subsetneq \prod_{p \nmid m} \pi_0(A_{p, m, \mathrm{perf}})$.
  \item[\textup{(3)}] For each prime $p$, the $p$-complete free $\mathbb{E}_2$-quotient $S_{p, \mathrm{Hab}} = {A_{\mathrm{Hab}}}^\wedge_p /\!/_{\mathbb{E}_2}^\wedge I_{p, \mathrm{Hab}}$ is discrete:
  \[
    S_{p, \mathrm{Hab}} \;\xrightarrow{\;\sim\;}\; \mathrm{H}\!\left(\prod_{p \nmid m} \left((\mathbb{Z}_p[q]/(\Phi_{pm}(q)))[P_{\mathbb{Q}}]\right)^\wedge_p\right).
  \]
\end{enumerate}
\end{mthm}

Parts~\textup{(1)} and~\textup{(2)} of Theorem~\ref{mthm:D} hold equally over $\mathcal{D}(\mathbb{Z})$ with $\mathbb{Z}$, $\mathbb{F}_p$, $\mathrm{H}R_m$, and $\mathrm{H}W(R_{\mathrm{Hab}, p})$ in place of $\mathbb{S}$, $\mathrm{H}\mathbb{F}_p$, $\mathbb{S}_m$, and $\mathbb{S}W(R_{\mathrm{Hab}, p})$. Since ${A_{\mathrm{Hab}}}^\wedge_p$ is not perfect, Theorem~\ref{mthm:D}\textup{(3)} extends the discreteness result of \cite[Thm.~1.13]{Mao23} to a $\Lambda$-prism whose $p$-adic completions are not perfect. Combining nilpotent invariance along a uniform cyclotomic congruence with Frobenius conjugation in characteristic $p$ also establishes dividing invariance for pro-nilpotent almost finite \'etale covers of $S_{p, \mathrm{Hab}}$, including wildly ramified Artin--Schreier covers; see Proposition~\ref{prop:habiro-pronilp-wild}.

Let $P$ be a sharp fine saturated monoid, with $\mathfrak{m}_{\partial, \{0\}, \mathbb{Q}} = \mathfrak{m}_{\partial, \{0\}, p} = \mathbb{S}$ when $P = \{0\}$, and write $\mathrm{F\acute{E}t}(A) = \mathrm{AF\acute{E}t}(A, A)$ and $\mathrm{F\acute{E}t}(U)$ for the categories of finite \'etale algebras over $A$ and over a scheme $U$. For any connective $\mathbb{S}[P_{\mathbb{Q}}]$-algebra $A$, following \cite{Bar17, BH21}, we associate to the effective Burnside $\infty$-category $\mathrm{Span}(\mathrm{AF\acute{E}t}(A, \mathfrak{m}_{\partial, \mathbb{Q}})^{\mathrm{op}})$ the almost finite \'etale $K$-theory spectrum $K^{\mathrm{f\acute{e}t}, \mathrm{alm}}(A, \mathfrak{m}_{\partial, \mathbb{Q}}) = K(\mathrm{Span}(\mathrm{AF\acute{E}t}(A, \mathfrak{m}_{\partial, \mathbb{Q}})^{\mathrm{op}}))$ and its $\mathrm{MU}$-module spectrum $K_{\mathrm{MU}}^{\mathrm{f\acute{e}t}, \mathrm{alm}} = \mathrm{MU} \otimes_{\mathbb{S}} K^{\mathrm{f\acute{e}t}, \mathrm{alm}}$, writing $K^{\mathrm{f\acute{e}t}}(A^\circ) = K^{\mathrm{f\acute{e}t}, \mathrm{alm}}(A^\circ, A^\circ)$ and $K_{\mathrm{MU}}^{\mathrm{f\acute{e}t}}(A^\circ) = \mathrm{MU} \otimes_{\mathbb{S}} K^{\mathrm{f\acute{e}t}}(A^\circ)$ on the unit ideal. We compare them with continuous nonconnective $K$-theory $\mathbb{K}^{\mathrm{cont}}$ and general continuous localizing invariants on the $\infty$-category $\mathrm{Cat}_{\mathrm{st}}^{\mathrm{dual}}$ of dualizable presentable stable $\infty$-categories \cite[Sections~1 and~4]{Efi24}, evaluated on the almost module $\infty$-category $\mathcal{A} = \mathrm{Mod}_A^{\mathrm{alm}}(\mathrm{Sp}) \in \mathrm{Cat}_{\mathrm{st}}^{\mathrm{dual}}$ associated with $(A, \mathfrak{m}_{\partial, \mathbb{Q}})$. On $\widehat{A}$, write $\prod_p^{\mathrm{unif}} \mathrm{AF\acute{E}t}(A^\wedge_p, \mathfrak{m}_{\partial, p})$ for the full subcategory of $\prod_p \mathrm{AF\acute{E}t}(A^\wedge_p, \mathfrak{m}_{\partial, p})$ cut out by uniform projective retract ranks across all primes $p$. Section~\ref{sec:fracture} proves the following theorem in $\mathrm{Sp}$, combining Theorems~\ref{thm:global-spherical-kummer}, \ref{thm:global-dividing-invariance}, and~\ref{thm:three-tier-arithmetic-fracture} with Lemma~\ref{lem:unif-product-AFEt}; the same statements hold for input algebras and module categories over $\mathcal{D}(\mathbb{Z})$ with $\mathbb{Z}$ in place of $\mathbb{S}$.

\begin{mthm}
\label{mthm:E}
Let $P$ be a sharp fine saturated monoid.
\begin{enumerate}
  \item[\textup{(1)}] Suppose $P \neq \{0\}$, let $B \in \mathrm{CAlg}(\mathrm{Sp}_{\ge 0})$ have $\pi_0(B) = R_0$ a regular Noetherian domain flat over $\mathbb{Z}$, and set $A = B[P_{\mathbb{Q}}]$, $\bar{\mathfrak{m}}_{\partial, \mathbb{Q}} = \mathrm{im}(\pi_0(\mathfrak{m}_{\partial, \mathbb{Q}}) \to R_0[P_{\mathbb{Q}}])$, and $U = \mathrm{Spec}(R_0[P^{\mathrm{gp}} \otimes_{\mathbb{Z}} \mathbb{Q}])$. Then base change and truncation induce equivalences of $\infty$-categories
  \[
    \mathrm{F\acute{E}t}(A) \;\longrightarrow\; \mathrm{AF\acute{E}t}\!\left(A, \mathfrak{m}_{\partial, \mathbb{Q}}\right) \;\longrightarrow\; \mathrm{AF\acute{E}t}\!\left(R_0[P_{\mathbb{Q}}], \bar{\mathfrak{m}}_{\partial, \mathbb{Q}}\right) \;\longrightarrow\; \mathrm{F\acute{E}t}(U).
  \]
  Hence, for any finite rational polyhedral fan $\Sigma$ subdividing $\sigma_P$ with chart algebras $A_{\tau_F} = B[Q_{\tau_F, \mathbb{Q}}]$ over $F \in \mathcal{I}$ and $A^\circ = B[P^{\mathrm{gp}} \otimes_{\mathbb{Z}} \mathbb{Q}]$, both $E = K^{\mathrm{f\acute{e}t}, \mathrm{alm}}$ and $E = K_{\mathrm{MU}}^{\mathrm{f\acute{e}t}, \mathrm{alm}}$ satisfy dividing descent $E(A, \mathfrak{m}_{\partial, \mathbb{Q}}) \xrightarrow{\sim} \varprojlim_{F \in \mathcal{I}} E(A_{\tau_F}, \mathfrak{m}_{\partial, \mathbb{Q}}) \xrightarrow{\sim} E(A^\circ, A^\circ)$, independently of the subdivision $\Sigma$.
  \item[\textup{(2)}] Let $A \in \mathrm{CAlg}_{\mathbb{S}[P_{\mathbb{Q}}]}(\mathrm{Sp}_{\ge 0})$, with arithmetic fracture pullback $A \simeq A_{\mathbb{Q}} \times_{\widehat{A}_{\mathbb{Q}}} \widehat{A}$.
  \begin{enumerate}
    \item[\textup{(a)}] Base change induces a symmetric monoidal equivalence $\mathcal{A} \to \mathcal{A}_{\mathbb{Q}} \times_{\widehat{\mathcal{A}}_{\mathbb{Q}}} \widehat{\mathcal{A}}$ for the corresponding almost module $\infty$-categories and restricts to a pullback equivalence of $\infty$-categories
    \[
      \mathrm{AF\acute{E}t}\!\left(A, \mathfrak{m}_{\partial, \mathbb{Q}}\right) \;\longrightarrow\; \mathrm{AF\acute{E}t}\!\left(A_{\mathbb{Q}}, \mathfrak{m}_{\partial, \mathbb{Q}}\right) \times_{\mathrm{AF\acute{E}t}(\widehat{A}_{\mathbb{Q}}, \mathfrak{m}_{\partial, \mathbb{Q}})} \prod_{p}^{\mathrm{unif}} \mathrm{AF\acute{E}t}\!\left(A^\wedge_p, \mathfrak{m}_{\partial, p}\right).
    \]
    \item[\textup{(b)}] For $A = \mathbb{S}[P_{\mathbb{Q}}]$ and for both $E = K^{\mathrm{f\acute{e}t}, \mathrm{alm}}$ and $E = K_{\mathrm{MU}}^{\mathrm{f\acute{e}t}, \mathrm{alm}}$, the comparison morphism of spectra $E(A, \mathfrak{m}_{\partial, \mathbb{Q}}) \to E(A_{\mathbb{Q}}, \mathfrak{m}_{\partial, \mathbb{Q}}) \times_{E(\widehat{A}_{\mathbb{Q}}, \mathfrak{m}_{\partial, \mathbb{Q}})} E(\widehat{A}, \mathfrak{m}_{\partial, \mathbb{Q}})$ fails to be surjective on $\pi_0$.
    \item[\textup{(c)}] Each continuous localizing invariant on $\mathrm{Cat}_{\mathrm{st}}^{\mathrm{dual}}$, and in particular $\mathbb{K}^{\mathrm{cont}}$, satisfies arithmetic fracture excision on the dualizable almost module category $\mathcal{A}$:
    \[
      \mathbb{K}^{\mathrm{cont}}(\mathcal{A}) \;\xrightarrow{\;\sim\;}\; \mathbb{K}^{\mathrm{cont}}(\mathcal{A}_{\mathbb{Q}}) \times_{\mathbb{K}^{\mathrm{cont}}(\widehat{\mathcal{A}}_{\mathbb{Q}})} \mathbb{K}^{\mathrm{cont}}(\widehat{\mathcal{A}}).
    \]
  \end{enumerate}
\end{enumerate}
\end{mthm}

\subsection{Organization of the paper}
Section~\ref{sec:bases} develops general prisms over a prismatic base $(\mathcal{C}, \mathbb{k})$ without a $t$-structure or $W_2$: we construct the internal Cuntz--Deninger Witt functor $W_{\mathbb{k}}$, define perfect and descendable prism objects via pullbacks of fibrations, prove rigidity of prism morphisms by combining square-zero endomorphisms on invertible modules with $(p, J)$-complete descendability \cite{Mat16}, and construct the universal perfection left adjoint $L_{\mathrm{perf}}$. Section~\ref{sec:rational-perf}, still in this generality, develops logarithmic prisms together with rational perfection $P_{\mathbb{Q}}$ of sharp fine saturated monoids, constructs the boundary commutative Smith ideal $\mathfrak{m}_{\partial, \mathbb{Q}}$ independent of $p$, proves dividing descent on rational perfections, and proves boundary rigidity under interior monoid morphisms.

Section~\ref{sec:tilting} specializes to local prisms at a fixed prime $p$ over $\mathrm{Sp}$ and over $\mathcal{D}(\mathbb{Z})$. We verify the prismatic base axioms for $(\mathrm{Sp}, \mathrm{H}\mathbb{F}_p)$ and $(\mathcal{D}(\mathbb{Z}), \mathbb{F}_p)$, show that $W_{\mathrm{big}}(\mathbb{F}_2)$ admits no monoid-ring kernel completion in Proposition~\ref{prop:no-big-witt-CD} and that compatibility with $(u_A, u_B)$ cannot in general be omitted over $\mathcal{D}(\mathbb{F}_p)$ in Proposition~\ref{prop:forgetful-rigidity}, prove the nonexistence of $\mathbb{E}_2$- and $\mathbb{E}_\infty$-algebra structures on linear quotients over $\mathrm{Sp}$ via the Hopkins--Mahowald theorem \cite[Thm.~5.1]{ACB19} and the nilpotence theorem \cite[Thm.~A, Thm.~4.7]{MNN15}, \cite[Thm.~1.1]{Hah22}, and deduce perfectoid and almost finite \'etale tilting over $\mathrm{Sp}$ and $\mathcal{D}(\mathbb{Z})$ from Postnikov towers in $\mathrm{Alg}_{\mathbb{E}_1}(\mathrm{LMod}_S)$ and the discrete theory of \cite{GR03}. Section~\ref{sec:global} formulates $\Lambda$-prisms and logarithmic $\Lambda$-prisms, establishes the $p$-adic Chinese remainder decomposition and perfection of the spherical logarithmic Habiro ring $A_{\mathrm{Hab}}$ and its $\mathcal{D}(\mathbb{Z})$ analogue, proves discreteness of its spherical $\mathbb{E}_2$-quotient $S_{p, \mathrm{Hab}}$ by reducing along a parameter map $u \mapsto 1$ from spherical group rings to the Hopkins--Mahowald theorem via a uniform cyclotomic congruence, and deduces dividing invariance for pro-nilpotent almost finite \'etale covers. Section~\ref{sec:fracture} establishes global Kummer purity and dividing invariance over regular Noetherian bases flat over $\mathbb{Z}$ via toroidal modifications \cite{KKMS73, Oda88}, exhibits the $\pi_0$-obstruction to arithmetic fracture excision for Span invariants using everywhere locally isomorphic Gassmann pairs \cite{Kom76, Per77}, and deduces arithmetic fracture excision for $\mathbb{K}^{\mathrm{cont}}$ on dualizable almost module $\infty$-categories from the equivalence $\mathcal{A}^{\mathrm{tors}} \to \widehat{\mathcal{A}}^{\mathrm{tors}}$ of torsion Verdier fibers under smashing rationalization.

This paper is self-contained. In future work, we intend to develop three further directions: $p$-divisible animated logarithmic prisms and logarithmic almost purity over semistable models of mixed characteristic; almost module theory independent of characteristic on divisible spherical monoid algebras and its applications to continuous $K$-theory of dual complexes; and higher-dimensional logarithmic derived algebraic cobordism incorporating quasi-smooth transfers, Lazard orientations, and localization sequences.

\subsection{Notation and conventions}
We work throughout in the language of $\infty$-categories following \cite{HTT, HA}. Write $\mathcal{S}$ for the $\infty$-category of spaces, $\mathrm{CMon}(\mathcal{S})$ for commutative monoid spaces, $\mathrm{CGrp}(\mathcal{S}) \subset \mathrm{CMon}(\mathcal{S})$ for grouplike commutative monoid spaces, $\mathrm{Sp}$ for spectra, $\mathrm{Cat}_\infty$ for small $\infty$-categories, $\mathrm{Pr}^L$ for presentable $\infty$-categories with colimit-preserving functors, and $\mathrm{Pr}^{L,\mathrm{st}}$ for presentable stable $\infty$-categories with colimit-preserving functors; for any $\infty$-category $\mathcal{E}$, write $\mathrm{Map}_{\mathcal{E}}(X, Y)$ for the mapping space between $X, Y \in \mathcal{E}$. Any $\mathcal{D} \in \mathrm{Pr}^{L,\mathrm{st}}$ is canonically tensored over $\mathrm{Sp}$ \cite[Prop.~4.8.2.18]{HA}; setting $\mathbb{S}_{\mathbb{Q}} = \varinjlim_{n \in (\mathbb{N}_{\ge 1}, |)} \mathbb{S}$, we write $X_{\mathbb{Q}} = X \otimes_{\mathbb{S}} \mathbb{S}_{\mathbb{Q}}$ for the rationalization of any $X \in \mathcal{D}$. For a symmetric monoidal $\infty$-category $\mathcal{D}$, write $\mathrm{CAlg}(\mathcal{D})$ for commutative algebra objects, $\mathrm{Alg}_{\mathbb{E}_n}(\mathcal{D})$ for $\mathbb{E}_n$-algebra objects, $\mathrm{Mod}_A(\mathcal{D})$ for $A$-modules over $A \in \mathrm{CAlg}(\mathcal{D})$, $\mathrm{LMod}_S(\mathcal{D})$ for left $S$-modules, and $\mathrm{BMod}_T(\mathcal{D})$ for $(T, T)$-bimodules over $T \in \mathrm{Alg}_{\mathbb{E}_1}(\mathcal{D})$. Write $\mathcal{D}^{\mathrm{dual}} \subset \mathcal{D}$ for the full subcategory of dualizable objects; when $\mathcal{D}$ is closed symmetric monoidal with unit $\mathbb{1}_{\mathcal{D}}$, write $\underline{\mathrm{Hom}}_{\mathcal{D}}(X, Y)$ for its internal $\mathrm{Hom}$ and $D^\vee = \underline{\mathrm{Hom}}_{\mathcal{D}}(D, \mathbb{1}_{\mathcal{D}})$ for the dual, abbreviating $\mathrm{Map}_{\mathrm{Mod}_A(\mathcal{D})}$ and $\underline{\mathrm{Hom}}_{\mathrm{Mod}_A(\mathcal{D})}$ to $\mathrm{Map}_A$ and $\underline{\mathrm{Hom}}_A$. An object $K \in \mathcal{D}$ is invertible if the functor $K \otimes - \colon \mathcal{D} \to \mathcal{D}$ is an equivalence, and we write $K^{-1}$ for its tensor inverse. Whenever $\mathcal{D}$ is a symmetric monoidal stable $\infty$-category, its tensor product is assumed exact in each variable, and for any $X \in \mathcal{D}$ we write $\mathrm{Thick}^\otimes_{\mathcal{D}}(X) \subset \mathcal{D}$ for the smallest full subcategory containing $X$ that is closed under shifts, finite colimits, retracts, and tensoring with arbitrary objects of $\mathcal{D}$.

For a stable $\infty$-category $\mathcal{D}$ equipped with a $t$-structure, we write $\mathcal{D}_{\ge 0}$ and $\mathcal{D}_{\le 0}$ for its connective and coconnective subcategories, $\mathcal{D}_{[0,0]} = \mathcal{D}_{\ge 0} \cap \mathcal{D}_{\le 0}$ for its heart, $\tau_{\ge n}$ and $\tau_{\le n}$ for the truncation functors, and $\pi_n = \pi_n^{\mathcal{D}} \colon \mathcal{D} \to \mathcal{D}_{[0,0]}$ for the $n$-th homotopy object functor. The $t$-structure is left-separated if $\bigcap_{n \ge 0} \mathcal{D}_{\ge n} = \{0\}$; when $\mathcal{D}$ is symmetric monoidal with unit $\mathbb{1}_{\mathcal{D}}$, a $t$-structure on $\mathcal{D}$ is compatible if $\mathbb{1}_{\mathcal{D}} \in \mathcal{D}_{\ge 0}$ and $\mathcal{D}_{\ge 0}$ is closed under $\otimes$. When $\mathcal{D} \in \mathrm{CAlg}(\mathrm{Pr}^{L,\mathrm{st}})$ carries a compatible $t$-structure whose coconnective part $\mathcal{D}_{\le 0}$ is closed under filtered colimits and $A \in \mathrm{CAlg}(\mathcal{D}_{\ge 0})$, an object $M \in \mathrm{Mod}_A(\mathcal{D})_{\ge 0}$ is flat over $A$ if $M \otimes_A -$ preserves $\mathrm{Mod}_A(\mathcal{D})_{[0,0]}$. In both $\mathrm{Sp}$ and $\mathcal{D}(\mathbb{Z})$, identifying the heart with $\mathrm{Ab}$ via $\pi_0$, we write $\mathrm{H}M$ for the discrete object associated with an abelian group $M$. For a morphism $A \to B$ of $\mathbb{E}_\infty$-algebras or $\mathbb{E}_1$-algebras, we write $L_{B/A}^{\mathbb{E}_\infty}$ and $L_{B/A}^{\mathbb{E}_1}$ for the relative cotangent complexes \cite[Section~7.3]{HA}. For an object $X$ of a stable $\infty$-category admitting sequential limits, a prime $p$, and $m \ge 1$, we write $X/p^m = \mathrm{cofib}(p^m \cdot \mathrm{id}_X \colon X \to X)$ and $X^\wedge_p = \varprojlim_{m \ge 1} X/p^m$ for its $p$-adic completion; for a monoidal unit $\mathbb{1}$, we write $\mathbb{1}_p = \mathbb{1}^\wedge_p$, and in particular $\mathbb{S}_p = \mathbb{S}^\wedge_p$. For a module $M$ and an element $a$ acting on $M$, we write $M[a] = \ker(a \colon M \to M)$ for the $a$-torsion submodule. Write $\mathbb{N} = \mathbb{Z}_{\ge 0}$ for the additive monoid of nonnegative integers, and view a monoid or group $G$ as a one-object category $BG$, so that $\mathrm{Fun}(B\mathbb{N}, \mathcal{E})$ and $\mathrm{Fun}(B\mathbb{Z}, \mathcal{E})$ denote the $\infty$-categories of objects of $\mathcal{E}$ equipped with an endomorphism or an autoequivalence, respectively. Write $\mathrm{Tot}(X^\bullet) = \varprojlim_{\Delta} X^\bullet$ for the totalization of a cosimplicial object $X^\bullet$, and $\mathrm{ev}_0, \mathrm{ev}_1 \colon \mathrm{Fun}(\Delta^1, \mathcal{E}) \to \mathcal{E}$ for evaluation at the endpoints of $\Delta^1$.

For $\mathcal{C} \in \mathrm{CAlg}(\mathrm{Pr}^{L,\mathrm{st}})$, following \cite[Thm.~1.6]{Smith-ideals} and \cite[Thm.~3.1.8]{WY2024}, a commutative Smith ideal in $\mathcal{C}$ is an object of $\mathrm{CAlg}(\mathrm{Fun}(\Delta^1, \mathcal{C})^\square)$ equipped with the pushout-product symmetric monoidal structure given by Day convolution on $\mathrm{Fun}((\Delta^1, \min), \mathcal{C})$ \cite[Section~2.2.6, Ex.~2.2.6.9]{HA}, equivalent via $(j \colon I \to A) \mapsto (A \to \mathrm{cofib}(j))$ to $\mathrm{Fun}(\Delta^1, \mathrm{CAlg}(\mathcal{C}))$; a commutative Smith ideal $\mathfrak{m} \to A$ is smashing idempotent if $\mathfrak{m} \otimes_A \mathfrak{m} \xrightarrow{\sim} \mathfrak{m}$, equivalently $(A/\mathfrak{m}) \otimes_A (A/\mathfrak{m}) \xrightarrow{\sim} A/\mathfrak{m}$. Extending the Smith ideal formulation of homotopical almost mathematics \cite{kato2023mathematics} to stable $\infty$-categories, for any smashing idempotent commutative Smith ideal $\mathfrak{m} \to A$ in $\mathcal{C}$, we write $(-)^a \colon \mathrm{Mod}_A(\mathcal{C}) \to \mathrm{Mod}_A^{\mathrm{alm}}(\mathcal{C}) = \mathrm{Mod}_A(\mathcal{C})/\mathrm{Mod}_{A/\mathfrak{m}}(\mathcal{C})$ for the Verdier quotient by $\ker(\mathfrak{m} \otimes_A -)$, with fully faithful left and right adjoints $(-)_!$ and $(-)_*$; see Section~\ref{subsec:almost-fet-tilting}. Throughout, $p$ and $\ell$ denote prime numbers, and fs abbreviates fine saturated.

\section{Prismatic bases and internal Cuntz--Deninger Witt objects}
\label{sec:bases}

Over any $\mathcal{C} \in \mathrm{CAlg}(\mathrm{Pr}^{L,\mathrm{st}})$ and $\mathbb{k} \in \mathrm{CAlg}(\mathcal{C})$ with $p \cdot \mathrm{id}_{\mathbb{k}} \simeq 0$, combining $\mathbb{1}[-] \dashv \Omega^\infty_{\mathcal{C}}$ with tilting $(-)^\flat$ on $\mathrm{CMon}(\mathcal{S})$ defines an internal Cuntz--Deninger Witt functor $W_{\mathbb{k}}$ without truncated Witt vectors $W_2$ or a $t$-structure. Encoding invertible prism ideals and distinguished factorizations via pullbacks of fibrations over perfect $\delta$-objects then gives perfect and descendable prism objects, morphism rigidity, and the perfection left adjoint $L_{\mathrm{perf}}$.

\subsection{Internal Cuntz--Deninger Witt functors and prismatic bases}
\label{subsec:CD-witt-bases}

Let $\mathcal{C} \in \mathrm{CAlg}(\mathrm{Pr}^{L,\mathrm{st}})$ have monoidal unit $\mathbb{1}$, and fix a prime $p$. Since $\mathcal{S}$ is initial in $\mathrm{CAlg}(\mathrm{Pr}^L)$ \cite[Prop.~4.8.1.15, Cor.~3.2.1.9]{HA}, there is a unique colimit-preserving symmetric monoidal functor $\mathcal{S} \to \mathcal{C}$, inducing a free--forgetful adjunction on commutative algebra objects
\[
  \mathbb{1}[-] \colon \mathrm{CMon}(\mathcal{S}) \;\rightleftarrows\; \mathrm{CAlg}(\mathcal{C}) \colon \Omega^\infty_{\mathcal{C}}, \qquad \Omega^\infty_{\mathcal{C}}(B) = \mathrm{Map}_{\mathcal{C}}(\mathbb{1}, B).
\]
Let $\psi_p \colon \mathrm{id} \Rightarrow \mathrm{id}$ denote the $p$-th power endomorphism on $\mathrm{CMon}(\mathcal{S})$, and let $\mathrm{CMon}_p^{\mathrm{perf}}(\mathcal{S}) \subset \mathrm{CMon}(\mathcal{S})$ be the full subcategory of $p$-perfect $\mathbb{E}_\infty$-monoid spaces, meaning those $M$ for which $\psi_{p,M} \colon M \to M$ is an equivalence. The inclusion admits a right adjoint $(-)^\flat \colon \mathrm{CMon}(\mathcal{S}) \to \mathrm{CMon}_p^{\mathrm{perf}}(\mathcal{S})$ given by $M^\flat = \varprojlim(\cdots \xrightarrow{\psi_p} M \xrightarrow{\psi_p} M)$.

Since any stable $\infty$-category $\mathcal{D}$ is additive \cite[Prop.~1.1.2.14, Cor.~1.4.4.6]{HA}, each $n \in \mathbb{Z}$ determines a natural endomorphism $n \cdot \mathrm{id} \colon \mathrm{id}_{\mathcal{D}} \Rightarrow \mathrm{id}_{\mathcal{D}}$ commuting with all exact functors. In particular, for $\mathcal{C} \in \mathrm{CAlg}(\mathrm{Pr}^{L,\mathrm{st}})$ and any $A \in \mathrm{CAlg}(\mathcal{C})$, the endomorphism $n \cdot \mathrm{id}_M$ on any $M \in \mathrm{Mod}_A(\mathcal{C})$ agrees with $(n \cdot \mathrm{id}_{\mathbb{1}}) \otimes_{\mathbb{1}} \mathrm{id}_M$ and commutes with base change along morphisms in $\mathrm{CAlg}(\mathcal{C})$. For $m \ge 1$, we write $p^m \colon M \to M$ for $p^m \cdot \mathrm{id}_M$.

\begin{definition}
\label{def:internal-CD-witt}
Let $\mathcal{C} \in \mathrm{CAlg}(\mathrm{Pr}^{L,\mathrm{st}})$ have monoidal unit $\mathbb{1}$, and let $\mathbb{k} \in \mathrm{CAlg}(\mathcal{C})$. For any $R \in \mathrm{CAlg}_{\mathbb{k}}(\mathcal{C})$, set $M_R = \Omega^\infty_{\mathcal{C}}(R)^\flat \in \mathrm{CMon}_p^{\mathrm{perf}}(\mathcal{S})$ and let $\varepsilon_R \colon \mathbb{1}[M_R] \to \mathbb{1}[\Omega^\infty_{\mathcal{C}}(R)] \to R$ be the counit composite in $\mathrm{CAlg}(\mathcal{C})$. The \emph{internal Cuntz--Deninger Witt functor} $W_{\mathbb{k}} \colon \mathrm{CAlg}_{\mathbb{k}}(\mathcal{C}) \to \mathrm{CAlg}(\mathcal{C})$ is the Amitsur completion of $\varepsilon_R$, defined by
\[
  W_{\mathbb{k}}(R) = \mathrm{Tot}\!\left(R^{\otimes_{\mathbb{1}[M_R]}(\bullet+1)}\right).
\]
The $\mathbb{1}[M_R]$-algebra structure on each cosimplicial term defines a coaugmentation $\mathbb{1}[M_R] \to W_{\mathbb{k}}(R)$, while projection to the $0$-simplex of $\mathrm{Tot}$ defines an augmentation $W_{\mathbb{k}}(R) \to R$, inducing a morphism $\overline{\mathrm{aug}}_R \colon W_{\mathbb{k}}(R) \otimes_{\mathbb{1}} \mathbb{k} \to R$ in $\mathrm{CAlg}_{\mathbb{k}}(\mathcal{C})$.
\begin{itemize}
  \item An object $R \in \mathrm{CAlg}_{\mathbb{k}}(\mathcal{C})$ is \emph{$\mathbb{k}$-perfect} if $\overline{\mathrm{aug}}_R \colon W_{\mathbb{k}}(R) \otimes_{\mathbb{1}} \mathbb{k} \to R$ is an equivalence.
  \item An object $(R, \phi_R) \in \mathrm{Fun}(B\mathbb{Z}, \mathrm{CAlg}_{\mathbb{k}}(\mathcal{C}))$ is \emph{compatible with $\psi_p$} if $\Omega^\infty_{\mathcal{C}}(\phi_R) \simeq \psi_p$ in $\mathrm{End}_{\mathrm{CMon}(\mathcal{S})}(\Omega^\infty_{\mathcal{C}}(R))$.
\end{itemize}
\end{definition}

By functoriality, $W_{\mathbb{k}}$ induces functors $\mathrm{Fun}(B\mathbb{N}, \mathrm{CAlg}_{\mathbb{k}}(\mathcal{C})) \to \mathrm{Fun}(B\mathbb{N}, \mathrm{CAlg}(\mathcal{C}))$ and $\mathrm{Fun}(B\mathbb{Z}, \mathrm{CAlg}_{\mathbb{k}}(\mathcal{C})) \to \mathrm{Fun}(B\mathbb{Z}, \mathrm{CAlg}(\mathcal{C}))$, and $\overline{\mathrm{aug}}$ defines a natural transformation $((-)\otimes_{\mathbb{1}} \mathbb{k}) \circ W_{\mathbb{k}} \Rightarrow \mathrm{id}$ on $\mathrm{Fun}(B\mathbb{Z}, \mathrm{CAlg}_{\mathbb{k}}(\mathcal{C}))$. When $(R, \phi_R)$ is compatible with $\psi_p$, $\Omega^\infty_{\mathcal{C}}(R)$ is $p$-perfect and the counit $M_R \to \Omega^\infty_{\mathcal{C}}(R)$ is an equivalence in $\mathrm{Fun}(B\mathbb{Z}, \mathrm{CMon}(\mathcal{S}))$. Since $I_R = \mathrm{fib}(\varepsilon_R)$ need not be dualizable in $\mathrm{Mod}_{\mathbb{1}[M_R]}(\mathcal{C})$, the Amitsur totalization $W_{\mathbb{k}}(R)$ differs in general from adic completion with respect to tensor powers of $I_R$.

\begin{definition}
\label{def:prismatic-base}
Fix a prime $p$. A \emph{prismatic base} for $p$ is a pair $(\mathcal{C}, \mathbb{k})$ equipped with a full subcategory $\mathcal{R}_{\mathrm{perf}} \subset \mathrm{Fun}(B\mathbb{Z}, \mathrm{CAlg}_{\mathbb{k}}(\mathcal{C}))$ closed under equivalences, omitted from the notation when understood from context, satisfying:
\begin{enumerate}
  \item[\textup{(1)}] the $\infty$-category $\mathcal{C}$ belongs to $\mathrm{CAlg}(\mathrm{Pr}^{L,\mathrm{st}})$ with monoidal unit $\mathbb{1}$;
  \item[\textup{(2)}] the object $\mathbb{k}$ belongs to $\mathrm{CAlg}(\mathcal{C})$ and is equipped with a nullhomotopy of $p \cdot \mathrm{id}_{\mathbb{k}}$ in $\mathrm{End}_{\mathrm{Mod}_{\mathbb{k}}(\mathcal{C})}(\mathbb{k})$;
  \item[\textup{(3)}] each object of $\mathcal{R}_{\mathrm{perf}}$ is $\mathbb{k}$-perfect and compatible with $\psi_p$, and the restriction $W_{\mathbb{k}}|_{\mathcal{R}_{\mathrm{perf}}} \colon \mathcal{R}_{\mathrm{perf}} \to \mathrm{Fun}(B\mathbb{Z}, \mathrm{CAlg}(\mathcal{C}))$ is fully faithful.
\end{enumerate}
The essential image $\mathcal{B}_{\mathrm{perf}} \subset \mathrm{Fun}(B\mathbb{Z}, \mathrm{CAlg}(\mathcal{C}))$ of $W_{\mathbb{k}}|_{\mathcal{R}_{\mathrm{perf}}}$ is the $\infty$-category of \emph{perfect $\delta$-objects} of the prismatic base.
\end{definition}

Equivalently, the nullhomotopy in Definition~\ref{def:prismatic-base}\textup{(2)} is a $\mathbb{1}$-module lift of the unit $\mathbb{1} \to \mathbb{k}$ along $\mathbb{1} \to \mathbb{1}/p$. By Definition~\ref{def:prismatic-base}\textup{(3)}, $W_{\mathbb{k}} \colon \mathcal{R}_{\mathrm{perf}} \to \mathcal{B}_{\mathrm{perf}}$ is an equivalence of $\infty$-categories; since $\overline{\mathrm{aug}} \colon ((-)\otimes_{\mathbb{1}} \mathbb{k}) \circ W_{\mathbb{k}} \Rightarrow \mathrm{id}_{\mathcal{R}_{\mathrm{perf}}}$ is a natural equivalence, the reduction functor $(-)\otimes_{\mathbb{1}} \mathbb{k} \colon \mathcal{B}_{\mathrm{perf}} \to \mathcal{R}_{\mathrm{perf}}$ is quasi-inverse to $W_{\mathbb{k}}$, giving a natural equivalence $\xi_{\mathbb{k}} \colon W_{\mathbb{k}}((-)\otimes_{\mathbb{1}} \mathbb{k}) \to \mathrm{id}_{\mathcal{B}_{\mathrm{perf}}}$ in $\mathrm{Fun}(\mathcal{B}_{\mathrm{perf}}, \mathcal{B}_{\mathrm{perf}})$.

Before defining prism objects, we record a general symmetric monoidal identity for endomorphisms factoring through an invertible module, which underlies the proof of rigidity below.

\begin{lemma}
\label{lem:square-zero-endomorphism}
Let $\mathcal{D}$ be a symmetric monoidal stable $\infty$-category with unit $B$, $\ell \colon K \to B$ a morphism from an invertible object $K \in \mathcal{D}$, and $\pi_B \colon B \to B/K = \mathrm{cofib}(\ell)$ the cofiber map. For any morphism $\epsilon \colon B \to B$ factoring as $B \xrightarrow{\gamma} K \xrightarrow{\ell} B$, the induced endomorphism $f = \epsilon \otimes_B \mathrm{id}_{B/K} \colon B/K \to B/K$ satisfies $f^2 \simeq 0$. In particular, $(\mathrm{id}_B - \epsilon) \otimes_B \mathrm{id}_{B/K}$ is an equivalence in $\mathcal{D}$.
\end{lemma}

\begin{proof}
Consider the cofiber sequence $K \xrightarrow{\ell} B \xrightarrow{\pi_B} B/K \xrightarrow{\partial} \Sigma K \xrightarrow{\Sigma \ell} \Sigma B$ in $\mathcal{D}$. Since $\pi_B \circ \epsilon = \pi_B \circ \ell \circ \gamma \simeq 0$, we have $f \circ \pi_B \simeq \pi_B \circ \epsilon \simeq 0$, so $f$ factors as $f \simeq \psi \circ \partial$ for some morphism $\psi \colon \Sigma K \to B/K$.

On the other hand, naturality of the symmetry isomorphism $\tau$ in $\mathcal{D}$ applied to $\gamma \colon B \to K$ and $\mathrm{id}_K \colon K \to K$ gives $\mathrm{id}_K \otimes_B \gamma \simeq \tau_{K, K} \circ (\gamma \otimes_B \mathrm{id}_K)$ under the unit identifications $B \otimes_B K \simeq K \simeq K \otimes_B B$. Since $K$ is invertible in $\mathcal{D}$, we have $\mathrm{End}_{\mathcal{D}}(K \otimes_B K) \simeq \mathrm{End}_{\mathcal{D}}(B)$, so $\tau_{K, K} \simeq \varepsilon_K \otimes_B \mathrm{id}_{K \otimes_B K}$ for some $\varepsilon_K \in \mathrm{Aut}_{\mathcal{D}}(B)$. By bifunctoriality of $\otimes_B$,
\[
  \mathrm{id}_K \otimes_B \epsilon = (\mathrm{id}_K \otimes_B \ell) \circ (\mathrm{id}_K \otimes_B \gamma)
  \;\simeq\; (\varepsilon_K \otimes_B \mathrm{id}_K) \circ (\mathrm{id}_K \otimes_B \ell) \circ (\gamma \otimes_B \mathrm{id}_K)
  \;\simeq\; (\varepsilon_K \otimes_B \mathrm{id}_K) \circ \gamma \circ \ell.
\]
Suspending and precomposing with $\partial \colon B/K \to \Sigma K$, the relation $(\Sigma \ell) \circ \partial \simeq 0$ gives
\[
  \partial \circ f \;\simeq\; (\mathrm{id}_{\Sigma K} \otimes_B \epsilon) \circ \partial \;\simeq\; (\varepsilon_K \otimes_B \mathrm{id}_{\Sigma K}) \circ (\Sigma \gamma) \circ (\Sigma \ell) \circ \partial \;\simeq\; 0.
\]
Hence, $f^2 \simeq \psi \circ \partial \circ f \simeq 0$. Therefore, $(\mathrm{id}_{B/K} - f)(\mathrm{id}_{B/K} + f) \simeq \mathrm{id}_{B/K} \simeq (\mathrm{id}_{B/K} + f)(\mathrm{id}_{B/K} - f)$, so $(\mathrm{id}_B - \epsilon) \otimes_B \mathrm{id}_{B/K} \simeq \mathrm{id}_{B/K} - f$ is an equivalence.
\end{proof}

\subsection{Perfect prism objects and coCartesian rigidity}
\label{subsec:perfect-prisms}

In a general stable $\infty$-category $\mathcal{C}$, a prism ideal morphism $j \colon J \to A$ from an invertible $A$-module $J$ need not lift to a commutative Smith ideal \cite[Thm.~1.6]{Smith-ideals}, \cite[Thm.~3.1.8]{WY2024}, so the linear cofiber $A/J$ need not carry a ring structure. We therefore omit any Smith ideal structure and encode both the ideal morphism and the distinguished condition via pullbacks of fibrations over $\mathcal{B}_{\mathrm{perf}}$:
\[
\xymatrix{
  \mathcal{P}_{\mathrm{inv}} \ar@{^{(}->}[r] &
  \mathrm{Fun}^{\mathrm{fib}}(\Delta^1, \mathcal{M}_{\mathrm{perf}}) \times_{\mathcal{M}_{\mathrm{perf}}} \mathcal{B}_{\mathrm{perf}} \ar[r] \ar[d] &
  \mathrm{Fun}^{\mathrm{fib}}(\Delta^1, \mathcal{M}_{\mathrm{perf}}) \ar[d]^{\mathrm{ev}_1} \\
  & \mathcal{B}_{\mathrm{perf}} \ar[r]^-{s_{\mathrm{unit}}} & \mathcal{M}_{\mathrm{perf}},
}
\]
\[
\xymatrix{
  \mathrm{PerfPrism}^{\mathrm{str}}(\mathcal{C}, \mathbb{k}) \ar@{^{(}->}[r] &
  \mathcal{E}_{\mathrm{dist}} \ar[r] \ar[d] &
  \mathcal{E}_{\mathrm{mod}} \ar[d]^{p_*} \\
  & \mathcal{P}_{\mathrm{inv}} \ar[r]^-{s_\phi} & \mathcal{E}_{\mathrm{mod}}.
}
\]
Here $\mathcal{P}_{\mathrm{inv}}$ and $\mathrm{PerfPrism}^{\mathrm{str}}(\mathcal{C}, \mathbb{k})$ are the full subcategories of the two pullbacks specified in Definition~\ref{def:perf-prism-str}.

For any prismatic base $(\mathcal{C}, \mathbb{k})$, let $\mathrm{Mod}(\mathcal{C}) \to \mathrm{CAlg}(\mathcal{C})$ denote the coCartesian fibration classifying $A \mapsto \mathrm{Mod}_A(\mathcal{C})$ \cite[Thm.~4.5.3.1]{HA}. Tensoring fiberwise with $n \cdot \mathrm{id}_{\mathbb{1}} \colon \mathbb{1} \to \mathbb{1}$ defines, for each $n \in \mathbb{Z}$, a natural endomorphism $n \cdot \mathrm{id}$ of $\mathrm{id}_{\mathrm{Mod}(\mathcal{C})}$ over $\mathrm{CAlg}(\mathcal{C})$ preserving coCartesian morphisms.

\begin{definition}
\label{def:perf-prism-str}
Let $(\mathcal{C}, \mathbb{k})$ be a prismatic base with $\infty$-category of perfect $\delta$-objects $\mathcal{B}_{\mathrm{perf}} \subset \mathrm{Fun}(B\mathbb{Z}, \mathrm{CAlg}(\mathcal{C}))$. Let $\mathcal{M}_{\mathrm{perf}} = \mathrm{Mod}(\mathcal{C}) \times_{\mathrm{CAlg}(\mathcal{C})} \mathcal{B}_{\mathrm{perf}} \to \mathcal{B}_{\mathrm{perf}}$ denote the induced coCartesian fibration with unit section $s_{\mathrm{unit}} \colon \mathcal{B}_{\mathrm{perf}} \to \mathcal{M}_{\mathrm{perf}}$, $(A, \phi_A) \mapsto A$, and let $\mathrm{Fun}^{\mathrm{fib}}(\Delta^1, \mathcal{M}_{\mathrm{perf}}) = \mathrm{Fun}(\Delta^1, \mathcal{M}_{\mathrm{perf}}) \times_{\mathrm{Fun}(\Delta^1, \mathcal{B}_{\mathrm{perf}})} \mathcal{B}_{\mathrm{perf}}$ be the $\infty$-category of fiberwise morphisms in $\mathcal{M}_{\mathrm{perf}}$. Define $\mathcal{P}_{\mathrm{inv}}$ to be the full subcategory of $\mathrm{Fun}^{\mathrm{fib}}(\Delta^1, \mathcal{M}_{\mathrm{perf}}) \times_{\mathrm{ev}_1, \mathcal{M}_{\mathrm{perf}}, s_{\mathrm{unit}}} \mathcal{B}_{\mathrm{perf}}$ spanned by objects $((A, \phi_A), j \colon J \to A)$ over $(A, \phi_A) \in \mathcal{B}_{\mathrm{perf}}$ such that $J$ is an invertible object of $\mathrm{Mod}_A(\mathcal{C})$, the algebra $A$ is $(p, J)$-complete in that, writing $A/J^{\otimes_A n} = \mathrm{cofib}(j^{\otimes_A n} \colon J^{\otimes_A n} \to A)$ and $A/(p, J) = A/p \otimes_A A/J$, the completion map
\[
  A \longrightarrow \varprojlim_{m, n \ge 1} \left(A/p^m \otimes_A A/J^{\otimes_A n}\right)
\]
is an equivalence in $\mathrm{Mod}_A(\mathcal{C})$, and the dualizable quotients generate the same thick tensor ideal in $\mathrm{Mod}_A(\mathcal{C})$:
\[
  \mathrm{Thick}^\otimes_{\mathrm{Mod}_A(\mathcal{C})}\!\left(A/(p, J)\right) = \mathrm{Thick}^\otimes_{\mathrm{Mod}_A(\mathcal{C})}\!\left(A/(p, \phi_A^*(J))\right).
\]

Over $\mathcal{P}_{\mathrm{inv}}$, write $\pi_A \colon A \to A/J = \mathrm{cofib}(j)$ for the cofiber map, and let $F_\phi, F_{\mathrm{cof}} \colon \mathcal{P}_{\mathrm{inv}} \to \mathcal{M}_{\mathrm{perf}}$ denote the covariant functors over $\mathcal{B}_{\mathrm{perf}}$ sending $((A, \phi_A), j \colon J \to A)$ to $\phi_A^*(J)$ and $A/J$, respectively. Pulling back $(\mathrm{ev}_0, \mathrm{ev}_1) \colon \mathrm{Fun}^{\mathrm{fib}}(\Delta^1, \mathcal{M}_{\mathrm{perf}}) \to \mathcal{M}_{\mathrm{perf}} \times_{\mathcal{B}_{\mathrm{perf}}} \mathcal{M}_{\mathrm{perf}}$ along $(F_\phi, F_{\mathrm{cof}})$ defines a categorical fibration $\mathcal{E}_{\mathrm{mod}} \to \mathcal{P}_{\mathrm{inv}}$ with fiber $\mathrm{Map}_{\mathrm{Mod}_A(\mathcal{C})}(\phi_A^*(J), A/J)$, equipped with the section $s_\phi \colon \mathcal{P}_{\mathrm{inv}} \to \mathcal{E}_{\mathrm{mod}}$ given by $\pi_A \circ \phi_A^*(j)$ and the endofunctor $p_* \colon \mathcal{E}_{\mathrm{mod}} \to \mathcal{E}_{\mathrm{mod}}$ given by postcomposition with $p \colon A/J \to A/J$. Form the pullback $\mathcal{E}_{\mathrm{dist}} = \mathcal{E}_{\mathrm{mod}} \times_{p_*, \mathcal{E}_{\mathrm{mod}}, s_\phi} \mathcal{P}_{\mathrm{inv}}$. The $\infty$-category $\mathrm{PerfPrism}^{\mathrm{str}}(\mathcal{C}, \mathbb{k})$ of \emph{perfect prism objects} is the full subcategory of $\mathcal{E}_{\mathrm{dist}}$ spanned by those objects $((A, \phi_A), j \colon J \to A, \bar{u}_A, \sigma_A)$ for which $\bar{u}_A \colon \phi_A^*(J) \to A/J$ lifts along $\pi_A \colon A \to A/J$ to an equivalence $u_A \colon \phi_A^*(J) \to A$ in $\mathrm{Mod}_A(\mathcal{C})$.

Concretely, an object of $\mathrm{PerfPrism}^{\mathrm{str}}(\mathcal{C}, \mathbb{k})$ is represented by a tuple $(A, \phi_A, j \colon J \to A, u_A, \sigma_A)$ satisfying:
\begin{enumerate}
  \item[\textup{(1)}] the pair $(A, \phi_A)$ belongs to $\mathcal{B}_{\mathrm{perf}}$;
  \item[\textup{(2)}] the map $j \colon J \to A$ is a morphism in $\mathrm{Mod}_A(\mathcal{C})$ from an invertible object $J$ such that $A$ is $(p, J)$-complete and $\mathrm{Thick}^\otimes_{\mathrm{Mod}_A(\mathcal{C})}(A/(p, J)) = \mathrm{Thick}^\otimes_{\mathrm{Mod}_A(\mathcal{C})}(A/(p, \phi_A^*(J)))$;
  \item[\textup{(3)}] the map $u_A \colon \phi_A^*(J) \to A$ is an equivalence in $\mathrm{Mod}_A(\mathcal{C})$ equipped with a homotopy
  \[
    \sigma_A \colon \pi_A \circ \phi_A^*(j) \;\simeq\; \pi_A \circ p \circ u_A \colon \phi_A^*(J) \longrightarrow A/J
  \]
  in $\mathrm{Mod}_A(\mathcal{C})$.
\end{enumerate}
A morphism $f \colon (A, \phi_A, j, u_A, \sigma_A) \to (B, \phi_B, \ell, u_B, \sigma_B)$ in $\mathrm{PerfPrism}^{\mathrm{str}}(\mathcal{C}, \mathbb{k})$ consists of a morphism $f_{\mathrm{alg}} \colon (A, \phi_A) \to (B, \phi_B)$ in $\mathrm{Fun}(B\mathbb{Z}, \mathrm{CAlg}(\mathcal{C}))$, a morphism $\alpha \colon J \otimes_A B \to K$ in $\mathrm{Mod}_B(\mathcal{C})$ with a homotopy $\ell \circ \alpha \simeq j \otimes_A \mathrm{id}_B$, and a homotopy
\[
  \pi_B \circ u_B \circ \phi_B^*(\alpha) \;\simeq\; \pi_B \circ (u_A \otimes_A \mathrm{id}_B) \colon \phi_B^*(J \otimes_A B) \longrightarrow B/K
\]
compatible with $(\sigma_A, \sigma_B)$ under postcomposition with $p$, where the induced map $\bar{f} \colon A/J \otimes_A B \to B/K$ satisfies $\bar{f} \circ (\pi_A \otimes_A \mathrm{id}_B) \simeq \pi_B$.
\end{definition}

\begin{lemma}
\label{lem:auto-completeness}
Let $(\mathcal{C}, \mathbb{k})$ be a prismatic base and $(B, \phi_B) \in \mathcal{B}_{\mathrm{perf}}$.
\begin{enumerate}
  \item[\textup{(1)}] The object $B$ is $p$-complete.
  \item[\textup{(2)}] If $\ell \colon K \to B$ is a morphism in $\mathrm{Mod}_B(\mathcal{C})$ from an invertible object $K$ such that $B$ is $(p, K)$-complete, in particular if $(B, \phi_B, \ell, u_B, \sigma_B) \in \mathrm{PerfPrism}^{\mathrm{str}}(\mathcal{C}, \mathbb{k})$, then $B$ is $K$-complete, meaning $B \xrightarrow{\sim} \varprojlim_{n \ge 1} B/K^{\otimes_B n}$.
\end{enumerate}
\end{lemma}

\begin{proof}
By Definition~\ref{def:prismatic-base}, we have $B \simeq W_{\mathbb{k}}(R) = \mathrm{Tot}(X^\bullet)$, where $R = B \otimes_{\mathbb{1}} \mathbb{k}$ and $X^n = R^{\otimes_{\mathbb{1}[M_R]}(n+1)}$.

For~\textup{(1)}, let $Y \in \mathcal{C}$. Taking the inverse limit of the fiber sequences $Y \xrightarrow{p^m} Y \to Y/p^m$, with transition maps $p$ on the left and $\mathrm{id}_Y$ in the middle, gives a fiber sequence
\[
  \varprojlim\!\left(\cdots \xrightarrow{\;p\;} Y \xrightarrow{\;p\;} Y\right) \longrightarrow Y \longrightarrow \varprojlim_{m \ge 1} Y/p^m.
\]
Each $X^n$ is an $R$-algebra and, hence, a $\mathbb{k}$-module in $\mathcal{C}$, so $p \cdot \mathrm{id}_{X^n} \simeq 0$. Thus, the left inverse limit vanishes for $Y = X^n$, showing that each $X^n$ is $p$-complete. Since $p$-complete objects are closed under limits in $\mathcal{C}$, $B$ is $p$-complete.

For~\textup{(2)}, since the invertible $B$-module $K$ is dualizable, each $B/K^{\otimes_B n}$ is dualizable in $\mathrm{Mod}_B(\mathcal{C})$, so $-\otimes_B B/K^{\otimes_B n}$ commutes with all limits in $\mathrm{Mod}_B(\mathcal{C})$. Since the forgetful functor $\mathrm{Mod}_B(\mathcal{C}) \to \mathcal{C}$ is conservative and preserves limits, part~\textup{(1)} holds in $\mathrm{Mod}_B(\mathcal{C})$, and combining it with $(p, K)$-completeness of $B$ gives
\[
  B \;\xrightarrow{\;\sim\;}\; \varprojlim_{n \ge 1} \varprojlim_{m \ge 1} \left(B/p^m \otimes_B B/K^{\otimes_B n}\right) \;\simeq\; \varprojlim_{n \ge 1} \left(\left(\varprojlim_{m \ge 1} B/p^m\right) \otimes_B B/K^{\otimes_B n}\right) \;\simeq\; \varprojlim_{n \ge 1} B/K^{\otimes_B n}. \qedhere
\]
\end{proof}

\begin{theorem}
\label{thm:uncond-rigidity}
Let $(\mathcal{C}, \mathbb{k})$ be a prismatic base. For any morphism $f \colon (A, \phi_A, j \colon J \to A, u_A, \sigma_A) \to (B, \phi_B, \ell \colon K \to B, u_B, \sigma_B)$ in $\mathrm{PerfPrism}^{\mathrm{str}}(\mathcal{C}, \mathbb{k})$, the induced morphism $\alpha \colon J \otimes_A B \to K$ is an equivalence in $\mathrm{Mod}_B(\mathcal{C})$.
\end{theorem}

\begin{proof}
Set $\beta = u_B \circ \phi_B^*(\alpha) \circ (u_A \otimes_A \mathrm{id}_B)^{-1} \colon B \to B$ in $\mathrm{Mod}_B(\mathcal{C})$. By Definition~\ref{def:perf-prism-str}, we have $\pi_B \circ \beta \simeq \pi_B \colon B \to B/K$, so $\epsilon = \mathrm{id}_B - \beta \colon B \to B$ satisfies $\pi_B \circ \epsilon \simeq 0$ and therefore factors through $\ell \colon K \to B$. Applying Lemma~\ref{lem:square-zero-endomorphism} to $\mathcal{D} = \mathrm{Mod}_B(\mathcal{C})$, the morphism $\beta \otimes_B \mathrm{id}_{B/K} \simeq (\mathrm{id}_B - \epsilon) \otimes_B \mathrm{id}_{B/K}$ is an equivalence.

Set $C = \mathrm{cofib}(\alpha \colon J \otimes_A B \to K) \in \mathrm{Mod}_B(\mathcal{C})$. Since $u_A \otimes_A \mathrm{id}_B$ and $u_B$ are equivalences, $\phi_B^*(C) \simeq \mathrm{cofib}(\phi_B^*(\alpha)) \simeq \mathrm{cofib}(\beta)$, so $\phi_B^*(C) \otimes_B B/K \simeq \mathrm{cofib}(\beta \otimes_B \mathrm{id}_{B/K}) \simeq 0$. Since $\phi_B \colon B \to B$ is an equivalence in $\mathrm{CAlg}(\mathcal{C})$, base change along $\phi_B^{-1}$ defines a symmetric monoidal equivalence $(\phi_B^{-1})^* \colon \mathrm{Mod}_B(\mathcal{C}) \to \mathrm{Mod}_B(\mathcal{C})$. Setting $K' = (\phi_B^{-1})^*(K) \xrightarrow{\ell'} B$ and applying $(\phi_B^{-1})^*$ to the vanishing above gives $C \otimes_B B/K' \simeq 0$.

By Lemma~\ref{lem:auto-completeness}\textup{(2)}, $B$ is $K$-complete; since $(\phi_B^{-1})^*$ preserves limits, $B$ is also $K'$-complete, so $B \xrightarrow{\sim} \varprojlim_{n \ge 1} B/(K')^{\otimes_B n}$. Since $J \otimes_A B$ and $K$ are invertible, $C$ is dualizable in $\mathrm{Mod}_B(\mathcal{C})$, so $C \otimes_B -$ preserves limits and $C \xrightarrow{\sim} \varprojlim_{n \ge 1} (C \otimes_B B/(K')^{\otimes_B n})$.
For each $n \ge 1$, the composite $(K')^{\otimes_B (n+1)} \to (K')^{\otimes_B n} \to B$ gives a cofiber sequence $(K')^{\otimes_B n} \otimes_B B/K' \to B/(K')^{\otimes_B (n+1)} \to B/(K')^{\otimes_B n}$. Tensoring with $C$ over $B$ gives cofiber sequences
\[
  (K')^{\otimes_B n} \otimes_B \left(C \otimes_B B/K'\right) \longrightarrow C \otimes_B B/(K')^{\otimes_B (n+1)} \longrightarrow C \otimes_B B/(K')^{\otimes_B n}.
\]
Since $C \otimes_B B/K' \simeq 0$, induction on $n$ shows $C \otimes_B B/(K')^{\otimes_B n} \simeq 0$ for all $n \ge 1$. Passing to the inverse limit gives $C \simeq 0$, so $\alpha \colon J \otimes_A B \to K$ is an equivalence.
\end{proof}

\begin{corollary}
\label{cor:cocartesian-rigidity}
Let $(\mathcal{C}, \mathbb{k})$ be a prismatic base and $U_{\mathrm{alg}} \colon \mathrm{PerfPrism}^{\mathrm{str}}(\mathcal{C}, \mathbb{k}) \to \mathrm{Fun}(B\mathbb{Z}, \mathrm{CAlg}(\mathcal{C}))$ the forgetful functor omitting $(j \colon J \to A, u_A, \sigma_A)$. Each morphism $\eta_1 \colon \underline{A} \to \underline{B}_1$ in $\mathrm{PerfPrism}^{\mathrm{str}}(\mathcal{C}, \mathbb{k})$ is $U_{\mathrm{alg}}$-coCartesian; in particular, for any $\underline{A} \in \mathrm{PerfPrism}^{\mathrm{str}}(\mathcal{C}, \mathbb{k})$ with underlying $\delta$-object $(A, \phi_A)$, the induced functor on slice $\infty$-categories
\[
  U_{\mathrm{alg}, \underline{A}/} \colon \mathrm{PerfPrism}^{\mathrm{str}}(\mathcal{C}, \mathbb{k})_{\underline{A}/} \longrightarrow \mathrm{Fun}(B\mathbb{Z}, \mathrm{CAlg}(\mathcal{C}))_{(A, \phi_A)/}
\]
is fully faithful.
\end{corollary}

\begin{proof}
Set $\mathcal{P} = \mathrm{PerfPrism}^{\mathrm{str}}(\mathcal{C}, \mathbb{k})$ and $\mathcal{B} = \mathrm{Fun}(B\mathbb{Z}, \mathrm{CAlg}(\mathcal{C}))$, and let $\underline{B}_2 = (B_2, \phi_2, \ell_2 \colon K_2 \to B_2, u_2, \sigma_2) \in \mathcal{P}$. To verify that the commutative square
\[
\begin{array}{ccc}
  \mathrm{Map}_{\mathcal{P}}(\underline{B}_1, \underline{B}_2) & \xrightarrow{\;-\circ \eta_1\;} & \mathrm{Map}_{\mathcal{P}}(\underline{A}, \underline{B}_2) \\
  \downarrow{\scriptstyle U_{\mathrm{alg}}} & & \downarrow{\scriptstyle U_{\mathrm{alg}}} \\
  \mathrm{Map}_{\mathcal{B}}((B_1, \phi_1), (B_2, \phi_2)) & \xrightarrow{\;-\circ U_{\mathrm{alg}}(\eta_1)\;} & \mathrm{Map}_{\mathcal{B}}((A, \phi_A), (B_2, \phi_2))
\end{array}
\]
is a homotopy pullback of spaces, fix $g_{\mathrm{alg}} \in \mathrm{Map}_{\mathcal{B}}((B_1, \phi_1), (B_2, \phi_2))$ and compare the vertical homotopy fibers $F(\underline{B}_1, g_{\mathrm{alg}})$ and $F(\underline{A}, g_{\mathrm{alg}} \circ U_{\mathrm{alg}}(\eta_1))$. For any $\underline{X} = (X, \phi_X, j_X \colon J_X \to X, u_X, \sigma_X) \in \mathcal{P}$ and $f_{\mathrm{alg}} \colon (X, \phi_X) \to (B_2, \phi_2)$ in $\mathcal{B}$, let $M(\underline{X}, f_{\mathrm{alg}}) = \mathrm{Map}_{\mathrm{Mod}_{B_2}(\mathcal{C})_{/B_2}}(J_X \otimes_X B_2, K_2)$ be the space of pairs $(\alpha, \eta_\alpha \colon \ell_2 \circ \alpha \simeq j_X \otimes_X \mathrm{id}_{B_2})$. By Definition~\ref{def:perf-prism-str}, $F(\underline{X}, f_{\mathrm{alg}})$ fibers over $M(\underline{X}, f_{\mathrm{alg}})$, with homotopy fiber over $(\alpha, \eta_\alpha)$ given by the homotopy fiber of postcomposition with $p$ on path spaces in $\mathrm{Map}_{B_2}(\phi_2^*(J_X \otimes_X B_2), B_2/K_2)$ from $\pi_{B_2} \circ u_2 \circ \phi_2^*(\alpha)$ to $\bar{f}_\alpha \circ (\pi_X \circ u_X \otimes_X \mathrm{id}_{B_2})$ over the path determined by $(\sigma_X, \sigma_2, \eta_\alpha)$.

By Theorem~\ref{thm:uncond-rigidity} applied to $\eta_1 \colon \underline{A} \to \underline{B}_1$, the underlying morphism $\alpha_{\eta_1} \colon J \otimes_A B_1 \to K_1$ is an equivalence in $\mathrm{Mod}_{B_1}(\mathcal{C})$. Hence, $(\alpha_{\eta_1}, \eta_{\alpha_{\eta_1}}) \otimes_{B_1} \mathrm{id}_{B_2}$ is an equivalence in $\mathrm{Mod}_{B_2}(\mathcal{C})_{/B_2}$, so precomposition with $\eta_1$ induces an equivalence $M(\underline{B}_1, g_{\mathrm{alg}}) \to M(\underline{A}, g_{\mathrm{alg}} \circ U_{\mathrm{alg}}(\eta_1))$ on base spaces. Over each $(\alpha, \eta_\alpha) \in M(\underline{B}_1, g_{\mathrm{alg}})$, precomposing with the equivalence $\phi_2^*(\alpha_{\eta_1} \otimes_{B_1} \mathrm{id}_{B_2})$ and concatenating with the fixed compatible homotopy $h_{\eta_1}$ of $\eta_1$ induces an equivalence on the path space fibers over $M(-, -)$. Thus, $F(\underline{B}_1, g_{\mathrm{alg}}) \to F(\underline{A}, g_{\mathrm{alg}} \circ U_{\mathrm{alg}}(\eta_1))$ is an equivalence, so $\eta_1$ is $U_{\mathrm{alg}}$-coCartesian and $U_{\mathrm{alg}, \underline{A}/}$ is fully faithful \cite[Prop.~2.4.4.3, Lem.~5.5.5.12]{HTT}.
\end{proof}

\subsection{Descendable prism objects and universal perfection}
\label{subsec:descendable-prisms}

Given an object $(A, \phi_A)$ of $\mathrm{Fun}(B\mathbb{N}, \mathrm{CAlg}(\mathcal{C}))$ and a morphism $j \colon J \to A$ from an invertible object $J \in \mathrm{Mod}_A(\mathcal{C})$, for any $M \in \mathrm{Mod}_A(\mathcal{C})$ write $M^\wedge_{(p, J)} = \varprojlim_{m, n \ge 1} (M \otimes_A A/p^m \otimes_A A/J^{\otimes_A n})$ for its $(p, J)$-completion, and let $\mathrm{Mod}_A(\mathcal{C})^\wedge_{(p, J)} \subset \mathrm{Mod}_A(\mathcal{C})$ denote the symmetric monoidal Bousfield localization of $(p, J)$-complete $A$-modules, with completed tensor product $(M, N) \mapsto (M \otimes_A N)^\wedge_{(p, J)}$. Write $A_\infty = \varinjlim(A \xrightarrow{\phi_A} A \xrightarrow{\phi_A} \cdots) \in \mathrm{Fun}(B\mathbb{Z}, \mathrm{CAlg}(\mathcal{C}))$ with automorphism $\phi_{A_\infty}$, set $J_\infty = J \otimes_A A_\infty$ and $j_\infty = j \otimes_A \mathrm{id}_{A_\infty} \colon J_\infty \to A_\infty$, and define the $(p, J)$-completed perfection by
\[
  A_{\mathrm{perf}} = (A_\infty)^\wedge_{(p, J_\infty)} = \varprojlim_{m, n \ge 1} \left(A_\infty/p^m \otimes_{A_\infty} A_\infty/J_\infty^{\otimes_{A_\infty} n}\right), \qquad J_{\mathrm{perf}} = J \otimes_A A_{\mathrm{perf}} \xrightarrow{\;j_{\mathrm{perf}}\;} A_{\mathrm{perf}},
\]
with structure morphism $\eta_A \colon A \to A_{\mathrm{perf}}$ in $\mathrm{CAlg}(\mathcal{C})$. Since $A_\infty/J_\infty^{\otimes_{A_\infty} n} \simeq (A/J^{\otimes_A n}) \otimes_A A_\infty$ and $A_{\mathrm{perf}}/J_{\mathrm{perf}}^{\otimes_{A_{\mathrm{perf}}} n} \simeq (A/J^{\otimes_A n}) \otimes_A A_{\mathrm{perf}}$, an $A_\infty$-module or $A_{\mathrm{perf}}$-module is $(p, J_\infty)$- or $(p, J_{\mathrm{perf}})$-complete if and only if its underlying $A$-module is $(p, J)$-complete. Following \cite[Def.~3.18, Prop.~3.20]{Mat16}, a morphism $\eta \colon A \to B$ of $(p, J)$-complete commutative $A$-algebras is \emph{$(p, J)$-completely descendable} if $A$ belongs to the thick tensor ideal $\mathrm{Thick}^\otimes(B)$ of $\mathrm{Mod}_A(\mathcal{C})^\wedge_{(p, J)}$ generated by $B$, or equivalently if $(\mathrm{fib}(\eta)^{\otimes_A d})^\wedge_{(p, J)} \to A$ is nullhomotopic for some $d \ge 1$; in particular, completed base change $(-\otimes_A B)^\wedge_{(p, J)}$ is conservative on $\mathrm{Mod}_A(\mathcal{C})^\wedge_{(p, J)}$ \cite[Prop.~3.19]{Mat16}.

\begin{definition}
\label{def:descendable-prism}
Let $(\mathcal{C}, \mathbb{k})$ be a prismatic base. Replacing $\mathcal{B}_{\mathrm{perf}}$ in Definition~\ref{def:perf-prism-str} by $\mathrm{Fun}(B\mathbb{N}, \mathrm{CAlg}(\mathcal{C}))$ and omitting the completeness and thick tensor ideal conditions from $\mathcal{P}_{\mathrm{inv}}$ defines the full subcategory $\mathcal{P}_{\mathrm{inv}}^{\mathbb{N}}$ of pairs $((A, \phi_A), j \colon J \to A)$ with $J$ invertible in $\mathrm{Mod}_A(\mathcal{C})$ and the pullback $\infty$-category $\mathcal{E}_{\mathrm{dist}}^{\mathbb{N}} = \mathcal{E}_{\mathrm{mod}}^{\mathbb{N}} \times_{p_*, \mathcal{E}_{\mathrm{mod}}^{\mathbb{N}}, s_\phi} \mathcal{P}_{\mathrm{inv}}^{\mathbb{N}}$. The $\infty$-category $\mathrm{Prism}^{\mathrm{desc}}(\mathcal{C}, \mathbb{k})$ of \emph{descendable prism objects} is the full subcategory of $\mathcal{E}_{\mathrm{dist}}^{\mathbb{N}}$ spanned by objects $((A, \phi_A), j \colon J \to A, \bar{u}_A, \sigma_A)$ for which $\bar{u}_A$ lifts along $\pi_A$ to a morphism $u_A \colon \phi_A^*(J) \to A$ in $\mathrm{Mod}_A(\mathcal{C})$ with $\sigma_A \colon \pi_A \circ \phi_A^*(j) \simeq \pi_A \circ p \circ u_A$ satisfying:
\begin{enumerate}
  \item[\textup{(1)}] the algebra $A$ is $(p, J)$-complete, and in $\mathrm{Mod}_{A_\infty}(\mathcal{C})$ the dualizable quotients generate the same thick tensor ideal:
  \[
    \mathrm{Thick}^\otimes_{\mathrm{Mod}_{A_\infty}(\mathcal{C})}\!\left(A_\infty/(p, J_\infty)\right) = \mathrm{Thick}^\otimes_{\mathrm{Mod}_{A_\infty}(\mathcal{C})}\!\left(A_\infty/(p, \phi_{A_\infty}^*(J_\infty))\right);
  \]
  \item[\textup{(2)}] the induced endomorphism $\Omega^\infty_{\mathcal{C}}(\phi_A \otimes_{\mathbb{1}} \mathrm{id}_{\mathbb{k}})$ agrees with $\psi_p$ in $\mathrm{End}_{\mathrm{CMon}(\mathcal{S})}(\Omega^\infty_{\mathcal{C}}(A \otimes_{\mathbb{1}} \mathbb{k}))$;
  \item[\textup{(3)}] the base change $(u_{\mathrm{perf}}, \sigma_{\mathrm{perf}})$ of $(u_A, \sigma_A)$ along $\eta_A \colon A \to A_{\mathrm{perf}}$ equips $(A_{\mathrm{perf}}, \phi_{A_{\mathrm{perf}}}, j_{\mathrm{perf}})$ with the structure of an object of $\mathrm{PerfPrism}^{\mathrm{str}}(\mathcal{C}, \mathbb{k})$, and $\eta_A$ is $(p, J)$-completely descendable.
\end{enumerate}
We also represent objects of $\mathrm{Prism}^{\mathrm{desc}}(\mathcal{C}, \mathbb{k})$ by tuples $(A, \phi_A, j \colon J \to A, u_A, \sigma_A)$ where $u_A$ is a lift of $\bar{u}_A$ along $\pi_A$.
\end{definition}

Since $(p, J_\infty)$-completion is Bousfield localization with respect to $\ker(-\otimes_{A_\infty} A_\infty/(p, J_\infty))$, which depends only on the thick tensor ideal in Definition~\ref{def:descendable-prism}\textup{(1)}, the automorphism $\phi_{A_\infty}$ descends to an equivalence $\phi_{A_{\mathrm{perf}}} \colon A_{\mathrm{perf}} \to A_{\mathrm{perf}}$ in $\mathrm{CAlg}(\mathcal{C})$, making Definition~\ref{def:descendable-prism}\textup{(3)} well defined.

\begin{theorem}
\label{thm:desc-rigidity}
Let $(\mathcal{C}, \mathbb{k})$ be a prismatic base.
\begin{enumerate}
  \item[\textup{(1)}] For each object $((A, \phi_A), j \colon J \to A, \bar{u}_A, \sigma_A) \in \mathrm{Prism}^{\mathrm{desc}}(\mathcal{C}, \mathbb{k})$, any lift $u_A \colon \phi_A^*(J) \to A$ of $\bar{u}_A$ along $\pi_A \colon A \to A/J$ is an equivalence in $\mathrm{Mod}_A(\mathcal{C})$.
  \item[\textup{(2)}] Perfection defines a functor $L_{\mathrm{perf}} \colon \mathrm{Prism}^{\mathrm{desc}}(\mathcal{C}, \mathbb{k}) \to \mathrm{PerfPrism}^{\mathrm{str}}(\mathcal{C}, \mathbb{k})$ left adjoint to the fully faithful inclusion $\mathrm{PerfPrism}^{\mathrm{str}}(\mathcal{C}, \mathbb{k}) \to \mathrm{Prism}^{\mathrm{desc}}(\mathcal{C}, \mathbb{k})$.
  \item[\textup{(3)}] For each morphism $f \colon (A, J) \to (B, K)$ in $\mathrm{Prism}^{\mathrm{desc}}(\mathcal{C}, \mathbb{k})$, the induced morphism $\alpha \colon J \otimes_A B \to K$ is an equivalence in $\mathrm{Mod}_B(\mathcal{C})$.
\end{enumerate}
\end{theorem}

\begin{proof}
For~\textup{(1)}, let $u'_A \colon \phi_A^*(J) \to A$ be a lift of $\bar{u}_A$ satisfying Definition~\ref{def:descendable-prism}\textup{(3)}, so that $u'_{\mathrm{perf}} = u'_A \otimes_A \mathrm{id}_{A_{\mathrm{perf}}}$ is an equivalence, and set $C = \mathrm{cofib}(u'_A) \in \mathrm{Mod}_A(\mathcal{C})$. Since $\phi_A^*(J)$ and $A$ are dualizable in $\mathrm{Mod}_A(\mathcal{C})$, $C$ is dualizable; since $A$ is $(p, J)$-complete and $A_{\mathrm{perf}}$ is $(p, J_{\mathrm{perf}})$-complete, $C$ is $(p, J)$-complete and $C \otimes_A A_{\mathrm{perf}}$ is already $(p, J_{\mathrm{perf}})$-complete, and, hence, $(p, J)$-complete. Thus,
\[
  \left(C \otimes_A A_{\mathrm{perf}}\right)^{\!\wedge}_{(p, J)} \;\simeq\; C \otimes_A A_{\mathrm{perf}} \;\simeq\; \mathrm{cofib}(u'_{\mathrm{perf}}) \;\simeq\; 0.
\]
By $(p, J)$-complete descendability of $\eta_A$, the functor $(-\otimes_A A_{\mathrm{perf}})^\wedge_{(p, J)}$ is conservative on $\mathrm{Mod}_A(\mathcal{C})^\wedge_{(p, J)}$, whence $C \simeq 0$ and $u'_A$ is an equivalence. Let $u_A \colon \phi_A^*(J) \to A$ be any other lift of $\bar{u}_A$ along $\pi_A$. Then $\epsilon = \mathrm{id}_A - u_A \circ (u'_A)^{-1}$ satisfies $\pi_A \circ \epsilon \simeq 0$ and therefore factors through $j \colon J \to A$. By Lemma~\ref{lem:square-zero-endomorphism}, $(u_A \circ (u'_A)^{-1}) \otimes_A \mathrm{id}_{A/J} \simeq (\mathrm{id}_A - \epsilon) \otimes_A \mathrm{id}_{A/J}$ is an equivalence. Induction on $n$ via the cofiber sequences $J^{\otimes_A n} \otimes_A A/J \to A/J^{\otimes_A (n+1)} \to A/J^{\otimes_A n}$ shows that $(u_A \circ (u'_A)^{-1}) \otimes_A \mathrm{id}_{A/p^m \otimes_A A/J^{\otimes_A n}}$ is an equivalence for all $m, n \ge 1$. Passing to $\varprojlim_{m, n}$ via $(p, J)$-completeness of $A$ shows that $u_A \circ (u'_A)^{-1}$, and therefore $u_A$, is an equivalence.

For~\textup{(2)}, since $\mathrm{Fun}(B\mathbb{Z}, \mathrm{CAlg}(\mathcal{C})) \to \mathrm{Fun}(B\mathbb{N}, \mathrm{CAlg}(\mathcal{C}))$ is fully faithful and each object of $\mathrm{PerfPrism}^{\mathrm{str}}(\mathcal{C}, \mathbb{k})$ satisfies $A \xrightarrow{\sim} A_\infty \xrightarrow{\sim} A_{\mathrm{perf}}$ together with the thick tensor ideal equality of Definition~\ref{def:perf-prism-str}\textup{(2)}, the natural inclusion $\mathrm{PerfPrism}^{\mathrm{str}}(\mathcal{C}, \mathbb{k}) \to \mathrm{Prism}^{\mathrm{desc}}(\mathcal{C}, \mathbb{k})$ is fully faithful. Let $(A, J) \in \mathrm{Prism}^{\mathrm{desc}}(\mathcal{C}, \mathbb{k})$ and $(B, K) \in \mathrm{PerfPrism}^{\mathrm{str}}(\mathcal{C}, \mathbb{k})$, and let $\lambda_A \colon A_\infty \to A_{\mathrm{perf}}$ denote the completion morphism in $\mathrm{Fun}(B\mathbb{Z}, \mathrm{CAlg}(\mathcal{C}))$.

We verify that for any morphism $f \colon (A, J) \to (B, K)$ in $\mathrm{Prism}^{\mathrm{desc}}(\mathcal{C}, \mathbb{k})$, the target $B$ is $(p, J_\infty)$-complete as an $A_\infty$-module along the induced morphism $f_\infty \colon A_\infty \to B$ in $\mathrm{Fun}(B\mathbb{Z}, \mathrm{CAlg}(\mathcal{C}))$. By Lemma~\ref{lem:auto-completeness}\textup{(1)--(2)}, $B$ is both $p$-complete and $K$-complete. Set $F = B/K$, let $J' = J_\infty \otimes_{A_\infty} B$ be the induced invertible $B$-module, and set $j' = j_\infty \otimes_{A_\infty} \mathrm{id}_B \colon J' \to B$, so that $j' \simeq \ell \circ \alpha$ for the ideal map $\alpha \colon J' \to K$. As in the proof of Lemma~\ref{lem:square-zero-endomorphism}, the symmetry automorphism $\tau_{K, K} \simeq \varepsilon_K \cdot \mathrm{id}$ gives $\partial \circ (\ell \otimes \mathrm{id}_F) \simeq \varepsilon_K \cdot (\mathrm{id}_K \otimes ((\Sigma \ell) \circ \partial)) \simeq 0$, so $\ell^{\otimes 2} \otimes_B \mathrm{id}_F \simeq 0$ and therefore $(j')^{\otimes 2} \otimes_B \mathrm{id}_F \simeq 0$. Writing $\tilde{j}' \colon B \to (J')^{-1}$ for the dual of $j'$ and forming the sequential colimit $B[(j')^{-1}] = \varinjlim(B \xrightarrow{\tilde{j}'} (J')^{-1} \to (J')^{\otimes (-2)} \to \cdots) \simeq A_\infty[j_\infty^{-1}] \otimes_{A_\infty} B$, we obtain $B[(j')^{-1}] \otimes_B F \simeq 0$. Dualizing $K \xrightarrow{\ell} B \to F$ identifies $F^\vee \simeq \Sigma^{-1} K^{-1} \otimes_B F$, so $B[(j')^{-1}] \otimes_B F^\vee \simeq 0$; by induction on $n$ via the duals of the cofiber sequences $K^{\otimes_B n} \otimes_B F \to B/K^{\otimes_B (n+1)} \to B/K^{\otimes_B n}$, we have $B[(j')^{-1}] \otimes_B (B/K^{\otimes_B n})^\vee \simeq 0$ for all $n \ge 1$. Using $K$-completeness of $B$ and dualizability of $B/K^{\otimes_B n}$ to evaluate the internal $\mathrm{Hom}$ gives
\begin{align*}
  \underline{\mathrm{Hom}}_{A_\infty}\!\left(A_\infty[j_\infty^{-1}],\; B\right)
  &\;\simeq\; \underline{\mathrm{Hom}}_B\!\left(B[(j')^{-1}],\; B\right) \\
  &\;\simeq\; \varprojlim_{n \ge 1} \underline{\mathrm{Hom}}_B\!\left(B[(j')^{-1}] \otimes_B (B/K^{\otimes_B n})^\vee,\; B\right)
  \;\simeq\; 0.
\end{align*}
From the fiber sequence $\underline{\mathrm{Hom}}_{A_\infty}(A_\infty[j_\infty^{-1}], B) \to B \to \varprojlim_{n \ge 1} (B \otimes_{A_\infty} A_\infty/J_\infty^{\otimes_{A_\infty} n})$, we conclude that $B$ is $J_\infty$-complete, and therefore $(p, J_\infty)$-complete, as an $A_\infty$-module. The same calculation applies to any morphism $(A_{\mathrm{perf}}, J_{\mathrm{perf}}) \to (B, K)$ in $\mathrm{PerfPrism}^{\mathrm{str}}(\mathcal{C}, \mathbb{k})$ and shows that its underlying algebra morphism $g_{\mathrm{alg}} \colon A_{\mathrm{perf}} \to B$ also makes $B$ a $(p, J_\infty)$-complete $A_\infty$-module, equivalently a $(p, J_{\mathrm{perf}})$-complete $A_{\mathrm{perf}}$-module.

For $X \in \{A, A_\infty, A_{\mathrm{perf}}\}$ and $\mathcal{E}$ denoting $\mathrm{CAlg}(\mathcal{C})$, $\mathrm{Fun}(B\mathbb{N}, \mathrm{CAlg}(\mathcal{C}))$, or $\mathrm{Fun}(B\mathbb{Z}, \mathrm{CAlg}(\mathcal{C}))$, let $\mathrm{Map}^{\mathrm{comp}}_{\mathcal{E}}(X, B) \subset \mathrm{Map}_{\mathcal{E}}(X, B)$ denote the union of connected components whose underlying morphism from $X$ makes $B$ a $(p, J_\infty)$-complete $A_\infty$-module, or a $(p, J)$-complete $A$-module when $X = A$. Over any point $f_\infty \in \mathrm{Map}^{\mathrm{comp}}_{\mathrm{CAlg}(\mathcal{C})}(A_\infty, B)$, the homotopy fiber of precomposition with $\lambda_A$ is the mapping space $\mathrm{Map}_{\mathrm{CAlg}_{A_\infty}(\mathcal{C})}(A_{\mathrm{perf}}, (B, f_\infty))$, which is contractible by the universal property of the symmetric monoidal Bousfield localization $(-)^\wedge_{(p, J_\infty)}$ on $\mathrm{Mod}_{A_\infty}(\mathcal{C})$. Hence, precomposition with $\lambda_A$ induces an equivalence $\mathrm{Map}^{\mathrm{comp}}_{\mathrm{CAlg}(\mathcal{C})}(A_{\mathrm{perf}}, B) \allowbreak \to \mathrm{Map}^{\mathrm{comp}}_{\mathrm{CAlg}(\mathcal{C})}(A_\infty, B)$. By Definition~\ref{def:descendable-prism}\textup{(1)} and invertibility of $\phi_B$, both maps $h \mapsto \phi_B \circ h$ and $h \mapsto h \circ \phi_X$ preserve $(p, J_\infty)$-completeness for $X \in \{A_\infty, A_{\mathrm{perf}}\}$; taking equalizers of these two endomorphisms and combining with the colimit equivalence for $A_\infty$ gives equivalences of restricted mapping spaces:
\[
  \mathrm{Map}^{\mathrm{comp}}_{\mathrm{Fun}(B\mathbb{Z}, \mathrm{CAlg}(\mathcal{C}))}(A_{\mathrm{perf}}, B)
  \;\longrightarrow\; \mathrm{Map}^{\mathrm{comp}}_{\mathrm{Fun}(B\mathbb{Z}, \mathrm{CAlg}(\mathcal{C}))}(A_\infty, B)
  \;\longrightarrow\; \mathrm{Map}^{\mathrm{comp}}_{\mathrm{Fun}(B\mathbb{N}, \mathrm{CAlg}(\mathcal{C}))}(A, B).
\]
By the completeness verification above, both $\mathrm{Map}_{\mathrm{PerfPrism}^{\mathrm{str}}(\mathcal{C}, \mathbb{k})}((A_{\mathrm{perf}}, J_{\mathrm{perf}}), (B, K))$ and $\mathrm{Map}_{\mathrm{Prism}^{\mathrm{desc}}(\mathcal{C}, \mathbb{k})}((A, J), (B, K))$ fiber over these restricted base spaces. Since $J_{\mathrm{perf}}$ and $(u_{\mathrm{perf}}, \sigma_{\mathrm{perf}})$ are obtained by base change along $\eta_A$, we have $J_{\mathrm{perf}} \otimes_{A_{\mathrm{perf}}} B \simeq J \otimes_A B$ and $(A_{\mathrm{perf}}/J_{\mathrm{perf}}) \otimes_{A_{\mathrm{perf}}} B \simeq (A/J) \otimes_A B$ over each $g_{\mathrm{alg}} \in \mathrm{Map}^{\mathrm{comp}}_{\mathrm{Fun}(B\mathbb{Z}, \mathrm{CAlg}(\mathcal{C}))}(A_{\mathrm{perf}}, B)$, so precomposition with $\eta_A$ induces an equivalence on the vertical homotopy fibers of $\mathcal{E}_{\mathrm{dist}}^{\mathbb{N}} \to \mathrm{Fun}(B\mathbb{N}, \mathrm{CAlg}(\mathcal{C}))$. Hence, precomposition with $\eta_A$ induces an equivalence
\[
  \mathrm{Map}_{\mathrm{PerfPrism}^{\mathrm{str}}(\mathcal{C}, \mathbb{k})}\!\left((A_{\mathrm{perf}}, J_{\mathrm{perf}}), (B, K)\right) \;\longrightarrow\; \mathrm{Map}_{\mathrm{Prism}^{\mathrm{desc}}(\mathcal{C}, \mathbb{k})}\!\left((A, J), (B, K)\right)
\]
for each $(B, K) \in \mathrm{PerfPrism}^{\mathrm{str}}(\mathcal{C}, \mathbb{k})$, defining the left adjoint $L_{\mathrm{perf}}$ \cite[Prop.~5.2.7.8]{HTT}.

For~\textup{(3)}, let $f \colon (A, J) \to (B, K)$ be a morphism in $\mathrm{Prism}^{\mathrm{desc}}(\mathcal{C}, \mathbb{k})$, and set $C' = \mathrm{cofib}(\alpha \colon J \otimes_A B \to K) \in \mathrm{Mod}_B(\mathcal{C})$. Since $J \otimes_A B$ and $K$ are invertible, $C'$ is dualizable and, hence, $(p, K)$-complete in $\mathrm{Mod}_B(\mathcal{C})$, and
\[
  \left(C' \otimes_B B_{\mathrm{perf}}\right)^{\!\wedge}_{(p, K)} \;\simeq\; C' \otimes_B B_{\mathrm{perf}} \;\simeq\; \mathrm{cofib}(\alpha_{\mathrm{perf}}) \;\simeq\; 0
\]
by Theorem~\ref{thm:uncond-rigidity} applied to $f_{\mathrm{perf}} = L_{\mathrm{perf}}(f)$. By $(p, K)$-complete descendability of $\eta_B \colon B \to B_{\mathrm{perf}}$, we conclude $C' \simeq 0$, so $\alpha$ is an equivalence.
\end{proof}

\section{Logarithmic prisms, rational perfection, and boundary Smith ideals}
\label{sec:rational-perf}

In logarithmic geometry \cite{Ogu18}, boundary structures are governed by sharp fs monoids $P$, which lie in $\mathrm{CMon}(\mathcal{S})$ and therefore induce commutative algebras and commutative Smith ideals \cite{Smith-ideals, WY2024} in any $\mathcal{C} \in \mathrm{CAlg}(\mathrm{Pr}^{L,\mathrm{st}})$ independently of a prime $p$. While $p$-local logarithmic perfection produces the $p$-perfection $P_{\mathrm{perf}}$, in Sections~\ref{sec:global} and~\ref{sec:fracture} we use the rational perfection $P_{\mathbb{Q}}$, whose boundary ideal agrees cofinally with the $p$-typical boundary ideal at each prime $p$.

\subsection{Rational perfection and global boundary Smith ideals}
\label{subsec:rational-perf-boundary}

For a nontrivial sharp fs monoid $P$, the boundary ideal of $\mathbb{1}[P]$ is neither principal nor idempotent in general. Passing to the rational perfection $P_{\mathbb{Q}}$ reduces this boundary structure to a one-dimensional translation: choosing an interior element $x_{\mathrm{tot}}$ splits $P_{\mathbb{Q}}$ as a free $\mathbb{Q}_{\ge 0}$-set over its boundary $\partial P_{\mathbb{Q}}$ (Proposition~\ref{prop:rational-perfection}). Applying the monoid algebra functor therefore identifies the boundary commutative Smith ideal $\mathfrak{m}_{\partial, \mathbb{Q}} \to \mathbb{1}[P_{\mathbb{Q}}]$ as the base change of the augmentation ideal of $\mathbb{1}[\mathbb{Q}_{\ge 0}]$, implying flatness, smashing idempotence, and cofinal agreement with the $p$-typical boundary ideal at each prime $p$ (Proposition~\ref{prop:global-boundary-ideal}).

Let $P$ be a nontrivial sharp fs commutative monoid, meaning that $P$ is finitely generated, integral, and saturated with $P^\times = \{0\}$ and $P \neq \{0\}$. Its \emph{rational perfection} is the filtered colimit $P_{\mathbb{Q}} = \varinjlim_{n \in (\mathbb{N}_{\ge 1}, |)} P$, where the transition map for $n \mid m$ is multiplication by $m/n$, and for each prime $p$ its \emph{$p$-perfection} is $P_{\mathrm{perf}} = \varinjlim_{\times p} P$. Let $\sigma_P = \mathrm{Hom}_{\mathrm{CMon}}(P, \mathbb{R}_{\ge 0})$ be the dual cone and $v_1, \dots, v_k \in \mathrm{Hom}_{\mathrm{CMon}}(P, \mathbb{N})$ with $k \ge 1$ the primitive generators of the extremal rays of $\sigma_P$, extended uniquely to linear forms $v_i \colon P^{\mathrm{gp}} \otimes_{\mathbb{Z}} \mathbb{Q} \to \mathbb{Q}$ restricting to $P_{\mathbb{Q}} \to \mathbb{Q}_{\ge 0}$. We define the interior and boundary of $P_{\mathbb{Q}}$ by
\[
  \mathrm{int}(P_{\mathbb{Q}}) = \left\{y \in P_{\mathbb{Q}} \;\middle|\; v_i(y) > 0 \text{ for all } 1 \le i \le k\right\}, \qquad \partial P_{\mathbb{Q}} = P_{\mathbb{Q}} \setminus \mathrm{int}(P_{\mathbb{Q}}).
\]
An \emph{interior element} of $P$ is an element $x_{\mathrm{tot}} \in \mathrm{int}(P) = P \cap \mathrm{int}(P_{\mathbb{Q}})$; for example, the sum of any finite generating set of $P$ lies in $\mathrm{int}(P)$. Fixing $x_{\mathrm{tot}} \in \mathrm{int}(P)$ equips $P_{\mathbb{Q}}$ with the $\mathbb{Q}_{\ge 0}$-action $q \cdot y = y + q x_{\mathrm{tot}}$.

\begin{proposition}
\label{prop:rational-perfection}
Let $P$ be a nontrivial sharp fs monoid, let $x_{\mathrm{tot}} \in \mathrm{int}(P)$, and let $\mathcal{C} \in \mathrm{CAlg}(\mathrm{Pr}^{L,\mathrm{st}})$ have monoidal unit $\mathbb{1}$.
\begin{enumerate}
  \item[\textup{(1)}] The group completion $P^{\mathrm{gp}}$ is torsion-free, the natural map identifies
  \[
    P_{\mathbb{Q}} \;\cong\; \left\{y \in P^{\mathrm{gp}} \otimes_{\mathbb{Z}} \mathbb{Q} \;\middle|\; v_i(y) \ge 0 \text{ for all } 1 \le i \le k\right\},
  \]
  and addition induces an isomorphism of $\mathbb{Q}_{\ge 0}$-sets
  \[
    \partial P_{\mathbb{Q}} \times \mathbb{Q}_{\ge 0} \;\longrightarrow\; P_{\mathbb{Q}}, \qquad (y_0, q) \longmapsto y_0 + q x_{\mathrm{tot}}.
  \]
  \item[\textup{(2)}] Both $\mathbb{1}[P] \to \mathbb{1}[P_{\mathbb{Q}}]$ and, for each prime $p$, the $p$-perfection $\mathbb{1}[P] \to \mathbb{1}[P_{\mathrm{perf}}]$ are split monomorphisms in $\mathrm{Mod}_{\mathbb{1}[P]}(\mathcal{C})$, and in particular descendable in $\mathrm{Mod}_{\mathbb{1}[P]}(\mathcal{C})$.
\end{enumerate}
\end{proposition}

\begin{proof}
For~\textup{(1)}, since $P$ is sharp, integral, and saturated, $P^{\mathrm{gp}}$ is a finitely generated free abelian group and $P = \{y \in P^{\mathrm{gp}} \mid v_i(y) \ge 0 \text{ for all } 1 \le i \le k\}$ \cite[Ch.~I, Prop.~1.3.5, Cor.~2.2.7]{Ogu18}; embedding $P_{\mathbb{Q}}$ into $P^{\mathrm{gp}} \otimes_{\mathbb{Z}} \mathbb{Q}$ and clearing denominators gives the stated description of $P_{\mathbb{Q}}$.

The addition map $\alpha \colon \partial P_{\mathbb{Q}} \times \mathbb{Q}_{\ge 0} \to P_{\mathbb{Q}}$, $(y_0, q) \mapsto y_0 + q x_{\mathrm{tot}}$, is $\mathbb{Q}_{\ge 0}$-equivariant. For any $y \in P_{\mathbb{Q}}$, since $k \ge 1$ and $v_i(x_{\mathrm{tot}}) \in \mathbb{Z}_{>0}$, set $q(y) = \min_{1 \le i \le k} v_i(y)/v_i(x_{\mathrm{tot}}) \in \mathbb{Q}_{\ge 0}$ and $y_0(y) = y - q(y) x_{\mathrm{tot}} \in P^{\mathrm{gp}} \otimes_{\mathbb{Z}} \mathbb{Q}$. For each $1 \le i \le k$, we have $v_i(y_0(y)) = v_i(y) - q(y) v_i(x_{\mathrm{tot}}) \ge 0$, so $y_0(y) \in P_{\mathbb{Q}}$, and $v_{i_0}(y_0(y)) = 0$ for any index $i_0$ achieving the minimum, so $y_0(y) \in \partial P_{\mathbb{Q}}$. Since $y = y_0(y) + q(y) x_{\mathrm{tot}}$, the map $\alpha$ is surjective. Conversely, if $y = y_0 + q x_{\mathrm{tot}}$ with $y_0 \in \partial P_{\mathbb{Q}}$ and $q \in \mathbb{Q}_{\ge 0}$, then $\frac{v_i(y)}{v_i(x_{\mathrm{tot}})} = \frac{v_i(y_0)}{v_i(x_{\mathrm{tot}})} + q \ge q$ for all $i$, with equality for at least one $i$ since $y_0 \in \partial P_{\mathbb{Q}}$. Thus, $q = q(y)$ and $y_0 = y_0(y)$, so $\alpha$ is bijective.

For~\textup{(2)}, suppose $y \in P_{\mathbb{Q}}$ and $x \in P$ satisfy $y + x \in P$. Then $y = (y+x) - x \in P^{\mathrm{gp}}$, and since $ny \in P$ for some $n \ge 1$, saturation of $P$ forces $y \in P$. Therefore, $P_{\mathbb{Q}} \setminus P$ is a $P$-subset of $P_{\mathbb{Q}}$, giving $P_{\mathbb{Q}} = P \sqcup (P_{\mathbb{Q}} \setminus P)$ in $\mathrm{Mod}_P(\mathcal{S})$. Applying $\mathbb{1}[-] \colon \mathrm{Mod}_P(\mathcal{S}) \to \mathrm{Mod}_{\mathbb{1}[P]}(\mathcal{C})$ gives a direct sum decomposition $\mathbb{1}[P_{\mathbb{Q}}] \simeq \mathbb{1}[P] \oplus \mathbb{1}[P_{\mathbb{Q}} \setminus P]$ in $\mathrm{Mod}_{\mathbb{1}[P]}(\mathcal{C})$, making $\mathbb{1}[P] \to \mathbb{1}[P_{\mathbb{Q}}]$ descendable of index $1$ in $\mathrm{Mod}_{\mathbb{1}[P]}(\mathcal{C})$ \cite[Def.~3.18]{Mat16}. Replacing $P_{\mathbb{Q}}$ by $P_{\mathrm{perf}}$ gives the same splitting for $\mathbb{1}[P] \to \mathbb{1}[P_{\mathrm{perf}}]$.
\end{proof}

Since $\mathcal{C} \in \mathrm{CAlg}(\mathrm{Pr}^{L,\mathrm{st}})$ is stable, the unique colimit-preserving symmetric monoidal functor $\mathcal{S} \to \mathcal{C}$ factors through pointed spaces $(\mathcal{S}_*, \wedge)$ as $\widetilde{\mathbb{1}}[-] \colon \mathcal{S}_* \to \mathcal{C}$ with $S^0 \mapsto \mathbb{1}$ and $\widetilde{\mathbb{1}}[X_+] \simeq \mathbb{1}[X]$ \cite[Prop.~4.8.2.11]{HA}, inducing $\widetilde{\mathbb{1}}[-] \colon \mathrm{CAlg}(\mathcal{S}_*) \to \mathrm{CAlg}(\mathcal{C})$. For any nontrivial sharp fs monoid $P$, $\mathrm{int}(P_{\mathbb{Q}})$ is a monoid ideal of $P_{\mathbb{Q}}$, so the Rees quotient $(P_{\mathbb{Q}})_+ \to (\partial P_{\mathbb{Q}})_+$ sending $\mathrm{int}(P_{\mathbb{Q}})$ to the absorbing basepoint $*$ and setting $y_1 \cdot y_2 = *$ in $(\partial P_{\mathbb{Q}})_+$ whenever $y_1 + y_2 \in \mathrm{int}(P_{\mathbb{Q}})$ is a morphism in $\mathrm{CAlg}(\mathcal{S}_*)$ independent of any choice of interior element; we write $\mathbb{1}[\partial P_{\mathbb{Q}}] = \widetilde{\mathbb{1}}[(\partial P_{\mathbb{Q}})_+] \in \mathrm{CAlg}(\mathcal{C})$, and use the same shorthand for pointed subsets and Rees quotients below. Similarly, collapsing $\mathbb{Q}_{>0}$ and $\mathbb{N}[1/p]_{>0}$ to $*$ defines augmentations $\epsilon_{\mathbb{Q}} \colon \mathbb{1}[\mathbb{Q}_{\ge 0}] \to \mathbb{1}$ and $\epsilon_p \colon \mathbb{1}[\mathbb{N}[1/p]] \to \mathbb{1}$ in $\mathrm{CAlg}(\mathcal{C})$ for each prime $p$. We define the boundary commutative Smith ideals $\mathfrak{m}_{\mathbb{Q}} = \mathrm{fib}(\epsilon_{\mathbb{Q}})$, $\mathfrak{m}_p = \mathrm{fib}(\epsilon_p)$, and
\[
  \mathfrak{m}_{\partial, \mathbb{Q}} = \mathrm{fib}\!\left(\mathbb{1}[P_{\mathbb{Q}}] \longrightarrow \mathbb{1}[\partial P_{\mathbb{Q}}]\right) \;\in\; \mathrm{CAlg}\!\left(\mathrm{Fun}(\Delta^1, \mathcal{C})^\square\right),
\]
also denoted $\mathfrak{m}_{\partial, P, \mathbb{Q}}$ when emphasizing $P$.
For any $x_{\mathrm{tot}} \in \mathrm{int}(P)$ with $t = [x_{\mathrm{tot}}] \in \mathbb{1}[P_{\mathbb{Q}}]$ and any $A \in \mathrm{CAlg}_{\mathbb{1}[P_{\mathbb{Q}}]}(\mathcal{C})$, we denote the base change $\mathfrak{m}_{\partial, \mathbb{Q}} \otimes_{\mathbb{1}[P_{\mathbb{Q}}]} A \to A$ again by $\mathfrak{m}_{\partial, \mathbb{Q}}$ and set $\mathfrak{m}_{\partial, p} = \mathfrak{m}_p \otimes_{\mathbb{1}[\mathbb{N}[1/p]]} A \to A$ along $\mathbb{N}[1/p] \to \mathbb{Q}_{\ge 0} \to P_{\mathbb{Q}}$, $q \mapsto q x_{\mathrm{tot}}$.

\begin{proposition}
\label{prop:global-boundary-ideal}
Let $P$ be a nontrivial sharp fs monoid, let $x_{\mathrm{tot}} \in \mathrm{int}(P)$ with $t = [x_{\mathrm{tot}}] \in \mathbb{1}[P_{\mathbb{Q}}]$, let $\mathcal{C} \in \mathrm{CAlg}(\mathrm{Pr}^{L,\mathrm{st}})$, and let $A \in \mathrm{CAlg}_{\mathbb{1}[P_{\mathbb{Q}}]}(\mathcal{C})$.
\begin{enumerate}
  \item[\textup{(1)}] The morphism $\mathbb{Q}_{\ge 0} \to P_{\mathbb{Q}}$, $q \mapsto q x_{\mathrm{tot}}$, induces an equivalence of commutative Smith ideals $\mathfrak{m}_{\mathbb{Q}} \otimes_{\mathbb{1}[\mathbb{Q}_{\ge 0}]} \mathbb{1}[P_{\mathbb{Q}}] \to \mathfrak{m}_{\partial, \mathbb{Q}}$ with cofiber $\mathbb{1}[P_{\mathbb{Q}}]/\mathfrak{m}_{\partial, \mathbb{Q}} \simeq \mathbb{1}[\partial P_{\mathbb{Q}}]$ in $\mathrm{CAlg}_{\mathbb{1}[P_{\mathbb{Q}}]}(\mathcal{C})$, and as an $A$-module
  \[
    \mathfrak{m}_{\partial, \mathbb{Q}} \;\simeq\; \varinjlim_{q \in (\mathbb{Q}_{>0}, \ge)} A,
  \]
  with transition map multiplication by $t^{q_1 - q_2}$ for $q_1 \ge q_2 > 0$ and structure map multiplication by $t^q$. Whenever $\mathcal{C}$ carries a compatible $t$-structure whose coconnective part $\mathcal{C}_{\le 0}$ is closed under filtered colimits and $A \in \mathrm{CAlg}_{\mathbb{1}[P_{\mathbb{Q}}]}(\mathcal{C}_{\ge 0})$, $\mathfrak{m}_{\partial, \mathbb{Q}}$ is flat over $A$.
  \item[\textup{(2)}] The multiplication map $\mathfrak{m}_{\partial, \mathbb{Q}} \otimes_A \mathfrak{m}_{\partial, \mathbb{Q}} \to \mathfrak{m}_{\partial, \mathbb{Q}}$ is an equivalence in $\mathrm{Mod}_A(\mathcal{C})$, and $(A/\mathfrak{m}_{\partial, \mathbb{Q}}) \otimes_A (A/\mathfrak{m}_{\partial, \mathbb{Q}}) \xrightarrow{\sim} A/\mathfrak{m}_{\partial, \mathbb{Q}}$.
  \item[\textup{(3)}] For each prime $p$, the comparison map $\mathfrak{m}_{\partial, p} \to \mathfrak{m}_{\partial, \mathbb{Q}}$ is an equivalence of commutative Smith ideals over $A$, and, hence, over $A^\wedge_p$.
\end{enumerate}
\end{proposition}

\begin{proof}
For~\textup{(1)}, in $\mathrm{Mod}_{(\mathbb{Q}_{\ge 0})_+}(\mathcal{S}_*)$ the set $\mathbb{Q}_{>0}$ is the union of the principal ideals $q + \mathbb{Q}_{\ge 0}$ over the filtered poset $(\mathbb{Q}_{>0}, \ge)$, sitting in a cofiber sequence $(\mathbb{Q}_{>0})_+ \to (\mathbb{Q}_{\ge 0})_+ \to S^0$. Identifying $\mathbb{Q}_{\ge 0}$ with $q + \mathbb{Q}_{\ge 0}$ via $a \mapsto a + q$, the inclusion $q_1 + \mathbb{Q}_{\ge 0} \to q_2 + \mathbb{Q}_{\ge 0}$ for $q_1 \ge q_2 > 0$ corresponds to addition of $q_1 - q_2$. Applying the colimit-preserving symmetric monoidal functor $\mathcal{S}_* \to \mathcal{C}$ produces a fiber sequence
\[
  \varinjlim_{q \in (\mathbb{Q}_{>0}, \ge)} \mathbb{1}[\mathbb{Q}_{\ge 0}] \longrightarrow \mathbb{1}[\mathbb{Q}_{\ge 0}] \xrightarrow{\;\epsilon_{\mathbb{Q}}\;} \mathbb{1}
\]
in $\mathrm{Mod}_{\mathbb{1}[\mathbb{Q}_{\ge 0}]}(\mathcal{C})$, giving $\mathfrak{m}_{\mathbb{Q}} \simeq \varinjlim_{q \in (\mathbb{Q}_{>0}, \ge)} \mathbb{1}[\mathbb{Q}_{\ge 0}]$.

By Proposition~\ref{prop:rational-perfection}\textup{(1)}, $P_{\mathbb{Q}} \cong \partial P_{\mathbb{Q}} \times \mathbb{Q}_{\ge 0}$ as $\mathbb{Q}_{\ge 0}$-sets. Since $v_{i_0}(y_0) = 0$ for some $i_0$ while $v_i(x_{\mathrm{tot}}) > 0$ for all $i$, an element $y_0 + q x_{\mathrm{tot}}$ with $y_0 \in \partial P_{\mathbb{Q}}$ and $q \in \mathbb{Q}_{\ge 0}$ belongs to $\mathrm{int}(P_{\mathbb{Q}})$ if and only if $q > 0$. The underlying pushout of pointed $\mathbb{Q}_{\ge 0}$-sets evaluates to $(\partial P_{\mathbb{Q}})_+ \wedge (\mathbb{Q}_{\ge 0})_+ \wedge_{(\mathbb{Q}_{\ge 0})_+} S^0 \simeq (\partial P_{\mathbb{Q}})_+$, so the square
\[
\begin{array}{ccc}
  (\mathbb{Q}_{\ge 0})_+ & \longrightarrow & (P_{\mathbb{Q}})_+ \\
  \downarrow & & \downarrow \\
  S^0 & \longrightarrow & (\partial P_{\mathbb{Q}})_+
\end{array}
\]
is a pushout in $\mathrm{CAlg}(\mathcal{S}_*)$. Applying $\widetilde{\mathbb{1}}[-] \colon \mathrm{CAlg}(\mathcal{S}_*) \to \mathrm{CAlg}(\mathcal{C})$ gives $\mathbb{1}[P_{\mathbb{Q}}] \otimes_{\mathbb{1}[\mathbb{Q}_{\ge 0}]} \mathbb{1} \xrightarrow{\sim} \mathbb{1}[\partial P_{\mathbb{Q}}]$ in $\mathrm{CAlg}_{\mathbb{1}[P_{\mathbb{Q}}]}(\mathcal{C})$, and taking fibers identifies $\mathfrak{m}_{\mathbb{Q}} \otimes_{\mathbb{1}[\mathbb{Q}_{\ge 0}]} \mathbb{1}[P_{\mathbb{Q}}] \xrightarrow{\sim} \mathfrak{m}_{\partial, \mathbb{Q}}$ in $\mathrm{CAlg}(\mathrm{Fun}(\Delta^1, \mathcal{C})^\square)$. Base changing the filtered colimit presentation of $\mathfrak{m}_{\mathbb{Q}}$ along $\mathbb{1}[\mathbb{Q}_{\ge 0}] \to \mathbb{1}[P_{\mathbb{Q}}] \to A$ gives $\mathfrak{m}_{\partial, \mathbb{Q}} \simeq \varinjlim_{q \in (\mathbb{Q}_{>0}, \ge)} A$. When $\mathcal{C}$ carries a compatible $t$-structure whose coconnective part $\mathcal{C}_{\le 0}$ is closed under filtered colimits and $A \in \mathrm{CAlg}_{\mathbb{1}[P_{\mathbb{Q}}]}(\mathcal{C}_{\ge 0})$, filtered colimits are $t$-exact in $\mathrm{Mod}_A(\mathcal{C})$, so this filtered colimit of free modules of rank $1$ is flat over $A$.

For~\textup{(2)}, by base change from $\mathbb{1}[\mathbb{Q}_{\ge 0}]$, it suffices to show $\mathfrak{m}_{\mathbb{Q}} \otimes_{\mathbb{1}[\mathbb{Q}_{\ge 0}]} \mathbb{1} \simeq 0$. Tensoring the filtered colimit presentation of $\mathfrak{m}_{\mathbb{Q}}$ with $\mathbb{1}$ over $\mathbb{1}[\mathbb{Q}_{\ge 0}]$ gives $\varinjlim_{q \in (\mathbb{Q}_{>0}, \ge)} \mathbb{1}$, where the transition map for $q_1 > q_2 > 0$ is multiplication by $\epsilon_{\mathbb{Q}}(t^{q_1 - q_2}) = 0$. Since $(\mathbb{Q}_{>0}, \ge)$ has no maximum element, as $q_1 > q_1/2 > 0$ for each $q_1 > 0$, this filtered colimit vanishes. From the fiber sequence $\mathfrak{m}_{\mathbb{Q}} \to \mathbb{1}[\mathbb{Q}_{\ge 0}] \to \mathbb{1}$, we obtain $\mathfrak{m}_{\mathbb{Q}} \otimes_{\mathbb{1}[\mathbb{Q}_{\ge 0}]} \mathfrak{m}_{\mathbb{Q}} \xrightarrow{\sim} \mathfrak{m}_{\mathbb{Q}}$ and $\mathbb{1} \otimes_{\mathbb{1}[\mathbb{Q}_{\ge 0}]} \mathbb{1} \xrightarrow{\sim} \mathbb{1}$.

For~\textup{(3)}, applying the same construction to $\mathbb{N}[1/p] \subset \mathbb{Q}_{\ge 0}$ gives $\mathfrak{m}_p \simeq \varinjlim_{k \ge 0} \mathbb{1}[\mathbb{N}[1/p]]$ indexed by $1/p^k \in \mathbb{N}[1/p]_{>0}$. For any $q = a/b \in \mathbb{Q}_{>0}$ with $a, b \in \mathbb{Z}_{>0}$, choosing $k \ge 0$ with $p^k \ge b$ gives $1/p^k \le 1/b \le q$, so $\{1/p^k \mid k \ge 0\}$ is cofinal in $(\mathbb{Q}_{>0}, \ge)$. Thus, the comparison morphism
\[
  \mathfrak{m}_p \otimes_{\mathbb{1}[\mathbb{N}[1/p]]} \mathbb{1}[\mathbb{Q}_{\ge 0}] \;\simeq\; \varinjlim_{k \ge 0} \mathbb{1}[\mathbb{Q}_{\ge 0}] \longrightarrow \varinjlim_{q \in (\mathbb{Q}_{>0}, \ge)} \mathbb{1}[\mathbb{Q}_{\ge 0}] \;\simeq\; \mathfrak{m}_{\mathbb{Q}}
\]
is an equivalence in $\mathrm{Mod}_{\mathbb{1}[\mathbb{Q}_{\ge 0}]}(\mathcal{C})$. Since the forgetful functor $\mathrm{CAlg}(\mathrm{Fun}(\Delta^1, \mathcal{C})^\square) \to \mathrm{Fun}(\Delta^1, \mathcal{C})$ is conservative, it is also an equivalence of commutative Smith ideals. Base changing to $A$ and to $A^\wedge_p$ gives $\mathfrak{m}_{\partial, p} \xrightarrow{\sim} \mathfrak{m}_{\partial, \mathbb{Q}}$.
\end{proof}

\begin{remark}
\label{rem:trivial-monoid}
Whenever we speak of extremal rays or dividing subdivisions of $\sigma_P$, we assume $P \neq \{0\}$. By convention, for the trivial sharp fs monoid $P = \{0\}$, one has $\sigma_P = \{0\}$, $P_{\mathbb{Q}} = \{0\}$, $\mathrm{int}(P) = \mathrm{int}(P_{\mathbb{Q}}) = \{0\}$, and $\partial P_{\mathbb{Q}} = \emptyset$, so $\mathbb{1}[\partial P_{\mathbb{Q}}] \simeq 0$ and the boundary ideals are the unit ideals $\mathfrak{m}_{\partial, \{0\}, \mathbb{Q}} = \mathfrak{m}_{\partial, \{0\}, p} = (\mathbb{1} \xrightarrow{\mathrm{id}} \mathbb{1})$ with vanishing cofiber; taking $x_{\mathrm{tot}} = 0$ with $t = [0] = 1$, Proposition~\ref{prop:global-boundary-ideal}\textup{(1)--(3)} holds for $P = \{0\}$ as well.
\end{remark}

\subsection{Dividing descent on rational perfections}
\label{subsec:dividing-descent}
In logarithmic geometry \cite{Ogu18}, dividing covers of a monoid chart $P$ are governed combinatorially by finite rational polyhedral fan subdivisions $\Sigma$ of the dual cone $\sigma_P$. Establishing invariance of the structure algebra and the boundary ideal under such subdivisions provides the homotopical foundation for dividing invariance in Sections~\ref{sec:global} and~\ref{sec:fracture}. The notation $X_\Sigma^{\mathbb{Q}}$ and $\mathrm{R}\Gamma(X_\Sigma^{\mathbb{Q}}, -)$ below denotes finite limits over the \v{C}ech poset $\mathcal{I}$ in $\mathrm{CAlg}(\mathcal{C})$ and $\mathrm{Mod}_{\mathbb{1}[P_{\mathbb{Q}}]}(\mathcal{C})$, formulated without a $t$-structure or scheme-theoretic cohomology.

Let $P$ be a nontrivial sharp fs monoid and $\Sigma$ a finite rational polyhedral fan subdividing $\sigma_P$, so that $\bigcup_{\tau \in \Sigma} \tau = \sigma_P$. For each cone $\tau \in \Sigma$, set $Q_\tau = \tau^\vee \cap P^{\mathrm{gp}} = \{u \in P^{\mathrm{gp}} \mid \psi(u) \ge 0 \text{ for all } \psi \in \tau\}$ and $Q_{\tau, \mathbb{Q}} = \{u \in P^{\mathrm{gp}} \otimes_{\mathbb{Z}} \mathbb{Q} \mid \psi(u) \ge 0 \text{ for all } \psi \in \tau\}$. Denote by $\Sigma_{\max} \subset \Sigma$ the finite set of maximal cones, set $\tau_F = \bigcap_{\tau \in F} \tau \in \Sigma$ for each nonempty subset $F \subset \Sigma_{\max}$, let $\mathcal{I} = \mathcal{P}_{\neq \emptyset}(\Sigma_{\max})$ be the poset of nonempty subsets of $\Sigma_{\max}$ ordered by inclusion, forming the finite \v{C}ech poset of the dividing cover $X_\Sigma^{\mathbb{Q}}$, and set
\[
  \mathrm{R}\Gamma\!\left(X_\Sigma^{\mathbb{Q}}, \mathcal{O}\right) = \varprojlim_{F \in \mathcal{I}} \mathbb{1}[Q_{\tau_F, \mathbb{Q}}], \qquad
  \mathrm{R}\Gamma\!\left(X_\Sigma^{\mathbb{Q}}, \mathfrak{m}_{\partial, \mathbb{Q}}\right) = \varprojlim_{F \in \mathcal{I}} \left(\mathfrak{m}_{\partial, P, \mathbb{Q}} \otimes_{\mathbb{1}[P_{\mathbb{Q}}]} \mathbb{1}[Q_{\tau_F, \mathbb{Q}}]\right).
\]

\begin{proposition}
\label{prop:dividing-descent-O}
Let $\mathcal{C} \in \mathrm{CAlg}(\mathrm{Pr}^{L,\mathrm{st}})$, let $P$ be a nontrivial sharp fs monoid, and $\Sigma$ a finite rational polyhedral fan subdividing $\sigma_P$. Then restriction induces equivalences
\begin{align*}
  \mathbb{1}[P_{\mathbb{Q}}] &\;\longrightarrow\; \mathrm{R}\Gamma\!\left(X_\Sigma^{\mathbb{Q}}, \mathcal{O}\right), \qquad
  \mathfrak{m}_{\partial, P, \mathbb{Q}} \;\longrightarrow\; \mathrm{R}\Gamma\!\left(X_\Sigma^{\mathbb{Q}}, \mathfrak{m}_{\partial, \mathbb{Q}}\right), \\
  \mathbb{1}[\partial P_{\mathbb{Q}}] &\;\longrightarrow\; \varprojlim_{F \in \mathcal{I}} \left(\mathbb{1}[Q_{\tau_F, \mathbb{Q}}] / \left(\mathfrak{m}_{\partial, P, \mathbb{Q}} \otimes_{\mathbb{1}[P_{\mathbb{Q}}]} \mathbb{1}[Q_{\tau_F, \mathbb{Q}}]\right)\right),
\end{align*}
with the first and third equivalences in $\mathrm{CAlg}(\mathcal{C})$ and the second in $\mathrm{Mod}_{\mathbb{1}[P_{\mathbb{Q}}]}(\mathcal{C})$.
\end{proposition}

\begin{proof}
For each $F \in \mathcal{I}$, decompose $\mathbb{1}[Q_{\tau_F, \mathbb{Q}}] \simeq \bigoplus_{u \in P^{\mathrm{gp}} \otimes_{\mathbb{Z}} \mathbb{Q}} M_{F, u}$ in $\mathcal{C}$, where $M_{F, u} = \mathbb{1}$ if $u \in Q_{\tau_F, \mathbb{Q}}$ and $M_{F, u} = 0$ otherwise. Since $\mathcal{I}$ is a finite poset and $\mathcal{C}$ is stable, limits over $\mathcal{I}$ commute with arbitrary direct sums in $\mathcal{C}$, giving
\[
  \mathrm{R}\Gamma\!\left(X_\Sigma^{\mathbb{Q}}, \mathcal{O}\right) \;\simeq\; \bigoplus_{u \in P^{\mathrm{gp}} \otimes_{\mathbb{Z}} \mathbb{Q}} \left(\varprojlim_{F \in \mathcal{I}} M_{F, u}\right).
\]
Fix $u \in P^{\mathrm{gp}} \otimes_{\mathbb{Z}} \mathbb{Q}$, and define $K_u = \{F \in \mathcal{I} \mid u \in Q_{\tau_F, \mathbb{Q}}\}$ and $L_u = \mathcal{I} \setminus K_u$. Since $F \subset F'$ implies $\tau_{F'} \subset \tau_F$ and, hence, $Q_{\tau_F, \mathbb{Q}} \subset Q_{\tau_{F'}, \mathbb{Q}}$, the subposet $K_u$ is closed upward, and $L_u$ is a simplicial complex on $\Sigma_{\max}$. Let $i \colon L_u \to \mathcal{I}$ be the inclusion, and let $\underline{\mathbb{1}}_{L_u}$ and $\underline{\mathbb{1}}_{\mathcal{I}}$ denote the constant functors with value $\mathbb{1}$. By the pointwise formula for right Kan extensions, $(i_* \underline{\mathbb{1}}_{L_u})(F) \simeq \varprojlim_{T \in L_u \cap \mathcal{I}_{F/}} \mathbb{1}$ evaluates to $\mathbb{1}$ for $F \in L_u$, where $F$ is initial in $L_u \cap \mathcal{I}_{F/}$, and to $0$ for $F \in K_u$, where $L_u \cap \mathcal{I}_{F/} = \emptyset$. Applying $\widetilde{\mathbb{1}}[-] \colon \mathcal{S}_* \to \mathcal{C}$ to the pointwise cofiber sequence of pointed set functors representing $K_u \subset \mathcal{I}$ produces a fiber sequence
\[
  M_{\bullet, u} \longrightarrow \underline{\mathbb{1}}_{\mathcal{I}} \longrightarrow i_*(\underline{\mathbb{1}}_{L_u})
\]
in $\mathrm{Fun}(\mathcal{I}, \mathcal{C})$. Since $\mathcal{I}$ has a maximum element $\Sigma_{\max}$ and, hence, a contractible nerve, passing to limits over $\mathcal{I}$ gives a fiber sequence
\[
  \varprojlim_{F \in \mathcal{I}} M_{F, u} \longrightarrow \mathbb{1} \longrightarrow \varprojlim_{L_u} \underline{\mathbb{1}}_{L_u} \;\simeq\; \mathbb{1}^{|L_u|}
\]
in $\mathcal{C}$, where $\mathbb{1}^{|L_u|}$ denotes the cotensor of $\mathbb{1}$ by the geometric realization $|L_u|$.

If $u \in P_{\mathbb{Q}}$, then $\psi(u) \ge 0$ for all $\psi \in \sigma_P$, so $L_u = \emptyset$, $\mathbb{1}^{|L_u|} \simeq 0$, and $\varprojlim_{F \in \mathcal{I}} M_{F, u} \simeq \mathbb{1}$.

Suppose that $u \notin P_{\mathbb{Q}}$. Fix $x_{\mathrm{tot}} \in \mathrm{int}(P)$ and intersect $\sigma_P$ with the transverse hyperplane $H_1 = \{\psi \in \mathrm{Hom}(P^{\mathrm{gp}}, \mathbb{R}) \mid \psi(x_{\mathrm{tot}}) = 1\}$. Then $\Delta = \sigma_P \cap H_1$ is a compact convex polytope, each $\Delta_\tau = \tau \cap H_1$ for $\tau \in \Sigma_{\max}$ is a compact convex polytope, and $\Delta_{\tau_F} = \bigcap_{\tau \in F} \Delta_\tau$. Since $\sigma_P \setminus \{0\} = \mathbb{R}_{>0} \cdot \Delta$, a nonempty subset $F \subset \Sigma_{\max}$ lies in $L_u$ if and only if there exists $\psi \in \Delta_{\tau_F}$ with $\psi(u) < 0$. In particular, $\Delta_{\tau_F}$ is nonempty and compact for each $F \in L_u$; since $L_u$ is finite and nonempty, we may select $0 < \varepsilon < \min_{F \in L_u} (-\min_{\psi \in \Delta_{\tau_F}} \psi(u))$ and define the nonempty compact convex polytope $K_u^- = \{\psi \in \Delta \mid \psi(u) \le -\varepsilon\}$. Then $F \in L_u$ if and only if $\bigcap_{\tau \in F} (\Delta_\tau \cap K_u^-) \neq \emptyset$. Fixing a Euclidean metric on $H_1$ and choosing $\delta > 0$ small enough that for any $F \notin L_u$, the open $\delta$-neighborhoods $U_{\tau, \delta} = \{x \in K_u^- \mid \mathrm{dist}(x, \Delta_\tau \cap K_u^-) < \delta\}$ in $K_u^-$ still satisfy $\bigcap_{\tau \in F} U_{\tau, \delta} = \emptyset$, the finite open cover $\{U_{\tau, \delta}\}_{\tau \in \Sigma_{\max},\, \Delta_\tau \cap K_u^- \neq \emptyset}$ of $K_u^-$ has convex and, therefore, contractible nonempty finite intersections and nerve $L_u$. By the Nerve Theorem \cite[Cor.~4G.3]{Hat02}, $|L_u| \simeq K_u^- \simeq *$. Hence, $\mathbb{1} \to \mathbb{1}^{|L_u|}$ is an equivalence, whence $\varprojlim_{F \in \mathcal{I}} M_{F, u} \simeq 0$. Summing over all $u \in P^{\mathrm{gp}} \otimes_{\mathbb{Z}} \mathbb{Q}$ gives $\mathbb{1}[P_{\mathbb{Q}}] \xrightarrow{\sim} \mathrm{R}\Gamma(X_\Sigma^{\mathbb{Q}}, \mathcal{O})$.

For the boundary ideal, Proposition~\ref{prop:global-boundary-ideal}\textup{(1)} identifies the base change $\mathfrak{m}_{\partial, P, \mathbb{Q}} \otimes_{\mathbb{1}[P_{\mathbb{Q}}]} \mathbb{1}[Q_{\tau_F, \mathbb{Q}}]$ with $\varinjlim_{q \in (\mathbb{Q}_{>0}, \ge)} \mathbb{1}[Q_{\tau_F, \mathbb{Q}}]$. Since finite limits over $\mathcal{I}$ commute with filtered colimits in the stable $\infty$-category $\mathcal{C}$, we obtain
\[
  \mathrm{R}\Gamma\!\left(X_\Sigma^{\mathbb{Q}}, \mathfrak{m}_{\partial, \mathbb{Q}}\right)
  \;\simeq\; \varinjlim_{q \in (\mathbb{Q}_{>0}, \ge)} \left(\varprojlim_{F \in \mathcal{I}} \mathbb{1}[Q_{\tau_F, \mathbb{Q}}]\right)
  \;\xleftarrow{\;\sim\;}\; \varinjlim_{q \in (\mathbb{Q}_{>0}, \ge)} \mathbb{1}[P_{\mathbb{Q}}]
  \;\simeq\; \mathfrak{m}_{\partial, P, \mathbb{Q}}.
\]
Taking cofibers of the first two equivalences in $\mathcal{C}$ and invoking the conservativity of the limit-preserving forgetful functor $\mathrm{CAlg}(\mathcal{C}) \to \mathcal{C}$ gives the third equivalence in $\mathrm{CAlg}(\mathcal{C})$.
\end{proof}

\subsection{Logarithmic prism objects and boundary rigidity}
\label{subsec:log-prisms-dividing}
In logarithmic prismatic cohomology over commutative rings \cite[Def.~2.2]{Kos22}, \cite[Section~2]{KY23}, a logarithmic $\delta$-structure on a $p$-torsion-free $p$-adically complete ring $A$ is given by a chart $m_A \colon P \to A$ satisfying $\phi(m_A(x)) = m_A(x)^p(1 + p\delta_{\log}(x))$. Over a prismatic base $(\mathcal{C}, \mathbb{k})$ for a prime $p$, we replace $1 + pA$ by the $\mathbb{E}_\infty$-group of units congruent to $1$ modulo $\mathbb{k}$: for $A \in \mathrm{CAlg}(\mathcal{C})$, let $\mathrm{GL}_1(A) = \Omega^\infty_{\mathcal{C}}(A)^\times \in \mathrm{CGrp}(\mathcal{S})$ denote the $\mathbb{E}_\infty$-group of units of $A$, and define
\[
  U_{\mathbb{k}}(A) = \mathrm{fib}\!\left(\mathrm{GL}_1(A) \longrightarrow \mathrm{GL}_1(A \otimes_{\mathbb{1}} \mathbb{k})\right) \;\in\; \mathrm{CGrp}(\mathcal{S}),
\]
equipped with the inclusion $\iota_A \colon U_{\mathbb{k}}(A) \to \mathrm{GL}_1(A) \to \Omega^\infty_{\mathcal{C}}(A)$ in $\mathrm{CMon}(\mathcal{S})$. Over $(\mathcal{D}(\mathbb{Z}), \mathbb{F}_p)$, any discrete $p$-torsion-free $p$-adically complete ring $A$ satisfies $\pi_0 U_{\mathbb{F}_p}(A) = 1 + pA$, recovering the multiplicative presentation of \cite{Kos22, KY23} from Definition~\ref{def:log-prism-desc}\textup{(1)}.

\begin{definition}
\label{def:log-prism-desc}
Let $(\mathcal{C}, \mathbb{k})$ be a prismatic base, and let $\mathrm{Mon}^{\mathrm{fs},\mathrm{sharp}} \subset \mathrm{CMon}(\mathcal{S})$ denote the $1$-category of sharp fs commutative monoids.
\begin{enumerate}
  \item[\textup{(1)}] Set $\mathcal{B}^{\log} = \mathrm{Prism}^{\mathrm{desc}}(\mathcal{C}, \mathbb{k}) \times \mathrm{Mon}^{\mathrm{fs},\mathrm{sharp}}$. Pulling back $(\mathrm{ev}_0, \mathrm{ev}_1) \colon \mathrm{Fun}(\Delta^1, \mathrm{CMon}(\mathcal{S})) \to \mathrm{CMon}(\mathcal{S}) \times \mathrm{CMon}(\mathcal{S})$ along $((A, J), P) \mapsto (P, \Omega^\infty_{\mathcal{C}}(A))$ and $((A, J), P) \mapsto (P, U_{\mathbb{k}}(A))$ defines comma $\infty$-categories $\mathcal{L}_{\mathrm{alg}} \to \mathcal{B}^{\log}$ and $\mathcal{L}_U \to \mathcal{B}^{\log}$; set $\mathcal{L}_{\mathrm{chart}} = \mathcal{L}_{\mathrm{alg}} \times_{\mathcal{B}^{\log}} \mathcal{L}_U$, equipped with the functors $\alpha_1, \alpha_2 \colon \mathcal{L}_{\mathrm{chart}} \to \mathcal{L}_{\mathrm{alg}}$ over $\mathcal{B}^{\log}$ given by $\alpha_1(m_A, e_A) = \Omega^\infty_{\mathcal{C}}(\phi_A) \circ m_A$ and $\alpha_2(m_A, e_A) = (\psi_p \circ m_A) \cdot (\iota_A \circ e_A)$, where $\cdot$ denotes pointwise multiplication in $\Omega^\infty_{\mathcal{C}}(A)$. The $\infty$-category $\mathrm{LogPrism}^{\mathrm{desc}}(\mathcal{C}, \mathbb{k})$ of \emph{descendable logarithmic prism objects} is the pullback of $(\alpha_1, \alpha_2) \colon \mathcal{L}_{\mathrm{chart}} \to \mathcal{L}_{\mathrm{alg}} \times_{\mathcal{B}^{\log}} \mathcal{L}_{\mathrm{alg}}$ along the diagonal of $\mathcal{L}_{\mathrm{alg}}$. Concretely, its objects are tuples $(A, \phi_A, j \colon J \to A, u_A, \sigma_A; P, m_A, e_A, \tau_A)$ with $(A, \phi_A, j, u_A, \sigma_A) \in \mathrm{Prism}^{\mathrm{desc}}(\mathcal{C}, \mathbb{k})$, $P \in \mathrm{Mon}^{\mathrm{fs},\mathrm{sharp}}$, $m_A \colon P \to \Omega^\infty_{\mathcal{C}}(A)$, $e_A \colon P \to U_{\mathbb{k}}(A)$, and a homotopy
  \[
    \tau_A \colon \Omega^\infty_{\mathcal{C}}(\phi_A) \circ m_A \;\simeq\; (\psi_p \circ m_A) \cdot (\iota_A \circ e_A) \colon P \longrightarrow \Omega^\infty_{\mathcal{C}}(A)
  \]
  in $\mathrm{CMon}(\mathcal{S})$.
  \item[\textup{(2)}] Let $\mathrm{Mon}^{\mathrm{fs},\mathrm{sharp}}_{p\text{-}\mathrm{perf}} \subset \mathrm{CMon}_p^{\mathrm{perf}}(\mathcal{S})$ be the full subcategory spanned by $p$-perfections $P_{\mathrm{perf}}$ for $P \in \mathrm{Mon}^{\mathrm{fs},\mathrm{sharp}}$, viewed as $B\mathbb{Z}$-objects via $\psi_p$, and set $\mathcal{B}_{\mathrm{perf}}^{\log} = \mathrm{PerfPrism}^{\mathrm{str}}(\mathcal{C}, \mathbb{k}) \times \mathrm{Mon}^{\mathrm{fs},\mathrm{sharp}}_{p\text{-}\mathrm{perf}}$ and $\mathcal{N} = \mathrm{Fun}(B\mathbb{Z}, \mathrm{CMon}(\mathcal{S}))$. The $\infty$-category $\mathrm{LogPerfPrism}^{\mathrm{str}}(\mathcal{C}, \mathbb{k})$ of \emph{perfect logarithmic prism objects} is the comma pullback
  \[
    \mathrm{LogPerfPrism}^{\mathrm{str}}(\mathcal{C}, \mathbb{k}) = \mathcal{B}_{\mathrm{perf}}^{\log} \times_{\mathcal{N} \times \mathcal{N}} \mathrm{Fun}(\Delta^1, \mathcal{N})
  \]
  along $((A, J), P_{\mathrm{perf}}) \mapsto (P_{\mathrm{perf}}, \Omega^\infty_{\mathcal{C}}(A))$, whose objects over $((A, J), P_{\mathrm{perf}})$ are $\phi_A$-equivariant charts $P_{\mathrm{perf}} \to \Omega^\infty_{\mathcal{C}}(A)$ with $e = 1$.
\end{enumerate}
\end{definition}

A morphism $\theta \colon P \to Q$ of nontrivial sharp fs monoids is \emph{interior} if the dual map of cones $\theta^* \colon \sigma_Q \to \sigma_P$ has trivial kernel, which implies $\theta(\mathrm{int}(P)) \subset \mathrm{int}(Q)$ and underlies boundary base-change rigidity in Theorem~\ref{thm:boundary-rigidity}\textup{(3)}. This class includes all strict morphisms, where $\theta$ is an isomorphism, all Kummer morphisms \cite[Ch.~I, Def.~4.3.6]{Ogu18}, where $\theta^*$ is an isomorphism, and the sharpifications $P \to Q_\tau / Q_\tau^\times$ of all nonzero cones $\tau \in \Sigma \setminus \{0\}$ in a dividing subdivision $\Sigma$ of $\sigma_P$, where $\theta^*$ is the inclusion $\tau \to \sigma_P$.

For any $(A, J; P, m_A, e_A, \tau_A) \in \mathrm{LogPrism}^{\mathrm{desc}}(\mathcal{C}, \mathbb{k})$, write $R_{\mathrm{perf}} = A_{\mathrm{perf}} \otimes_{\mathbb{1}} \mathbb{k} \in \mathcal{R}_{\mathrm{perf}}$. Since $e_A$ lands in $U_{\mathbb{k}}(A)$, the image of $\iota_A \circ e_A$ in $\Omega^\infty_{\mathcal{C}}(A \otimes_{\mathbb{1}} \mathbb{k})$ carries a homotopy to the constant unit map $1$. Reducing $\tau_A$ along $A \to A \otimes_{\mathbb{1}} \mathbb{k}$ therefore equips the composite $\bar{m}_A \colon P \to \Omega^\infty_{\mathcal{C}}(A \otimes_{\mathbb{1}} \mathbb{k})$ with an induced homotopy $\Omega^\infty_{\mathcal{C}}(\phi_A \otimes_{\mathbb{1}} \mathrm{id}_{\mathbb{k}}) \circ \bar{m}_A \simeq \psi_p \circ \bar{m}_A$, defining a morphism $(P, \psi_p) \to (\Omega^\infty_{\mathcal{C}}(A \otimes_{\mathbb{1}} \mathbb{k}), \Omega^\infty_{\mathcal{C}}(\phi_A \otimes_{\mathbb{1}} \mathrm{id}_{\mathbb{k}}))$ in $\mathrm{Fun}(B\mathbb{N}, \mathrm{CMon}(\mathcal{S}))$. Postcomposing with $\Omega^\infty_{\mathcal{C}}(\eta_A \otimes_{\mathbb{1}} \mathrm{id}_{\mathbb{k}})$ into the $B\mathbb{Z}$-object $(\Omega^\infty_{\mathcal{C}}(R_{\mathrm{perf}}), \Omega^\infty_{\mathcal{C}}(\phi_{R_{\mathrm{perf}}}))$ and applying the left adjoint to $\mathrm{Fun}(B\mathbb{Z}, \mathrm{CMon}(\mathcal{S})) \to \mathrm{Fun}(B\mathbb{N}, \mathrm{CMon}(\mathcal{S}))$ factors this morphism uniquely through the $p$-perfection $P_{\mathrm{perf}}$ as a morphism $\bar{m}_{\mathrm{perf}} \colon (P_{\mathrm{perf}}, \psi_p) \to (\Omega^\infty_{\mathcal{C}}(R_{\mathrm{perf}}), \Omega^\infty_{\mathcal{C}}(\phi_{R_{\mathrm{perf}}}))$ in $\mathrm{Fun}(B\mathbb{Z}, \mathrm{CMon}(\mathcal{S}))$. Since $P_{\mathrm{perf}}$ is $p$-perfect, applying $(-)^\flat$ and composing with the natural Teichm\"uller unit $M_{R_{\mathrm{perf}}} \to \Omega^\infty_{\mathcal{C}}(\mathbb{1}[M_{R_{\mathrm{perf}}}]) \to \Omega^\infty_{\mathcal{C}}(W_{\mathbb{k}}(R_{\mathrm{perf}}))$ and the natural equivalence $\xi_{\mathbb{k}, A_{\mathrm{perf}}} \colon W_{\mathbb{k}}(R_{\mathrm{perf}}) \to A_{\mathrm{perf}}$ from Definition~\ref{def:prismatic-base}\textup{(3)} defines a canonical $\phi_{A_{\mathrm{perf}}}$-equivariant chart
\[
  m_{A,\mathrm{perf}}^{\mathrm{Teich}} \colon (P_{\mathrm{perf}}, \psi_p) \longrightarrow \left(\Omega^\infty_{\mathcal{C}}(A_{\mathrm{perf}}), \Omega^\infty_{\mathcal{C}}(\phi_{A_{\mathrm{perf}}})\right)
\]
in $\mathrm{Fun}(B\mathbb{Z}, \mathrm{CMon}(\mathcal{S}))$, equivalently a morphism $\mathbb{1}[P_{\mathrm{perf}}] \to A_{\mathrm{perf}}$ in $\mathrm{Fun}(B\mathbb{Z}, \mathrm{CAlg}(\mathcal{C}))$. When $P \neq \{0\}$, setting $\mathrm{int}(P_{\mathrm{perf}}) = P_{\mathrm{perf}} \cap \mathrm{int}(P_{\mathbb{Q}})$ and $\partial P_{\mathrm{perf}} = P_{\mathrm{perf}} \setminus \mathrm{int}(P_{\mathrm{perf}})$ and using the Rees quotient $(P_{\mathrm{perf}})_+ \to (\partial P_{\mathrm{perf}})_+$, we set $\mathfrak{m}_{\partial, P, p} = \mathrm{fib}(\mathbb{1}[P_{\mathrm{perf}}] \to \mathbb{1}[\partial P_{\mathrm{perf}}])$ and define the boundary commutative Smith ideal on $A_{\mathrm{perf}}$ by $\mathfrak{m}_{\partial, A_{\mathrm{perf}}} = \mathfrak{m}_{\partial, P, p} \otimes_{\mathbb{1}[P_{\mathrm{perf}}]} A_{\mathrm{perf}} \to A_{\mathrm{perf}}$.

\begin{theorem}
\label{thm:boundary-rigidity}
Let $(\mathcal{C}, \mathbb{k})$ be a prismatic base.
\begin{enumerate}
  \item[\textup{(1)}] For each nontrivial sharp fs monoid $P$ and each $x_{\mathrm{tot}} \in \mathrm{int}(P)$, the morphism $\mathbb{N}[1/p] \to P_{\mathrm{perf}}$, $1 \mapsto x_{\mathrm{tot}}$, induces an equivalence of smashing idempotent commutative Smith ideals
  \[
    \mathfrak{m}_p \otimes_{\mathbb{1}[\mathbb{N}[1/p]]} \mathbb{1}[P_{\mathrm{perf}}] \;\longrightarrow\; \mathfrak{m}_{\partial, P, p}
  \]
  over $\mathbb{1}[P_{\mathrm{perf}}]$, with cofiber $\mathbb{1}[P_{\mathrm{perf}}] \otimes_{\mathbb{1}[\mathbb{N}[1/p]]} \mathbb{1} \xrightarrow{\sim} \mathbb{1}[\partial P_{\mathrm{perf}}]$. In particular, for each $(A, J; P) \in \mathrm{LogPrism}^{\mathrm{desc}}(\mathcal{C}, \mathbb{k})$ with $P \neq \{0\}$, the base change $\mathfrak{m}_{\partial, A_{\mathrm{perf}}} \to A_{\mathrm{perf}}$ is a smashing idempotent commutative Smith ideal independent of any choice of interior element.
  \item[\textup{(2)}] Sending $(A, J; P, m_A, e_A, \tau_A)$ to $(A_{\mathrm{perf}}, J_{\mathrm{perf}}; P_{\mathrm{perf}}, m_{A,\mathrm{perf}}^{\mathrm{Teich}})$ defines a logarithmic perfection functor $L_{\mathrm{perf}}^{\log} \colon \mathrm{LogPrism}^{\mathrm{desc}}(\mathcal{C}, \mathbb{k}) \to \mathrm{LogPerfPrism}^{\mathrm{str}}(\mathcal{C}, \mathbb{k})$.
  \item[\textup{(3)}] For any morphism $(f, \theta) \colon (A, J; P) \to (B, K; Q)$ in $\mathrm{LogPrism}^{\mathrm{desc}}(\mathcal{C}, \mathbb{k})$ between nontrivial sharp fs monoids such that $\theta \colon P \to Q$ is interior, the induced base change morphism of boundary commutative Smith ideals is an equivalence:
  \[
    \mathfrak{m}_{\partial, A_{\mathrm{perf}}} \otimes_{A_{\mathrm{perf}}} B_{\mathrm{perf}} \;\longrightarrow\; \mathfrak{m}_{\partial, B_{\mathrm{perf}}}.
  \]
\end{enumerate}
\end{theorem}

\begin{proof}
For~\textup{(1)}, let $v_1, \dots, v_k \in \mathrm{Hom}_{\mathrm{CMon}}(P, \mathbb{N})$ be the primitive extremal ray generators of $\sigma_P$. Since $P$ is integral, for each $n \ge 0$ the translation $z \mapsto z + \frac{1}{p^n} x_{\mathrm{tot}}$ embeds $P_{\mathrm{perf}}$ onto the subset $\frac{1}{p^n} x_{\mathrm{tot}} + P_{\mathrm{perf}} \subset \mathrm{int}(P_{\mathrm{perf}})$, and the transition map $+ \frac{p-1}{p^{n+1}} x_{\mathrm{tot}}$ corresponds to the inclusion $\frac{1}{p^n} x_{\mathrm{tot}} + P_{\mathrm{perf}} \to \frac{1}{p^{n+1}} x_{\mathrm{tot}} + P_{\mathrm{perf}}$. For any $y \in \mathrm{int}(P_{\mathrm{perf}})$, we have $v_i(y) > 0$ for all $1 \le i \le k$; choosing $n \ge 0$ with $v_i(y) \ge \frac{1}{p^n} v_i(x_{\mathrm{tot}})$ for all $i$ and clearing denominators, saturation of $P$ implies $y - \frac{1}{p^n} x_{\mathrm{tot}} \in P_{\mathrm{perf}}$. Thus, $\bigcup_{n \ge 0} (\frac{1}{p^n} x_{\mathrm{tot}} + P_{\mathrm{perf}}) = \mathrm{int}(P_{\mathrm{perf}})$. Applying $\widetilde{\mathbb{1}}[-] \colon \mathcal{S}_* \to \mathcal{C}$ to the resulting filtered colimit in $\mathrm{Mod}_{(P_{\mathrm{perf}})_+}(\mathcal{S}_*)$ gives
\begin{align*}
  \mathfrak{m}_p \otimes_{\mathbb{1}[\mathbb{N}[1/p]]} \mathbb{1}[P_{\mathrm{perf}}]
  &\;\simeq\; \varinjlim_{n \ge 0} \mathbb{1}\!\left[\tfrac{1}{p^n} x_{\mathrm{tot}} + P_{\mathrm{perf}}\right]
  \;\xrightarrow{\;\sim\;}\; \mathbb{1}\!\left[\mathrm{int}(P_{\mathrm{perf}})\right] \\
  &\;\simeq\; \mathrm{fib}\!\left(\mathbb{1}[P_{\mathrm{perf}}] \longrightarrow \mathbb{1}[\partial P_{\mathrm{perf}}]\right)
  = \mathfrak{m}_{\partial, P, p}.
\end{align*}
Since the forgetful functor $\mathrm{CAlg}(\mathrm{Fun}(\Delta^1, \mathcal{C})^\square) \to \mathrm{Fun}(\Delta^1, \mathcal{C})$ is conservative, this is an equivalence of commutative Smith ideals, and smashing idempotence follows by base change from $\mathfrak{m}_p \otimes_{\mathbb{1}[\mathbb{N}[1/p]]} \mathfrak{m}_p \xrightarrow{\sim} \mathfrak{m}_p$, which is proved as in Proposition~\ref{prop:global-boundary-ideal}\textup{(2)}.

For~\textup{(2)}, functoriality of $L_{\mathrm{perf}}$ and its unit $\eta$ from Theorem~\ref{thm:desc-rigidity}\textup{(2)}, naturality of the reduction of $\tau_A$ modulo $\mathbb{k}$, functoriality of $(-)_{\mathrm{perf}}$ and of $(-)^\flat$, naturality of the Teichm\"uller unit $M_R \to \Omega^\infty_{\mathcal{C}}(W_{\mathbb{k}}(R))$, and naturality of the equivalence $\xi_{\mathbb{k}} \colon W_{\mathbb{k}}((-)\otimes_{\mathbb{1}} \mathbb{k}) \to \mathrm{id}_{\mathcal{B}_{\mathrm{perf}}}$ from Definition~\ref{def:prismatic-base}\textup{(3)} define a functor $\mathrm{LogPrism}^{\mathrm{desc}}(\mathcal{C}, \mathbb{k}) \to \mathrm{Fun}(\Delta^1, \mathcal{N})$ compatible with $(L_{\mathrm{perf}}, (-)_{\mathrm{perf}})$. By the comma pullback in Definition~\ref{def:log-prism-desc}\textup{(2)}, this gives the functor $L_{\mathrm{perf}}^{\log}$, carrying each morphism $(f, \theta)$ to a commutative square in $\mathrm{Fun}(B\mathbb{Z}, \mathrm{CAlg}(\mathcal{C}))$:
\[
\begin{array}{ccc}
  \mathbb{1}[P_{\mathrm{perf}}] & \xrightarrow{\;m_{A,\mathrm{perf}}^{\mathrm{Teich}}\;} & A_{\mathrm{perf}} \\
  \downarrow{\scriptstyle \mathbb{1}[\theta_{\mathrm{perf}}]} & & \downarrow{\scriptstyle f_{\mathrm{perf}}} \\
  \mathbb{1}[Q_{\mathrm{perf}}] & \xrightarrow{\;m_{B,\mathrm{perf}}^{\mathrm{Teich}}\;} & B_{\mathrm{perf}}.
\end{array}
\]

For~\textup{(3)}, fix $x_{\mathrm{tot}} \in \mathrm{int}(P)$, and let $w_1, \dots, w_r \in \sigma_Q \setminus \{0\}$ be the extremal ray generators of $\sigma_Q$. Since $\theta$ is interior, $\theta^*(w_j) = w_j \circ \theta \in \sigma_P \setminus \{0\}$ for each $1 \le j \le r$. Writing $\theta^*(w_j)$ as a nonzero nonnegative linear combination of $v_1, \dots, v_k$ gives $w_j(\theta(x_{\mathrm{tot}})) = \theta^*(w_j)(x_{\mathrm{tot}}) > 0$ for all $j$, so $y_{\mathrm{tot}} = \theta(x_{\mathrm{tot}}) \in \mathrm{int}(Q)$. Applying part~\textup{(1)} to $(P, x_{\mathrm{tot}})$ and $(Q, y_{\mathrm{tot}})$ gives equivalences of commutative Smith ideals
\[
  \mathfrak{m}_{\partial, P, p} \otimes_{\mathbb{1}[P_{\mathrm{perf}}]} \mathbb{1}[Q_{\mathrm{perf}}]
  \;\longleftarrow\; \mathfrak{m}_p \otimes_{\mathbb{1}[\mathbb{N}[1/p]]} \mathbb{1}[Q_{\mathrm{perf}}]
  \;\longrightarrow\; \mathfrak{m}_{\partial, Q, p}.
\]
Base changing along the commutative square from part~\textup{(2)} gives $\mathfrak{m}_{\partial, A_{\mathrm{perf}}} \otimes_{A_{\mathrm{perf}}} B_{\mathrm{perf}} \xrightarrow{\sim} \mathfrak{m}_{\partial, B_{\mathrm{perf}}}$.
\end{proof}

\begin{remark}
\label{rem:log-perf-not-adjoint}
Unlike the perfection functor $L_{\mathrm{perf}}$ of Theorem~\ref{thm:desc-rigidity}\textup{(2)}, the logarithmic perfection functor $L_{\mathrm{perf}}^{\log}$ of Theorem~\ref{thm:boundary-rigidity}\textup{(2)} does not form a left adjoint to a forgetful inclusion: $P_{\mathrm{perf}}$ does not belong to $\mathrm{Mon}^{\mathrm{fs},\mathrm{sharp}}$ when $P \neq \{0\}$, and even if chart monoids in Definition~\ref{def:log-prism-desc}\textup{(1)} are enlarged to include $\mathrm{Mon}^{\mathrm{fs},\mathrm{sharp}}_{p\text{-}\mathrm{perf}}$, the Teichm\"uller chart $m_{A,\mathrm{perf}}^{\mathrm{Teich}}$ discards the unit factor $e_A \colon P \to U_{\mathbb{k}}(A)$ and therefore need not receive a chart morphism from $m_A$ over $\eta_A \colon A \to A_{\mathrm{perf}}$. Concretely, over $(\mathcal{C}, \mathbb{k}) = (\mathcal{D}(\mathbb{Z}), \mathbb{F}_p)$, take the perfect prism $(A, \phi_A, j, u_A, \sigma_A) = (\mathrm{H}\mathbb{Z}_p, \mathrm{id}, p \cdot \mathrm{id}, \mathrm{id}, 0)$, $P = \mathbb{N}$, $m_A(1) = 1 + p \in \mathbb{Z}_p$, and $e_A(1) = (1 + p)^{1 - p} \in 1 + p\mathbb{Z}_p$; this defines an object of $\mathrm{LogPrism}^{\mathrm{desc}}(\mathcal{D}(\mathbb{Z}), \mathbb{F}_p)$ with $A_{\mathrm{perf}} \simeq \mathrm{H}\mathbb{Z}_p$ whose logarithmic perfection has constant unit Teichm\"uller chart $m_{A,\mathrm{perf}}^{\mathrm{Teich}}(1) = 1 \neq 1 + p$, admitting no chart morphism from $m_A$ over $\mathrm{id}_{\mathrm{H}\mathbb{Z}_p}$.
\end{remark}
\section{Local prisms over \texorpdfstring{$\mathrm{Sp}$}{Sp} and \texorpdfstring{$\mathcal{D}(\mathbb{Z})$}{D(Z)}: \texorpdfstring{$\mathbb{E}_2$}{E2}-quotients and tilting equivalences}
\label{sec:tilting}

\subsection{Concrete prismatic bases and forgetful rigidity}
\label{subsec:concrete-bases}

Over $(\mathcal{D}(\mathbb{F}_p), \mathbb{F}_p)$, taking $\mathcal{R}_{\mathrm{perf}}$ to consist of all $\mathbb{F}_p$-perfect objects compatible with $\psi_p$ satisfies Definition~\ref{def:prismatic-base}\textup{(3)} since $\overline{\mathrm{aug}}_R \colon W_{\mathbb{F}_p}(R) \to R$ is an equivalence. Writing $\mathrm{Perf}_{\mathbb{F}_p}$ for the category of discrete perfect $\mathbb{F}_p$-algebras, for any $R_0 \in \mathrm{Perf}_{\mathbb{F}_p}$ the Amitsur totalization of Definition~\ref{def:internal-CD-witt} recovers spherical Witt vectors $W_{\mathrm{H}\mathbb{F}_p}(\mathrm{H}R_0) \simeq \mathbb{S}W(R_0)$ over $\mathrm{Sp}$ \cite[Ex.~5.2.7]{Lur18}, \cite[Thm.~1]{NY24} and agrees over $\mathcal{D}(\mathbb{Z})$ with the $K_{R_0}$-adic completion $W_{\mathbb{F}_p}(\mathrm{H}R_0) \simeq \mathrm{H}(\mathbb{Z}[R_0]^\wedge_{K_{R_0}}) \simeq \mathrm{H}W(R_0)$ along $K_{R_0} = \ker(\mathbb{Z}[R_0] \to R_0)$ \cite[Thm.~1]{CD14}. Throughout the remainder of this section, we work primarily over $\mathrm{Sp}$ with monoidal unit $\mathbb{S}$ and $\mathbb{k} = \mathrm{H}\mathbb{F}_p$, and state the corresponding results over $\mathcal{D}(\mathbb{Z})$ with monoidal unit $\mathbb{Z}$ and $\mathbb{k} = \mathbb{F}_p$ alongside them. Let $\mathcal{F}_p \subset \mathrm{Mod}_{\mathbb{S}_p}(\mathrm{Sp})_{\ge 0}$ denote the full subcategory spanned by connective, $p$-complete, $\mathbb{S}_p$-flat spectra $M$ such that $\pi_0(M)$ is $p$-torsion-free.

\begin{lemma}
\label{lem:connective-nakayama}
Fix a prime $p$, and work in $\mathrm{Sp}$ with $\mathbb{k} = \mathrm{H}\mathbb{F}_p$.
\begin{enumerate}
  \item[\textup{(1)}] If $X \in \mathrm{Sp}_{\ge 0}$ satisfies $(X/p) \otimes_{\mathbb{S}} \mathrm{H}\mathbb{F}_p \simeq 0$, then $X/p \simeq 0$ and $X^\wedge_p \simeq 0$. For any $A \in \mathrm{CAlg}(\mathrm{Sp}_{\ge 0})$ and any $d \in \pi_0(A)$, a morphism $f \colon M \to N$ between $(p, d)$-complete objects in $\mathrm{Mod}_A(\mathrm{Sp})_{\ge 0}$ is an equivalence whenever $(f/d) \otimes_{\mathbb{S}} \mathrm{H}\mathbb{F}_p$ is an equivalence; taking $d = 0$ covers $p$-complete objects in $\mathrm{Sp}_{\ge 0}$.
  \item[\textup{(2)}] For any $\widetilde{Q} \in \mathrm{Sp}_{\ge 0}$ such that $\mathrm{H}\pi_0(\widetilde{Q})$ is $p$-complete in $\mathrm{Sp}$, we have $\widetilde{Q}^\wedge_p \in \mathrm{Sp}_{\ge 0}$ and the completion morphism induces an isomorphism $\pi_0(\widetilde{Q}) \to \pi_0(\widetilde{Q}^\wedge_p)$.
  \item[\textup{(3)}] Each $M \in \mathcal{F}_p$ satisfies $\pi_k(M) \cong \pi_k(\mathbb{S}_p) \otimes_{\mathbb{Z}_p} \pi_0(M)$ for all $k \ge 0$ and $M \otimes_{\mathbb{S}} \mathrm{H}\mathbb{F}_p \simeq \mathrm{H}(\pi_0(M)/p)$. In addition:
  \begin{enumerate}
    \item[\textup{(a)}] for any $\mathbb{S}_p$-flat object $Y \in \mathrm{Mod}_{\mathbb{S}_p}(\mathrm{Sp})_{\ge 0}$ with $p$-torsion-free $\pi_0(Y)$, we have $Y^\wedge_p \in \mathcal{F}_p$ with $\pi_0(Y^\wedge_p) \cong \pi_0(Y)^\wedge_p$;
    \item[\textup{(b)}] the subcategory $\mathcal{F}_p$ is closed under arbitrary products $\prod_{i \in I} M_i$ and under sequential inverse limits $\varprojlim_{b \ge 1} M_b$ whose transition maps $\pi_0(M_{b+1}) \to \pi_0(M_b)$ are surjective, with $\pi_0$ commuting with both limits.
  \end{enumerate}
\end{enumerate}
The same statements hold in $\mathcal{D}(\mathbb{Z})$ with $\mathbb{Z}$, $\mathbb{Z}_p$, and $\mathbb{F}_p$ in place of $\mathbb{S}$, $\mathbb{S}_p$, and $\mathrm{H}\mathbb{F}_p$.
\end{lemma}

\begin{proof}
For~\textup{(1)}, set $W = X/p \in \mathrm{Sp}_{\ge 0}$, so $p^2 \cdot \mathrm{id}_W \simeq 0$ by Lemma~\ref{lem:square-zero-endomorphism} and $W \otimes_{\mathbb{S}} \mathrm{H}\mathbb{F}_p \simeq 0$. If $W \not\simeq 0$ and $q \ge 0$ is minimal with $\pi_q(W) \neq 0$, then $\mathrm{cofib}(\mathbb{S} \to \mathrm{H}\mathbb{Z}) \in \mathrm{Sp}_{\ge 2}$ gives $\pi_q(W) \xrightarrow{\sim} \pi_q(W \otimes_{\mathbb{S}} \mathrm{H}\mathbb{Z})$, whence $\pi_q(W)/p \hookrightarrow \pi_q(W \otimes_{\mathbb{S}} \mathrm{H}\mathbb{F}_p) = 0$ and $\pi_q(W) = p^2 \pi_q(W) = 0$, a contradiction. Thus, $X/p \simeq 0$; induction on $m$ via $X/p \to X/p^{m+1} \to X/p^m$ gives $X/p^m \simeq 0$ for all $m \ge 1$, so $X^\wedge_p \simeq 0$. For $f \colon M \to N$, the object $C = \mathrm{cofib}(f) \in \mathrm{Mod}_A(\mathrm{Sp})_{\ge 0}$ is $(p, d)$-complete and $C/d \in \mathrm{Sp}_{\ge 0}$ satisfies $((C/d)/p) \otimes_{\mathbb{S}} \mathrm{H}\mathbb{F}_p \simeq 0$, so $C/(p, d) \simeq 0$; induction on $m, n \ge 1$ gives $C/(p^m, d^n) \simeq 0$ and, hence, $C \simeq 0$.

For~\textup{(2)}, in the fiber sequence $\widetilde{Q} \to \mathrm{H}\pi_0(\widetilde{Q}) \to Y$, we have $Y \in \mathrm{Sp}_{\ge 2}$, so $\pi_i(Y/p^m) = 0$ for $i \le 1$ and $\pi_2(Y/p^{m+1}) \to \pi_2(Y/p^m)$ is surjective for all $m \ge 1$. Milnor's exact sequence implies $Y^\wedge_p \in \mathrm{Sp}_{\ge 2}$, and applying $(-)^\wedge_p$ gives $\widetilde{Q}^\wedge_p \in \mathrm{Sp}_{\ge 0}$ with $\pi_0(\widetilde{Q}) \xrightarrow{\sim} \pi_0((\mathrm{H}\pi_0(\widetilde{Q}))^\wedge_p) \xleftarrow{\sim} \pi_0(\widetilde{Q}^\wedge_p)$.

For~\textup{(3)}, flat modules over $\mathbb{S}_p$ satisfy $\pi_k(M) \cong \pi_k(\mathbb{S}_p) \otimes_{\mathbb{Z}_p} \pi_0(M)$ for all $k \ge 0$ \cite[Thm.~7.2.2.15]{HA}; since $p \cdot \mathrm{id}_{\mathrm{H}\mathbb{F}_p} \simeq 0$ annihilates the $p$-invertible spectrum $\mathrm{cofib}(\mathbb{S} \to \mathbb{S}_p)$, we have $\mathbb{S}_p \otimes_{\mathbb{S}} \mathrm{H}\mathbb{F}_p \xrightarrow{\sim} \mathrm{H}\mathbb{F}_p$, so applying $-\otimes_{\mathbb{S}_p} \mathrm{H}\mathbb{F}_p$ to the bar resolution $M \simeq |M \otimes_{\mathbb{S}} \mathbb{S}_p^{\otimes_{\mathbb{S}}(\bullet + 1)}|$ gives $M \otimes_{\mathbb{S}} \mathrm{H}\mathbb{F}_p \simeq M \otimes_{\mathbb{S}_p} \mathrm{H}\mathbb{F}_p \simeq \mathrm{H}(\pi_0(M)/p)$. For~\textup{(a)}, $\pi_0(Y)[p^s] = 0$ for all $s \ge 1$, while for $k > 0$ the finite abelian $p$-group $\pi_k(\mathbb{S}_p)$ is annihilated by some $p^{e_k}$, so $\{\pi_k(Y)[p^s]\}_{s \ge 1}$ with transition maps $\cdot p$ is pro-zero. Milnor's exact sequence gives $Y^\wedge_p \in \mathrm{Sp}_{\ge 0}$ with $p$-torsion-free $\pi_0(Y^\wedge_p) \cong \pi_0(Y)^\wedge_p$ and $\pi_k(Y^\wedge_p) \cong \pi_k(\mathbb{S}_p) \otimes_{\mathbb{Z}_p} (\pi_0(Y)/p^{e_k}) \cong \pi_k(\mathbb{S}_p) \otimes_{\mathbb{Z}_p} \pi_0(Y^\wedge_p)$ for $k > 0$, whence $Y^\wedge_p \in \mathcal{F}_p$ by \cite[Thm.~7.2.2.15]{HA}. For~\textup{(b)}, since $\pi_k(\mathbb{S}_p)$ is finitely presented over $\mathbb{Z}_p$, $\pi_k(\mathbb{S}_p) \otimes_{\mathbb{Z}_p} -$ commutes with arbitrary products, giving closure under products. Given $\{M_b\}_{b \ge 1}$ in $\mathcal{F}_p$ with surjective transition maps on $D_b = \pi_0(M_b)$, right exactness of $\pi_k(\mathbb{S}_p) \otimes_{\mathbb{Z}_p} -$ gives surjectivity on $\pi_k(M_b)$ and, hence, $\varprojlim^1_b \pi_k(M_b) = 0$ for all $k \ge 0$, so $M = \varprojlim_b M_b \in \mathrm{Sp}_{\ge 0}$ has $p$-torsion-free $\pi_0(M) \cong \varprojlim_b D_b$. Since $\varprojlim^1_b D_b = 0$ and each $D_b$ is $p$-torsion-free, passing to $\varprojlim_b$ on $0 \to D_b \xrightarrow{p^e} D_b \to D_b/p^e D_b \to 0$ gives $\pi_0(M)/p^e \xrightarrow{\sim} \varprojlim_b (D_b/p^e D_b)$ for all $e \ge 1$; decomposing the finite abelian $p$-group $\pi_k(\mathbb{S}_p)$ into cyclic summands gives $\pi_k(\mathbb{S}_p) \otimes_{\mathbb{Z}_p} \pi_0(M) \xrightarrow{\sim} \varprojlim_b \pi_k(M_b) \cong \pi_k(M)$ for all $k > 0$, so $M \in \mathcal{F}_p$.

In $\mathcal{D}(\mathbb{Z})$, the monoidal unit is discrete and $\pi_k(\mathbb{Z}_p) = 0$ for all $k > 0$, so the same arguments hold verbatim.
\end{proof}

Over $(\mathrm{Sp}, \mathrm{H}\mathbb{F}_p)$, let $\mathcal{R}_{\mathrm{perf}} \subset \mathrm{Fun}(B\mathbb{Z}, \mathrm{CAlg}_{\mathrm{H}\mathbb{F}_p}(\mathrm{Sp}))$ denote the full subcategory spanned by connective $\mathrm{H}\mathbb{F}_p$-perfect objects compatible with $\psi_p$, let $\mathcal{E} \subset \mathrm{CAlg}(\mathrm{Sp})$ denote the full subcategory spanned by algebras equivalent to $W_{\mathrm{H}\mathbb{F}_p}(\mathrm{H}R_0)$ for $R_0 \in \mathrm{Perf}_{\mathbb{F}_p}$, and write $T \colon \mathcal{E} \to \mathrm{Perf}_{\mathbb{F}_p}$, $B' \mapsto \pi_0(B' \otimes_{\mathbb{S}} \mathrm{H}\mathbb{F}_p)$, for the reduction functor.

\begin{proposition}
\label{prop:concrete-prismatic-bases}
Fix a prime $p$.
\begin{enumerate}
  \item[\textup{(1)}] Each object $(R, \phi_R) \in \mathcal{R}_{\mathrm{perf}}$ is discrete of the form $(\mathrm{H}R_0, \mathrm{H}\varphi_{R_0})$ for some $R_0 \in \mathrm{Perf}_{\mathbb{F}_p}$ with $\varphi_{R_0}(x) = x^p$, and $\pi_0$ induces an equivalence $\mathcal{R}_{\mathrm{perf}} \to \mathrm{Perf}_{\mathbb{F}_p}$.
  \item[\textup{(2)}] The triple $(\mathrm{Sp}, \mathrm{H}\mathbb{F}_p, \mathcal{R}_{\mathrm{perf}})$ is a prismatic base, each $B_1 \in \mathcal{E}$ satisfies $(L_{B_1/\mathbb{S}}^{\mathbb{E}_\infty})^\wedge_p \simeq 0$, and forgetting the $B\mathbb{Z}$-action and applying $T$ induce equivalences of $\infty$-categories $\mathcal{B}_{\mathrm{perf}} \to \mathcal{E} \to \mathrm{Perf}_{\mathbb{F}_p}$.
\end{enumerate}
The same statements hold for $(\mathcal{D}(\mathbb{Z}), \mathbb{F}_p)$ with $W_{\mathbb{F}_p}(\mathrm{H}R_0) \simeq \mathrm{H}W(R_0)$, defining a prismatic base $(\mathcal{D}(\mathbb{Z}), \mathbb{F}_p, \mathcal{R}_{\mathrm{perf}}^{\mathbb{Z}})$.
\end{proposition}

\begin{proof}
For~\textup{(1)}, let $(R, \phi_R) \in \mathcal{R}_{\mathrm{perf}}$. For each $i \ge 1$, the homotopy group $\pi_i(R)$ is an $\mathbb{F}_p$-vector space isomorphic via translation by $1$ to $\pi_i(\mathrm{GL}_1(R), 1)$, on which $\psi_p$ acts by multiplication by $p$ and therefore vanishes; since $\psi_p \simeq \Omega^\infty_{\mathrm{Sp}}(\phi_R)$ is an equivalence, $\pi_i(R) = 0$ for all $i \ge 1$. Thus, $R \simeq \mathrm{H}R_0$ is discrete, and $\psi_p \simeq \Omega^\infty_{\mathrm{Sp}}(\phi_R)$ on $\pi_0$ shows that $R_0 \in \mathrm{Perf}_{\mathbb{F}_p}$ with $\phi_R = \mathrm{H}\varphi_{R_0}$. Conversely, for any $R_0 \in \mathrm{Perf}_{\mathbb{F}_p}$, we have $W_{\mathrm{H}\mathbb{F}_p}(\mathrm{H}R_0) \simeq \mathbb{S}W(R_0)$ \cite[Ex.~5.2.7]{Lur18}, \cite[Thm.~1]{NY24} satisfying $W_{\mathrm{H}\mathbb{F}_p}(\mathrm{H}R_0) \otimes_{\mathbb{S}} \mathrm{H}\mathbb{F}_p \simeq \mathrm{H}R_0$. Since $\mathrm{Perf}_{\mathbb{F}_p}$ is an ordinary category in which any ring homomorphism commutes with $\varphi$, applying $\pi_0$ and forgetting $\phi_R$ defines an equivalence $\mathcal{R}_{\mathrm{perf}} \to \mathrm{Perf}_{\mathbb{F}_p}$.

For~\textup{(2)}, since $W_{\mathrm{H}\mathbb{F}_p}(\mathrm{H}R_0) \otimes_{\mathbb{S}} \mathrm{H}\mathbb{F}_p \simeq \mathrm{H}R_0$, the functor $T \colon \mathcal{E} \to \mathrm{Perf}_{\mathbb{F}_p}$ is essentially surjective. Let $B_1, B_2 \in \mathcal{E}$ with $\mathrm{H}R_i = B_i \otimes_{\mathbb{S}} \mathrm{H}\mathbb{F}_p$ for $i = 1, 2$. Since $\mathrm{H}R_1$ is the pushout of $\mathbb{S} \to \mathrm{H}\mathbb{F}_p$ along $\mathbb{S} \to B_1$ in $\mathrm{CAlg}(\mathrm{Sp})$, base change of $\mathbb{E}_\infty$-cotangent complexes \cite[Prop.~7.3.3.7]{HA} and perfectness of $R_1$ \cite[Lem.~5.2.8]{Lur18} give $L_{B_1/\mathbb{S}}^{\mathbb{E}_\infty} \otimes_{\mathbb{S}} \mathrm{H}\mathbb{F}_p \simeq L_{\mathrm{H}R_1 / \mathrm{H}\mathbb{F}_p}^{\mathbb{E}_\infty} \simeq 0$ under $\mathrm{Mod}_{\mathrm{H}\mathbb{F}_p}(\mathrm{Sp}) \simeq \mathcal{D}(\mathbb{F}_p)$. Since $B_1$ and $\mathbb{S}$ are connective, $L_{B_1/\mathbb{S}}^{\mathbb{E}_\infty} \in \mathrm{Sp}_{\ge 0}$ \cite[Cor.~7.4.3.2]{HA}, so Lemma~\ref{lem:connective-nakayama}\textup{(1)} gives $(L_{B_1/\mathbb{S}}^{\mathbb{E}_\infty})^\wedge_p \simeq 0$.

On the other hand, $B_2 \xrightarrow{\sim} \varprojlim_m \tau_{\le m} B_2$ is Postnikov complete. For each $m \ge 1$, flatness of $B_2 \simeq \mathbb{S}W(R_2)$ over $\mathbb{S}_p$ \cite[Thm.~5.2.5, Ex.~5.2.7]{Lur18} gives $\pi_m(B_2) \cong \pi_m(\mathbb{S}_p) \otimes_{\mathbb{Z}_p} W(R_2)$, which is annihilated by a finite power of $p$ since $\pi_m(\mathbb{S}_p)$ is finite. Thus, $\mathrm{H}\pi_m(B_2)$ is $p$-complete in $\mathrm{Sp}$, so $\mathrm{Map}_{B_1}(L_{B_1/\mathbb{S}}^{\mathbb{E}_\infty}, \Sigma^r \mathrm{H}\pi_m(B_2)) \simeq *$ for all $m \ge 1$ and $r \in \mathbb{Z}$. Passing to the inverse limit over $m$ gives
\begin{align*}
  \mathrm{Map}_{\mathrm{CAlg}(\mathrm{Sp})}(B_1, B_2)
  &\;\xrightarrow{\;\sim\;}\; \mathrm{Map}_{\mathrm{CAlg}(\mathrm{Sp}_{[0,0]})}(\tau_{\le 0} B_1, \tau_{\le 0} B_2) \\
  &\;\cong\; \mathrm{Hom}_{\mathrm{CRing}}(W(R_1), W(R_2))
  \;\xrightarrow{\;\sim\;}\; \mathrm{Hom}_{\mathrm{CRing}}(R_1, R_2),
\end{align*}
so $T \colon \mathcal{E} \to \mathrm{Perf}_{\mathbb{F}_p}$ is an equivalence. Passing to $B\mathbb{Z}$-objects gives an equivalence $\mathrm{Fun}(B\mathbb{Z}, \mathcal{E}) \to \mathrm{Fun}(B\mathbb{Z}, \mathrm{Perf}_{\mathbb{F}_p})$, whose composite with $W_{\mathrm{H}\mathbb{F}_p}|_{\mathcal{R}_{\mathrm{perf}}}$ is the composite $\mathcal{R}_{\mathrm{perf}} \xrightarrow{\sim} \mathrm{Perf}_{\mathbb{F}_p} \to \mathrm{Fun}(B\mathbb{Z}, \mathrm{Perf}_{\mathbb{F}_p})$, $R_0 \mapsto (R_0, \varphi_{R_0})$, which is fully faithful. Hence, $W_{\mathrm{H}\mathbb{F}_p}|_{\mathcal{R}_{\mathrm{perf}}}$ is fully faithful and forgetting the $B\mathbb{Z}$-action gives an equivalence $\mathcal{B}_{\mathrm{perf}} \to \mathcal{E}$.

Over $(\mathcal{D}(\mathbb{Z}), \mathbb{F}_p)$, for any $R_0 \in \mathrm{Perf}_{\mathbb{F}_p}$, both $\mathbb{F}_p[R_0]$ and $R_0$ are discrete perfect $\mathbb{F}_p$-algebras, so $L_{\mathbb{F}_p[R_0]/\mathbb{F}_p}^{\mathbb{E}_\infty} \simeq 0$ and $L_{R_0/\mathbb{F}_p}^{\mathbb{E}_\infty} \simeq 0$ in $\mathcal{D}(\mathbb{F}_p)$ \cite[Lem.~5.2.8]{Lur18}; pushout base change, transitivity, and the Hurewicz theorem \cite[Prop.~7.3.3.6, Prop.~7.3.3.7, Cor.~7.4.3.2]{HA} give $\mathrm{H}R_0^{\otimes_{\mathbb{F}_p[R_0]}(n+1)} \xrightarrow{\sim} \mathrm{H}R_0$ in $\mathcal{D}(\mathbb{F}_p)$ for all $n \ge 0$. Factoring $\mathbb{Z}[R_0] \to \mathrm{H}R_0$ through $\mathrm{H}W(R_0) \cong \mathrm{H}(\mathbb{Z}[R_0]^\wedge_{K_{R_0}})$ \cite[Thm.~1]{CD14}, where $\mathrm{H}W(R_0)/p \simeq \mathrm{H}R_0$, induces termwise equivalences $\mathrm{H}R_0^{\otimes_{\mathbb{Z}[R_0]}(n+1)} \to \mathrm{H}R_0^{\otimes_{\mathrm{H}W(R_0)}(n+1)} \simeq \mathbb{F}_p^{\otimes_{\mathbb{Z}}(n+1)} \otimes_{\mathbb{F}_p} \mathrm{H}R_0$ for all $n \ge 0$, so passing to totalizations gives $W_{\mathbb{F}_p}(\mathrm{H}R_0) \simeq \mathrm{H}W(R_0)^\wedge_p \simeq \mathrm{H}W(R_0)$. Since $\pi_m(\mathrm{H}W(R_2)) = 0$ for all $m \ge 1$, the cotangent vanishing and equivalence proofs apply identically in $\mathcal{D}(\mathbb{Z})$.
\end{proof}

Over $(\mathrm{Sp}, \mathrm{H}\mathbb{F}_p)$, for any $R_0 \in \mathrm{Perf}_{\mathbb{F}_p}$ with $A = \mathbb{S}W(R_0)$, any distinguished element $\xi \in W(R_0)$ satisfies $\phi(\xi) - p\delta(\xi) = \xi^p$ with $p \ge 2$, so $\pi_A \circ \xi^p \simeq (\pi_A \circ \xi) \circ \xi^{p-1} \simeq 0$, giving Definition~\ref{def:perf-prism-str}\textup{(3)}; by Lemma~\ref{lem:square-zero-endomorphism}, $\xi^{3p} = (\phi(\xi) - p\delta(\xi))^3 \simeq 0$ on $A/(p, \phi(\xi))$ and $\phi(\xi)^3 = (\xi^p + p\delta(\xi))^3 \simeq 0$ on $A/(p, \xi)$, so the thick tensor ideal equality in Definition~\ref{def:perf-prism-str}\textup{(2)} holds automatically in both $(\mathcal{D}(\mathbb{Z}), \mathbb{F}_p)$ and $(\mathrm{Sp}, \mathrm{H}\mathbb{F}_p)$.

A \emph{forgetful morphism} $(f_{\mathrm{alg}}, \alpha) \colon (A, \phi_A, j \colon J \to A, u_A, \sigma_A) \to (B, \phi_B, \ell \colon K \to B, u_B, \sigma_B)$ consists of a morphism $f_{\mathrm{alg}} \colon (A, \phi_A) \to (B, \phi_B)$ in $\mathrm{Fun}(B\mathbb{Z}, \mathrm{CAlg}(\mathcal{C}))$ and a morphism $\alpha \colon J \otimes_A B \to K$ in $\mathrm{Mod}_B(\mathcal{C})$ with a homotopy $\ell \circ \alpha \simeq j \otimes_A \mathrm{id}_B$, omitting the compatibility with $(u_A, u_B)$.

\begin{proposition}
\label{prop:forgetful-rigidity}
Let $(\mathcal{C}, \mathbb{k})$ be a prismatic base.
\begin{enumerate}
  \item[\textup{(1)}] Suppose $\mathcal{C}$ admits a left-separated compatible $t$-structure whose coconnective part $\mathcal{C}_{\le 0}$ is closed under filtered colimits, and let $(f_{\mathrm{alg}}, \alpha) \colon (A, \phi_A, j \colon J \to A, u_A, \sigma_A) \to (B, \phi_B, \ell \colon K \to B, u_B, \sigma_B)$ be a forgetful morphism of perfect prism objects such that $A, B \in \mathrm{CAlg}(\mathcal{C}_{\ge 0})$ and $J, J^{-1}, K, K^{-1}$ are connective. Then $\alpha \colon J \otimes_A B \to K$ is an equivalence in $\mathrm{Mod}_B(\mathcal{C})$ whenever either of the following holds:
  \begin{enumerate}
    \item[\textup{(a)}] Multiplication by $p$ on $\pi_0(B/K)$ is a monomorphism in $\mathcal{C}_{[0,0]}$.
    \item[\textup{(b)}] The category $\mathcal{C}$ is either $\mathcal{D}(\mathbb{Z})$ or $\mathrm{Sp}$, the rings $A_0 = \pi_0(A)$ and $B_0 = \pi_0(B)$ are $p$-torsion-free, $\pi_0(\phi_A)(x) \equiv x^p \pmod p$ on $A_0$, and $\pi_0(\phi_B)(y) \equiv y^p \pmod p$ on $B_0$.
  \end{enumerate}
  In case~\textup{(b)}, under the induced $\delta$-ring structure $\delta_B$ on $B_0$, the image $e = \pi_0(\ell)_{\mathfrak{p}}(\tilde{e}) \in (B_0)_{\mathfrak{p}}$ of any local generator $\tilde{e}$ of $\pi_0(K)_{\mathfrak{p}}$ at a prime ideal $\mathfrak{p} \subset B_0$ containing $p$ and $\mathrm{im}(\pi_0(\ell))$ satisfies $\delta_B(e) \in (B_0)_{\mathfrak{p}}^\times$, and $\delta_B(e) \in B_0^\times$ for $e = \pi_0(\ell)(\tilde{e})$ whenever $\pi_0(K) = B_0 \cdot \tilde{e}$ is free.
  \item[\textup{(2)}] Over $(\mathcal{C}, \mathbb{k}) = (\mathcal{D}(\mathbb{F}_p), \mathbb{F}_p)$, for $R = (\mathbb{F}_p[t^{1/p^\infty}])^\wedge_t$ with Frobenius $\varphi_R(x) = x^p$, the tuples $(R, \varphi_R, t^2 \colon R \to R, \mathrm{id}_R, 0)$ and $(R, \varphi_R, t \colon R \to R, \mathrm{id}_R, 0)$ both belong to $\mathrm{PerfPrism}^{\mathrm{str}}(\mathcal{C}, \mathbb{k})$, and $(\mathrm{id}_R, \cdot t)$ is a forgetful morphism whose ideal map $\alpha = (\cdot t)$ is not an equivalence.
\end{enumerate}
\end{proposition}

\begin{proof}
For~\textup{(1)}, since $K$ and $K^{-1}$ are connective, for any $M \in \mathrm{Mod}_B(\mathcal{C})_{\le 0}$ and $Y \in \mathrm{Mod}_B(\mathcal{C})_{\ge 1}$ we have $K^{-1} \otimes_B Y \in \mathrm{Mod}_B(\mathcal{C})_{\ge 1}$, so $\mathrm{Map}_B(Y, K \otimes_B M) \simeq \mathrm{Map}_B(K^{-1} \otimes_B Y, M) \simeq *$. Thus, $K \otimes_B -$ is $t$-exact, so $\pi_0(K)$ is an invertible object of $\mathrm{Mod}_{\pi_0(B)}(\mathcal{C}_{[0,0]})$ and $\pi_n(K \otimes_B M) \cong \pi_0(K) \otimes_{\pi_0(B)} \pi_n(M)$ for all $n \in \mathbb{Z}$. The same holds for $J \otimes_A B$ and for the equivalence $\phi_B^*$.

In case~\textup{(a)}, functoriality of cofibers applied to $\ell \circ \alpha \simeq j \otimes_A \mathrm{id}_B$ produces $\bar{f} \colon A/J \otimes_A B \to B/K$ with $\bar{f} \circ (\pi_A \otimes_A \mathrm{id}_B) \simeq \pi_B$. Applying $\pi_B \circ (-)$ to $\phi_B^*(\ell) \circ \phi_B^*(\alpha) \simeq \phi_B^*(j \otimes_A \mathrm{id}_B)$ and invoking $\sigma_A, \sigma_B$ gives
\[
  \pi_B \circ p \circ u_B \circ \phi_B^*(\alpha) \;\simeq\; \pi_B \circ p \circ (u_A \otimes_A \mathrm{id}_B).
\]
Set $\beta = u_B \circ \phi_B^*(\alpha) \circ (u_A \otimes_A \mathrm{id}_B)^{-1} \colon B \to B$ and $\epsilon_0 = \mathrm{id}_{\pi_0(B)} - \pi_0(\beta) \in \mathrm{End}_{\mathrm{Mod}_{\pi_0(B)}(\mathcal{C}_{[0,0]})}(\pi_0(B))$. Passing to $\pi_0$ gives $p \cdot (\pi_0(\pi_B) \circ \epsilon_0) = 0$; since $p$ is a monomorphism on $\pi_0(B/K)$, we obtain $\pi_0(\pi_B) \circ \epsilon_0 = 0$. Hence, $\epsilon_0$ factors through $I_0 = \mathrm{im}(\pi_0(\ell) \colon \pi_0(K) \to \pi_0(B)) = \ker(\pi_0(\pi_B))$.

For each $n \ge 0$, the cofiber sequence $K \xrightarrow{\ell} B \to B/K$ induces a short exact sequence
\[
  0 \longrightarrow \mathrm{coker}(\pi_n(\ell)) \longrightarrow \pi_n(B/K) \longrightarrow N_{n-1} \longrightarrow 0
\]
in $\mathrm{Mod}_{\pi_0(B)}(\mathcal{C}_{[0,0]})$, where $N_{n-1} = \ker(\pi_{n-1}(\ell)) \subset \pi_{n-1}(K) \cong \pi_0(K) \otimes_{\pi_0(B)} \pi_{n-1}(B)$. Since $\pi_0(K) \to I_0$ is an epimorphism and $\pi_n(\ell) = \pi_0(\ell) \otimes \mathrm{id}_{\pi_n(B)}$, the endomorphism $\epsilon_0$ annihilates $\mathrm{coker}(\pi_n(\ell))$. On $N_{n-1}$, right exactness of $-\otimes_{\pi_0(B)} N_{n-1}$ applied to the epimorphism $\pi_0(K) \to I_0$ shows that $\pi_0(K) \otimes_{\pi_0(B)} N_{n-1} \to I_0 \otimes_{\pi_0(B)} N_{n-1}$ is an epimorphism, so the image of $\epsilon_0 \otimes \mathrm{id}_{N_{n-1}}$ lies in the image of $\pi_0(\ell) \otimes \mathrm{id}_{N_{n-1}} \colon \pi_0(K) \otimes_{\pi_0(B)} N_{n-1} \to N_{n-1}$. Since $\pi_0(K)$ is invertible, its symmetry automorphism corresponds to an element $\varepsilon_K \in \mathrm{Aut}_{\pi_0(B)}(\pi_0(B))$; thus, after composing with the monomorphism $N_{n-1} \to \pi_0(K) \otimes_{\pi_0(B)} \pi_{n-1}(B)$, the map $\pi_0(\ell) \otimes \mathrm{id}_{N_{n-1}}$ equals $\varepsilon_K \cdot (\mathrm{id}_{\pi_0(K)} \otimes \pi_{n-1}(\ell))|_{\pi_0(K) \otimes N_{n-1}} = 0$. Hence, $\epsilon_0$ annihilates both $\mathrm{coker}(\pi_n(\ell))$ and $N_{n-1}$, so $\epsilon_0^2 = 0$ on $\pi_n(B/K)$ and $\pi_0(\beta) = 1 - \epsilon_0$ is an isomorphism on $\pi_n(B/K)$ for all $n \ge 0$. As the $t$-structure is left-separated and $B/K$ is connective, $\beta \otimes_B \mathrm{id}_{B/K}$ is an equivalence in $\mathrm{Mod}_B(\mathcal{C})$. The proof of Theorem~\ref{thm:uncond-rigidity} then applies to give $\mathrm{cofib}(\alpha) \simeq 0$.

In case~\textup{(b)}, since $B_0$ is $p$-torsion-free and $\phi_{B_0}$ is a Frobenius lift, setting $\delta_B(x) = (\phi_{B_0}(x) - x^p)/p$ equips $B_0$ with a unique $\delta$-ring structure, and likewise $\delta_A$ on $A_0$, making $f_0 = \pi_0(f_{\mathrm{alg}}) \colon A_0 \to B_0$ a $\delta$-ring homomorphism. For any $y \in \mathrm{im}(\pi_0(\ell))$ or $y \in p B_0$, Lemma~\ref{lem:square-zero-endomorphism} and $(p, K)$-completeness of $B$ show that multiplication by $1 - y$ on $B$ is an equivalence; hence, $p$ and $\mathrm{im}(\pi_0(\ell))$ lie in the Jacobson radical of $B_0$, and similarly for $A_0$. For any prime ideal $\mathfrak{p} \subset B_0$ containing $p$ and $\mathrm{im}(\pi_0(\ell))$, we have $\phi_{B_0}^{-1}(\mathfrak{p}) = \mathfrak{p}$, so $R = (B_0)_{\mathfrak{p}}$ is a local $\delta$-ring whose maximal ideal $\mathfrak{m}_R$ contains $p$ and the image $e = \pi_0(\ell)_{\mathfrak{p}}(\tilde{e}) \in R$ of any local generator $\tilde{e}$ of $\pi_0(K)_{\mathfrak{p}}$. By $\sigma_B$, we have $\phi_{B_0}(e) = p u + c e$ in $R$ with $u \in R^\times$, so $p \in (e, \phi_{B_0}(e))R$; by \cite[Lem.~2.25]{BS22}, $\delta_B(e) \in R^\times$, and when $\pi_0(K) = B_0 \cdot \tilde{e}$ is free, $p, e \in \mathrm{Rad}(B_0)$ gives $\delta_B(e) \in B_0^\times$. Likewise, for any maximal ideal $\mathfrak{m} \subset B_0$, the prime ideal $\mathfrak{p} = f_0^{-1}(\mathfrak{m}) \subset A_0$ contains $p$ and $\mathrm{im}(\pi_0(j))$, so $\delta_A(d) \in (A_0)_{\mathfrak{p}}^\times$ for the image $d = \pi_0(j)_{\mathfrak{p}}(\tilde{d})$ of any local generator $\tilde{d}$ of $\pi_0(J)_{\mathfrak{p}}$. Writing $\pi_0(\alpha)_{\mathfrak{m}}(\tilde{d} \otimes 1) = a \tilde{e}$ for $a \in (B_0)_{\mathfrak{m}}$ gives $f_0(d) = a e$ in $(B_0)_{\mathfrak{m}}$, and applying $\delta_B$ modulo $\mathfrak{m}(B_0)_{\mathfrak{m}}$ as in \cite[Lem.~2.24, Lem.~3.5]{BS22} gives $f_0(\delta_A(d)) \equiv a^p \delta_B(e) \pmod{\mathfrak{m}(B_0)_{\mathfrak{m}}}$, forcing $a \in (B_0)_{\mathfrak{m}}^\times$. Hence, $\pi_0(\alpha) \colon \pi_0(J \otimes_A B) \to \pi_0(K)$ is an isomorphism; $t$-exactness of $J \otimes_A B$ and $K$ together with left-separatedness implies that $\alpha$ is an equivalence.

For~\textup{(2)}, since $R \in \mathrm{Perf}_{\mathbb{F}_p}$ satisfies $M_R = R^\flat \cong R$, the proof of Proposition~\ref{prop:concrete-prismatic-bases}\textup{(2)} gives $R^{\otimes_{\mathbb{F}_p[M_R]}(n+1)} \xrightarrow{\sim} R$ in $\mathcal{D}(\mathbb{F}_p)$ for all $n \ge 0$, whence $W_{\mathbb{F}_p}(R) \simeq R$ and $(R, \varphi_R)$ is a perfect $\delta$-object in $(\mathcal{D}(\mathbb{F}_p), \mathbb{F}_p)$.

Since $p = 0$ in $\mathcal{D}(\mathbb{F}_p)$ and $R$ is $t$-complete, $R$ is both $(p, t)$-complete and $(p, t^2)$-complete. Since $p \ge 2$, we have $\varphi_R(t^2) = t^{2p} \equiv 0 \pmod{t^2}$ and $\varphi_R(t) = t^p \equiv 0 \pmod t$, and $\mathrm{Thick}^\otimes_{\mathrm{Mod}_R(\mathcal{D}(\mathbb{F}_p))}(R/(p, t^{kp})) = \mathrm{Thick}^\otimes_{\mathrm{Mod}_R(\mathcal{D}(\mathbb{F}_p))}(R/(p, t^k))$ for $k \in \{1, 2\}$ since $t^{kp} = (t^k)^p$. Hence, both $(R, \varphi_R, t^2, \mathrm{id}_R, 0)$ and $(R, \varphi_R, t, \mathrm{id}_R, 0)$ satisfy Definition~\ref{def:perf-prism-str}. Taking $f_{\mathrm{alg}} = \mathrm{id}_R$ and $\alpha = (\cdot t)$ satisfies $t \circ \alpha = t^2$, yet $\alpha$ is not an equivalence.
\end{proof}

\begin{remark}
\label{rem:prismatic-base-examples}
Definition~\ref{def:prismatic-base} admits further realizations and failure boundaries beyond $(\mathcal{D}(\mathbb{F}_p), \mathbb{F}_p)$, $(\mathcal{D}(\mathbb{Z}), \mathbb{F}_p)$, and $(\mathrm{Sp}, \mathrm{H}\mathbb{F}_p)$:
\begin{enumerate}
  \item[\textup{(1)}] Let $\mathcal{O}_K$ be a complete discrete valuation ring of mixed characteristic $(0, p)$ with uniformizer $\pi$ and residue field $\mathcal{O}_K/(\pi) \cong \mathbb{F}_p$. For $(\mathcal{C}, \mathbb{k}) = (\mathcal{D}(\mathcal{O}_K), \mathbb{F}_p)$ with $\mathcal{R}_{\mathrm{perf}}$ consisting of connective $\mathbb{k}$-perfect objects compatible with $\psi_p$, Proposition~\ref{prop:concrete-prismatic-bases}\textup{(1)} gives $\mathcal{R}_{\mathrm{perf}} \xrightarrow{\sim} \mathrm{Perf}_{\mathbb{F}_p}$. For any $R_0 \in \mathrm{Perf}_{\mathbb{F}_p}$, both $\mathbb{F}_p[R_0]$ and $R_0$ are perfect $\mathbb{F}_p$-algebras, so $R_0^{\otimes_{\mathbb{F}_p[R_0]}(n+1)} \xrightarrow{\sim} R_0$ in $\mathcal{D}(\mathbb{F}_p)$ as verified in the proof of Proposition~\ref{prop:concrete-prismatic-bases}\textup{(2)}. Factoring $\varepsilon_{\mathrm{H}R_0} \colon \mathcal{O}_K[R_0] \to \mathrm{H}R_0$ through $B_0 = \mathcal{O}_K \otimes_{\mathbb{Z}_p} W(R_0)$ induces termwise equivalences $\mathrm{H}R_0^{\otimes_{\mathcal{O}_K[R_0]}(n+1)} \to \mathrm{H}R_0^{\otimes_{B_0}(n+1)}$ for all $n \ge 0$, identifying $W_{\mathbb{F}_p}(\mathrm{H}R_0) \simeq \mathrm{H}({B_0}^\wedge_\pi) \simeq \mathrm{H}(\mathcal{O}_K \otimes_{\mathbb{Z}_p} W(R_0))$ with ramified Witt vectors. Since $\pi$ is nilpotent in $B_0/pB_0 \cong (\mathcal{O}_K/p\mathcal{O}_K) \otimes_{\mathbb{F}_p} R_0$, we have $(B_0/pB_0)^\flat \cong R_0$, so $\mathrm{Hom}_{\mathrm{CRing}_{\mathcal{O}_K}}(\mathcal{O}_K \otimes_{\mathbb{Z}_p} W(R_1), \mathcal{O}_K \otimes_{\mathbb{Z}_p} W(R_2)) \cong \mathrm{Hom}_{\mathrm{CRing}}(R_1, R_2)$ and Definition~\ref{def:prismatic-base}\textup{(3)} holds. Similarly, for $(\mathcal{D}(\mathbb{F}_p[x_1, \dots, x_r]), \mathbb{F}_p)$ with augmentation $x_i \mapsto 0$, the same cosimplicial comparison along $\mathbb{F}_p[x_1, \dots, x_r][R_0] \to R_0[[x_1, \dots, x_r]]$ identifies $W_{\mathbb{F}_p}(\mathrm{H}R_0) \simeq \mathrm{H}(R_0[[x_1, \dots, x_r]])$, and $\bigcap_{n \ge 1} (R_2[[x_1, \dots, x_r]])^{p^n} = R_2$ gives full faithfulness of $W_{\mathbb{F}_p}|_{\mathcal{R}_{\mathrm{perf}}}$.
  \item[\textup{(2)}] By contrast, in the $K(n)$-local category $\mathrm{Sp}_{K(n)}$ at chromatic height $n \ge 1$, nilpotence of $\mathbb{S}/p$ \cite[Thm.~A, Thm.~4.7]{MNN15}, \cite[Thm.~1.1]{Hah22} forces any $\mathbb{k} \in \mathrm{CAlg}(\mathrm{Sp}_{K(n)})$ with $p \cdot \mathrm{id}_{\mathbb{k}} \simeq 0$ to vanish, while for $(\mathcal{D}(W(\mathbb{F}_{p^f})), \mathbb{F}_{p^f})$ with $f \ge 2$, any $\mathbb{F}_{p^f}$-linear endomorphism $\phi_R$ fixes $\mathbb{F}_{p^f}$ whereas $\psi_p(a) = a^p$, forcing any object compatible with $\psi_p$ to satisfy $R \simeq 0$.
\end{enumerate}
\end{remark}

For big Witt vectors, a kernel completion of a monoid ring does not recover $W_{\mathrm{big}}(\mathbb{F}_2)$.

\begin{proposition}
\label{prop:no-big-witt-CD}
There exists no commutative monoid $M$ equipped with a surjective ring homomorphism $\mathbb{Z}[M] \to \mathbb{F}_2$ whose kernel completion $\mathbb{Z}[M]^\wedge_I = \varprojlim_{n \ge 1} \mathbb{Z}[M]/I^n$, with $I = \ker(\mathbb{Z}[M] \to \mathbb{F}_2)$, is isomorphic as a ring to the big Witt ring $W_{\mathrm{big}}(\mathbb{F}_2)$.
\end{proposition}

\begin{proof}
Set $A = \mathbb{Z}[M]^\wedge_I$, let $\pi_n \colon A \to \mathbb{Z}[M]/I^n$ denote the canonical projection for each $n \ge 1$, and let $K = \ker(\pi_1 \colon A \to \mathbb{F}_2) \cong \varprojlim_{n \ge 1} I/I^n$. If $e \in K$ satisfies $e^2 = e$, then $\pi_n(e) = \pi_n(e)^n \in (I/I^n)^n = 0$ for each $n \ge 1$, so $e = 0$. Since $\mathbb{F}_2$ has only the idempotents $0$ and $1$, each idempotent $e \in A$ satisfies either $e \in K$ or $1 - e \in K$, forcing $e \in \{0, 1\}$. On the other hand, for each odd integer $m > 1$, the ghost map $w = (w_k)_{k \ge 1} \colon W_{\mathrm{big}}(\mathbb{Z}[1/m]) \to \mathbb{Z}[1/m]^{\mathbb{N}_{\ge 1}}$ is an injective ring homomorphism under which $E_m = m^{-1} V_m(1)$ has coordinates $w_k(E_m) = 1$ if $m \mid k$ and $w_k(E_m) = 0$ otherwise, so $E_m^2 = E_m$ in $W_{\mathrm{big}}(\mathbb{Z}[1/m])$. Its image $e_m$ under $W_{\mathrm{big}}(\mathbb{Z}[1/m]) \to W_{\mathrm{big}}(\mathbb{F}_2)$ is an idempotent in $W_{\mathrm{big}}(\mathbb{F}_2)$ satisfying $w_1(e_m) = 0 \neq w_1(1)$ and, for any odd $m' \ge m$ with $g = \gcd(m, m')$, $w_1(F_m(e_{m'})) = m'^{-1} g \, w_1(V_{m'/g}(1))$, which equals $1$ when $m' = m$ and $0$ when $m' > m$. Thus, $\{e_m\}_{2 \nmid m,\, m > 1}$ is an infinite family of distinct nontrivial idempotents in $W_{\mathrm{big}}(\mathbb{F}_2)$, so $A$ cannot be isomorphic to $W_{\mathrm{big}}(\mathbb{F}_2)$.
\end{proof}

\subsection{Obstructions to commutative quotients and the \texorpdfstring{$\mathbb{E}_2$}{E2}-tilting cospan}
\label{subsec:E2-nogo-cospan}

In $(\mathcal{D}(\mathbb{Z}), \mathbb{F}_p)$, each prism ideal $J \to A$ on a discrete prism arises from an invertible commutative Smith ideal, endowing the linear cofiber $A/J$ with a commutative $A$-algebra structure. Over $(\mathrm{Sp}, \mathrm{H}\mathbb{F}_p)$, for any perfect prism object with nonzero discrete tilt, the linear cofiber $A/J$ admits no $\mathbb{E}_2$-algebra structure in $\mathrm{Mod}_A(\mathrm{Sp})$ (Theorem~\ref{thm:E2-nogo}); each $\mathbb{E}_\infty$-ring spectrum carries an underlying $H_\infty$-ring structure on the homotopy category of spectra \cite[Def.~2.2]{MNN15}.

\begin{lemma}
\label{lem:perfect-prism-field-splitting}
Let $R_0$ be a nonzero discrete perfect $\mathbb{F}_p$-algebra and $(A, \phi_A, j \colon J \to A, u_A, \sigma_A) \in \mathrm{PerfPrism}^{\mathrm{str}}(\mathrm{Sp}, \mathrm{H}\mathbb{F}_p)$ with $A \otimes_{\mathbb{S}} \mathrm{H}\mathbb{F}_p \simeq \mathrm{H}R_0$.
\begin{enumerate}
  \item[\textup{(1)}] For any maximal ideal $\mathfrak{m} \subset R_0$, the residue field $k_0 = R_0/\mathfrak{m}$ is perfect, and setting $B = W_{\mathrm{H}\mathbb{F}_p}(\mathrm{H}k_0) \simeq \mathbb{S}W(k_0)$, the induced morphism $f \colon A \to B$ in $\mathrm{Fun}(B\mathbb{Z}, \mathrm{CAlg}(\mathrm{Sp}))$ satisfies $(A/J^{\otimes_A q}) \otimes_A B \simeq B/p^q$ in $\mathrm{Mod}_B(\mathrm{Sp})$ for each integer $q \ge 1$.
  \item[\textup{(2)}] For each integer $q \ge 1$, choosing an $\mathbb{F}_p$-basis $\{e_i\}_{i \in I}$ of $k_0$ with $e_0 = 1$ induces an equivalence $\bigoplus_{i \in I} (\mathbb{S}/p^q) \to B/p^q$ in $\mathrm{Sp}$, exhibiting $\mathbb{S}/p^q$ as a retract of $B/p^q$. When $j = p \cdot \mathrm{id}_A$, the same splitting holds for $A/p^q$ using an $\mathbb{F}_p$-basis of $R_0$ containing $1$.
\end{enumerate}
\end{lemma}

\begin{proof}
By \cite[Ex.~5.2.7]{Lur18}, \cite[Thm.~1]{NY24}, we have $A \simeq W_{\mathrm{H}\mathbb{F}_p}(\mathrm{H}R_0) \simeq \mathbb{S}W(R_0)$. For~\textup{(1)}, since Frobenius is surjective on $R_0$, it is surjective and, hence, bijective on the residue field $k_0 = R_0/\mathfrak{m}$. Functoriality of $W_{\mathrm{H}\mathbb{F}_p}$ gives a morphism $f \colon A \to B = W_{\mathrm{H}\mathbb{F}_p}(\mathrm{H}k_0) \simeq \mathbb{S}W(k_0)$ in $\mathrm{Fun}(B\mathbb{Z}, \mathrm{CAlg}(\mathrm{Sp}))$ inducing the surjective Witt ring homomorphism $W(R_0) = \pi_0(A) \to W(k_0) = \pi_0(B)$ on $\pi_0$.

By Definition~\ref{def:perf-prism-str}\textup{(3)}, $u_A \colon \phi_A^*(J) \to A$ is an equivalence in $\mathrm{Mod}_A(\mathrm{Sp})$; applying the symmetric monoidal equivalence $(\phi_A^{-1})^*$ produces an equivalence $\theta \colon A \to J$ in $\mathrm{Mod}_A(\mathrm{Sp})$. Let $d \in \pi_0 \mathrm{End}_{\mathrm{Mod}_A(\mathrm{Sp})}(A) \cong W(R_0)$ denote the homotopy class of $j \circ \theta \colon A \to A$, and let $\bar{d} \in W(k_0)$ be its image under $W(R_0) \twoheadrightarrow W(k_0)$. As in the proof of Proposition~\ref{prop:forgetful-rigidity}\textup{(1)(b)}, Lemma~\ref{lem:square-zero-endomorphism} and $(p, J)$-completeness of $A$ place $d$ in the Jacobson radical of $W(R_0)$, so surjectivity of $W(R_0) \to W(k_0)$ implies $1 - \bar{c}\bar{d} \in W(k_0)^\times$ for all $\bar{c} \in W(k_0)$, forcing $\bar{d}$ into the maximal ideal $(p)$ of the discrete valuation ring $W(k_0)$.

Base changing $\sigma_A$ along $f$ and taking $\pi_0$ gives $\phi(\bar{d}) \equiv p \bar{u} \pmod{\bar{d}}$ in $W(k_0)$ for some $\bar{u} \in W(k_0)^\times$, where $\phi$ is the Witt Frobenius. If $\bar{d} \in (p^2)$, then $\phi(\bar{d}) \in (p^2)$ and, hence, $p\bar{u} \in (p^2)$, contradicting $\bar{u} \in W(k_0)^\times$ in the $p$-torsion-free ring $W(k_0)$. Hence, $\bar{d} = p v$ for some $v \in W(k_0)^\times$. Setting $K = J \otimes_A B$ and $\ell = j \otimes_A \mathrm{id}_B \colon K \to B$, for each integer $q \ge 1$ the composite $\ell^{\otimes_B q} \circ (\theta^{\otimes q} \otimes_A \mathrm{id}_B) \colon B \to B$ has homotopy class $\bar{d}^q = p^q v^q \in \pi_0 \mathrm{End}_{\mathrm{Mod}_B(\mathrm{Sp})}(B) \cong W(k_0)$. Lifting $v^q \in W(k_0)^\times$ to a $B$-module autoequivalence of $B$ gives equivalences in $\mathrm{Mod}_B(\mathrm{Sp})$:
\[
  (A/J^{\otimes_A q}) \otimes_A B \;\simeq\; B/K^{\otimes_B q} \;\simeq\; B/p^q.
\]

For~\textup{(2)}, lift each element $e_i$ of the $\mathbb{F}_p$-basis $\{e_i\}_{i \in I}$ of $k_0$ with $e_0 = 1$ to an element $\hat{e}_i \in W(k_0)$ with $\hat{e}_0 = 1_B$, corresponding to morphisms $\hat{e}_i \colon \mathbb{S} \to B$ in $\mathrm{Sp}$. For each $q \ge 1$, consider the induced morphism
\[
  g_q \colon \bigoplus_{i \in I} (\mathbb{S}/p^q) \longrightarrow B/p^q
\]
in $\mathrm{Sp}$. When $q = 1$, applying $-\otimes_{\mathbb{S}} \mathrm{H}\mathbb{F}_p$ identifies $g_1 \otimes_{\mathbb{S}} \mathrm{H}\mathbb{F}_p$ with $\mathrm{id}_{\mathbb{S}/p} \otimes_{\mathbb{S}} (\bigoplus_{i \in I} \mathrm{H}\mathbb{F}_p \to B \otimes_{\mathbb{S}} \mathrm{H}\mathbb{F}_p \simeq \mathrm{H}k_0)$, which is an equivalence by choice of $\{e_i\}_{i \in I}$. Since both $\bigoplus_{i \in I} (\mathbb{S}/p)$ and $B/p$ are connective and annihilated by $p^2$ by Lemma~\ref{lem:square-zero-endomorphism}, they are $p$-complete, so Lemma~\ref{lem:connective-nakayama}\textup{(1)} implies that $g_1$ is an equivalence. Induction on $q \ge 1$ via the cofiber sequences $\mathbb{S}/p \to \mathbb{S}/p^{q+1} \to \mathbb{S}/p^q$ shows that $g_q$ is an equivalence for all $q \ge 1$. In particular, the unit map $\mathbb{S}/p^q \to B/p^q$ corresponding to the $i = 0$ summand exhibits $\mathbb{S}/p^q$ as a retract of $B/p^q$ in $\mathrm{Sp}$. Replacing $(B, k_0)$ by $(A, R_0)$ gives the same splitting for $A/p^q$ when $j = p \cdot \mathrm{id}_A$.
\end{proof}

\begin{theorem}
\label{thm:E2-nogo}
Let $R_0$ be a nonzero discrete perfect $\mathbb{F}_p$-algebra and $(A, \phi_A, j \colon J \to A, u_A, \sigma_A) \in \mathrm{PerfPrism}^{\mathrm{str}}(\mathrm{Sp}, \mathrm{H}\mathbb{F}_p)$ with $A \otimes_{\mathbb{S}} \mathrm{H}\mathbb{F}_p \simeq \mathrm{H}R_0$.
\begin{enumerate}
  \item[\textup{(1)}] The linear cofiber $A/J$ admits no $\mathbb{E}_2$-algebra structure in $\mathrm{Mod}_A(\mathrm{Sp})$.
  \item[\textup{(2)}] For each integer $q \ge 1$, the quotient $A/J^{\otimes_A q}$ admits no $\mathbb{E}_\infty$-algebra structure in $\mathrm{Mod}_A(\mathrm{Sp})$; in particular, $j^{\otimes_A q} \colon J^{\otimes_A q} \to A$ cannot be lifted to a commutative Smith ideal in $\mathrm{Sp}$.
\end{enumerate}
Whenever $R_0$ is a field or $j = p \cdot \mathrm{id}_A$, the underlying spectrum $A/J$ admits no $\mathbb{E}_2$-ring structure in $\mathrm{Sp}$, and $A/J^{\otimes_A q}$ admits no $H_\infty$-ring structure, and, hence, no $\mathbb{E}_\infty$-ring structure, in $\mathrm{Sp}$ for any $q \ge 1$.
\end{theorem}

\begin{proof}
Choose a maximal ideal $\mathfrak{m} \subset R_0$, let $k_0 = R_0/\mathfrak{m}$, and let $f \colon A \to B = W_{\mathrm{H}\mathbb{F}_p}(\mathrm{H}k_0) \simeq \mathbb{S}W(k_0)$ be the morphism of Lemma~\ref{lem:perfect-prism-field-splitting}, so that $(A/J^{\otimes_A q}) \otimes_A B \simeq B/p^q$ in $\mathrm{Mod}_B(\mathrm{Sp})$ and $\mathbb{S}/p^q$ is a retract of $B/p^q$ in $\mathrm{Sp}$ for each integer $q \ge 1$.

To prove~\textup{(1)}, suppose $A/J$ admits an $\mathbb{E}_2$-algebra structure in $\mathrm{Mod}_A(\mathrm{Sp})$. Since $-\otimes_A B \colon \mathrm{Mod}_A(\mathrm{Sp}) \to \mathrm{Mod}_B(\mathrm{Sp})$ is symmetric monoidal and the forgetful functor $\mathrm{Mod}_B(\mathrm{Sp}) \to \mathrm{Sp}$ is lax symmetric monoidal, $B/p \simeq (A/J) \otimes_A B$ inherits an $\mathbb{E}_2$-ring structure in $\mathrm{Sp}$. Since $B/p$ is $p$-complete and $\pi_{-1}(B) = 0$, we have $B/p \in \mathrm{Alg}_{\mathbb{E}_2}(\mathrm{Sp}^\wedge_p)$ and $\pi_0(B/p) \cong W(k_0)/p \cong k_0$, so $p \cdot 1_{B/p} = 0$ in $\pi_0(B/p)$. By the Hopkins--Mahowald theorem \cite[Thm.~5.1]{ACB19}, $\mathrm{H}\mathbb{F}_p \simeq \mathbb{S}_p /\!/_{\mathbb{E}_2}^\wedge p$ is initial among objects $E \in \mathrm{Alg}_{\mathbb{E}_2}(\mathrm{Sp}^\wedge_p)$ equipped with a nullhomotopy of $p \cdot 1_E \colon \mathbb{S}_p \to E$. The unit $\mathbb{S}_p \to B/p$ therefore factors in $\mathrm{Alg}_{\mathbb{E}_2}(\mathrm{Sp}^\wedge_p)$ through $\mathrm{H}\mathbb{F}_p$, making $B/p$ a connective left $\mathrm{H}\mathbb{F}_p$-module spectrum.

Splitting $B/p \simeq \bigoplus_{n \ge 0} \Sigma^n \mathrm{H}\pi_n(B/p)$ in $\mathrm{Mod}_{\mathrm{H}\mathbb{F}_p}(\mathrm{Sp}) \simeq \mathcal{D}(\mathbb{F}_p)$ with $\pi_0(B/p) \cong k_0 \neq 0$ exhibits $\mathrm{H}k_0 \otimes_{\mathrm{H}\mathbb{F}_p} (\mathrm{H}\mathbb{F}_p \otimes_{\mathbb{S}} \mathrm{H}\mathbb{F}_p)$ as a direct summand of $(B/p) \otimes_{\mathbb{S}} \mathrm{H}\mathbb{F}_p$. Since the dual Steenrod algebra $\mathcal{A}_* = \pi_*(\mathrm{H}\mathbb{F}_p \otimes_{\mathbb{S}} \mathrm{H}\mathbb{F}_p)$ is nonzero in degree $d_p = 2$ for $p = 2$, generated by $\zeta_1^2$, and in degree $d_p = 2p - 2 \ge 4$ for odd $p$, generated by $\xi_1$, we obtain $\pi_{d_p}((B/p) \otimes_{\mathbb{S}} \mathrm{H}\mathbb{F}_p) \neq 0$ for some $d_p \ge 2$. On the other hand, tensoring $B \xrightarrow{p} B \to B/p$ with $\mathrm{H}\mathbb{F}_p$ over $\mathbb{S}$ gives $(B/p) \otimes_{\mathbb{S}} \mathrm{H}\mathbb{F}_p \simeq \mathrm{H}k_0 \oplus \Sigma \mathrm{H}k_0$, whose homotopy vanishes in all degrees at least $2$, a contradiction.

To prove~\textup{(2)}, suppose $A/J^{\otimes_A q}$ admits an $\mathbb{E}_\infty$-algebra structure in $\mathrm{Mod}_A(\mathrm{Sp})$ for some $q \ge 1$. Base change along $f \colon A \to B$ endows $B/p^q \simeq (A/J^{\otimes_A q}) \otimes_A B$ with an $\mathbb{E}_\infty$-ring and, hence, an $H_\infty$-ring structure in $\mathrm{Sp}$. Since $\pi_0(B/p^q) \cong W(k_0)/p^q$ is annihilated by $p^q$, we have $p^q \cdot 1_{B/p^q} = 0$ in $\pi_0(B/p^q)$, so the rationalization $L_{K(0)}(B/p^q) \simeq (B/p^q)_{\mathbb{Q}}$ vanishes. By the nilpotence theorem \cite[Thm.~A, Thm.~4.7]{MNN15} and the chromatic vanishing theorem \cite[Thm.~1.1]{Hah22}, $L_{K(0)}(B/p^q) \simeq 0$ implies $L_{K(1)}(B/p^q) \simeq 0$. Since the mod $p$ complex $K$-theory spectrum $\mathrm{KU}/p$ splits into shifts of Morava $K(1)$, this forces $(B/p^q) \otimes_{\mathbb{S}} (\mathrm{KU}/p) \simeq 0$. However, by Lemma~\ref{lem:perfect-prism-field-splitting}\textup{(2)}, $(\mathbb{S}/p^q) \otimes_{\mathbb{S}} (\mathrm{KU}/p)$ is a retract of $(B/p^q) \otimes_{\mathbb{S}} (\mathrm{KU}/p)$, and since $\pi_{-1}(\mathrm{KU}/p) = 0$, its $\pi_0$ is $\pi_0(\mathrm{KU}/p)/p^q \cong \mathbb{Z}/p \neq 0$, a contradiction.

If $R_0$ is a field then $A = B$, and if $j = p \cdot \mathrm{id}_A$ then Lemma~\ref{lem:perfect-prism-field-splitting}\textup{(2)} applies to $A/p^q$; in both cases the arguments for~\textup{(1)} and~\textup{(2)} apply to $A/J$ and $A/J^{\otimes_A q}$ without invoking an $A$-algebra structure.
\end{proof}

Theorem~\ref{thm:E2-nogo} shows that treating $(\mathcal{D}(\mathbb{Z}), \mathbb{F}_p)$ and $(\mathrm{Sp}, \mathrm{H}\mathbb{F}_p)$ on an equal footing requires replacing the linear cofiber $A/J$ on the left leg of the tilting cospan by a universal $\mathbb{E}_2$-algebra quotient. Let $(\mathcal{C}, \mathbb{k})$ be a prismatic base for $p$, and let $A \in \mathrm{CAlg}(\mathcal{C})$. Since $A/p$ is dualizable in $\mathrm{Mod}_A(\mathcal{C})$, the $p$-complete subcategory $\mathcal{V}_A = \mathrm{Mod}_A(\mathcal{C})^\wedge_p$ is a symmetric monoidal Bousfield localization of $\mathrm{Mod}_A(\mathcal{C})$ in $\mathrm{CAlg}(\mathrm{Pr}^{L,\mathrm{st}})$, with completed relative tensor product $M \widehat{\otimes}_A N = (M \otimes_A N)^\wedge_p$ and monoidal unit $A^\wedge_p$. Write
\[
  \mathrm{Free}_{\mathbb{E}_2}^A \colon \mathrm{Mod}_A(\mathcal{C}) \;\rightleftarrows\; \mathrm{Alg}_{\mathbb{E}_2}\!\left(\mathrm{Mod}_A(\mathcal{C})\right) \colon U_{\mathbb{E}_2}^A
\]
for the free--forgetful adjunction, noting that $A$ is initial in $\mathrm{Alg}_{\mathbb{E}_2}(\mathrm{Mod}_A(\mathcal{C}))$. Since $\mathrm{LMod}_{(-)}(\mathcal{V}_A) \colon \mathrm{Alg}_{\mathbb{E}_1}(\mathcal{V}_A) \to \mathrm{Mod}_{\mathcal{V}_A}(\mathrm{Pr}^{L,\mathrm{st}})_{\mathcal{V}_A/}$ is symmetric monoidal \cite[Cor.~4.8.5.21]{HA}, Dunn additivity $\mathrm{Alg}_{\mathbb{E}_2}(\mathcal{V}_A) \simeq \mathrm{Alg}_{\mathbb{E}_1}(\mathrm{Alg}_{\mathbb{E}_1}(\mathcal{V}_A))$ \cite[Thm.~5.1.2.2, Cor.~5.1.2.6]{HA} equips $\mathrm{LMod}_S(\mathcal{V}_A)$ with the structure of an $\mathbb{E}_1$-algebra in $\mathrm{Mod}_{\mathcal{V}_A}(\mathrm{Pr}^{L,\mathrm{st}})$ for any $S \in \mathrm{Alg}_{\mathbb{E}_2}(\mathcal{V}_A)$.

\begin{definition}
\label{def:E2-left-leg}
Let $(\mathcal{C}, \mathbb{k})$ be a prismatic base for $p$.
\begin{enumerate}
  \item[\textup{(1)}] For $A \in \mathrm{CAlg}(\mathcal{C})$ and any morphism $j \colon J \to A$ in $\mathrm{Mod}_A(\mathcal{C})$, let $\tilde{j}, \tilde{0} \colon \mathrm{Free}_{\mathbb{E}_2}^A(J) \to A$ denote the morphisms in $\mathrm{Alg}_{\mathbb{E}_2}(\mathrm{Mod}_A(\mathcal{C}))$ adjoint to $j \colon J \to A$ and $0 \colon J \to A$, respectively. The \emph{free $\mathbb{E}_2$-quotient} and \emph{$p$-complete free $\mathbb{E}_2$-quotient} of $A$ by $j$ are defined by
  \[
    A /\!/_{\mathbb{E}_2} J = A \amalg^{\mathbb{E}_2}_{\mathrm{Free}_{\mathbb{E}_2}^A(J)} A \;\in\; \mathrm{Alg}_{\mathbb{E}_2}\!\left(\mathrm{Mod}_A(\mathcal{C})\right), \qquad
    A /\!/_{\mathbb{E}_2}^\wedge J = \left(A /\!/_{\mathbb{E}_2} J\right)^{\!\wedge}_p \;\in\; \mathrm{Alg}_{\mathbb{E}_2}(\mathcal{V}_A),
  \]
  equipped with the initial morphism $\pi_{\mathbb{E}_2} \colon A^\wedge_p \to A /\!/_{\mathbb{E}_2}^\wedge J$ in $\mathrm{Alg}_{\mathbb{E}_2}(\mathcal{V}_A)$. Since $(-)^\wedge_p \colon \mathrm{Mod}_A(\mathcal{C}) \to \mathcal{V}_A$ lies in $\mathrm{CAlg}(\mathrm{Pr}^{L,\mathrm{st}})$, $A /\!/_{\mathbb{E}_2}^\wedge J$ identifies with the pushout $A^\wedge_p \amalg^{\mathbb{E}_2}_{\mathrm{Free}_{\mathbb{E}_2}^{A^\wedge_p}(J^\wedge_p)} A^\wedge_p$ formed in $\mathrm{Alg}_{\mathbb{E}_2}(\mathcal{V}_A)$; for any $Q \in \mathrm{Alg}_{\mathbb{E}_2}(\mathcal{V}_A)$, $\mathrm{Map}_{\mathrm{Alg}_{\mathbb{E}_2}(\mathcal{V}_A)}(A /\!/_{\mathbb{E}_2}^\wedge J, Q)$ is the space of nullhomotopies of the composite $J \xrightarrow{j} A \to U_{\mathbb{E}_2}^A(Q)$ in $\mathrm{Mod}_A(\mathcal{C})$.
  \item[\textup{(2)}] Let $(A, \phi_A, j \colon J \to A, u_A, \sigma_A) \in \mathrm{PerfPrism}^{\mathrm{str}}(\mathcal{C}, \mathbb{k})$, so that $A \xrightarrow{\sim} A^\wedge_p$ by Lemma~\ref{lem:auto-completeness}\textup{(1)}. Its \emph{tilting cospan} in $\mathrm{Alg}_{\mathbb{E}_2}(\mathcal{C})$ is the diagram
  \[
    S = A /\!/_{\mathbb{E}_2}^\wedge J \;\xleftarrow{\;\pi_{\mathbb{E}_2}\;}\; A \;\xrightarrow{\;q_A\;}\; R = A \otimes_{\mathbb{1}} \mathbb{k}.
  \]
  The presentably $\mathbb{E}_1$-monoidal stable $\infty$-category $\mathrm{LMod}_S(\mathcal{V}_A)$ has unit $S$ and central tensoring $F_S(-) = (-) \widehat{\otimes}_A S \colon \mathcal{V}_A \to \mathrm{LMod}_S(\mathcal{V}_A)$ over $\mathcal{V}_A$. Passing to $\mathbb{E}_1$-algebra objects along $F_S$ and its lax $\mathbb{E}_1$-monoidal forgetful right adjoint $U_S$ gives an adjunction
  \[
    F_S \colon \mathrm{Alg}_{\mathbb{E}_1}(\mathcal{V}_A) \;\rightleftarrows\; \mathrm{Alg}_{\mathbb{E}_1}\!\left(\mathrm{LMod}_S(\mathcal{V}_A)\right) \colon U_S.
  \]
  \item[\textup{(3)}] Write $\mathrm{PerfPrism}^{\mathrm{str}}_{(A, J)}(\mathcal{C}, \mathbb{k}) = \mathrm{PerfPrism}^{\mathrm{str}}(\mathcal{C}, \mathbb{k})_{(A, J)/}$ for the slice $\infty$-category of perfect prism objects under $(A, J)$, and write $\mathrm{CAlg}_R^{\mathbb{k}\text{-}\mathrm{perf}}(\mathcal{C}) \subset \mathrm{CAlg}_R(\mathcal{C})$ for the full subcategory of $\mathbb{k}$-perfect $R$-algebras of Definition~\ref{def:internal-CD-witt}. The left and right leg functors of the tilting cospan are defined by
  \[
    \mathrm{Alg}_{\mathbb{E}_1}\!\left(\mathrm{LMod}_S(\mathcal{V}_A)\right) \;\xleftarrow{\;L_{\mathbb{E}_2}\;}\; \mathrm{PerfPrism}^{\mathrm{str}}_{(A, J)}(\mathcal{C}, \mathbb{k}) \;\xrightarrow{\;R_{\mathrm{tilt}}\;}\; \mathrm{CAlg}_R^{\mathbb{k}\text{-}\mathrm{perf}}(\mathcal{C}),
  \]
  where $L_{\mathbb{E}_2}(B, K) = F_S(B) = B \widehat{\otimes}_A S$, viewing $B \in \mathrm{CAlg}(\mathcal{V}_A)$ as an object of $\mathrm{Alg}_{\mathbb{E}_1}(\mathcal{V}_A)$, and $R_{\mathrm{tilt}}(B, K) = B \otimes_{\mathbb{1}} \mathbb{k} \simeq B \otimes_A R$.
\end{enumerate}
\end{definition}

For any $(B, K) \in \mathrm{PerfPrism}^{\mathrm{str}}_{(A, J)}(\mathcal{C}, \mathbb{k})$, and more generally for any morphism $(A, J) \to (B, K)$ in $\mathrm{Prism}^{\mathrm{desc}}(\mathcal{C}, \mathbb{k})$, rigidity $J \otimes_A B \xrightarrow{\sim} K$ from Theorems~\ref{thm:uncond-rigidity} and~\ref{thm:desc-rigidity} together with the symmetric monoidal functor $-\widehat{\otimes}_A B \colon \mathcal{V}_A \to \mathcal{V}_B$ gives equivalences
\[
  B /\!/_{\mathbb{E}_2}^\wedge K \;\simeq\; B /\!/_{\mathbb{E}_2}^\wedge (J \otimes_A B) \;\simeq\; B \widehat{\otimes}_A S
\]
in $\mathrm{Alg}_{\mathbb{E}_2}(\mathcal{V}_B)$, identifying the underlying $\mathbb{E}_1$-algebra $U_S(L_{\mathbb{E}_2}(B, K))$ in $\mathcal{V}_A$ with $B /\!/_{\mathbb{E}_2}^\wedge K$. In particular, when $(A, J) \in \mathrm{Prism}^{\mathrm{desc}}(\mathcal{C}, \mathbb{k})$, $(p, J)$-complete descendability of $\eta_A \colon A \to A_{\mathrm{perf}}$ implies $p$-complete descendability of the induced morphism $A /\!/_{\mathbb{E}_2}^\wedge J \to A_{\mathrm{perf}} /\!/_{\mathbb{E}_2}^\wedge J_{\mathrm{perf}} \simeq A_{\mathrm{perf}} \widehat{\otimes}_A (A /\!/_{\mathbb{E}_2}^\wedge J)$.

Working in the associative algebra category $\mathrm{Alg}_{\mathbb{E}_1}(\mathrm{LMod}_S(\mathcal{V}_A))$ of Definition~\ref{def:E2-left-leg}\textup{(2)} applies to both $(\mathrm{Sp}, \mathrm{H}\mathbb{F}_p)$ and $(\mathcal{D}(\mathbb{Z}), \mathbb{F}_p)$. For a connective spherical perfect prism $A = \mathbb{S}W(R_0)$ in $(\mathrm{Sp}, \mathrm{H}\mathbb{F}_p)$, building on the universal property of Thom ring spectra \cite[Section~3]{ACB19}, the perfectoid Hopkins--Mahowald theorem \cite[Thm.~1.13, Section~5]{Mao23} gives $S = \mathbb{S}W(R_0) /\!/_{\mathbb{E}_2}^\wedge J \simeq \mathrm{H}S_0$ with $S_0 = W(R_0)/\pi_0(J)$, which is discrete. Over $(\mathcal{D}(\mathbb{Z}), \mathbb{F}_p)$ with $\mathcal{D}(\mathbb{Z}) \simeq \mathrm{Mod}_{\mathrm{H}\mathbb{Z}}(\mathrm{Sp})$, however, the symmetric monoidal functor $-\otimes_{\mathbb{S}} \mathrm{H}\mathbb{Z}$ gives
\[
  \mathrm{H}W(R_0) /\!/_{\mathbb{E}_2}^\wedge J \;\simeq\; \left((\mathbb{S}W(R_0) /\!/_{\mathbb{E}_2}^\wedge J_{\mathbb{S}}) \otimes_{\mathbb{S}} \mathrm{H}\mathbb{Z}\right)^{\!\wedge}_p \;\simeq\; \left(\mathrm{H}S_0 \otimes_{\mathbb{S}} \mathrm{H}\mathbb{Z}\right)^{\!\wedge}_p,
\]
which retains higher homotopy groups coming from $\mathrm{H}\mathbb{Z} \otimes_{\mathbb{S}} \mathrm{H}\mathbb{Z}$ and therefore differs from the linear quotient $\mathrm{H}S_0$. Using the adjunction $F_S \dashv U_S$ gives the identification of mapping spaces
\[
  \mathrm{Map}_{\mathrm{Alg}_{\mathbb{E}_1}(\mathrm{LMod}_S(\mathcal{V}_A))}\!\left(L_{\mathbb{E}_2}(B_1, K_1),\; L_{\mathbb{E}_2}(B_2, K_2)\right) \;\simeq\; \mathrm{Map}_{\mathrm{Alg}_{\mathbb{E}_1}(\mathcal{V}_A)}\!\left(B_1,\; B_2 \widehat{\otimes}_A S\right),
\]
avoiding the noncontractible loop space fibers of $\mathrm{Alg}_{\mathbb{E}_2}(\mathcal{V}_A)_{S/}$ so that the same relative Hochschild vanishing argument applies to both bases.

\subsection{Perfectoid tilting via \texorpdfstring{$\mathbb{E}_1$}{E1}-Postnikov rigidity}
\label{subsec:perfectoid-tilting}

Throughout this subsection, we work in $\mathrm{Sp}$ with monoidal unit $\mathbb{S}$ and $\mathbb{k} = \mathrm{H}\mathbb{F}_p$, so that $\mathrm{Mod}_{\mathrm{H}\mathbb{F}_p}(\mathrm{Sp}) \simeq \mathcal{D}(\mathbb{F}_p)$; the corresponding $\mathcal{D}(\mathbb{Z})$ statements with $\mathbb{Z}$ and $\mathbb{F}_p$ are recorded in Theorem~\ref{thm:unified-tilting}\textup{(4)}.

Fix $\underline{A} = (A, \phi_A, j \colon J \to A, u_A, \sigma_A) \in \mathrm{PerfPrism}^{\mathrm{str}}(\mathrm{Sp}, \mathrm{H}\mathbb{F}_p)$ whose tilt $R = A \otimes_{\mathbb{S}} \mathrm{H}\mathbb{F}_p$ lies in $\mathrm{Sp}_{[0,0]}$, and write $R_0 = \pi_0(R)$. By Proposition~\ref{prop:concrete-prismatic-bases} and \cite[Thm.~1]{NY24}, the ring $R_0$ is a discrete perfect $\mathbb{F}_p$-algebra and $A \simeq W_{\mathrm{H}\mathbb{F}_p}(\mathrm{H}R_0) \simeq \mathbb{S}W(R_0)$, which is connective with $\pi_0(A) \cong W(R_0)$. Since the equivalence $\theta_A = (\phi_A^{-1})^*(u_A)^{-1} \colon A \to J$ trivializes $J$ in $\mathrm{Mod}_A(\mathrm{Sp})$, the endomorphism $j \circ \theta_A \colon A \to A$ corresponds to an element $\xi \in W(R_0)$ whose image $\bar{\xi} \in R_0$ modulo $p$ generates the ideal $I_{R_0} = \mathrm{im}(\pi_0(j \otimes_{\mathbb{S}} \mathrm{id}_{\mathrm{H}\mathbb{F}_p}) \colon \pi_0(J \otimes_{\mathbb{S}} \mathrm{H}\mathbb{F}_p) \to R_0) = (\bar{\xi}) \subset R_0$.
\begin{itemize}
  \item Write $\mathrm{PerfPrism}^{\mathrm{str}, \mathrm{disc}}_{\underline{A}}(\mathrm{Sp}, \mathrm{H}\mathbb{F}_p) \subset \mathrm{PerfPrism}^{\mathrm{str}}_{\underline{A}}(\mathrm{Sp}, \mathrm{H}\mathbb{F}_p)$ for the full subcategory spanned by objects $\underline{B}$ under $\underline{A}$ satisfying $B \otimes_{\mathbb{S}} \mathrm{H}\mathbb{F}_p \in \mathrm{Sp}_{[0,0]}$.
  \item Write $\mathrm{Perf}_{R_0}^{I_{R_0}\text{-}\mathrm{comp}} \subset \mathrm{CAlg}_R^{\mathrm{H}\mathbb{F}_p\text{-}\mathrm{perf}}(\mathrm{Sp})$ for the full subcategory spanned by discrete objects $\mathrm{H}R'_0$ where $R'_0$ is an $I_{R_0}$-adically complete perfect $R_0$-algebra.
  \item Write $\mathrm{Perfd}_S^{\mathbb{E}_2} \subset \mathrm{Alg}_{\mathbb{E}_1}(\mathrm{LMod}_S(\mathcal{V}_A))$ for the essential image of $\mathrm{PerfPrism}^{\mathrm{str}, \mathrm{disc}}_{\underline{A}}(\mathrm{Sp}, \mathrm{H}\mathbb{F}_p)$ under $L_{\mathbb{E}_2}$ from Definition~\ref{def:E2-left-leg}\textup{(3)}, where $S = A /\!/_{\mathbb{E}_2}^\wedge J$.
\end{itemize}

Set $S_0 = W(R_0)/\xi W(R_0)$. For any $p$-adically separated and complete commutative $S_0$-algebra $Q_0$, the composite $W(R_0) \twoheadrightarrow S_0 \to Q_0$ corresponds by the universal property of Witt vectors for $R_0 \in \mathrm{Perf}_{\mathbb{F}_p}$ to a unique ring homomorphism $\iota_{Q_0} \colon R_0 \to R'_0 = (Q_0/pQ_0)^\flat = \varprojlim_{\varphi} (Q_0/pQ_0)$ such that the Witt homomorphism $\theta_{Q_0} \colon W(R'_0) \to Q_0$ restricts along $W(\iota_{Q_0})$ to $W(R_0) \to Q_0$; write $[-]_{Q_0} \colon R'_0 \to Q_0$, $x \mapsto \theta_{Q_0}([x])$, for the Teichm\"uller map. We call $Q_0$ an \emph{integral perfectoid $S_0$-algebra}, and write $\mathrm{Perfd}_{S_0} \subset \mathrm{CRing}_{S_0}$ for the full subcategory spanned by such algebras, if $Q_0$ is $p$-adically separated and complete, the Frobenius endomorphism $\varphi(x) = x^p$ on $Q_0/pQ_0$ is surjective, the projection $\mathrm{pr}_0 \colon R'_0 \to Q_0/pQ_0$ has kernel $\bar{\xi} R'_0$ under $\iota_{Q_0}$, and $[-]_{Q_0}$ restricts to a surjection $R'_0[\bar{\xi}] \to Q_0[p]$. When $\bar{\xi}$ is a nonzerodivisor in $R'_0$, this torsion condition reduces to $Q_0[p] = 0$, whereas when $\xi = p$ so that $\bar{\xi} = 0$, it reduces to $Q_0 \in \mathrm{Perf}_{R_0}$.

The following lemma records the discrete algebraic properties of $(W(R'_0), (\xi))$ and the tilting characterization of $\mathrm{Perfd}_{S_0}$, building on \cite[Lem.~2.34, Thm.~3.10]{BS22}.

\begin{lemma}
\label{lem:discrete-perfectoid-prism}
Let $R_0 \in \mathrm{Perf}_{\mathbb{F}_p}$ and let $\xi \in W(R_0)$ be a distinguished element with $\bar{\xi} = \xi \bmod p$, $I_{R_0} = (\bar{\xi}) \subset R_0$, and $S_0 = W(R_0)/\xi W(R_0)$.
\begin{enumerate}
  \item[\textup{(1)}] For each $I_{R_0}$-adically complete perfect $R_0$-algebra $R'_0$ with $S'_0 = W(R'_0)/\xi W(R'_0)$, the element $\xi$ is a nonzerodivisor in $W(R'_0)$, the quotient $S'_0$ satisfies $S'_0[p^2] = S'_0[p]$ and $S'_0 \xrightarrow{\sim} \varprojlim_{m \ge 1} S'_0/p^m S'_0$, the discrete object $\mathrm{H}S'_0$ is $p$-complete in both $\mathrm{Sp}$ and $\mathcal{D}(\mathbb{Z})$, and the maps $R'_0 \xrightarrow{\varphi^{-n}} R'_0 \twoheadrightarrow R'_0/\bar{\xi} R'_0 \cong S'_0/pS'_0$ induce an $R_0$-algebra isomorphism $R'_0 \to (S'_0/pS'_0)^\flat$ with $\varprojlim^1_\varphi (S'_0/pS'_0) = 0$.
  \item[\textup{(2)}] A commutative $S_0$-algebra $Q_0$ belongs to $\mathrm{Perfd}_{S_0}$ if and only if $R'_0 = (Q_0/pQ_0)^\flat$ is an $I_{R_0}$-adically complete perfect $R_0$-algebra and the induced $S_0$-algebra homomorphism $\bar{\theta}_{Q_0} \colon W(R'_0)/\xi W(R'_0) \to Q_0$ is an isomorphism.
\end{enumerate}
\end{lemma}

\begin{proof}
For~\textup{(1)}, since $W(R'_0)$ is a $p$-torsion-free, $p$-adically separated and complete $\delta$-ring with reduced quotient $W(R'_0)/pW(R'_0) \cong R'_0$ and distinguished element $\xi$, \cite[Lem.~2.34]{BS22} shows that $\xi$ is a nonzerodivisor in $W(R'_0)$ and $S'_0[p^\infty] = S'_0[p]$, in particular $S'_0[p^2] = S'_0[p]$. Hence, $\mathrm{H}S'_0 \simeq \mathrm{cofib}(\xi \colon \mathrm{H}W(R'_0) \to \mathrm{H}W(R'_0))$ is $p$-complete in both $\mathrm{Sp}$ and $\mathcal{D}(\mathbb{Z})$, and the transition maps $\cdot p \colon S'_0[p^{m+1}] \to S'_0[p^m]$ vanish for all $m \ge 1$, giving $\varprojlim^1_m S'_0[p^m] = 0$ and $S'_0 \xrightarrow{\sim} \varprojlim_{m \ge 1} S'_0/p^m S'_0$. Under $S'_0/pS'_0 \cong R'_0/\bar{\xi} R'_0$, the Frobenius automorphism $\varphi$ of $R'_0$ induces ring isomorphisms $\alpha_n \colon R'_0/(\bar{\xi}^{p^n}) \to R'_0/(\bar{\xi})$, $x \bmod \bar{\xi}^{p^n} \mapsto \varphi^{-n}(x) \bmod \bar{\xi}$, carrying the surjective transition map $R'_0/(\bar{\xi}^{p^{n+1}}) \to R'_0/(\bar{\xi}^{p^n})$ to $\varphi \colon R'_0/(\bar{\xi}) \to R'_0/(\bar{\xi})$. Thus, $\varprojlim^1_\varphi (S'_0/pS'_0) = 0$, and $\bar{\xi}$-adic completeness $R'_0 \xrightarrow{\sim} \varprojlim_n R'_0/(\bar{\xi}^{p^n})$ gives $R'_0 \xrightarrow{\sim} (S'_0/pS'_0)^\flat$.

For~\textup{(2)}, given an $I_{R_0}$-adically complete perfect $R_0$-algebra $R'_0$, write $\xi = [\bar{\xi}] + p w$ in $W(R'_0)$. Dividing $\phi(\xi) - \xi^p = p\phi(w) - (([\bar{\xi}] + pw)^p - [\bar{\xi}]^p)$ by $p$ in $W(R'_0)$ gives $\delta(\xi) \equiv \phi(w) \pmod p$; since $\delta(\xi) \in W(R'_0)^\times$, we have $\bar{w} \in (R'_0)^\times$ and $w \in W(R'_0)^\times$. If $p b = \xi a$ in $W(R'_0)$ with $a = [a_0] + p a_1$, reducing modulo $p$ gives $a_0 \in R'_0[\bar{\xi}]$, so $[\bar{\xi}][a_0] = 0$, $p[a_0] = w^{-1}\xi[a_0] \in \xi W(R'_0)$, and canceling $p$ from $p b = ([\bar{\xi}] + p w)([a_0] + p a_1)$ gives $b = w[a_0] + \xi a_1 \equiv [\bar{w} a_0] \pmod{\xi W(R'_0)}$ with $\bar{w} a_0 \in R'_0[\bar{\xi}]$. Combined with~\textup{(1)}, this shows $S'_0 \in \mathrm{Perfd}_{S_0}$. Conversely, let $Q_0 \in \mathrm{Perfd}_{S_0}$. Surjectivity of $\varphi$ on $Q_0/pQ_0$ implies surjectivity of $\mathrm{pr}_n = \mathrm{pr}_0 \circ \varphi^{-n} \colon R'_0 \to Q_0/pQ_0$ with $\ker(\mathrm{pr}_n) = \varphi^n(\bar{\xi} R'_0) = \bar{\xi}^{p^n} R'_0$ for each $n \ge 0$, so $R'_0 \xrightarrow{\sim} \varprojlim_n R'_0/\bar{\xi}^{p^n} R'_0$ is $I_{R_0}$-adically complete. Since $\theta_{Q_0}(\xi) = 0$, $\theta_{Q_0}$ factors through an $S_0$-algebra homomorphism $\bar{\theta}_{Q_0} \colon S'_0 \to Q_0$ whose reduction $R'_0/\bar{\xi} R'_0 \to Q_0/pQ_0$ modulo $p$ is an isomorphism; $p$-adic completeness of $S'_0$ and $p$-adic separatedness of $Q_0$ imply that $\bar{\theta}_{Q_0}$ is surjective. For each $r \in R'_0[\bar{\xi}]$, we have $\xi[r] = p w[r]$ in $W(R'_0)$, so $[r]_{S'_0} \in S'_0[p]$ maps to $[r]_{Q_0}$, and surjectivity of $[-]_{Q_0} \colon R'_0[\bar{\xi}] \to Q_0[p]$ implies surjectivity of $\bar{\theta}_{Q_0}|_{S'_0[p]} \colon S'_0[p] \to Q_0[p]$. Applying the snake lemma to multiplication by $p$ on $0 \to K \to S'_0 \to Q_0 \to 0$ gives $K/pK = 0$, whence $K \subset \bigcap_{m \ge 1} p^m S'_0 = 0$ and $\bar{\theta}_{Q_0} \colon S'_0 \xrightarrow{\sim} Q_0$.
\end{proof}

For any $Q \in \mathrm{Alg}_{\mathbb{E}_1}(\mathrm{LMod}_S(\mathcal{V}_A))$ with connective $U_S(Q)$ such that $\tau_{\le 0}(U_S(Q) \otimes_{\mathbb{S}} \mathrm{H}\mathbb{F}_p)$ is commutative in $\mathrm{Sp}_{[0,0]}$, let $(\tau_{\le 0}(U_S(Q) \otimes_{\mathbb{S}} \mathrm{H}\mathbb{F}_p))^\flat = \varprojlim_{\varphi} \tau_{\le 0}(U_S(Q) \otimes_{\mathbb{S}} \mathrm{H}\mathbb{F}_p)$ denote its tilt in $\mathrm{CAlg}_{\mathrm{H}\mathbb{F}_p}(\mathrm{Sp})$ along $\varphi(x) = x^p$, and define
\[
  A_{\mathrm{inf}, \mathrm{H}\mathbb{F}_p}(Q) \;=\; W_{\mathrm{H}\mathbb{F}_p}\!\left(\left(\tau_{\le 0}(U_S(Q) \otimes_{\mathbb{S}} \mathrm{H}\mathbb{F}_p)\right)^\flat\right),
\]
equipped whenever $(\tau_{\le 0}(U_S(Q) \otimes_{\mathbb{S}} \mathrm{H}\mathbb{F}_p))^\flat \in \mathrm{Perf}_{R_0}^{I_{R_0}\text{-}\mathrm{comp}}$ with the induced prism structure $(j \otimes_A \mathrm{id}, u_A \otimes_A \mathrm{id}, \sigma_A \otimes_A \mathrm{id})$. Define $A_{\mathrm{inf}, \mathbb{F}_p}$ analogously in $\mathcal{D}(\mathbb{Z})$.

\begin{lemma}
\label{lem:E1-postnikov-hochschild}
Let $\underline{A} = (A, \phi_A, j \colon J \to A, u_A, \sigma_A) \in \mathrm{PerfPrism}^{\mathrm{str}}(\mathrm{Sp}, \mathrm{H}\mathbb{F}_p)$ have discrete tilt $R = \mathrm{H}R_0$, let $\underline{B}_1 \in \mathrm{PerfPrism}^{\mathrm{str}, \mathrm{disc}}_{\underline{A}}(\mathrm{Sp}, \mathrm{H}\mathbb{F}_p)$ have tilt $\mathrm{H}R_1$, and set $\mathcal{M}_A = \mathrm{Mod}_A(\mathrm{Sp})$.
\begin{enumerate}
  \item[\textup{(1)}] The relative bimodule object $X = L_{B_1/A}^{\mathbb{E}_1} \otimes_{B_1 \otimes_A B_1} B_1 \in \mathrm{Mod}_{B_1}(\mathrm{Sp})_{\ge 0}$ satisfies $X^\wedge_p \simeq 0$.
  \item[\textup{(2)}] For any $p$-complete connective object $Q \in \mathrm{Alg}_{\mathbb{E}_1}(\mathcal{M}_A)$ such that $\pi_0(Q)$ is commutative and the left and right actions of $\pi_0(Q)$ on $\pi_m(Q)$ coincide for all $m \ge 1$, passing to $\pi_0$ induces an equivalence
  \[
    \mathrm{Map}_{\mathrm{Alg}_{\mathbb{E}_1}(\mathcal{M}_A)}(B_1, Q) \;\xrightarrow{\;\sim\;}\; \mathrm{Hom}_{\mathrm{CRing}_{W(R_0)}}\!\left(W(R_1),\; \pi_0(Q)\right).
  \]
\end{enumerate}
The same statements hold over $(\mathcal{D}(\mathbb{Z}), \mathbb{F}_p)$ with $\mathcal{D}(\mathbb{Z})$ and $\mathbb{F}_p$ in place of $\mathrm{Sp}$ and $\mathrm{H}\mathbb{F}_p$.
\end{lemma}

\begin{proof}
For~\textup{(1)}, from the fiber sequence $L_{B_1/A}^{\mathbb{E}_1} \to B_1 \otimes_A B_1 \xrightarrow{\mu_{B_1}} B_1$ \cite[Thm.~7.3.5.1]{HA} and surjectivity of $\pi_0(\mu_{B_1})$, we have $X \in \mathrm{Sp}_{\ge 0}$ and $X \simeq \Sigma^{-1}\mathrm{cofib}(B_1 \to \mathrm{HH}^{\mathrm{Sp}}(B_1/A))$ with $\mathrm{HH}^{\mathrm{Sp}}(B_1/A) = B_1 \otimes_{B_1 \otimes_A B_1} B_1$. In $\mathrm{CAlg}(\mathcal{D}(\mathbb{F}_p))$, set $C = \mathrm{H}R_1 \otimes_{\mathrm{H}R_0} \mathrm{H}R_1$ and $D = \mathrm{HH}^{\mathrm{Sp}}(B_1/A) \otimes_{\mathbb{S}} \mathrm{H}\mathbb{F}_p \simeq \mathrm{H}R_1 \otimes_C \mathrm{H}R_1$. Since $L_{\mathrm{H}R_0/\mathrm{H}\mathbb{F}_p}^{\mathbb{E}_\infty} \simeq 0$ and $L_{\mathrm{H}R_1/\mathrm{H}\mathbb{F}_p}^{\mathbb{E}_\infty} \simeq 0$ \cite[Lem.~5.2.8]{Lur18}, relative tensor products compute pushouts in $\mathrm{CAlg}(\mathcal{D}(\mathbb{F}_p))$ \cite[Prop.~3.2.4.7]{HA}, so transitivity and pushout base change \cite[Prop.~7.3.3.6, Prop.~7.3.3.7]{HA} applied successively to $\mathrm{H}R_0 \to \mathrm{H}R_1$, $C \to \mathrm{H}R_1$, and $\mu_D \colon D \to \mathrm{H}R_1$ give $L_{\mathrm{H}R_1/D}^{\mathbb{E}_\infty} \simeq 0$. Since $\pi_0(\mu_D) \colon R_1 \otimes_{R_1 \otimes_{R_0} R_1} R_1 \to R_1$ is an isomorphism, $\mathrm{cofib}(\mu_D) \in \mathcal{D}(\mathbb{F}_p)_{\ge 2}$ vanishes by the Hurewicz theorem for $\mathbb{E}_\infty$-algebras \cite[Cor.~7.4.3.2]{HA}, so $X \otimes_{\mathbb{S}} \mathrm{H}\mathbb{F}_p \simeq 0$. By Lemma~\ref{lem:connective-nakayama}\textup{(1)}, $X^\wedge_p \simeq 0$.

For~\textup{(2)}, climb the Postnikov tower $Q \xrightarrow{\sim} \varprojlim_{m \ge 0} \tau_{\le m} Q$ in $\mathrm{Alg}_{\mathbb{E}_1}(\mathcal{M}_A)$. Since $Q$ is $p$-complete in $\mathrm{Sp}$, we have $\underline{\mathrm{Hom}}_{\mathbb{S}}(\mathbb{S}[1/p], Q) \simeq 0$, so Milnor's exact sequence shows that each Eilenberg--MacLane object $\mathrm{H}\pi_m(Q)$ is $p$-complete in $\mathrm{Sp}$. For each $m \ge 1$, the truncation $\tau_{\le m} Q \to \tau_{\le m-1} Q$ is a square-zero extension in $\mathrm{Alg}_{\mathbb{E}_1}(\mathcal{M}_A)$ classified by a derivation into $\Sigma^{m+1}\mathrm{H}\pi_m(Q)$ \cite[Cor.~7.4.1.28, Rem.~7.4.1.29]{HA}. Fix $g \in \mathrm{Map}_{\mathrm{Alg}_{\mathbb{E}_1}(\mathcal{M}_A)}(B_1, \tau_{\le m-1} Q)$. Since $B_1 \in \mathrm{CAlg}(\mathcal{M}_A)$, we have $\mathrm{BMod}_{B_1}(\mathcal{M}_A) \simeq \mathrm{Mod}_{B_1 \otimes_A B_1}(\mathrm{Sp})$ \cite[Prop.~4.6.3.11]{HA}, with heart $\mathrm{Mod}_{W(R_1) \otimes_{W(R_0)} W(R_1)}(\mathrm{Ab})$ \cite[Prop.~7.1.1.13]{HA}. Since the left and right actions of $\pi_0(Q)$ on $\pi_m(Q)$ coincide, we have $g^*(\mathrm{H}\pi_m(Q)) \simeq \mu_{B_1}^*(M_m)$ for a $p$-complete object $M_m \in \mathrm{Mod}_{B_1}(\mathrm{Sp})_{[0,0]}$. By $-\otimes_{B_1 \otimes_A B_1} B_1 \dashv \mu_{B_1}^*$ and part~\textup{(1)},
\[
  \mathrm{Map}_{\mathrm{BMod}_{B_1}(\mathcal{M}_A)}\!\left(L_{B_1/A}^{\mathbb{E}_1},\; \Sigma^r g^*(\mathrm{H}\pi_m(Q))\right)
  \;\simeq\; \mathrm{Map}_{\mathrm{Mod}_{B_1}(\mathrm{Sp})}\!\left(X,\; \Sigma^r M_m\right)
  \;\simeq\; *
\]
for all $m \ge 1$ and $r \in \mathbb{Z}$. Passing to $\varprojlim_m$ therefore gives $\mathrm{Map}_{\mathrm{Alg}_{\mathbb{E}_1}(\mathcal{M}_A)}(B_1, Q) \xrightarrow{\sim} \mathrm{Map}_{\mathrm{Alg}_{\mathbb{E}_1}(\mathcal{M}_A)}(B_1, \tau_{\le 0} Q) \cong \mathrm{Hom}_{\mathrm{CRing}_{W(R_0)}}(W(R_1), \pi_0(Q))$. The same proof holds verbatim in $\mathcal{D}(\mathbb{Z})$ with $\mathbb{Z}$ and $\mathbb{F}_p$.
\end{proof}

\begin{theorem}
\label{thm:unified-tilting}
Let $\underline{A} = (A, \phi_A, j \colon J \to A, u_A, \sigma_A) \in \mathrm{PerfPrism}^{\mathrm{str}}(\mathrm{Sp}, \mathrm{H}\mathbb{F}_p)$ have discrete tilt $R = \mathrm{H}R_0$ and $p$-complete free $\mathbb{E}_2$-quotient $S = A /\!/_{\mathbb{E}_2}^\wedge J$.
\begin{enumerate}
  \item[\textup{(1)}] The functors $L_{\mathbb{E}_2}$ and $R_{\mathrm{tilt}}$ restrict to equivalences of $\infty$-categories
  \[
    \mathrm{Perfd}_S^{\mathbb{E}_2} \;\xleftarrow[\;\sim\;]{\;L_{\mathbb{E}_2}\;}\; \mathrm{PerfPrism}^{\mathrm{str}, \mathrm{disc}}_{\underline{A}}(\mathrm{Sp}, \mathrm{H}\mathbb{F}_p) \;\xrightarrow[\;\sim\;]{\;R_{\mathrm{tilt}}\;}\; \mathrm{Perf}_{R_0}^{I_{R_0}\text{-}\mathrm{comp}},
  \]
  and $\pi_0 \circ U_S$ induces an equivalence of $\infty$-categories $\mathrm{Perfd}_S^{\mathbb{E}_2} \to \mathrm{Perfd}_{S_0}$.
  \item[\textup{(2)}] On $\mathrm{Perfd}_S^{\mathbb{E}_2}$, the functor $A_{\mathrm{inf}, \mathrm{H}\mathbb{F}_p}$ is quasi-inverse to $L_{\mathbb{E}_2}$.
  \item[\textup{(3)}] An object $Q \in \mathrm{Alg}_{\mathbb{E}_1}(\mathrm{LMod}_S(\mathcal{V}_A))$ belongs to $\mathrm{Perfd}_S^{\mathbb{E}_2}$ if and only if $U_S(Q)$ is discrete and $\pi_0(U_S(Q)) \in \mathrm{Perfd}_{S_0}$ via $\pi_0$ of the unit map $S \to Q$.
  \item[\textup{(4)}] For any $\underline{A}_{\mathbb{Z}} = (A_{\mathbb{Z}}, \phi_{A_{\mathbb{Z}}}, j_{\mathbb{Z}} \colon J_{\mathbb{Z}} \to A_{\mathbb{Z}}, u_{A_{\mathbb{Z}}}, \sigma_{A_{\mathbb{Z}}}) \in \mathrm{PerfPrism}^{\mathrm{str}}(\mathcal{D}(\mathbb{Z}), \mathbb{F}_p)$ with discrete tilt $R = \mathrm{H}R_0$, quotient $S_{\mathbb{Z}} = A_{\mathbb{Z}} /\!/_{\mathbb{E}_2}^\wedge J_{\mathbb{Z}}$, and $S_0 = \pi_0(S_{\mathbb{Z}})$, the analogues of \textup{(1)} and \textup{(2)} hold with $A_{\mathrm{inf}, \mathbb{F}_p}$. For any $Q \in \mathrm{Alg}_{\mathbb{E}_1}(\mathrm{LMod}_{S_{\mathbb{Z}}}(\mathcal{V}_{A_{\mathbb{Z}}}))$ with connective $U_{S_{\mathbb{Z}}}(Q)$ and $Q_0 = \pi_0(U_{S_{\mathbb{Z}}}(Q)) \in \mathrm{Perfd}_{S_0}$ such that the left and right actions of $Q_0$ on $\pi_m(U_{S_{\mathbb{Z}}}(Q))$ coincide for all $m \ge 1$, the homomorphism $\theta_{Q_0}$ lifts uniquely up to contractible choice to a morphism $\vartheta_Q \colon L_{\mathbb{E}_2}(A_{\mathrm{inf}, \mathbb{F}_p}(Q)) \to Q$ inducing an isomorphism on $\pi_0$. An object $Q \in \mathrm{Alg}_{\mathbb{E}_1}(\mathrm{LMod}_{S_{\mathbb{Z}}}(\mathcal{V}_{A_{\mathbb{Z}}}))$ belongs to $\mathrm{Perfd}_{S_{\mathbb{Z}}}^{\mathbb{E}_2}$ if and only if it satisfies these conditions and $\vartheta_Q$ is an equivalence; no nonzero object of $\mathrm{Perfd}_{S_{\mathbb{Z}}}^{\mathbb{E}_2}$ is discrete.
\end{enumerate}
\end{theorem}

\begin{proof}
We prove \textup{(1)} and \textup{(2)} in $\mathrm{Sp}$, noting the two points where the same proof applies to $\mathcal{D}(\mathbb{Z})$ for \textup{(4)}.

For~\textup{(1)}, by Proposition~\ref{prop:concrete-prismatic-bases}\textup{(2)}, forgetting the $B\mathbb{Z}$-action and applying $\pi_0((-) \otimes_{\mathbb{S}} \mathrm{H}\mathbb{F}_p)$ induces an equivalence $\mathcal{B}_{\mathrm{perf}} \to \mathcal{E} \to \mathrm{Perf}_{\mathbb{F}_p}$. Passing to slice categories under $(A, \phi_A) \mapsto R_0$ and combining with full faithfulness of $U_{\mathrm{alg}, \underline{A}/}$ from Corollary~\ref{cor:cocartesian-rigidity} shows that $R_{\mathrm{tilt}}$ is fully faithful on $\mathrm{PerfPrism}^{\mathrm{str}, \mathrm{disc}}_{\underline{A}}(\mathrm{Sp}, \mathrm{H}\mathbb{F}_p)$.

We identify the essential image of $R_{\mathrm{tilt}}$ with $\mathrm{Perf}_{R_0}^{I_{R_0}\text{-}\mathrm{comp}}$. For any $B' \simeq W_{\mathrm{H}\mathbb{F}_p}(\mathrm{H}R'_0) \in \mathcal{E}$ under $A$ with $J_{B'} = J \otimes_A B'$, Lemma~\ref{lem:auto-completeness}\textup{(1)} ensures that $B'$ is $p$-complete, so $(p, J_{B'})$-completeness of $B'$ is equivalent to $\xi$-completeness $B' \xrightarrow{\sim} \varprojlim_n B'/\xi^n$, and, hence, to the vanishing of $T_\xi(B') = \varprojlim(\cdots \xrightarrow{\xi} B' \xrightarrow{\xi} B')$. If $\underline{B}' \in \mathrm{PerfPrism}^{\mathrm{str}, \mathrm{disc}}_{\underline{A}}(\mathrm{Sp}, \mathrm{H}\mathbb{F}_p)$, then $J_{B'} \xrightarrow{\sim} K'$ by Theorem~\ref{thm:uncond-rigidity}, so $T_\xi(B') \simeq 0$ by Lemma~\ref{lem:auto-completeness}\textup{(2)}. Since $\pi_{-1}(B') = 0$, Milnor's exact sequence gives $\varprojlim_\xi W(R'_0) = 0$ and $\varprojlim^1_\xi W(R'_0) = 0$; hence, $\mathrm{H}W(R'_0)$ is $\xi$-complete in $\mathcal{D}(\mathbb{Z})$, and $\mathrm{H}W(R'_0)/p \simeq \mathrm{H}R'_0$ is $\bar{\xi}$-complete. Since $R'_0$ is perfect and therefore reduced, $\ker(\bar{\xi}^n \colon R'_0 \to R'_0) = R'_0[\bar{\xi}]$ has zero transition map $\cdot \bar{\xi}$ as $n$ varies, so $\bar{\xi}$-completeness of $\mathrm{H}R'_0$ is equivalent to ordinary $\bar{\xi}$-adic completeness $R'_0 \xrightarrow{\sim} \varprojlim_n R'_0/(\bar{\xi}^n)$. Conversely, for any $\mathrm{H}R'_0 \in \mathrm{Perf}_{R_0}^{I_{R_0}\text{-}\mathrm{comp}}$, set $(B', \phi_{B'}) = W_{\mathrm{H}\mathbb{F}_p}(\mathrm{H}R'_0)$ under $(A, \phi_A)$. Reversing the implication above shows that $\mathrm{H}W(R'_0) \simeq \varprojlim_m \mathrm{H}(W(R'_0)/p^m)$ is $\xi$-complete in $\mathcal{D}(\mathbb{Z})$; for each $q \ge 1$, the group $\pi_q(B') \cong \pi_q(\mathbb{S}_p) \otimes_{\mathbb{Z}_p} W(R'_0)$ is derived $\xi$-complete since $\pi_q(\mathbb{S}_p)$ is finitely presented over $\mathbb{Z}_p$, while in $\mathcal{D}(\mathbb{Z})$ these higher homotopy groups vanish. Thus, $T_\xi(B') \simeq 0$ by Milnor's exact sequence, and equipping $(B', \phi_{B'})$ with $(j \otimes_A \mathrm{id}_{B'}, u_A \otimes_A \mathrm{id}_{B'}, \sigma_A \otimes_A \mathrm{id}_{B'})$ produces an object of $\mathrm{PerfPrism}^{\mathrm{str}, \mathrm{disc}}_{\underline{A}}(\mathrm{Sp}, \mathrm{H}\mathbb{F}_p)$ mapping to $\mathrm{H}R'_0$ under $R_{\mathrm{tilt}}$.

To prove full faithfulness of the left leg $L_{\mathbb{E}_2}$, let $\underline{B}_1, \underline{B}_2 \in \mathrm{PerfPrism}^{\mathrm{str}, \mathrm{disc}}_{\underline{A}}(\mathrm{Sp}, \mathrm{H}\mathbb{F}_p)$ have tilts $\mathrm{H}R_i = B_i \otimes_{\mathbb{S}} \mathrm{H}\mathbb{F}_p$ for $i = 1, 2$, and set $\mathcal{M}_A = \mathrm{Mod}_A(\mathrm{Sp})$, $S_i = W(R_i)/\xi W(R_i)$, and $Q_2 = B_2 \widehat{\otimes}_A S \in \mathrm{Alg}_{\mathbb{E}_2}(\mathcal{V}_A)$. By Corollary~\ref{cor:cocartesian-rigidity} and Proposition~\ref{prop:concrete-prismatic-bases}\textup{(2)}, forgetting prism data and the $B\mathbb{Z}$-action gives an equivalence $\mathrm{Map}_{\mathrm{PerfPrism}^{\mathrm{str}, \mathrm{disc}}_{\underline{A}}(\mathrm{Sp}, \mathrm{H}\mathbb{F}_p)}(\underline{B}_1, \underline{B}_2) \to \mathrm{Map}_{\mathrm{CAlg}(\mathcal{V}_A)}(B_1, B_2)$. Under the adjunction $F_S \dashv U_S$ of Definition~\ref{def:E2-left-leg}\textup{(2)} and the fully faithful inclusion $\mathrm{Alg}_{\mathbb{E}_1}(\mathcal{V}_A) \to \mathrm{Alg}_{\mathbb{E}_1}(\mathcal{M}_A)$, the map on morphism spaces induced by $L_{\mathbb{E}_2}$ identifies with
\[
  \Phi_{1,2} \colon \mathrm{Map}_{\mathrm{CAlg}(\mathcal{V}_A)}(B_1, B_2) \longrightarrow \mathrm{Map}_{\mathrm{Alg}_{\mathbb{E}_1}(\mathcal{M}_A)}(B_1, Q_2)
\]
induced by postcomposition with $B_2 \to B_2 \widehat{\otimes}_A S = Q_2$. By Theorem~\ref{thm:uncond-rigidity}, $Q_2 \simeq B_2 /\!/_{\mathbb{E}_2}^\wedge K_2 = (\widetilde{Q}_2)^\wedge_p$, where $\widetilde{Q}_2 = B_2 /\!/_{\mathbb{E}_2} K_2 \in \mathrm{Alg}_{\mathbb{E}_2}(\mathrm{Mod}_{B_2}(\mathrm{Sp}))$ is connective; testing against discrete commutative $W(R_2)$-algebras gives $\pi_0(\widetilde{Q}_2) \cong S_2$. Since $\mathrm{H}S_2$ is $p$-complete in $\mathrm{Sp}$ by Lemma~\ref{lem:discrete-perfectoid-prism}\textup{(1)}, Lemma~\ref{lem:connective-nakayama}\textup{(2)} implies that $Q_2 \in \mathrm{Sp}_{\ge 0}$ with $\pi_0(Q_2) \cong S_2$. Since $Q_2$ is a $p$-complete $\mathbb{E}_2$-algebra, $\pi_*(Q_2)$ is graded commutative; applying Lemma~\ref{lem:E1-postnikov-hochschild}\textup{(2)} and Lemma~\ref{lem:discrete-perfectoid-prism}\textup{(1)} therefore gives
\begin{align*}
  \mathrm{Map}_{\mathrm{Alg}_{\mathbb{E}_1}(\mathcal{M}_A)}(B_1, Q_2)
  &\;\xrightarrow{\;\sim\;}\; \mathrm{Hom}_{\mathrm{CRing}_{W(R_0)}}(W(R_1), S_2) \\
  &\;\cong\; \mathrm{Hom}_{\mathrm{CRing}_{R_0}}\!\left(R_1, (S_2/pS_2)^\flat\right)
  \;\xleftarrow{\;\sim\;}\; \mathrm{Hom}_{\mathrm{CRing}_{R_0}}(R_1, R_2).
\end{align*}
Hence, $\Phi_{1,2}$ is an equivalence, so $L_{\mathbb{E}_2}$ is an equivalence onto $\mathrm{Perfd}_S^{\mathbb{E}_2}$, and $\pi_0 \circ U_S$ induces a fully faithful functor $\mathrm{Perfd}_S^{\mathbb{E}_2} \to \mathrm{Perfd}_{S_0}$, which is essentially surjective by Lemma~\ref{lem:discrete-perfectoid-prism}\textup{(2)}.

To prove~\textup{(2)}, write $Q$ as shorthand for $U_S(Q) \in \mathrm{Alg}_{\mathbb{E}_1}(\mathcal{V}_A)$. For each $Q \simeq L_{\mathbb{E}_2}(\underline{B}) \in \mathrm{Perfd}_S^{\mathbb{E}_2}$ with $R_{\mathrm{tilt}}(\underline{B}) = \mathrm{H}R'_0$ and $S'_0 = W(R'_0)/\xi W(R'_0)$, we have $Q \in \mathrm{Sp}_{\ge 0}$ with $\pi_0(Q) \cong S'_0$, so $\tau_{\le 0}(Q \otimes_{\mathbb{S}} \mathrm{H}\mathbb{F}_p) \simeq \mathrm{H}(S'_0/pS'_0) \cong \mathrm{H}(R'_0/\bar{\xi} R'_0)$ defines a functor $\mathrm{Perfd}_S^{\mathbb{E}_2} \to \mathrm{CAlg}_{\mathrm{H}\mathbb{F}_p}(\mathrm{Sp}_{[0,0]})$ carrying the natural Frobenius endomorphism $\varphi$. Since $\mathrm{CAlg}_{\mathrm{H}\mathbb{F}_p}(\mathrm{Sp}) \to \mathrm{Mod}_{\mathrm{H}\mathbb{F}_p}(\mathrm{Sp})$ preserves limits, Lemma~\ref{lem:discrete-perfectoid-prism}\textup{(1)} shows that $(\tau_{\le 0}(Q \otimes_{\mathbb{S}} \mathrm{H}\mathbb{F}_p))^\flat$ is discrete and naturally equivalent to $R_{\mathrm{tilt}}(\underline{B})$ in $\mathrm{Fun}(B\mathbb{Z}, \mathrm{CAlg}_{\mathrm{H}\mathbb{F}_p}(\mathrm{Sp}))_{\mathrm{H}R_0/}$. Applying $W_{\mathrm{H}\mathbb{F}_p}$ gives a natural equivalence $(B, \phi_B) \to A_{\mathrm{inf}, \mathrm{H}\mathbb{F}_p}(L_{\mathbb{E}_2}(\underline{B}))$ in $\mathrm{Fun}(B\mathbb{Z}, \mathrm{CAlg}(\mathrm{Sp}))_{(A, \phi_A)/}$, which lifts uniquely by Corollary~\ref{cor:cocartesian-rigidity} to a natural equivalence $\mathrm{id} \to A_{\mathrm{inf}, \mathrm{H}\mathbb{F}_p} \circ L_{\mathbb{E}_2}$ in $\mathrm{PerfPrism}^{\mathrm{str}, \mathrm{disc}}_{\underline{A}}(\mathrm{Sp}, \mathrm{H}\mathbb{F}_p)$, so $A_{\mathrm{inf}, \mathrm{H}\mathbb{F}_p}$ is quasi-inverse to $L_{\mathbb{E}_2}$.

For~\textup{(3)}, each $\underline{B}' \in \mathrm{PerfPrism}^{\mathrm{str}, \mathrm{disc}}_{\underline{A}}(\mathrm{Sp}, \mathrm{H}\mathbb{F}_p)$ satisfies $U_S(L_{\mathbb{E}_2}(\underline{B}')) \simeq B' /\!/_{\mathbb{E}_2}^\wedge K' \simeq \mathrm{H}S'_0$ by \cite[Thm.~1.13]{Mao23}, which is discrete with $S'_0 \in \mathrm{Perfd}_{S_0}$. Conversely, if $Q \in \mathrm{Alg}_{\mathbb{E}_1}(\mathrm{LMod}_S(\mathcal{V}_A))$ has discrete $U_S(Q)$ with $Q_0 = \pi_0(U_S(Q)) \in \mathrm{Perfd}_{S_0}$, then $\tau_{\le 0}(U_S(Q) \otimes_{\mathbb{S}} \mathrm{H}\mathbb{F}_p) \simeq \mathrm{H}(Q_0/pQ_0)$ has $\varprojlim^1_\varphi (Q_0/pQ_0) = 0$ by surjectivity of $\varphi$ on $Q_0/pQ_0$. Thus, $(\tau_{\le 0}(U_S(Q) \otimes_{\mathbb{S}} \mathrm{H}\mathbb{F}_p))^\flat \simeq \mathrm{H}R'_0 \in \mathrm{Perf}_{R_0}^{I_{R_0}\text{-}\mathrm{comp}}$ by Lemma~\ref{lem:discrete-perfectoid-prism}\textup{(2)}, defining $A_{\mathrm{inf}, \mathrm{H}\mathbb{F}_p}(Q) \in \mathrm{PerfPrism}^{\mathrm{str}, \mathrm{disc}}_{\underline{A}}(\mathrm{Sp}, \mathrm{H}\mathbb{F}_p)$ with underlying algebra $B' = W_{\mathrm{H}\mathbb{F}_p}(\mathrm{H}R'_0)$. By Lemma~\ref{lem:E1-postnikov-hochschild}\textup{(2)}, $\mathrm{Map}_{\mathrm{Alg}_{\mathbb{E}_1}(\mathcal{V}_A)}(B', U_S(Q)) \xrightarrow{\sim} \mathrm{Hom}_{\mathrm{CRing}_{W(R_0)}}(W(R'_0), Q_0)$; lifting $\theta_{Q_0}$ and passing to its adjoint under $F_S \dashv U_S$ produces a morphism $\vartheta_Q \colon L_{\mathbb{E}_2}(A_{\mathrm{inf}, \mathrm{H}\mathbb{F}_p}(Q)) \to Q$ in $\mathrm{Alg}_{\mathbb{E}_1}(\mathrm{LMod}_S(\mathcal{V}_A))$ inducing the isomorphism $\bar{\theta}_{Q_0} \colon S'_0 \to Q_0$ of Lemma~\ref{lem:discrete-perfectoid-prism}\textup{(2)} on $\pi_0$ between discrete objects. By conservativity of the forgetful functor $\mathrm{Alg}_{\mathbb{E}_1}(\mathrm{LMod}_S(\mathcal{V}_A)) \to \mathrm{Sp}$, the morphism $\vartheta_Q$ is an equivalence, so $Q \in \mathrm{Perfd}_S^{\mathbb{E}_2}$.

For~\textup{(4)}, the proofs of~\textup{(1)} and~\textup{(2)} apply verbatim in $\mathcal{D}(\mathbb{Z})$ with $\mathbb{Z}$, $\mathbb{F}_p$, and $A_{\mathrm{inf}, \mathbb{F}_p}$. For any $Q \in \mathrm{Alg}_{\mathbb{E}_1}(\mathrm{LMod}_{S_{\mathbb{Z}}}(\mathcal{V}_{A_{\mathbb{Z}}}))$ with connective $U_{S_{\mathbb{Z}}}(Q)$ and $Q_0 = \pi_0(U_{S_{\mathbb{Z}}}(Q)) \in \mathrm{Perfd}_{S_0}$, we have $\tau_{\le 0}(U_{S_{\mathbb{Z}}}(Q) \otimes_{\mathbb{Z}} \mathbb{F}_p) \simeq \mathrm{H}(Q_0/pQ_0)$ and, hence, $A_{\mathrm{inf}, \mathbb{F}_p}(Q) \in \mathrm{PerfPrism}^{\mathrm{str}, \mathrm{disc}}_{\underline{A}_{\mathbb{Z}}}(\mathcal{D}(\mathbb{Z}), \mathbb{F}_p)$ as above. Whenever the left and right actions of $Q_0$ on $\pi_m(U_{S_{\mathbb{Z}}}(Q))$ coincide for all $m \ge 1$, Lemma~\ref{lem:E1-postnikov-hochschild}\textup{(2)} lifts $\theta_{Q_0}$ uniquely up to contractible choice to $\vartheta_Q \colon L_{\mathbb{E}_2}(A_{\mathrm{inf}, \mathbb{F}_p}(Q)) \to Q$ inducing the isomorphism $\bar{\theta}_{Q_0}$ on $\pi_0$. Necessity of these conditions and of invertibility of $\vartheta_Q$ for membership in $\mathrm{Perfd}_{S_{\mathbb{Z}}}^{\mathbb{E}_2}$ follows from~\textup{(1)}--\textup{(2)} and graded commutativity of the $\mathbb{E}_2$-algebra $B' \widehat{\otimes}_{A_{\mathbb{Z}}} S_{\mathbb{Z}}$, while sufficiency is immediate since $L_{\mathbb{E}_2}(A_{\mathrm{inf}, \mathbb{F}_p}(Q)) \in \mathrm{Perfd}_{S_{\mathbb{Z}}}^{\mathbb{E}_2}$. Finally, for any nonzero $Q \simeq L_{\mathbb{E}_2}(\underline{B}') \in \mathrm{Perfd}_{S_{\mathbb{Z}}}^{\mathbb{E}_2}$, we have $R'_0 \neq 0$ and, hence, $S'_0/pS'_0 \cong R'_0/\bar{\xi} R'_0 \neq 0$ by $\bar{\xi}$-adic separatedness of $R'_0$. Under $\mathcal{D}(\mathbb{Z}) \simeq \mathrm{Mod}_{\mathrm{H}\mathbb{Z}}(\mathrm{Sp})$, where $U_{S_{\mathbb{Z}}}(Q) \simeq (\mathrm{H}S'_0 \otimes_{\mathbb{S}} \mathrm{H}\mathbb{Z})^\wedge_p$, dualizability of $\mathrm{H}\mathbb{F}_p$ in $\mathrm{Mod}_{\mathrm{H}\mathbb{Z}}(\mathrm{Sp})$ gives $U_{S_{\mathbb{Z}}}(Q) \otimes_{\mathrm{H}\mathbb{Z}} \mathrm{H}\mathbb{F}_p \simeq \mathrm{H}S'_0 \otimes_{\mathbb{S}} \mathrm{H}\mathbb{F}_p \simeq \mathrm{H}S'_0 \otimes_{\mathrm{H}\mathbb{Z}} (\mathrm{H}\mathbb{Z} \otimes_{\mathbb{S}} \mathrm{H}\mathbb{F}_p)$. Since $\mathbb{Z}$ has global dimension $1$ and $\pi_{2p-2}(\mathrm{H}\mathbb{Z} \otimes_{\mathbb{S}} \mathrm{H}\mathbb{F}_p) \cong \mathbb{F}_p$, generated by $\zeta_1^2$ for $p = 2$ and $\xi_1$ for odd $p$, the shift $\Sigma^{2p-2}\mathrm{H}\mathbb{F}_p$ splits off $\mathrm{H}\mathbb{Z} \otimes_{\mathbb{S}} \mathrm{H}\mathbb{F}_p$ in $\mathcal{D}(\mathbb{Z})$, so $\pi_{2p-2}(U_{S_{\mathbb{Z}}}(Q) \otimes_{\mathrm{H}\mathbb{Z}} \mathrm{H}\mathbb{F}_p)$ contains $S'_0/pS'_0 \neq 0$. As $2p - 2 \ge 2$ whereas $M \otimes_{\mathrm{H}\mathbb{Z}} \mathrm{H}\mathbb{F}_p \in \mathcal{D}(\mathbb{Z})_{[0, 1]}$ for any $M \in \mathcal{D}(\mathbb{Z})_{[0,0]}$, the object $U_{S_{\mathbb{Z}}}(Q)$ is not discrete.
\end{proof}

\subsection{Almost finite \'etale tilting over \texorpdfstring{$\mathbb{E}_2$}{E2}-quotients}
\label{subsec:almost-fet-tilting}

Throughout this subsection, we work in $\mathrm{Sp}$ with monoidal unit $\mathbb{S}$ and, when fixing a prime $p$, with $\mathbb{k} = \mathrm{H}\mathbb{F}_p$; the analogous definitions, lemmas, and Theorem~\ref{thm:unified-AFEt-tilting} hold equally in $\mathcal{D}(\mathbb{Z})$ with $\mathbb{Z}$ and $\mathbb{F}_p$, as recorded in the proof of Proposition~\ref{prop:E2-almost-lift}. Incorporating boundary idempotent commutative Smith ideals lifts the bilocalization of \cite{kato2023mathematics} to $\mathrm{CAlg}(\mathrm{Pr}^{L,\mathrm{st}})$ and extends it across $\mathbb{E}_2$-algebras to their $\mathbb{E}_1$-monoidal left module $\infty$-categories. An \emph{almost setup} $(A, \mathfrak{m})$ in $\mathrm{Sp}$ consists of an object $A \in \mathrm{CAlg}(\mathrm{Sp}_{\ge 0})$ and a smashing idempotent commutative Smith ideal $j_{\mathfrak{m}} \colon \mathfrak{m} \to A$ whose underlying $A$-module admits a sequential colimit presentation $\mathfrak{m} \simeq \varinjlim_{r \ge 1} P_r$ in $\mathcal{D} = \mathrm{Mod}_A(\mathrm{Sp})$ with each $P_r$ a retract of a finite free $A$-module; examples include the unit ideal $\mathfrak{m} = A$, $\mathfrak{m}_{\partial, \mathbb{Q}}$ of Proposition~\ref{prop:global-boundary-ideal}, and $\mathfrak{m}_{\partial, p}$ of Theorem~\ref{thm:boundary-rigidity}. For any almost setup $(A, \mathfrak{m})$, set $\mathcal{K} = \ker(\mathfrak{m} \otimes_A -) \subset \mathcal{D}$, define the almost module $\infty$-category $\mathcal{A} = \mathrm{Mod}_A^{\mathrm{alm}}(\mathrm{Sp}) = \mathcal{D}/\mathcal{K}$ with exact symmetric monoidal quotient functor $(-)^a \colon \mathcal{D} \to \mathcal{A}$ and monoidal unit $A^a$, and write $\bar{\mathfrak{m}}_0 = \mathrm{im}(\pi_0(\mathfrak{m}) \to \pi_0(A)) \subset \pi_0(A)$. Whenever $\underline{A} = (A, \phi_A, j \colon J \to A, u_A, \sigma_A) \in \mathrm{PerfPrism}^{\mathrm{str}}(\mathrm{Sp}, \mathrm{H}\mathbb{F}_p)$ has discrete tilt $R = A \otimes_{\mathbb{S}} \mathrm{H}\mathbb{F}_p = \mathrm{H}R_0$, write $S = A /\!/_{\mathbb{E}_2}^\wedge J$, $J_R = J \otimes_{\mathbb{S}} \mathrm{H}\mathbb{F}_p$, $I_A = \mathrm{im}(\pi_0(j) \to W(R_0))$, $I_{R_0} = \mathrm{im}(\pi_0(j \otimes_{\mathbb{S}} \mathrm{id}_{\mathrm{H}\mathbb{F}_p}) \to R_0)$, and $S_0 = W(R_0)/I_A \cong \pi_0(S)$; for any almost setup $(A, \mathfrak{m}_\partial)$, denote base-changed ideals along $A$-algebras again by $\mathfrak{m}_\partial$ and write $\bar{\mathfrak{m}}_{\partial, B} \subset B$ for the induced idempotent ideal on any discrete $\pi_0(A)$-algebra $B$, abbreviated to $\bar{\mathfrak{m}}_{\partial, S} \subset S_0$ and $\bar{\mathfrak{m}}_{\partial, R} \subset R_0$.

\begin{lemma}
\label{lem:almost-postnikov-cospan}
Let $(A, \mathfrak{m})$ be an almost setup in $\mathrm{Sp}$.
\begin{enumerate}
  \item[\textup{(1)}] The almost module $\infty$-category $\mathcal{A}$ satisfies the following properties:
  \begin{enumerate}
    \item[\textup{(a)}] The category $\mathcal{A}$ belongs to $\mathrm{CAlg}(\mathrm{Pr}^{L,\mathrm{st}})$, and $(-)^a \colon \mathcal{D} \to \mathcal{A}$ admits a fully faithful left adjoint $(-)_! \colon \mathcal{A} \to \mathcal{D}$ satisfying $(X^a)_! \simeq \mathfrak{m} \otimes_A X$ and a fully faithful right adjoint $(-)_* \colon \mathcal{A} \to \mathcal{D}$ satisfying $(X^a)_* \simeq \underline{\mathrm{Hom}}_A(\mathfrak{m}, X)$ for all $X \in \mathcal{D}$ and $Y_* \simeq \underline{\mathrm{Hom}}_A(\mathfrak{m}, Y_!)$ for all $Y \in \mathcal{A}$.
    \item[\textup{(b)}] Setting $\mathcal{A}_{\ge 0} = \{Y \in \mathcal{A} \mid Y_! \in \mathcal{D}_{\ge 0}\}$ and $\mathcal{A}_{\le 0} = \{Y \in \mathcal{A} \mid Y_! \in \mathcal{D}_{\le 0}\}$ defines a compatible Postnikov complete $t$-structure on $\mathcal{A}$ for which $(-)^a$, $(-)_!$, and filtered colimits are $t$-exact and $\mathcal{A}_{\ge 0}$ is closed under arbitrary products in $\mathcal{A}$.
    \item[\textup{(c)}] The ideal $\bar{\mathfrak{m}}_0$ satisfies $\bar{\mathfrak{m}}_0^2 = \bar{\mathfrak{m}}_0$, the module $\bar{\mathfrak{m}}_0 \otimes_{\pi_0(A)} \bar{\mathfrak{m}}_0 \cong \pi_0(\mathfrak{m})$ is flat over $\pi_0(A)$, and $(-)^a$ induces a symmetric monoidal equivalence of abelian categories
    \[
      \mathrm{Mod}_{\pi_0(A)}^{\mathrm{alm}}(\mathrm{Ab}) = \mathrm{Mod}_{\pi_0(A)}(\mathrm{Ab}) / \{M \mid \bar{\mathfrak{m}}_0 M = 0\} \;\xrightarrow{\;\sim\;}\; \mathcal{A}_{[0,0]}.
    \]
  \end{enumerate}
  \item[\textup{(2)}] When $\underline{A} \in \mathrm{PerfPrism}^{\mathrm{str}}(\mathrm{Sp}, \mathrm{H}\mathbb{F}_p)$ has discrete tilt $R = \mathrm{H}R_0$ and $\mathfrak{m} = \mathfrak{m}_\partial$, the object $A^a$ and all dualizable objects of $\mathcal{A}$ are $(p, J^a)$-complete in $\mathcal{A}$, while $S^a$ and all objects of $\mathrm{LMod}_{S^a}(\mathcal{A})$ admitting a left dual are $p$-complete.
  \item[\textup{(3)}] In the setting of~\textup{(2)}, applying $(-)^a$ to $S \leftarrow A \to R$ gives a diagram $S^a \xleftarrow{\pi_{\mathbb{E}_2}^a} A^a \allowbreak \xrightarrow{q_A^a} R^a \simeq A^a \otimes_{\mathbb{S}} \mathrm{H}\mathbb{F}_p$ in $\mathrm{Alg}_{\mathbb{E}_2}(\mathcal{A}_{\ge 0})$ with $\pi_0^{\mathcal{A}}(S^a) \cong S_0^a$ and $\mathrm{Mod}_{R^a}(\mathcal{A}) \allowbreak \simeq \mathrm{Mod}_R^{\mathrm{alm}}(\mathcal{D}(\mathbb{F}_p))$. The category $\mathcal{M} = \mathrm{LMod}_{S^a}(\mathcal{A}) \allowbreak \simeq \mathrm{LMod}_S(\mathcal{D}) \otimes_{\mathcal{D}} \mathcal{A}$ is presentably $\mathbb{E}_1$-monoidal, centrally tensored over $\mathcal{A}$ via $F(-) = (-) \otimes_{A^a} S^a$, with induced adjunction $F \colon \mathrm{Alg}_{\mathbb{E}_1}(\mathcal{A}) \allowbreak \rightleftarrows \mathrm{Alg}_{\mathbb{E}_1}(\mathrm{LMod}_{S^a}(\mathcal{A})) \colon U_{S^a}$.
\end{enumerate}
\end{lemma}

\begin{proof}
For~\textup{(1)(a)}, since $A/\mathfrak{m} = \mathrm{cofib}(j_{\mathfrak{m}}) \in \mathrm{CAlg}_A(\mathrm{Sp})$ satisfies $(A/\mathfrak{m}) \otimes_A (A/\mathfrak{m}) \xrightarrow{\sim} A/\mathfrak{m}$ and $\mathfrak{m} \otimes_A (A/\mathfrak{m}) \simeq 0$, the forgetful functor $\mathrm{Mod}_{A/\mathfrak{m}}(\mathcal{D}) \to \mathcal{D}$ is fully faithful \cite[Prop.~4.8.2.10]{HA}; tensoring $\mathfrak{m} \to A \to A/\mathfrak{m}$ with any $X \in \mathcal{D}$ identifies $\mathcal{K} = \mathrm{Mod}_{A/\mathfrak{m}}(\mathcal{D})$ with $\ker(\mathfrak{m} \otimes_A -)$. Since $\mathcal{K}$ is a tensor ideal of $\mathcal{D}$ closed under colimits, the Verdier quotient $\mathcal{A} = \mathcal{D}/\mathcal{K}$ lies in $\mathrm{CAlg}(\mathrm{Pr}^{L,\mathrm{st}})$ \cite[Prop.~2.2.1.9]{HA}. For each $X \in \mathcal{D}$, we have $\mathrm{cofib}(\mathfrak{m} \otimes_A X \to X) \simeq (A/\mathfrak{m}) \otimes_A X \in \mathcal{K}$ while $\mathrm{Map}_{\mathcal{D}}(\mathfrak{m} \otimes_A X, K) \simeq \mathrm{Map}_{A/\mathfrak{m}}((A/\mathfrak{m}) \otimes_A \mathfrak{m} \otimes_A X, K) \simeq *$ for all $K \in \mathcal{K}$, which exhibits $(-)_!$ with $(X^a)_! \simeq \mathfrak{m} \otimes_A X$ as the fully faithful left adjoint to $(-)^a$. Dually, applying $\underline{\mathrm{Hom}}_A(-, X)$ to $\mathfrak{m} \to A \to A/\mathfrak{m}$ gives $\mathrm{fib}(X \to \underline{\mathrm{Hom}}_A(\mathfrak{m}, X)) \simeq \underline{\mathrm{Hom}}_A(A/\mathfrak{m}, X) \in \mathcal{K}$ with $\underline{\mathrm{Hom}}_A(\mathfrak{m}, X)$ being $\mathcal{K}$-local, identifying $(X^a)_* \simeq \underline{\mathrm{Hom}}_A(\mathfrak{m}, X)$ as the fully faithful right adjoint to $(-)^a$. For any $Y \in \mathcal{A}$, $(Y_!)^a \simeq Y$ gives $Y_* \simeq ((Y_!)^a)_* \simeq \underline{\mathrm{Hom}}_A(\mathfrak{m}, Y_!)$.

For the $t$-structure in~\textup{(1)(b)}, since $A \in \mathrm{CAlg}(\mathrm{Sp}_{\ge 0})$, the forgetful functor $\mathcal{D} \to \mathrm{Sp}$ creates a compatible Postnikov complete $t$-structure on $\mathcal{D}$ with $\mathcal{D}_{[0,0]} \simeq \mathrm{Mod}_{\pi_0(A)}(\mathrm{Ab})$, whose connective and coconnective parts are closed under filtered colimits and arbitrary products \cite[Prop.~7.1.1.13]{HA}. Each $P_r$ is a retract of a finite free $A$-module, so $P_r \otimes_A -$ is $t$-exact on $\mathcal{D}$; passing to the sequential colimit shows that $\mathfrak{m} \otimes_A -$ preserves both $\mathcal{D}_{\ge 0}$ and $\mathcal{D}_{\le 0}$ and is therefore $t$-exact.

For $Y \in \mathcal{A}_{\ge 1}$ and $Z \in \mathcal{A}_{\le 0}$, full faithfulness of $(-)_!$ gives $\mathrm{Map}_{\mathcal{A}}(Y, Z) \simeq \mathrm{Map}_{\mathcal{D}}(Y_!, Z_!) \simeq *$. By $t$-exactness of $\mathfrak{m} \otimes_A -$, $(-)^a$ carries $\mathcal{D}_{\ge 0}$ into $\mathcal{A}_{\ge 0}$ and $\mathcal{D}_{\le 0}$ into $\mathcal{A}_{\le 0}$; applying $(-)^a$ to $\tau_{\ge 1}^{\mathcal{D}}(Y_!) \to Y_! \to \tau_{\le 0}^{\mathcal{D}}(Y_!)$ gives the truncation fiber sequence for any $Y \in \mathcal{A}$. Hence, $(\mathcal{A}_{\ge 0}, \mathcal{A}_{\le 0})$ is a $t$-structure on $\mathcal{A}$ for which $(-)^a$ and $(-)_!$ are $t$-exact. Since $(-)_!$ preserves colimits and reflects connectivity, filtered colimits are $t$-exact; since $A^a \in \mathcal{A}_{\ge 0}$ and $Y_! \otimes_A Z_! \in \mathcal{D}_{\ge 0}$ implies $Y \otimes_{A^a} Z \simeq (Y_! \otimes_A Z_!)^a \in \mathcal{A}_{\ge 0}$, $\mathcal{A}_{\ge 0}$ is closed under $\otimes_{A^a}$.

For~\textup{(1)(c)}, set $V = \pi_0(A)$ and $F = \pi_0(\mathfrak{m}) \cong \varinjlim_{r \ge 1} \pi_0(P_r)$, which is flat over $V$ and satisfies $F \otimes_V F \xrightarrow{\sim} F$ and $F \otimes_V (V/\bar{\mathfrak{m}}_0) = 0$. Tensoring $0 \to \bar{\mathfrak{m}}_0 \to V \to V/\bar{\mathfrak{m}}_0 \to 0$ with $F$ gives $F \otimes_V \bar{\mathfrak{m}}_0 \xrightarrow{\sim} F$, whose image under the surjection $F \to \bar{\mathfrak{m}}_0$ gives $\bar{\mathfrak{m}}_0^2 = \bar{\mathfrak{m}}_0$. Tensoring $0 \to K \to F \to \bar{\mathfrak{m}}_0 \to 0$ with $F$ forces $F \otimes_V K = 0$ and, hence, $\bar{\mathfrak{m}}_0 \otimes_V K = 0$; tensoring the same sequence with $\bar{\mathfrak{m}}_0$ gives $\bar{\mathfrak{m}}_0 \otimes_V \bar{\mathfrak{m}}_0 \xleftarrow{\sim} \bar{\mathfrak{m}}_0 \otimes_V F \xrightarrow{\sim} F$, which is flat over $V$. On $\mathcal{D}_{[0,0]} \simeq \mathrm{Mod}_V(\mathrm{Ab})$, the exact endofunctor $L_0(M) = F \otimes_V M$ satisfies $L_0^2 \cong L_0$. Since $F \otimes_V (V/\bar{\mathfrak{m}}_0) = 0$ and $F \otimes_V M \to \bar{\mathfrak{m}}_0 M$ is surjective, we have $\ker(L_0) = \{M \mid \bar{\mathfrak{m}}_0 M = 0\} = \mathcal{K}_{[0,0]}$, and both the kernel and cokernel of $L_0(M) \to M$ lie in $\mathcal{K}_{[0,0]}$. Thus, $L_0$ identifies both $\mathrm{Mod}_V^{\mathrm{alm}}(\mathrm{Ab}) = \mathcal{D}_{[0,0]}/\mathcal{K}_{[0,0]}$ and $\mathcal{A}_{[0,0]}$, via the fully faithful $t$-exact functor $(-)_!|_{\mathcal{A}_{[0,0]}}$, with $\{N \in \mathcal{D}_{[0,0]} \mid L_0(N) \xrightarrow{\sim} N\} \subset \mathcal{D}_{[0,0]}$.

To complete~\textup{(1)(b)}, if $Y \in \bigcap_{m \ge 0} \mathcal{A}_{\ge m}$, then $Y_! \in \bigcap_{m \ge 0} \mathcal{D}_{\ge m} = \{0\}$, so $Y \simeq 0$. For any family $\{Y_i\}_{i \in I}$ in $\mathcal{A}_{\ge 0}$, we have $(Y_i)_! \in \mathcal{D}_{\ge 0}$ and $\underline{\mathrm{Hom}}_A(P_r, (Y_i)_!) \in \mathcal{D}_{\ge 0}$ for all $r \ge 1$, so $(Y_i)_* \simeq \varprojlim_{r \ge 1} \underline{\mathrm{Hom}}_A(P_r, (Y_i)_!)$ lies in $\mathcal{D}_{\ge -1}$ with $(\pi_{-1}^{\mathcal{D}}((Y_i)_*))^a \simeq \pi_{-1}^{\mathcal{A}}(Y_i) = 0$. By~\textup{(1)(c)}, $\bar{\mathfrak{m}}_0$ annihilates each $\pi_{-1}^{\mathcal{D}}((Y_i)_*)$, and therefore annihilates $\prod_{i \in I} \pi_{-1}^{\mathcal{D}}((Y_i)_*) \cong \pi_{-1}^{\mathcal{D}}(\prod_{i \in I}^{\mathcal{D}} (Y_i)_*)$ pointwise. Since $\prod_{i \in I}^{\mathcal{D}} (Y_i)_* \in \mathcal{D}_{\ge -1}$ and $\prod_{i \in I}^{\mathcal{A}} Y_i \simeq (\prod_{i \in I}^{\mathcal{D}} (Y_i)_*)^a$, $t$-exactness of $(-)^a$ and~\textup{(1)(c)} give $\prod_{i \in I}^{\mathcal{A}} Y_i \in \mathcal{A}_{\ge 0}$, so $\mathcal{A}$ is Postnikov complete by \cite[Prop.~1.2.1.19]{HA}.

For~\textup{(2)}, for any $D \in \mathcal{D}^{\mathrm{dual}}$ with dual $D^\vee$ and any $Z \in \mathcal{A}$, we have
\[
  (Z \otimes_{A^a} D^a)_* \;\simeq\; \underline{\mathrm{Hom}}_A(\mathfrak{m}_\partial, Z_! \otimes_A D) \;\simeq\; \underline{\mathrm{Hom}}_A(\mathfrak{m}_\partial \otimes_A D^\vee, Z_!) \;\simeq\; Z_* \otimes_A D.
\]
By Definition~\ref{def:perf-prism-str}\textup{(2)} and Lemma~\ref{lem:auto-completeness}\textup{(1)}, $A$ is $(p, J)$-complete in $\mathcal{D}$; since $\underline{\mathrm{Hom}}_A(\mathfrak{m}_\partial, -)$ preserves limits and commutes with $-\otimes_A D$ for $D = A/p^m \otimes_A A/J^{\otimes_A n} \in \mathcal{D}^{\mathrm{dual}}$, the object $(A^a)_* \simeq \underline{\mathrm{Hom}}_A(\mathfrak{m}_\partial, A)$ is $(p, J)$-complete in $\mathcal{D}$. Since $(-)_* \colon \mathcal{A} \to \mathcal{D}$ is conservative and preserves limits, it follows that $A^a \xrightarrow{\sim} \varprojlim_{m,n} (A^a/p^m \otimes_{A^a} A^a/(J^a)^{\otimes_{A^a} n})$ in $\mathcal{A}$. The same argument with $D = A/p^m$ shows that $S^a$ is $p$-complete in $\mathcal{A}$. Tensoring with a dualizable object in $\mathcal{A}$ preserves all limits, so each dualizable object of $\mathcal{A}$ is $(p, J^a)$-complete. Likewise, if $M \in \mathcal{M} = \mathrm{LMod}_{S^a}(\mathcal{A})$ admits a left dual $M'$ in the monoidal $\infty$-category $(\mathcal{M}, \otimes_{S^a}, S^a)$ \cite[Def.~4.6.1.1]{HA}, then $M' \otimes_{S^a} - \dashv M \otimes_{S^a} -$ \cite[Lem.~4.6.1.6]{HA}, so $M \otimes_{S^a} -$ preserves limits and $M \simeq M \otimes_{S^a} (\varprojlim_m S^a/p^m) \xrightarrow{\sim} \varprojlim_m M/p^m$.

For~\textup{(3)}, by the proof of Theorem~\ref{thm:unified-tilting}\textup{(1)}, $S \in \mathrm{Alg}_{\mathbb{E}_2}(\mathcal{D}_{\ge 0})$ satisfies $\pi_0(S) \cong W(R_0)/I_A$, while $R = \mathrm{H}R_0 \in \mathrm{CAlg}_A(\mathcal{D}_{[0,0]})$. Applying the $t$-exact symmetric monoidal functor $(-)^a \colon \mathcal{D} \to \mathcal{A}$ produces $S^a \leftarrow A^a \to R^a$ in $\mathrm{Alg}_{\mathbb{E}_2}(\mathcal{A}_{\ge 0})$ with the stated $\pi_0^{\mathcal{A}}$. Since $\mathcal{A}$ is the localization of $\mathcal{D}$ killing $A/\mathfrak{m}_\partial$, base change in $\mathrm{Pr}^{L,\mathrm{st}}$ \cite[Thm.~4.8.4.6]{HA} gives $\mathrm{Mod}_{R^a}(\mathcal{A}) \simeq \mathrm{Mod}_R(\mathcal{D}) \otimes_{\mathcal{D}} \mathcal{A} \simeq \mathrm{Mod}_R^{\mathrm{alm}}(\mathcal{D}(\mathbb{F}_p))$ and $\mathcal{M} = \mathrm{LMod}_{S^a}(\mathcal{A}) \simeq \mathrm{LMod}_S(\mathcal{D}) \otimes_{\mathcal{D}} \mathcal{A}$. Combining \cite[Cor.~4.8.5.21]{HA} and Dunn additivity \cite[Thm.~5.1.2.2]{HA} as in Definition~\ref{def:E2-left-leg}\textup{(2)} equips $\mathcal{M}$ with its presentably $\mathbb{E}_1$-monoidal structure, central tensoring $F(-) = (-) \otimes_{A^a} S^a$ over $\mathcal{A}$, and induced $\mathbb{E}_1$-algebra adjunction $F \dashv U_{S^a}$.
\end{proof}

For a discrete ring $R_0$ with flat idempotent ideal $\mathfrak{m}_0$, the ordinary category $\mathrm{AF\acute{E}t}(R_0, \mathfrak{m}_0)$ of discrete almost finite \'etale $(R_0, \mathfrak{m}_0)$-algebras is developed in \cite[Section~3.1]{GR03}; when $\mathfrak{m} = A$, as for $P = \{0\}$ in Remark~\ref{rem:trivial-monoid}, $\mathrm{Mod}_A^{\mathrm{alm}}(\mathrm{Sp})$ reduces to $\mathrm{Mod}_A(\mathrm{Sp})$ and the almost categories below reduce to their ordinary versions.

\begin{definition}
\label{def:AFEt-categories}
Let $(A, \mathfrak{m})$ be an almost setup in $\mathrm{Sp}$ with $\mathfrak{m}_0 = \bar{\mathfrak{m}}_0$.
\begin{enumerate}
  \item[\textup{(1)}] Define $\mathrm{AF\acute{E}t}(A, \mathfrak{m}) \subset \mathrm{CAlg}_{A^a}(\mathcal{A})$ to be the full subcategory spanned by objects $C$ such that:
  \begin{enumerate}
    \item[\textup{(i)}] the object $C$ is connective and flat over $A^a$, meaning $C \otimes_{A^a} M \in \mathcal{A}_{[0,0]}$ for all $M \in \mathcal{A}_{[0,0]}$;
    \item[\textup{(ii)}] the object $C$ is dualizable in the symmetric monoidal $\infty$-category $\mathcal{A}$;
    \item[\textup{(iii)}] the algebra $C$ is separable over $A^a$, meaning that multiplication $\mu_C \colon C \otimes_{A^a} C \to C$ admits a section in $\mathrm{Mod}_{C \otimes_{A^a} C}(\mathcal{A})$.
  \end{enumerate}
  Write $\mathrm{AF\acute{E}t}(\pi_0(A), \mathfrak{m}_0) \subset \mathrm{CAlg}(\mathcal{A}_{[0,0]})$ for the ordinary category of discrete almost finite \'etale $(\pi_0(A), \mathfrak{m}_0)$-algebras, namely commutative algebras $B_0$ in $\mathcal{A}_{[0,0]}$ that are dualizable in $\mathcal{A}_{[0,0]}$ and separable in that $B_0 \otimes_{\pi_0(A)^a} B_0 \to B_0$ admits a bimodule section in $\mathcal{A}_{[0,0]}$. When $\mathfrak{m} = A$, we write $\mathrm{F\acute{E}t}(A) = \mathrm{AF\acute{E}t}(A, A)$ for the $\infty$-category of finite \'etale $A$-algebras, and for a scheme $X$ we write $\mathrm{F\acute{E}t}(X)$ for the ordinary category of finite \'etale $\mathcal{O}_X$-algebras, so that $\mathrm{F\acute{E}t}(\mathrm{Spec}(R_0)) = \mathrm{F\acute{E}t}(R_0)$.
  \item[\textup{(2)}] Let $S \in \mathrm{Alg}_{\mathbb{E}_2}(\mathrm{Mod}_A(\mathrm{Sp})_{\ge 0})$, set $\mathcal{M} = \mathrm{LMod}_{S^a}(\mathcal{A})$, and set $\mathfrak{m}_{S, 0} = \mathrm{im}(\pi_0(\mathfrak{m} \otimes_A S) \to \pi_0(S)) \subset \pi_0(S)$. Define $\mathrm{AF\acute{E}t}^{\mathbb{E}_1}(S, \mathfrak{m}) \subset \mathrm{Alg}_{\mathbb{E}_1}(\mathcal{M})$ to be the full subcategory spanned by objects $T$ such that:
  \begin{enumerate}
    \item[\textup{(i)}] the object $T$ is connective and flat over $S^a$, so both $T \otimes_{S^a} -$ and $-\otimes_{S^a} T$ preserve $\mathcal{M}_{[0,0]}$;
    \item[\textup{(ii)}] the object $T$ admits both a left dual and a right dual in the $\mathbb{E}_1$-monoidal $\infty$-category $(\mathcal{M}, \otimes_{S^a}, S^a)$;
    \item[\textup{(iii)}] the algebra $T$ is separable over $S^a$, meaning that multiplication $\mu \colon T \otimes_{S^a} T \to T$ admits a section in $\mathrm{BMod}_T(\mathcal{M})$;
    \item[\textup{(iv)}] the truncation $\pi_0^{\mathcal{A}}(T)$ is a commutative algebra in $\mathcal{M}_{[0,0]} \simeq \mathrm{Mod}_{\pi_0(S)}^{\mathrm{alm}}(\mathrm{Ab})$, whence $\pi_0^{\mathcal{A}}(T) \in \mathrm{AF\acute{E}t}(\pi_0(S), \mathfrak{m}_{S, 0})$.
  \end{enumerate}
  \item[\textup{(3)}] When $\underline{A} \in \mathrm{PerfPrism}^{\mathrm{str}}(\mathrm{Sp}, \mathrm{H}\mathbb{F}_p)$ has discrete tilt $R = \mathrm{H}R_0$ and $\mathfrak{m} = \mathfrak{m}_\partial$, using the truncation projections $A \to \tau_{\le 0} A \to \mathrm{H}(W(R_0)/(p^m, I_A^n))$ in $\mathrm{CAlg}_A(\mathrm{Sp})$ and $S \to \tau_{\le 0} S \to \mathrm{H}(S_0/p^m S_0)$ in $\mathrm{Alg}_{\mathbb{E}_2}(\mathrm{Mod}_A(\mathrm{Sp}))$, we define the pro-nilpotent $\infty$-categories as limits in $\mathrm{Cat}_\infty$:
  \begin{align*}
    \mathrm{AF\acute{E}t}^{\wedge_{(p, J)}}\!\left(A, \mathfrak{m}_\partial\right) &= \varprojlim_{m, n \ge 1} \mathrm{AF\acute{E}t}\!\left(\mathrm{H}\!\left(W(R_0)/(p^m, I_A^n)\right),\; \mathfrak{m}_\partial\right), \\
    \mathrm{AF\acute{E}t}^{\wedge_p, \mathbb{E}_1}\!\left(S, \mathfrak{m}_\partial\right) &= \varprojlim_{m \ge 1} \mathrm{AF\acute{E}t}^{\mathbb{E}_1}\!\left(\mathrm{H}(S_0/p^m S_0),\; \mathfrak{m}_\partial\right), \\
    \mathrm{AF\acute{E}t}^{\wedge_{J_R}}\!\left(R, \mathfrak{m}_\partial\right) &= \varprojlim_{n \ge 1} \mathrm{AF\acute{E}t}\!\left(\mathrm{H}(R_0/I_{R_0}^n),\; \mathfrak{m}_\partial\right).
  \end{align*}
\end{enumerate}
\end{definition}

\begin{lemma}
\label{lem:E1-postnikov-internal-hom}
Let $(A, \mathfrak{m})$ be an almost setup in $\mathrm{Sp}$, let $S^a \in \mathrm{Alg}_{\mathbb{E}_2}(\mathcal{A}_{\ge 0})$, and set $\mathcal{M} = \mathrm{LMod}_{S^a}(\mathcal{A})$.
\begin{enumerate}
  \item[\textup{(1)}] Both $\mathcal{M}$ and, for any $T \in \mathrm{Alg}_{\mathbb{E}_1}(\mathcal{M}_{\ge 0})$, the bimodule $\infty$-category $\mathrm{BMod}_T(\mathcal{M})$ admit compatible Postnikov complete $t$-structures created by the forgetful functors to $\mathcal{A}$, with $\mathrm{BMod}_T(\mathcal{M})_{[0,0]} \simeq \mathrm{BMod}_{\pi_0(T)}(\mathcal{M}_{[0,0]})$. For each $m \ge 1$, the truncation morphism $\tau_{\le m} T \to \tau_{\le m-1} T$ is a square-zero extension in $\mathrm{Alg}_{\mathbb{E}_1}(\mathcal{M})$ classified by a derivation $L_{\tau_{\le m-1} T / S^a}^{\mathbb{E}_1} \to \Sigma^{m+1}\pi_m(T)$ in $\mathrm{BMod}_{\tau_{\le m-1} T}(\mathcal{M})$.
  \item[\textup{(2)}] For any $T \in \mathrm{Alg}_{\mathbb{E}_1}(\mathcal{M}_{\ge 0})$ separable over $S^a$ and any symmetric bimodule $N \in \mathrm{BMod}_T(\mathcal{M})_{[0,0]}$, the $\mathcal{A}$-valued internal $\mathrm{Hom}$ satisfies
  \[
    \underline{\mathrm{Hom}}_{\mathrm{BMod}_T(\mathcal{M})}^{\mathcal{A}}\!\left(L_{T/S^a}^{\mathbb{E}_1},\; N\right) \;\simeq\; 0 \quad \text{in }\mathcal{A};
  \]
  in particular, $\mathrm{Map}_{\mathrm{BMod}_T(\mathcal{M})}(L_{T/S^a}^{\mathbb{E}_1}, \Sigma^r N) \simeq *$ for all $r \in \mathbb{Z}$.
\end{enumerate}
\end{lemma}

\begin{proof}
For~\textup{(1)}, since $S^a \in \mathrm{Alg}_{\mathbb{E}_2}(\mathcal{A}_{\ge 0})$ and $\mathcal{A}_{\ge 0}$ is closed under $\otimes_{A^a}$ and geometric realizations, the forgetful functor $U_{\mathcal{A}} \colon \mathcal{M} \to \mathcal{A}$ creates a compatible Postnikov complete $t$-structure on $\mathcal{M}$ whose coconnective part $\mathcal{M}_{\le 0}$ is closed under filtered colimits, and for any $T \in \mathrm{Alg}_{\mathbb{E}_1}(\mathcal{M}_{\ge 0})$ the forgetful functor $\mathrm{BMod}_T(\mathcal{M}) \to \mathcal{M} \to \mathcal{A}$ creates a Postnikov complete $t$-structure with heart $\mathrm{BMod}_{\pi_0(T)}(\mathcal{M}_{[0,0]})$ \cite[Prop.~7.1.1.13]{HA}. Since the $\mathbb{E}_1$-operad is coherent, \cite[Cor.~7.4.1.28, Rem.~7.4.1.29]{HA} exhibits $\tau_{\le m} T \to \tau_{\le m-1} T$ as a square-zero extension in $\mathrm{Alg}_{\mathbb{E}_1}(\mathcal{M})$ classified by a derivation $d_m \colon L_{\tau_{\le m-1} T / S^a}^{\mathbb{E}_1} \to \Sigma^{m+1}\pi_m(T)$ for each $m \ge 1$.

For~\textup{(2)}, since $\mu \colon T \otimes_{S^a} T \to T$ splits in $\mathrm{BMod}_T(\mathcal{M})$ and $L_{T/S^a}^{\mathbb{E}_1} \simeq \mathrm{fib}(\mu)$, we have a direct sum decomposition $T \otimes_{S^a} T \simeq T \oplus L_{T/S^a}^{\mathbb{E}_1}$ in $\mathrm{BMod}_T(\mathcal{M})$. Since $S^a \in \mathrm{Alg}_{\mathbb{E}_2}(\mathcal{A})$ induces a central tensoring on $\mathcal{M}$ over $\mathcal{A}$, the $\infty$-category $\mathrm{BMod}_T(\mathcal{M})$ is tensored over $\mathcal{A}$ with $X \otimes_{A^a} (T \otimes_{S^a} T) \simeq T \otimes_{S^a} F(X) \otimes_{S^a} T$ for all $X \in \mathcal{A}$. By the free--forgetful adjunctions $\mathcal{A} \rightleftarrows \mathcal{M} \rightleftarrows \mathrm{BMod}_T(\mathcal{M})$, we obtain for each $X \in \mathcal{A}$ natural equivalences
\[
  \mathrm{Map}_{\mathcal{A}}\!\left(X,\; \underline{\mathrm{Hom}}_{\mathrm{BMod}_T(\mathcal{M})}^{\mathcal{A}}(T \otimes_{S^a} T, N)\right)
  \;\simeq\; \mathrm{Map}_{\mathcal{M}}\!\left(F(X),\; N\right)
  \;\simeq\; \mathrm{Map}_{\mathcal{A}}\!\left(X,\; U_{\mathcal{A}}(N)\right).
\]
Hence, $\underline{\mathrm{Hom}}_{\mathrm{BMod}_T(\mathcal{M})}^{\mathcal{A}}(T \otimes_{S^a} T, N) \simeq U_{\mathcal{A}}(N)$ in $\mathcal{A}$, and the splitting of $\mu$ gives a direct sum decomposition
\[
  U_{\mathcal{A}}(N) \;\simeq\; \underline{\mathrm{Hom}}_{\mathrm{BMod}_T(\mathcal{M})}^{\mathcal{A}}(T, N) \;\oplus\; \underline{\mathrm{Hom}}_{\mathrm{BMod}_T(\mathcal{M})}^{\mathcal{A}}\!\left(L_{T/S^a}^{\mathbb{E}_1},\; N\right)
\]
in $\mathcal{A}$. Since $U_{\mathcal{A}}(N) \in \mathcal{A}_{[0,0]}$ and $\mathcal{A}_{[0,0]}$ is closed under retracts, both summands lie in $\mathcal{A}_{[0,0]}$. It therefore suffices to verify that the morphism $\mu^* \colon \underline{\mathrm{Hom}}_{\mathrm{BMod}_T(\mathcal{M})}^{\mathcal{A}}(T, N) \to U_{\mathcal{A}}(N)$ is an isomorphism in $\mathcal{A}_{[0,0]}$.

For any $X \in \mathcal{A}_{[0,0]}$, the object $X \otimes_{A^a} T$ belongs to $\mathrm{BMod}_T(\mathcal{M})_{\ge 0}$ with $\pi_0(X \otimes_{A^a} T) \cong X \otimes_{\pi_0(A^a)} \pi_0(T)$, whereas $N \in \mathrm{BMod}_T(\mathcal{M})_{[0,0]}$. By the truncation adjunction $\tau_{\le 0} \dashv \mathrm{incl}$, we have
\[
  \mathrm{Hom}_{\mathcal{A}_{[0,0]}}\!\left(X,\; \underline{\mathrm{Hom}}_{\mathrm{BMod}_T(\mathcal{M})}^{\mathcal{A}}(T, N)\right)
  \;\cong\; \mathrm{Hom}_{\mathrm{BMod}_{\pi_0(T)}(\mathcal{M}_{[0,0]})}\!\left(X \otimes_{\pi_0(A^a)} \pi_0(T),\; N\right).
\]
Under $\mu^*$, a bimodule morphism $g \colon X \otimes_{\pi_0(A^a)} \pi_0(T) \to N$ maps to $f = g \circ (\mathrm{id}_X \otimes 1_{\pi_0(T)}) \colon X \to U_{\mathcal{A}}(N)$. Conversely, given any $f \in \mathrm{Hom}_{\mathcal{A}_{[0,0]}}(X, U_{\mathcal{A}}(N))$, define $\bar{f} \colon X \otimes_{\pi_0(A^a)} \pi_0(T) \to N$ as the composite
\[
  X \otimes_{\pi_0(A^a)} \pi_0(T) \xrightarrow{\;f \otimes \mathrm{id}\;} N \otimes_{\pi_0(A^a)} \pi_0(T) \xrightarrow{\;\rho_N\;} N,
\]
where $\rho_N$ denotes the right action of $\pi_0(T)$ on $N$. Right linearity of $\bar{f}$ over $\pi_0(T)$ follows from associativity of $\rho_N$, and left linearity over $\pi_0(T)$ follows from bimodule associativity together with the symmetry $\lambda_N = \rho_N \circ \tau$ of $N$ in $\mathcal{A}_{[0,0]}$. Since $g = \overline{g \circ (\mathrm{id}_X \otimes 1_{\pi_0(T)})}$ and $\bar{f} \circ (\mathrm{id}_X \otimes 1_{\pi_0(T)}) = f$, the map $\mu^*$ is a natural bijection for all $X \in \mathcal{A}_{[0,0]}$. By Yoneda, $\mu^*$ is an isomorphism in $\mathcal{A}_{[0,0]}$, so the complementary summand $\underline{\mathrm{Hom}}_{\mathrm{BMod}_T(\mathcal{M})}^{\mathcal{A}}(L_{T/S^a}^{\mathbb{E}_1}, N)$ vanishes in $\mathcal{A}$. Applying $\mathrm{Map}_{\mathcal{A}}(A^a, \Sigma^r(-))$ gives $\mathrm{Map}_{\mathrm{BMod}_T(\mathcal{M})}(L_{T/S^a}^{\mathbb{E}_1}, \Sigma^r N) \simeq *$ for all $r \in \mathbb{Z}$.
\end{proof}

\begin{corollary}
\label{cor:E1-AFEt-pi0-ff}
Let $(A, \mathfrak{m})$ be an almost setup in $\mathrm{Sp}$ and let $S \in \mathrm{Alg}_{\mathbb{E}_2}(\mathrm{Mod}_A(\mathrm{Sp})_{\ge 0})$ with $\mathfrak{m}_{S, 0} = \mathrm{im}(\pi_0(\mathfrak{m} \otimes_A S) \to \pi_0(S))$. Then the truncation functor
\[
  \pi_0^{\mathcal{A}} \colon \mathrm{AF\acute{E}t}^{\mathbb{E}_1}(S, \mathfrak{m}) \longrightarrow \mathrm{AF\acute{E}t}\!\left(\pi_0(S), \mathfrak{m}_{S, 0}\right)
\]
is fully faithful.
\end{corollary}

\begin{proof}
Let $T_1, T_2 \in \mathrm{AF\acute{E}t}^{\mathbb{E}_1}(S, \mathfrak{m})$, and set $\mathcal{M} = \mathrm{LMod}_{S^a}(\mathcal{A})$. Since $\mathcal{M}$ is Postnikov complete and the forgetful functor $\mathrm{Alg}_{\mathbb{E}_1}(\mathcal{M}) \to \mathcal{M}$ preserves limits, we have $T_2 \xrightarrow{\sim} \varprojlim_m \tau_{\le m} T_2$ in $\mathrm{Alg}_{\mathbb{E}_1}(\mathcal{M})$. Since $S^a \in \mathrm{Alg}_{\mathbb{E}_2}(\mathcal{A}_{\ge 0})$ acts centrally on $T_2$, the left and right actions of $\pi_0(T_2)$ on the image of $\pi_m(S^a)$ coincide; combining flatness $\pi_m(S^a) \otimes_{\pi_0(S^a)} \pi_0(T_2) \xrightarrow{\sim} \pi_m(T_2)$ with the commutativity of $\pi_0(T_2)$ implies that $\pi_m(T_2)$ is a symmetric $(\pi_0(T_2), \pi_0(T_2))$-bimodule in $\mathcal{A}_{[0,0]}$ for each $m \ge 1$. For any $g \in \mathrm{Map}_{\mathrm{Alg}_{\mathbb{E}_1}(\mathcal{M})}(T_1, \tau_{\le m-1} T_2)$, the restricted object $g^*\pi_m(T_2) \in \mathrm{BMod}_{T_1}(\mathcal{M})_{[0,0]}$ is therefore symmetric. By Lemma~\ref{lem:E1-postnikov-internal-hom}, the fiber of $\mathrm{Map}_{\mathrm{Alg}_{\mathbb{E}_1}(\mathcal{M})}(T_1, \tau_{\le m} T_2) \to \mathrm{Map}_{\mathrm{Alg}_{\mathbb{E}_1}(\mathcal{M})}(T_1, \tau_{\le m-1} T_2)$ over $g$ is the fiber of a map into the contractible space $\mathrm{Map}_{\mathrm{BMod}_{T_1}(\mathcal{M})}(L_{T_1/S^a}^{\mathbb{E}_1}, \Sigma^{m+1} g^*\pi_m(T_2)) \simeq *$, and, hence, contractible. Passing to the inverse limit over $m$ gives $\mathrm{Map}_{\mathrm{Alg}_{\mathbb{E}_1}(\mathcal{M})}(T_1, T_2) \xrightarrow{\sim} \mathrm{Map}_{\mathrm{Alg}_{\mathbb{E}_1}(\mathcal{M})}(T_1, \tau_{\le 0} T_2) \simeq \mathrm{Map}_{\mathrm{CAlg}(\mathcal{M}_{[0,0]})}(\pi_0(T_1), \pi_0(T_2))$.
\end{proof}

\begin{lemma}
\label{lem:almost-flat-idempotent}
Let $(A, \mathfrak{m})$ be an almost setup in $\mathrm{Sp}$ with $A_0^a = \tau_{\le 0} A^a \in \mathrm{CAlg}(\mathcal{A}_{[0,0]})$.
\begin{enumerate}
  \item[\textup{(1)}] An object $X \in \mathcal{A}_{\ge 0}$ is flat over $A^a$ if and only if $\pi_0^{\mathcal{A}}(X)$ is flat over $A_0^a$ and the map $\pi_0^{\mathcal{A}}(X) \otimes_{A_0^a} \pi_n^{\mathcal{A}}(A^a) \to \pi_n^{\mathcal{A}}(X)$ is an isomorphism in $\mathcal{A}_{[0,0]}$ for all $n \ge 0$.
  \item[\textup{(2)}] For each $D \in \mathrm{CAlg}(\mathcal{A}_{\ge 0})$ with $D_0 = \pi_0^{\mathcal{A}}(D)$, the ring homomorphism $\rho_D \colon \pi_0(D_*) \to \pi_0((D_0)_*)$ induced by $D \to \tau_{\le 0} D$ is surjective with square-zero kernel; in particular, each idempotent in $\pi_0((D_0)_*)$ lifts uniquely to an idempotent in $\pi_0(D_*)$.
\end{enumerate}
\end{lemma}

\begin{proof}
For~\textup{(1)}, necessity follows from base change along $\Sigma^n \pi_n^{\mathcal{A}}(A^a) \to \tau_{\le n} A^a \to \tau_{\le n-1} A^a$. Conversely, assume the two conditions hold; we prove $\pi_q^{\mathcal{A}}(X \otimes_{A^a} M) = 0$ for all $M \in \mathcal{A}_{[0,0]}$ by induction on $q \ge 1$. Choose a surjection $\bigoplus_{i \in I} \pi_0(A) \to M_!$ in $\mathcal{D}_{[0,0]}$, lift it to a morphism $\widetilde{F} = \bigoplus_{i \in I} A^a \to M$ in $\mathcal{A}$ surjective on $\pi_0^{\mathcal{A}}$, and set $K = \mathrm{fib}(\widetilde{F} \to M) \in \mathcal{A}_{\ge 0}$, so $\pi_0^{\mathcal{A}}(K) = \ker(\pi_0^{\mathcal{A}}(\widetilde{F}) \twoheadrightarrow M)$ and $\pi_n^{\mathcal{A}}(K) \xrightarrow{\sim} \pi_n^{\mathcal{A}}(\widetilde{F}) \cong \bigoplus_{i \in I} \pi_n^{\mathcal{A}}(A^a)$ for all $n \ge 1$. By the induction hypothesis on $1 \le j < q$ and finite d\'evissage of $\tau_{\le q}(\tau_{\ge 1} K)$, we obtain $\pi_j^{\mathcal{A}}(X \otimes_{A^a} \tau_{\ge 1} K) \xrightarrow{\sim} \pi_0^{\mathcal{A}}(X) \otimes_{A_0^a} \pi_j^{\mathcal{A}}(\tau_{\ge 1} K) \xrightarrow{\sim} \pi_j^{\mathcal{A}}(X \otimes_{A^a} \widetilde{F})$ for all $1 \le j \le q$. In the exact sequence
\[
  \pi_q^{\mathcal{A}}(X \otimes_{A^a} K) \longrightarrow \pi_q^{\mathcal{A}}(X \otimes_{A^a} \widetilde{F}) \longrightarrow \pi_q^{\mathcal{A}}(X \otimes_{A^a} M) \longrightarrow \pi_{q-1}^{\mathcal{A}}(X \otimes_{A^a} K) \longrightarrow \pi_{q-1}^{\mathcal{A}}(X \otimes_{A^a} \widetilde{F}),
\]
the leftmost arrow is surjective since its precomposition with $\tau_{\ge 1} K \to K$ is an isomorphism. For $q = 1$, the rightmost arrow is injective by flatness of $\pi_0^{\mathcal{A}}(X)$ over $A_0^a$; for $q \ge 2$, $\pi_{q-1}^{\mathcal{A}}(X \otimes_{A^a} \pi_0^{\mathcal{A}}(K)) = 0$ implies that $\pi_{q-1}^{\mathcal{A}}(X \otimes_{A^a} \tau_{\ge 1} K) \to \pi_{q-1}^{\mathcal{A}}(X \otimes_{A^a} K)$ is surjective while its composite to $\pi_{q-1}^{\mathcal{A}}(X \otimes_{A^a} \widetilde{F})$ is an isomorphism, so the rightmost arrow is injective. Hence, $\pi_q^{\mathcal{A}}(X \otimes_{A^a} M) = 0$.

For~\textup{(2)}, for any $N \in \mathcal{A}_{[0,0]}$, we have $N_! \in \mathcal{D}_{[0,0]}$ and $\underline{\mathrm{Hom}}_A(P_r, N_!) \in \mathcal{D}_{[0,0]}$ for each $r \ge 1$, so $N_* \simeq \varprojlim_{r \ge 1} \underline{\mathrm{Hom}}_A(P_r, N_!)$ has homotopy concentrated in degrees $0$ and $-1$, with $\pi_0(N_*) \cong \mathrm{Hom}_{\pi_0(A)}(\pi_0(\mathfrak{m}), N_!)$ matching \cite[Section~2.2]{GR03}. By Lemma~\ref{lem:almost-postnikov-cospan}\textup{(1)(b)}, $D \xrightarrow{\sim} \varprojlim_{m \ge 0} \tau_{\le m} D$ in $\mathrm{CAlg}(\mathcal{A})$, so $D_* \xrightarrow{\sim} \varprojlim_{m \ge 0} (\tau_{\le m} D)_*$ in $\mathrm{CAlg}(\mathcal{D})$. For each $m \ge 1$, the fiber $\Sigma^m(\pi_m^{\mathcal{A}}(D))_*$ of $(\tau_{\le m} D)_* \to (\tau_{\le m-1} D)_*$ has homotopy concentrated in degrees $m$ and $m - 1$, so Milnor's exact sequence gives $\pi_0(D_*) \xrightarrow{\sim} \pi_0((\tau_{\le 1} D)_*)$. For $m = 1$, setting $F = \Sigma \pi_1^{\mathcal{A}}(D) = \mathrm{fib}(\tau_{\le 1} D \to \tau_{\le 0} D)$, we have $\pi_{-1}(F_*) = 0$ and an exact sequence $\pi_0(F_*) \to \pi_0((\tau_{\le 1} D)_*) \xrightarrow{\rho_D} \pi_0((D_0)_*) \to 0$. Since $F \otimes_{A^a} F \in \mathcal{A}_{\ge 2}$ while $\tau_{\le 1} D \in \mathcal{A}_{\le 1}$, the composite $F \otimes_{A^a} F \to \tau_{\le 1} D \otimes_{A^a} \tau_{\le 1} D \xrightarrow{\mu} \tau_{\le 1} D$ is nullhomotopic; lax symmetric monoidal functoriality of $(-)_*$ gives $\ker(\rho_D)^2 = 0$, and any idempotent $e_0 \in \pi_0((D_0)_*)$ lifts uniquely to $3x^2 - 2x^3 \in \pi_0(D_*)$ for any preimage $x$.
\end{proof}

\begin{lemma}
\label{lem:almost-separability-dualizability}
Let $(A, \mathfrak{m})$ be an almost setup in $\mathrm{Sp}$ with $\mathfrak{m}_0 = \bar{\mathfrak{m}}_0 \subset \pi_0(A)$. Each flat object $C \in \mathrm{CAlg}_{A^a}(\mathcal{A}_{\ge 0})$ with $\pi_0^{\mathcal{A}}(C) \in \mathrm{AF\acute{E}t}(\pi_0(A), \mathfrak{m}_0)$ splits as $C \otimes_{A^a} C \xrightarrow{\sim} C \times D'$ in $\mathrm{CAlg}_{A^a}(\mathcal{A})$, satisfies $L_{C/A^a}^{\mathbb{E}_\infty} \simeq 0$, is dualizable in $\mathcal{A}$, and therefore belongs to $\mathrm{AF\acute{E}t}(A, \mathfrak{m})$.
\end{lemma}

\begin{proof}
Set $A_0^a = \tau_{\le 0} A^a \in \mathrm{CAlg}(\mathcal{A}_{[0,0]})$, identifying $\pi_0^{\mathcal{A}}(A^a) = \pi_0(A)^a$, let $C_0 = \pi_0^{\mathcal{A}}(C) \in \mathrm{AF\acute{E}t}(\pi_0(A), \mathfrak{m}_0)$, and set $D = C \otimes_{A^a} C \in \mathrm{CAlg}_{A^a}(\mathcal{A}_{\ge 0})$, which satisfies $D_0 = \pi_0^{\mathcal{A}}(D) \cong C_0 \otimes_{A_0^a} C_0$ by flatness of $C$. Let $e_0 \in \pi_0((C_0 \otimes_{A_0^a} C_0)_*)$ be the almost separability idempotent of $C_0$ \cite[Prop.~3.1.4]{GR03}, and let $e \in \pi_0(D_*)$ be its unique idempotent lift provided by Lemma~\ref{lem:almost-flat-idempotent}\textup{(2)}. Viewing $e \colon A^a \to D$ as a $D$-module endomorphism $\cdot e \colon D \to D$ with $(\cdot e)^2 \simeq \cdot e$, form the sequential colimit $D[e^{-1}] = \varinjlim(D \xrightarrow{\cdot e} D \to \cdots)$ in $\mathrm{Mod}_D(\mathcal{A})$. Multiplication by $e$ is an equivalence on $D[e^{-1}]$ satisfying $(\cdot e)^2 \simeq \cdot e$, and, hence, is homotopic to $\mathrm{id}_{D[e^{-1}]}$; thus, $D[e^{-1}] \xrightarrow{\sim} D[e^{-1}] \otimes_D D[e^{-1}]$, lifting $D[e^{-1}]$ uniquely to an idempotent object of $\mathrm{CAlg}_D(\mathcal{A})$ \cite[Prop.~4.8.2.10]{HA}, and similarly for $D' = D[(1-e)^{-1}]$. Since filtered colimits are $t$-exact in $\mathcal{A}$ by Lemma~\ref{lem:almost-postnikov-cospan}\textup{(1)(b)}, we have $\pi_n^{\mathcal{A}}(D) \xrightarrow{\sim} e_0 \pi_n^{\mathcal{A}}(D) \oplus (1-e_0)\pi_n^{\mathcal{A}}(D) \cong \pi_n^{\mathcal{A}}(D[e^{-1}]) \oplus \pi_n^{\mathcal{A}}(D')$ for all $n \ge 0$, so Postnikov completeness gives a product splitting $D \xrightarrow{\sim} D[e^{-1}] \times D'$ in $\mathrm{CAlg}_{A^a}(\mathcal{A})$. Under $\pi_0((\mu_C)_*) \colon \pi_0(D_*) \to \pi_0(C_*)$, the idempotent $e$ maps to an idempotent lifting $\mu_0(e_0) = 1 \in \pi_0((C_0)_*)$, and, hence, equals $1 \in \pi_0(C_*)$ by uniqueness of idempotent lifts. Therefore, $\mu_C$ factors uniquely through a morphism $\bar{\mu}_C \colon D[e^{-1}] \to C$ in $\mathrm{CAlg}_D(\mathcal{A})$. By flatness of $C$, $\pi_n^{\mathcal{A}}(\bar{\mu}_C)$ identifies with $(\mu_0|_{e_0(C_0 \otimes_{A_0^a} C_0)}) \otimes_{A_0^a} \mathrm{id}_{\pi_n^{\mathcal{A}}(A^a)}$, which is an isomorphism for each $n \ge 0$. Hence, $\bar{\mu}_C \colon D[e^{-1}] \to C$ is an equivalence, giving $C \otimes_{A^a} C \xrightarrow{\sim} C \times D'$ in $\mathrm{CAlg}_{A^a}(\mathcal{A})$.

Since $C \simeq (C \otimes_{A^a} C)[e^{-1}]$ is an idempotent $(C \otimes_{A^a} C)$-algebra, we have $C \otimes_{C \otimes_{A^a} C} C \xrightarrow{\sim} C$; hence, for each $M \in \mathrm{Mod}_C(\mathcal{A})$,
\begin{align*}
  \mathrm{Map}_{\mathrm{Mod}_C(\mathcal{A})}\!\left(L_{C/(C \otimes_{A^a} C)}^{\mathbb{E}_\infty},\; M\right)
  &\;\simeq\; \mathrm{Map}_{\mathrm{CAlg}_{C \otimes_{A^a} C}(\mathcal{A})_{/C}}(C, C \oplus M) \\
  &\;\simeq\; \mathrm{Map}_{\mathrm{CAlg}_C(\mathcal{A})_{/C}}(C, C \oplus M) \;\simeq\; *,
\end{align*}
so $L_{C/(C \otimes_{A^a} C)}^{\mathbb{E}_\infty} \simeq 0$. Applying transitivity \cite[Prop.~7.3.3.6]{HA} to $C \xrightarrow{\iota_1} C \otimes_{A^a} C \xrightarrow{\mu_C} C$, where $\mu_C \circ \iota_1 \simeq \mathrm{id}_C$, gives a fiber sequence
\[
  L_{(C \otimes_{A^a} C)/C}^{\mathbb{E}_\infty} \otimes_{C \otimes_{A^a} C} C \longrightarrow L_{C/C}^{\mathbb{E}_\infty} \longrightarrow L_{C/(C \otimes_{A^a} C)}^{\mathbb{E}_\infty},
\]
whose middle and right terms vanish. By pushout base change \cite[Prop.~7.3.3.7]{HA}, $L_{(C \otimes_{A^a} C)/C}^{\mathbb{E}_\infty} \simeq L_{C/A^a}^{\mathbb{E}_\infty} \otimes_{A^a} C$ via $\iota_2$, whence $L_{C/A^a}^{\mathbb{E}_\infty} \simeq L_{(C \otimes_{A^a} C)/C}^{\mathbb{E}_\infty} \otimes_{C \otimes_{A^a} C} C \simeq 0$.

To prove dualizability of $C$ in $\mathcal{A}$, set $C^\vee = \underline{\mathrm{Hom}}_{\mathcal{A}}(C, A^a) \in \mathcal{A}$ with evaluation morphism $\mathrm{ev} \colon C^\vee \otimes_{A^a} C \to A^a$, and let $C_0^\vee = \mathrm{alHom}_{A_0^a}(C_0, A_0^a) \in \mathcal{A}_{[0,0]}$ denote the internal $\mathrm{Hom}$ in $\mathcal{A}_{[0,0]}$ \cite[Section~2.2]{GR03}. For any $M \in \mathcal{A}_{[0,0]} = \mathrm{Mod}_{A_0^a}(\mathcal{A})_{[0,0]}$, flatness of $C$ over $A^a$ gives $C \otimes_{A^a} A_0^a \simeq C_0$, so base change adjunction identifies $\underline{\mathrm{Hom}}_{\mathcal{A}}(C, M) \simeq \underline{\mathrm{Hom}}_{\mathrm{Mod}_{A_0^a}(\mathcal{A})}(C_0, M)$. Since $C_0$ is almost finitely generated projective over $A_0^a$ \cite[Section~2.4]{GR03}, for each $\varepsilon \in \mathfrak{m}_0$ there exist $N \ge 0$ and morphisms $u_0 \colon C_0 \to (A_0^a)^{\oplus N}$, $v_0 \colon (A_0^a)^{\oplus N} \to C_0$ with $v_0 \circ u_0 = \varepsilon \cdot \mathrm{id}_{C_0}$. Applying $\underline{\mathrm{Hom}}_{\mathrm{Mod}_{A_0^a}(\mathcal{A})}(-, M)$ shows that $\varepsilon$ annihilates $\pi_q^{\mathcal{A}}(\underline{\mathrm{Hom}}_{\mathcal{A}}(C, M))$ for each $q \neq 0$, so $\underline{\mathrm{Hom}}_{\mathcal{A}}(C, M) \in \mathcal{A}_{[0,0]}$ and the map $C_0^\vee \otimes_{A_0^a} M \to \underline{\mathrm{Hom}}_{\mathcal{A}}(C, M)$ is an isomorphism in $\mathcal{A}_{[0,0]}$.

Applying $\underline{\mathrm{Hom}}_{\mathcal{A}}(C, -)$ to the Postnikov tower $A^a \xrightarrow{\sim} \varprojlim_{m \ge 0} \tau_{\le m} A^a$ gives $C^\vee \xrightarrow{\sim} \varprojlim_{m \ge 0} \underline{\mathrm{Hom}}_{\mathcal{A}}(C, \tau_{\le m} A^a)$. For each $m \ge 0$, the fiber of $\underline{\mathrm{Hom}}_{\mathcal{A}}(C, \tau_{\le m} A^a) \to \underline{\mathrm{Hom}}_{\mathcal{A}}(C, \tau_{\le m-1} A^a)$ is $\Sigma^m \underline{\mathrm{Hom}}_{\mathcal{A}}(C, \pi_m^{\mathcal{A}}(A^a)) \simeq \Sigma^m(C_0^\vee \otimes_{A_0^a} \pi_m^{\mathcal{A}}(A^a))$, concentrated in degree $m$. Since $\mathcal{A}_{\ge q+2}$ is closed under arbitrary products by Lemma~\ref{lem:almost-postnikov-cospan}\textup{(1)(b)}, the fiber of $C^\vee \to \underline{\mathrm{Hom}}_{\mathcal{A}}(C, \tau_{\le q+1} A^a)$ lies in $\mathcal{A}_{\ge q+1}$ for each $q \ge 0$; hence, $C^\vee \in \mathcal{A}_{\ge 0}$ with $\pi_q^{\mathcal{A}}(C^\vee) \cong C_0^\vee \otimes_{A_0^a} \pi_q^{\mathcal{A}}(A^a)$ for all $q \ge 0$. Since $C_0^\vee$ is almost finitely generated projective and, hence, flat over $A_0^a$, Lemma~\ref{lem:almost-flat-idempotent}\textup{(1)} implies that $C^\vee$ is flat over $A^a$.

Consider the comparison morphism $\alpha_Y \colon C^\vee \otimes_{A^a} Y \to \underline{\mathrm{Hom}}_{\mathcal{A}}(C, Y)$ for $Y \in \mathcal{A}_{\ge 0}$. When $Y \in \mathcal{A}_{[0,0]}$, both sides lie in $\mathcal{A}_{[0,0]}$ and $\alpha_Y$ reduces to the isomorphism $C_0^\vee \otimes_{A_0^a} Y \to \mathrm{alHom}_{A_0^a}(C_0, Y)$; finite d\'evissage shows that $\alpha_{\tau_{\le m} Y}$ is an equivalence for each $m \ge 0$. Since $C^\vee$ is connective and flat over $A^a$, we have $C^\vee \otimes_{A^a} \tau_{\ge m+1} Y \in \mathcal{A}_{\ge m+1}$ and $C^\vee \otimes_{A^a} \tau_{\le m} Y \in \mathcal{A}_{[0, m]}$, whence $C^\vee \otimes_{A^a} \tau_{\le m} Y \simeq \tau_{\le m}(C^\vee \otimes_{A^a} Y)$. By Postnikov completeness of $\mathcal{A}$,
\[
  C^\vee \otimes_{A^a} Y \;\xrightarrow{\;\sim\;}\; \varprojlim_{m \ge 0} \left(C^\vee \otimes_{A^a} \tau_{\le m} Y\right) \;\xrightarrow[\;\sim\;]{\;\varprojlim \alpha_{\tau_{\le m} Y}\;}\; \varprojlim_{m \ge 0} \underline{\mathrm{Hom}}_{\mathcal{A}}(C, \tau_{\le m} Y) \;\xleftarrow{\;\sim\;}\; \underline{\mathrm{Hom}}_{\mathcal{A}}(C, Y).
\]
Setting $Y = C \in \mathcal{A}_{\ge 0}$ gives an equivalence $\alpha_C \colon C \otimes_{A^a} C^\vee \to \underline{\mathrm{Hom}}_{\mathcal{A}}(C, C)$, so $\mathrm{id}_C$ lifts to a coevaluation morphism $\mathrm{coev} \colon A^a \to C \otimes_{A^a} C^\vee$ satisfying the first triangle identity $(\mathrm{id}_C \otimes \mathrm{ev}) \circ (\mathrm{coev} \otimes \mathrm{id}_C) \simeq \mathrm{id}_C$. Setting $\psi = (\mathrm{ev} \otimes \mathrm{id}_{C^\vee}) \circ (\mathrm{id}_{C^\vee} \otimes \mathrm{coev}) \in \mathrm{End}_{\mathcal{A}}(C^\vee)$, bifunctoriality in $\mathcal{A}$ gives
\[
  \mathrm{ev} \circ (\psi \otimes \mathrm{id}_C)
  \;\simeq\; \mathrm{ev} \circ \left(\mathrm{id}_{C^\vee} \otimes \left((\mathrm{id}_C \otimes \mathrm{ev}) \circ (\mathrm{coev} \otimes \mathrm{id}_C)\right)\right)
  \;\simeq\; \mathrm{ev}.
\]
By the universal property of $C^\vee$, this forces $\psi \simeq \mathrm{id}_{C^\vee}$, so $C$ is dualizable in $\mathcal{A}$.
\end{proof}

\begin{lemma}
\label{lem:spherical-almost-lift}
Let $(A, \mathfrak{m})$ be an almost setup in $\mathrm{Sp}$ with $\mathfrak{m}_0 = \bar{\mathfrak{m}}_0 \subset \pi_0(A)$. Truncation induces an equivalence of $\infty$-categories
\[
  \pi_0^{\mathcal{A}} \colon \mathrm{AF\acute{E}t}(A, \mathfrak{m}) \;\xrightarrow{\;\sim\;}\; \mathrm{AF\acute{E}t}\!\left(\pi_0(A), \mathfrak{m}_0\right).
\]
\end{lemma}

\begin{proof}
Set $A_0^a = \tau_{\le 0} A^a \in \mathrm{CAlg}(\mathcal{A}_{[0,0]})$, identifying $\pi_0^{\mathcal{A}}(A^a) = \pi_0(A)^a$. To verify that $\pi_0^{\mathcal{A}}$ lands in $\mathrm{AF\acute{E}t}(\pi_0(A), \mathfrak{m}_0)$, let $C \in \mathrm{AF\acute{E}t}(A, \mathfrak{m})$ with dual $C^\vee$ in $\mathcal{A}$. For any $X \in \mathcal{A}_{\le -1}$, right completeness of $\mathcal{D}$ gives $X_! \simeq \varinjlim_{n \ge 1} \tau_{\ge -n}^{\mathcal{D}}(X_!)$, and applying the $t$-exact colimit-preserving functor $(-)^a$ gives $X \simeq \varinjlim_{n \ge 1} \tau_{\ge -n}^{\mathcal{A}} X$. Since $C$ is flat over $A^a$, finite d\'evissage shows $C \otimes_{A^a} \tau_{\ge -n}^{\mathcal{A}} X \in \mathcal{A}_{\le -1}$ for each $n \ge 1$; by $t$-exactness of filtered colimits from Lemma~\ref{lem:almost-postnikov-cospan}\textup{(1)(b)}, $C \otimes_{A^a} X \in \mathcal{A}_{\le -1}$, so $\mathrm{Map}_{\mathcal{A}}(C^\vee, X) \simeq \mathrm{Map}_{\mathcal{A}}(A^a, C \otimes_{A^a} X) \simeq *$. Hence, $C^\vee \in \mathcal{A}_{\ge 0}$, and since $\pi_0^{\mathcal{A}} \colon \mathcal{A}_{\ge 0} \to \mathcal{A}_{[0,0]}$ is symmetric monoidal, $\pi_0^{\mathcal{A}}(C^\vee)$ is a dual of $\pi_0^{\mathcal{A}}(C)$ in $\mathcal{A}_{[0,0]}$. Applying $\pi_0^{\mathcal{A}}$ to the $(C \otimes_{A^a} C)$-module section of $\mu_C$ gives a $(\pi_0^{\mathcal{A}}(C) \otimes_{A_0^a} \pi_0^{\mathcal{A}}(C))$-module section of $\mu_{\pi_0^{\mathcal{A}}(C)}$, since $\pi_0^{\mathcal{A}}(C \otimes_{A^a} C) \cong \pi_0^{\mathcal{A}}(C) \otimes_{A_0^a} \pi_0^{\mathcal{A}}(C)$ by flatness. Thus, $\pi_0^{\mathcal{A}}(C) \in \mathrm{AF\acute{E}t}(\pi_0(A), \mathfrak{m}_0)$, and Lemma~\ref{lem:almost-separability-dualizability} gives $L_{C/A^a}^{\mathbb{E}_\infty} \simeq 0$.

For full faithfulness, let $C_1, C_2 \in \mathrm{AF\acute{E}t}(A, \mathfrak{m})$. By Postnikov completeness of $\mathcal{A}$, $C_2 \xrightarrow{\sim} \varprojlim_{m \ge 0} \tau_{\le m} C_2$ in $\mathrm{CAlg}_{A^a}(\mathcal{A})$. Set $\widetilde{C}_2 = \tau_{\ge 0}((C_2)_*) \in \mathrm{CAlg}_A(\mathcal{D}_{\ge 0})$. Since $(C_2)_* \in \mathcal{D}_{\ge -1}$ with $(\pi_{-1}((C_2)_*))^a \simeq \pi_{-1}^{\mathcal{A}}(C_2) = 0$, the fiber of $\widetilde{C}_2 \to (C_2)_*$ lies in $\mathcal{K}$, so $(\widetilde{C}_2)^a \xrightarrow{\sim} C_2$ in $\mathrm{CAlg}_{A^a}(\mathcal{A})$. Applying the $t$-exact symmetric monoidal functor $(-)^a$ to the square-zero extension $\tau_{\le m} \widetilde{C}_2 \to \tau_{\le m-1} \widetilde{C}_2$ in $\mathrm{CAlg}(\mathcal{D}_{\ge 0})$ \cite[Cor.~7.4.1.28]{HA} exhibits $\tau_{\le m} C_2 \to \tau_{\le m-1} C_2$ as a square-zero extension in $\mathrm{CAlg}_{A^a}(\mathcal{A})$ classified by a derivation into $\Sigma^{m+1}\pi_m^{\mathcal{A}}(C_2)$ for each $m \ge 1$. Since $L_{C_1/A^a}^{\mathbb{E}_\infty} \simeq 0$, the fiber of $\mathrm{Map}_{\mathrm{CAlg}_{A^a}(\mathcal{A})}(C_1, \tau_{\le m} C_2) \to \mathrm{Map}_{\mathrm{CAlg}_{A^a}(\mathcal{A})}(C_1, \tau_{\le m-1} C_2)$ over any point is contractible. Passing to $\varprojlim_m$ gives an equivalence $\mathrm{Map}_{\mathrm{CAlg}_{A^a}(\mathcal{A})}(C_1, C_2) \allowbreak \to \mathrm{Map}_{\mathrm{CAlg}(\mathcal{A}_{[0,0]})}(\pi_0^{\mathcal{A}}(C_1), \pi_0^{\mathcal{A}}(C_2))$.

For essential surjectivity, let $C_0 \in \mathrm{AF\acute{E}t}(\pi_0(A), \mathfrak{m}_0)$. We construct by induction on $m \ge 0$ a tower of objects $C^{(m)} \in \mathrm{CAlg}_{\tau_{\le m} A^a}(\mathcal{A})$ such that $C^{(m)} \in \mathcal{A}_{[0,m]}$ is flat over $\tau_{\le m} A^a$ with $C^{(m)} \otimes_{\tau_{\le m} A^a} \tau_{\le m-1} A^a \xrightarrow{\sim} C^{(m-1)}$ and $C^{(0)} = C_0$. Assume $C^{(m-1)}$ has been constructed for some $m \ge 1$. Applying $(-)^a$ to the square-zero extension $\tau_{\le m} A \to \tau_{\le m-1} A$ in $\mathrm{CAlg}_A(\mathrm{Sp})$ \cite[Cor.~7.4.1.28]{HA} exhibits $\tau_{\le m} A^a \to \tau_{\le m-1} A^a$ as a square-zero extension in $\mathrm{CAlg}(\mathcal{A})$ classified by a derivation $d_m \colon L_{\tau_{\le m-1} A^a / A^a}^{\mathbb{E}_\infty} \to \Sigma^{m+1}\pi_m^{\mathcal{A}}(A^a)$. Applying Lemma~\ref{lem:almost-separability-dualizability} to the connective algebra $\tau_{\le m-1} A$ and $C^{(m-1)}$ gives $L_{C^{(m-1)}/\tau_{\le m-1} A^a}^{\mathbb{E}_\infty} \simeq 0$, so transitivity gives $L_{\tau_{\le m-1} A^a / A^a}^{\mathbb{E}_\infty} \otimes_{\tau_{\le m-1} A^a} C^{(m-1)} \xrightarrow{\sim} L_{C^{(m-1)}/A^a}^{\mathbb{E}_\infty}$. Base changing $d_m$ along $\tau_{\le m-1} A^a \to C^{(m-1)}$ produces a derivation $\tilde{d}_m \colon L_{C^{(m-1)}/A^a}^{\mathbb{E}_\infty} \to \Sigma^{m+1}(C_0 \otimes_{A_0^a} \pi_m^{\mathcal{A}}(A^a))$, whose associated square-zero extension $C^{(m)} \in \mathrm{CAlg}_{\tau_{\le m} A^a}(\mathcal{A})$ satisfies $\pi_q^{\mathcal{A}}(C^{(m)}) \cong C_0 \otimes_{A_0^a} \pi_q^{\mathcal{A}}(\tau_{\le m} A^a)$ for all $q \ge 0$. By Lemma~\ref{lem:almost-flat-idempotent}\textup{(1)}, $C^{(m)}$ is flat over $\tau_{\le m} A^a$ with $C^{(m)} \otimes_{\tau_{\le m} A^a} \tau_{\le m-1} A^a \xrightarrow{\sim} C^{(m-1)}$. Setting $C = \varprojlim_{m \ge 0} C^{(m)} \in \mathrm{CAlg}_{A^a}(\mathcal{A})$, closure of $\mathcal{A}_{\ge q+2}$ under arbitrary products gives $\tau_{\le m} C \xrightarrow{\sim} C^{(m)}$ for all $m \ge 0$, so $C \in \mathcal{A}_{\ge 0}$ satisfies $\pi_q^{\mathcal{A}}(C) \cong C_0 \otimes_{A_0^a} \pi_q^{\mathcal{A}}(A^a)$ for all $q \ge 0$. By Lemma~\ref{lem:almost-flat-idempotent}\textup{(1)} and Lemma~\ref{lem:almost-separability-dualizability}, $C$ lies in $\mathrm{AF\acute{E}t}(A, \mathfrak{m})$ with $\pi_0^{\mathcal{A}}(C) \cong C_0$.
\end{proof}

\begin{proposition}
\label{prop:E2-almost-lift}
Let $(A, \mathfrak{m})$ be an almost setup in $\mathrm{Sp}$.
\begin{enumerate}
  \item[\textup{(1)}] For any $S \in \mathrm{Alg}_{\mathbb{E}_2}(\mathrm{Mod}_A(\mathrm{Sp})_{\ge 0})$, central base change $F(-) = (-) \otimes_{A^a} S^a$ restricts to a functor $\mathrm{AF\acute{E}t}(A, \mathfrak{m}) \to \mathrm{AF\acute{E}t}^{\mathbb{E}_1}(S, \mathfrak{m})$, which is an equivalence whenever $S = A = \mathrm{H}B_0$ is discrete commutative.
  \item[\textup{(2)}] When $\underline{A} \in \mathrm{PerfPrism}^{\mathrm{str}}(\mathrm{Sp}, \mathrm{H}\mathbb{F}_p)$ has discrete tilt $R = \mathrm{H}R_0$ and $\mathfrak{m} = \mathfrak{m}_\partial$, truncation induces an equivalence of $\infty$-categories
  \[
    \pi_0^{\mathcal{A}} \colon \mathrm{AF\acute{E}t}^{\mathbb{E}_1}(S, \mathfrak{m}_\partial) \;\xrightarrow{\;\sim\;}\; \mathrm{AF\acute{E}t}\!\left(S_0, \bar{\mathfrak{m}}_{\partial, S}\right).
  \]
\end{enumerate}
The same assertions, together with Lemmas~\ref{lem:almost-separability-dualizability} and~\ref{lem:spherical-almost-lift}, hold over $(\mathcal{D}(\mathbb{Z}), \mathbb{F}_p)$ with $\mathcal{D}(\mathbb{Z})$ and $\mathbb{F}_p$ in place of $\mathrm{Sp}$ and $\mathrm{H}\mathbb{F}_p$.
\end{proposition}

\begin{proof}
For~\textup{(1)}, set $A_0^a = \tau_{\le 0} A^a$ and $\mathcal{M} = \mathrm{LMod}_{S^a}(\mathcal{A})$. For any $C \in \mathrm{AF\acute{E}t}(A, \mathfrak{m})$, set $T = F(C) = C \otimes_{A^a} S^a \in \mathrm{Alg}_{\mathbb{E}_1}(\mathcal{M})$. Since $C, S^a \in \mathcal{A}_{\ge 0}$ and $F \colon \mathcal{A} \to \mathcal{M}$ is a central $\mathbb{E}_1$-monoidal functor, $T$ lies in $\mathcal{M}_{\ge 0}$, both $T \otimes_{S^a} N \simeq C \otimes_{A^a} N$ and $N \otimes_{S^a} T \simeq N \otimes_{A^a} C$ lie in $\mathcal{M}_{[0,0]}$ for each $N \in \mathcal{M}_{[0,0]}$, and $T$ inherits left and right duals equivalent to $F(C^\vee)$ together with a bimodule section of $\mu_T \colon T \otimes_{S^a} T \to T$ from the product splitting of $\mu_C$ given by Lemma~\ref{lem:almost-separability-dualizability}. Since $S^a$ is an $\mathbb{E}_2$-algebra, $\pi_0^{\mathcal{A}}(S^a)$ is commutative, so $\pi_0^{\mathcal{A}}(T) \cong \pi_0^{\mathcal{A}}(C) \otimes_{A_0^a} \pi_0^{\mathcal{A}}(S^a)$ is commutative. Thus, $F$ restricts to $\mathrm{AF\acute{E}t}(A, \mathfrak{m}) \to \mathrm{AF\acute{E}t}^{\mathbb{E}_1}(S, \mathfrak{m})$. When $S = A = \mathrm{H}B_0$ is discrete commutative, the composite $\pi_0^{\mathcal{A}} \circ F \colon \mathrm{AF\acute{E}t}(\mathrm{H}B_0, \mathfrak{m}) \to \mathrm{AF\acute{E}t}(B_0, \mathfrak{m}_0)$ is an equivalence by Lemma~\ref{lem:spherical-almost-lift}, while $\pi_0^{\mathcal{A}} \colon \mathrm{AF\acute{E}t}^{\mathbb{E}_1}(\mathrm{H}B_0, \mathfrak{m}) \to \mathrm{AF\acute{E}t}(B_0, \mathfrak{m}_0)$ is fully faithful by Corollary~\ref{cor:E1-AFEt-pi0-ff}; hence, both $\pi_0^{\mathcal{A}}$ and $F$ are equivalences.

For~\textup{(2)}, by Corollary~\ref{cor:E1-AFEt-pi0-ff} it suffices to prove that $\pi_0^{\mathcal{A}} \colon \mathrm{AF\acute{E}t}^{\mathbb{E}_1}(S, \mathfrak{m}_\partial) \to \mathrm{AF\acute{E}t}(S_0, \bar{\mathfrak{m}}_{\partial, S})$ is essentially surjective. Let $T_0 \in \mathrm{AF\acute{E}t}(S_0, \bar{\mathfrak{m}}_{\partial, S})$. As shown prior to Theorem~\ref{thm:unified-tilting} and in Proposition~\ref{prop:forgetful-rigidity}\textup{(1)(b)}, $J \simeq A$ is generated by a distinguished element $\xi \in W(R_0)$, with $A \simeq \mathbb{S}W(R_0)$ and $S \simeq \mathrm{H}S_0$ in $\mathrm{Alg}_{\mathbb{E}_2}(\mathrm{Mod}_A(\mathrm{Sp}))$ by the perfectoid Hopkins--Mahowald theorem \cite[Thm.~1.13]{Mao23}.

For any $A' \in \mathrm{CAlg}(\mathrm{Sp})$ and $S' \in \mathrm{Alg}_{\mathbb{E}_2}(\mathrm{Mod}_{A'}(\mathrm{Sp}))$, the lax symmetric monoidal forgetful functor $U_{A'} \colon \mathrm{Mod}_{A'}(\mathrm{Sp}) \to \mathrm{Sp}$ is conservative and preserves all colimits, so the induced lax $\mathbb{E}_1$-monoidal functor $\widetilde{U}_{A'} \colon \mathrm{LMod}_{S'}(\mathrm{Mod}_{A'}(\mathrm{Sp})) \to \mathrm{LMod}_{S'}(\mathrm{Sp})$ is an equivalence of underlying $\infty$-categories; its lax monoidal comparison morphism $S' \otimes_{S' \otimes_{\mathbb{S}} S'} (\widetilde{U}_{A'}(M) \otimes_{\mathbb{S}} \widetilde{U}_{A'}(N)) \to \widetilde{U}_{A'}(S' \otimes_{S' \otimes_{A'} S'} (M \otimes_{A'} N))$ preserves colimits in each variable and reduces on $M = N = S'$ via $S' \otimes_{A'} S' \simeq (S' \otimes_{\mathbb{S}} S') \otimes_{A' \otimes_{\mathbb{S}} A'} A'$ to $\mathrm{id}_{S'}$, so $\widetilde{U}_{A'}$ is an equivalence of $\mathbb{E}_1$-monoidal $\infty$-categories. Taking $A' = A$ gives an $\mathbb{E}_1$-monoidal equivalence $\mathrm{LMod}_S(\mathrm{Mod}_A(\mathrm{Sp})) \to \mathrm{LMod}_{\mathrm{H}S_0}(\mathrm{Sp}) \simeq \mathrm{Mod}_{\mathrm{H}S_0}(\mathrm{Sp})$. Passing to the Verdier quotient by $\ker(-\otimes_A \mathfrak{m}_\partial) = \ker(-\otimes_{\mathrm{H}S_0} (\mathfrak{m}_\partial \otimes_A \mathrm{H}S_0))$ identifies $\mathcal{M} \simeq \mathrm{Mod}_{\mathrm{H}S_0}^{\mathrm{alm}}(\mathrm{Sp})$ as $\mathbb{E}_1$-monoidal $\infty$-categories, so the discrete commutative case in~\textup{(1)} gives a lift $T \in \mathrm{AF\acute{E}t}^{\mathbb{E}_1}(S, \mathfrak{m}_\partial)$ of $T_0$.

The same statements hold in $\mathcal{D}(\mathbb{Z})$ with $\mathbb{Z}$ and $\mathbb{F}_p$: the arguments for Lemma~\ref{lem:almost-postnikov-cospan}, Corollary~\ref{cor:E1-AFEt-pi0-ff}, Lemmas~\ref{lem:almost-flat-idempotent}, \ref{lem:almost-separability-dualizability}, and~\ref{lem:spherical-almost-lift}, and~\textup{(1)} above apply verbatim in $\mathcal{D}(\mathbb{Z})$, and for $S_{\mathbb{Z}} = \mathrm{H}W(R_0) /\!/_{\mathbb{E}_2}^\wedge (\xi)$ the symmetric monoidal left adjoint $(-\otimes_{\mathbb{S}} \mathrm{H}\mathbb{Z})^\wedge_p \colon\allowbreak \mathrm{Mod}_{\mathbb{S}W(R_0)}(\mathrm{Sp})^\wedge_p \to\allowbreak \mathrm{Mod}_{\mathrm{H}W(R_0)}(\mathcal{D}(\mathbb{Z}))^\wedge_p$ commutes with $p$-complete free $\mathbb{E}_2$-quotients and induces an $\mathbb{E}_2$-ring spectrum morphism $\gamma \colon \mathrm{H}S_0 \simeq S_{\mathrm{Sp}} \to (S_{\mathrm{Sp}} \otimes_{\mathbb{S}} \mathrm{H}\mathbb{Z})^\wedge_p \simeq S_{\mathbb{Z}}$ with $\pi_0(\gamma) = \mathrm{id}_{S_0}$. Applying $\widetilde{U}_{A_{\mathbb{Z}}}$ to $A_{\mathbb{Z}} = \mathrm{H}W(R_0)$ gives an equivalence of $\mathbb{E}_1$-monoidal $\infty$-categories $\mathrm{LMod}_{S_{\mathbb{Z}}}(\mathrm{Mod}_{A_{\mathbb{Z}}}(\mathcal{D}(\mathbb{Z}))) \to \mathrm{LMod}_{S_{\mathbb{Z}}}(\mathrm{Sp})$, and base change along $\gamma$ gives a colimit-preserving $\mathbb{E}_1$-monoidal functor $-\otimes_{\mathrm{H}S_0} S_{\mathbb{Z}} \colon \mathrm{Mod}_{\mathrm{H}S_0}(\mathrm{Sp}) \to \mathrm{LMod}_{S_{\mathbb{Z}}}(\mathrm{Sp})$. Let $\mathfrak{m}_{S_0} = \mathfrak{m}_\partial \otimes_{\mathrm{H}W(R_0)} \mathrm{H}S_0 \to \mathrm{H}S_0$. Since $\mathfrak{m}_\partial$ is a discrete flat $W(R_0)$-module, $\pi_0(\gamma) = \mathrm{id}_{S_0}$, and $\bar{\mathfrak{m}}_{\partial, S}^2 = \bar{\mathfrak{m}}_{\partial, S}$, on the generator $\mathrm{H}S_0/\mathfrak{m}_{S_0}$ of $\ker(-\otimes_{\mathrm{H}S_0} \mathfrak{m}_{S_0})$ we have $\bar{\mathfrak{m}}_{\partial, S} \cdot \pi_q((\mathrm{H}S_0/\mathfrak{m}_{S_0}) \otimes_{\mathrm{H}S_0} S_{\mathbb{Z}}) = 0$ for all $q \in \mathbb{Z}$, so $(\mathrm{H}S_0/\mathfrak{m}_{S_0}) \otimes_{\mathrm{H}S_0} S_{\mathbb{Z}}$ is annihilated by $-\otimes_{A_{\mathbb{Z}}} \mathfrak{m}_\partial$. Hence, $-\otimes_{\mathrm{H}S_0} S_{\mathbb{Z}}$ descends across the almost quotients to a colimit-preserving $\mathbb{E}_1$-monoidal functor $\Psi \colon \mathrm{Mod}_{\mathrm{H}S_0}^{\mathrm{alm}}(\mathrm{Sp}) \to \mathcal{M}_{\mathbb{Z}}$. Letting $\widetilde{T}_0 \in \mathrm{AF\acute{E}t}(\mathrm{H}S_0, \mathfrak{m}_{S_0})$ denote the lift of $T_0$ given by Lemma~\ref{lem:spherical-almost-lift}, the object $T = \Psi(\widetilde{T}_0) \in \mathrm{Alg}_{\mathbb{E}_1}(\mathcal{M}_{\mathbb{Z}})$ inherits left and right dualizability, with dual $\Psi(\widetilde{T}_0^\vee)$, and separability since $\Psi$ is $\mathbb{E}_1$-monoidal. Letting $\Psi^R \colon \mathcal{M}_{\mathbb{Z}} \to \mathrm{Mod}_{\mathrm{H}S_0}^{\mathrm{alm}}(\mathrm{Sp})$ denote the conservative $t$-exact forgetful right adjoint to $\Psi$, for any $N \in (\mathcal{M}_{\mathbb{Z}})_{[0,0]}$ the projection formula for the $\mathbb{E}_1$-monoidal adjunction $\Psi \dashv \Psi^R$ and the dualizable object $\widetilde{T}_0$ identifies $\Psi^R(T \otimes_{S_{\mathbb{Z}}^a} N) \simeq \widetilde{T}_0 \otimes_{(\mathrm{H}S_0)^a} \Psi^R(N)$ and $\Psi^R(N \otimes_{S_{\mathbb{Z}}^a} T) \simeq \Psi^R(N) \otimes_{(\mathrm{H}S_0)^a} \widetilde{T}_0$, both concentrated in degree $0$ by flatness of $\widetilde{T}_0$ over $(\mathrm{H}S_0)^a$. Since $T$ lies in $(\mathcal{M}_{\mathbb{Z}})_{\ge 0}$ with $\pi_0^{\mathcal{A}_{\mathbb{Z}}}(T) \cong T_0 \otimes_{S_0^a} S_0^a \cong T_0$, we obtain $T \in \mathrm{AF\acute{E}t}^{\mathbb{E}_1}(S_{\mathbb{Z}}, \mathfrak{m}_\partial)$ lifting $T_0$.
\end{proof}

Pro-nilpotent almost finite \'etale tilting holds without any radical condition on $(p, J)$, while lifting to the uncompleted categories holds under the radical hypotheses $I_{R_0} \subset \sqrt{\bar{\mathfrak{m}}_{\partial, R}}$ and $p \in \sqrt{\bar{\mathfrak{m}}_{\partial, S}}$.

\begin{theorem}
\label{thm:unified-AFEt-tilting}
Let $\underline{A} \in \mathrm{PerfPrism}^{\mathrm{str}}(\mathrm{Sp}, \mathrm{H}\mathbb{F}_p)$ have discrete tilt $R = \mathrm{H}R_0$, and let $(A, \mathfrak{m}_\partial)$ be an almost setup in $\mathrm{Sp}$.
\begin{enumerate}
  \item[\textup{(1)}] Base change along the projections modulo $I_A$ and modulo $p$ induces equivalences of $\infty$-categories
  \[
    \mathrm{AF\acute{E}t}^{\wedge_p, \mathbb{E}_1}\!\left(S, \mathfrak{m}_\partial\right) \;\xleftarrow[\;\sim\;]{\;L_{\mathrm{AF\acute{E}t}}^\wedge\;}\; \mathrm{AF\acute{E}t}^{\wedge_{(p, J)}}\!\left(A, \mathfrak{m}_\partial\right) \;\xrightarrow[\;\sim\;]{\;R_{\mathrm{AF\acute{E}t}}^\wedge\;}\; \mathrm{AF\acute{E}t}^{\wedge_{J_R}}\!\left(R, \mathfrak{m}_\partial\right),
  \]
  and reduction modulo $(p, I_A)$ identifies all three pro-nilpotent $\infty$-categories with the category $\mathrm{AF\acute{E}t}(\mathrm{H}(R_0/I_{R_0}), \mathfrak{m}_\partial)$ and with $\mathrm{AF\acute{E}t}(R_0/I_{R_0}, \bar{\mathfrak{m}}_{\partial, R_0/I_{R_0}})$.
  \item[\textup{(2)}] For the completion functors:
  \begin{enumerate}
    \item[\textup{(a)}] If $I_{R_0} \subset \sqrt{\bar{\mathfrak{m}}_{\partial, R}}$, then $\mathrm{AF\acute{E}t}(R, \mathfrak{m}_\partial) \to \mathrm{AF\acute{E}t}^{\wedge_{J_R}}(R, \mathfrak{m}_\partial)$ is an equivalence.
    \item[\textup{(b)}] If $p \in \sqrt{\bar{\mathfrak{m}}_{\partial, S}}$, then $\mathrm{AF\acute{E}t}^{\mathbb{E}_1}(S, \mathfrak{m}_\partial) \to \mathrm{AF\acute{E}t}^{\wedge_p, \mathbb{E}_1}(S, \mathfrak{m}_\partial)$ is an equivalence.
  \end{enumerate}
  In particular, whenever both $p \in \sqrt{\bar{\mathfrak{m}}_{\partial, S}}$ and $I_{R_0} \subset \sqrt{\bar{\mathfrak{m}}_{\partial, R}}$ hold, one obtains equivalences of uncompleted categories:
  \[
    \mathrm{AF\acute{E}t}^{\mathbb{E}_1}\!\left(S, \mathfrak{m}_\partial\right) \;\xleftarrow{\;\sim\;}\; \mathrm{AF\acute{E}t}^{\wedge_{(p, J)}}\!\left(A, \mathfrak{m}_\partial\right) \;\xrightarrow{\;\sim\;}\; \mathrm{AF\acute{E}t}\!\left(R, \mathfrak{m}_\partial\right).
  \]
\end{enumerate}
The same equivalences hold over $(\mathcal{D}(\mathbb{Z}), \mathbb{F}_p)$ with $\mathcal{D}(\mathbb{Z})$ and $\mathbb{F}_p$ in place of $\mathrm{Sp}$ and $\mathrm{H}\mathbb{F}_p$.
\end{theorem}

\begin{proof}
By Lemma~\ref{lem:almost-postnikov-cospan}\textup{(1)(c)} and base change from $\pi_0(A)$, each induced idempotent ideal $\bar{\mathfrak{m}}_{\partial, B} \subset B$ on a discrete $\pi_0(A)$-algebra $B$ satisfies flatness of $\bar{\mathfrak{m}}_{\partial, B} \otimes_B \bar{\mathfrak{m}}_{\partial, B} \cong \pi_0(\mathfrak{m}_\partial) \otimes_{\pi_0(A)} B$ over $B$ as required in \cite[Section~2.1]{GR03}.

To prove~\textup{(1)}, for integers $m, n \ge 1$ set
\begin{align*}
  A_{m, n} &= W(R_0)/(p^m, I_A^n), \qquad S_m = S_0/p^m S_0 \;\cong\; W(R_0)/(p^m, I_A), \\
  R_n &= R_0/I_{R_0}^n \;\cong\; W(R_0)/(p, I_A^n),
\end{align*}
noting that $A_{1, 1} = S_1 = R_1 = R_0/I_{R_0}$. By Lemma~\ref{lem:spherical-almost-lift} and Proposition~\ref{prop:E2-almost-lift}\textup{(1)}, the truncation functor $\pi_0^{\mathcal{A}}$ induces equivalences of $\infty$-categories
\begin{align*}
  \mathrm{AF\acute{E}t}(\mathrm{H}A_{m, n}, \mathfrak{m}_\partial) &\;\xrightarrow{\;\sim\;}\; \mathrm{AF\acute{E}t}(A_{m, n}, \bar{\mathfrak{m}}_{\partial, A_{m, n}}), \\
  \mathrm{AF\acute{E}t}^{\mathbb{E}_1}(\mathrm{H}S_m, \mathfrak{m}_\partial) &\;\xrightarrow{\;\sim\;}\; \mathrm{AF\acute{E}t}(S_m, \bar{\mathfrak{m}}_{\partial, S_m}), \\
  \mathrm{AF\acute{E}t}(\mathrm{H}R_n, \mathfrak{m}_\partial) &\;\xrightarrow{\;\sim\;}\; \mathrm{AF\acute{E}t}(R_n, \bar{\mathfrak{m}}_{\partial, R_n}), \\
  \mathrm{AF\acute{E}t}(\mathrm{H}(R_0/I_{R_0}), \mathfrak{m}_\partial) &\;\xrightarrow{\;\sim\;}\; \mathrm{AF\acute{E}t}(R_0/I_{R_0}, \bar{\mathfrak{m}}_{\partial, R_0/I_{R_0}}).
\end{align*}
For each $m, n \ge 1$, the kernels of the surjections $A_{m, n} \to R_0/I_{R_0}$, $S_m \to R_0/I_{R_0}$, and $R_n \to R_0/I_{R_0}$ are nilpotent ideals annihilated by powers $m + n - 1$, $m$, and $n$, respectively. By nilpotent lifting \cite[Section~3.2, Thm.~5.3.27]{GR03}, which requires no radical condition since any nilpotent ideal is tight and adically complete, reduction modulo $(p, I_A)$ induces equivalences of ordinary categories
\begin{align*}
  \mathrm{AF\acute{E}t}(S_m, \bar{\mathfrak{m}}_{\partial, S_m}) &\;\xrightarrow{\;\sim\;}\; \mathrm{AF\acute{E}t}(R_0/I_{R_0}, \bar{\mathfrak{m}}_{\partial, R_0/I_{R_0}}), \\
  \mathrm{AF\acute{E}t}(A_{m, n}, \bar{\mathfrak{m}}_{\partial, A_{m, n}}) &\;\xrightarrow{\;\sim\;}\; \mathrm{AF\acute{E}t}(R_0/I_{R_0}, \bar{\mathfrak{m}}_{\partial, R_0/I_{R_0}}),
\end{align*}
and $\mathrm{AF\acute{E}t}(R_n, \bar{\mathfrak{m}}_{\partial, R_n}) \xrightarrow{\sim} \mathrm{AF\acute{E}t}(R_0/I_{R_0}, \bar{\mathfrak{m}}_{\partial, R_0/I_{R_0}})$, compatibly with all transition maps and with the surjections $A_{m, n} \to S_m$ and $A_{m, n} \to R_n$. Since $\mathbb{N}_{\ge 1}^{\mathrm{op}}$ and $(\mathbb{N}_{\ge 1} \times \mathbb{N}_{\ge 1})^{\mathrm{op}}$ have contractible nerves, passing to inverse limits in $\mathrm{Cat}_\infty$ over $m, n \ge 1$ shows that all three pro-nilpotent $\infty$-categories are equivalent to $\mathrm{AF\acute{E}t}(\mathrm{H}(R_0/I_{R_0}), \mathfrak{m}_\partial)$, and that $L_{\mathrm{AF\acute{E}t}}^\wedge$ and $R_{\mathrm{AF\acute{E}t}}^\wedge$ are equivalences.

To prove~\textup{(2)}, if $I_{R_0} \subset \sqrt{\bar{\mathfrak{m}}_{\partial, R}}$, choose $N \ge 1$ such that $I' = I_{R_0}^N \subset \bar{\mathfrak{m}}_{\partial, R}$. Since $R_0$ is $I_{R_0}$-adically complete by Theorem~\ref{thm:unified-tilting}\textup{(1)}, $(R_0, I')$ is a complete Henselian pair with $I' \subset \bar{\mathfrak{m}}_{\partial, R}$. Applying Lemma~\ref{lem:spherical-almost-lift}, Henselian lifting \cite[Thm.~5.3.27, Section~5.5]{GR03} to $(R_0, I')$, and nilpotent invariance \cite[Section~3.2, Thm.~5.3.27]{GR03} to $I_{R_0}/I' \subset R_0/I'$ gives equivalences
\begin{align*}
  \mathrm{AF\acute{E}t}(R, \mathfrak{m}_\partial)
  &\;\xrightarrow[\;\sim\;]{\;\pi_0^{\mathcal{A}}\;}\; \mathrm{AF\acute{E}t}(R_0, \bar{\mathfrak{m}}_{\partial, R}) \\
  &\;\xrightarrow{\;\sim\;}\; \mathrm{AF\acute{E}t}(R_0/I', \bar{\mathfrak{m}}_{\partial, R_0/I'})
  \;\xrightarrow{\;\sim\;}\; \mathrm{AF\acute{E}t}(R_0/I_{R_0}, \bar{\mathfrak{m}}_{\partial, R_0/I_{R_0}}),
\end{align*}
showing by comparison with~\textup{(1)} that $\mathrm{AF\acute{E}t}(R, \mathfrak{m}_\partial) \to \mathrm{AF\acute{E}t}^{\wedge_{J_R}}(R, \mathfrak{m}_\partial)$ is an equivalence. When $p \in \sqrt{\bar{\mathfrak{m}}_{\partial, S}}$, choosing $N \ge 1$ with $(p^N) \subset \bar{\mathfrak{m}}_{\partial, S}$ and invoking $p$-adic completeness of $S_0$ from Lemma~\ref{lem:discrete-perfectoid-prism}\textup{(1)} together with Proposition~\ref{prop:E2-almost-lift}\textup{(2)} gives $\mathrm{AF\acute{E}t}^{\mathbb{E}_1}(S, \mathfrak{m}_\partial) \xrightarrow{\sim} \mathrm{AF\acute{E}t}(S_0/pS_0, \bar{\mathfrak{m}}_{\partial, S_0/p}) \cong \mathrm{AF\acute{E}t}(R_0/I_{R_0}, \bar{\mathfrak{m}}_{\partial, R_0/I_{R_0}})$ by the same argument, proving~\textup{(2)(b)} and the uncompleted tilting equivalence.
\end{proof}

\begin{remark}
\label{rem:counterexample-nonliftable}
Neither of the radical hypotheses $I_{R_0} \subset \sqrt{\bar{\mathfrak{m}}_{\partial, R}}$ and $p \in \sqrt{\bar{\mathfrak{m}}_{\partial, S}}$ in Theorem~\ref{thm:unified-AFEt-tilting}\textup{(2)} can be omitted. Fix any prime $p$, take $P = \mathbb{N}$ with $P_{\mathbb{Q}} = \mathbb{Q}_{\ge 0}$, and work over $(\mathrm{Sp}, \mathrm{H}\mathbb{F}_p)$; the same construction applies over $(\mathcal{D}(\mathbb{Z}), \mathbb{F}_p)$. Set $K_0 = (\mathbb{F}_p[t^{\mathbb{Q}_{\ge 0}}])^\wedge_t = \varprojlim_{m \ge 1} \mathbb{F}_p[t^{\mathbb{Q}_{\ge 0}}]/(t^m)$ and define the discrete perfect $\mathbb{F}_p$-algebra $R_0^{\mathrm{perf}} = \prod_{n \ge 1} K_0$, which is complete with respect to the diagonal element $t_{\mathrm{diag}} = (t)_{n \ge 1} \in R_0^{\mathrm{perf}}$. Since $\delta(\xi) \equiv \pm 1 \pmod{(p, [t_{\mathrm{diag}}])}$ lies in $W(R_0^{\mathrm{perf}})^\times$, the element $\xi = p - [t_{\mathrm{diag}}] \in W(R_0^{\mathrm{perf}})$ is distinguished, defining a perfect prism object $\underline{A} = (W_{\mathrm{H}\mathbb{F}_p}(\mathrm{H}R_0^{\mathrm{perf}}), \phi, (\xi))$ with tilt $R = \mathrm{H}R_0^{\mathrm{perf}}$, ideal $I_{R_0} = (t_{\mathrm{diag}})$, and quotient ring
\[
  S_0 = W(R_0^{\mathrm{perf}})/(\xi) \;\cong\; \prod_{n \ge 1} \mathcal{O}_K, \qquad \mathcal{O}_K = W(K_0)/(p - [t]) \;\cong\; \left(\mathbb{Z}_p[p^{\mathbb{Q}_{\ge 0}}]\right)^{\!\wedge}_p,
\]
where $\mathcal{O}_K$ is the valuation ring of the perfectoid field $K = \mathcal{O}_K[p^{-1}]$ with maximal ideal $\mathfrak{m}_K = (p^{\mathbb{Q}_{>0}})$.

The $\phi$-equivariant monoid map $\mathbb{Q}_{\ge 0} \to \Omega^\infty_{\mathrm{Sp}}(\mathrm{H}R_0^{\mathrm{perf}})$ sending $q \mapsto (t^{nq})_{n \ge 1}$ composes with the Teichm\"uller map to a morphism $\mathbb{S}[\mathbb{Q}_{\ge 0}] \to A$ in $\mathrm{Fun}(B\mathbb{Z}, \mathrm{CAlg}(\mathrm{Sp}))$ sending $T^q = [q] \mapsto ([t^{nq}])_{n \ge 1}$. Base changing $\mathfrak{m}_{\partial, \mathbb{Q}}$ from Proposition~\ref{prop:global-boundary-ideal} defines a smashing idempotent commutative Smith ideal $\mathfrak{m}_\partial \to A$ whose induced ideals on $R_0^{\mathrm{perf}}$ and $S_0$ are $\bar{\mathfrak{m}}_{\partial, R} = ((t^{n/p^k})_{n \ge 1})_{k \ge 0}$ and $\bar{\mathfrak{m}}_{\partial, S} = ((p^{n/p^k})_{n \ge 1})_{k \ge 0}$. If $p^N \in \bar{\mathfrak{m}}_{\partial, S}$ for some $N \ge 1$, then $p^N = a \cdot T^{1/p^k}$ for some $k \ge 0$ and $a = (a_n)_n \in \prod_{n \ge 1} \mathcal{O}_K$; evaluating at $n = (N + 1)p^k$ gives $p^N = a_n p^{N+1}$ in $\mathcal{O}_K$, contradicting $p \notin \mathcal{O}_K^\times$. Similarly, $t_{\mathrm{diag}}^N \notin \bar{\mathfrak{m}}_{\partial, R}$ for all $N \ge 1$. Thus, $p \notin \sqrt{\bar{\mathfrak{m}}_{\partial, S}}$ and $I_{R_0} \not\subset \sqrt{\bar{\mathfrak{m}}_{\partial, R}}$.

For each $m \ge 1$, set $S_m = S_0/p^m S_0 \cong \prod_{n \ge 1} (\mathcal{O}_K/p^m \mathcal{O}_K)$ and consider the discrete $S_m$-algebra $B_m = \prod_{n \ge 1} (\mathcal{O}_K/p^m \mathcal{O}_K)^{\times n}$ with $C_m = (B_m)^a$. For any $k \ge 0$, each component $n \ge m p^k$ satisfies $p^{n/p^k} \equiv 0 \pmod{p^m}$, so the central idempotent $e_{m, k} \in S_m$ supported on $\{1 \le n < m p^k\}$ satisfies $T^{1/p^k}(1 - e_{m, k}) = 0$ in $S_m$. Since $e_{m, k} B_m = \prod_{1 \le n < m p^k} (\mathcal{O}_K/p^m \mathcal{O}_K)^{\times n}$ is a direct summand of $(e_{m, k} S_m)^{\oplus m p^k}$, multiplying the retract maps by $T^{1/p^k}$ exhibits $C_m$ as almost finitely generated projective over $S_m^a$. Likewise, letting $\varepsilon_{n, 1}, \dots, \varepsilon_{n, n} \in B_m$ be the $n$ orthogonal idempotents of the $n$-th factor, the elements $\tilde{\sigma}_{m, k} = T^{1/p^k} \sum_{1 \le n < m p^k} \sum_{j=1}^n \varepsilon_{n, j} \otimes \varepsilon_{n, j} \in B_m \otimes_{S_m} B_m$ satisfy $T^{(p-1)/p^{k+1}} \tilde{\sigma}_{m, k+1} = \tilde{\sigma}_{m, k}$ and define a separability idempotent in $(C_m \otimes_{S_m^a} C_m)_*$. Hence, $C_m \in \mathrm{AF\acute{E}t}(S_m, \bar{\mathfrak{m}}_{\partial, S_m})$ for each $m \ge 1$, defining an object $C^\wedge \in \mathrm{AF\acute{E}t}^{\wedge_p, \mathbb{E}_1}(S, \mathfrak{m}_\partial)$ via Proposition~\ref{prop:E2-almost-lift}\textup{(1)}.

We claim that $C^\wedge$ does not lie in the essential image of $\mathrm{AF\acute{E}t}^{\mathbb{E}_1}(S, \mathfrak{m}_\partial) \to \mathrm{AF\acute{E}t}^{\wedge_p, \mathbb{E}_1}(S, \mathfrak{m}_\partial)$. Suppose for contradiction that $D_0 \in \mathrm{AF\acute{E}t}(S_0, \bar{\mathfrak{m}}_{\partial, S})$ satisfies $D_0/p D_0 \cong C_1$. By almost finite projectivity \cite[Section~2.4]{GR03}, for $T = (p^n)_{n \ge 1} \in \bar{\mathfrak{m}}_{\partial, S}$ there exist an integer $N \ge 0$ and $S_0^a$-module morphisms $u \colon D_0 \to (S_0^a)^{\oplus N}$ and $v \colon (S_0^a)^{\oplus N} \to D_0$ with $v \circ u = T \cdot \mathrm{id}_{D_0}$. Under projection $\mathrm{pr}_{N+1} \colon S_0 \to \mathcal{O}_K$ onto the $(N + 1)$-th factor, $\bar{\mathfrak{m}}_{\partial, S}$ maps onto $\mathfrak{m}_K$ and $T$ maps to $p^{N+1}$. Setting $E = D_0 \otimes_{S_0^a} \mathcal{O}_K^a \in \mathrm{AF\acute{E}t}(\mathcal{O}_K, \mathfrak{m}_K)$, base changing $(u, v)$ and applying $(-)_*[p^{-1}]$ exhibits $E_*[p^{-1}]$ as a direct summand of $K^{\oplus N}$, forcing $\dim_K E_*[p^{-1}] \le N$. On the other hand, projecting the direct factor $C_1$ to the $(N + 1)$-th coordinate gives $E/pE \cong ((\mathcal{O}_K/p\mathcal{O}_K)^{\times (N+1)})^a$. Since $(\mathcal{O}_K, (p))$ is a complete Henselian pair with $(p) \subset \mathfrak{m}_K$, Henselian lifting \cite[Thm.~5.3.27, Section~5.5]{GR03} forces $E \cong (\mathcal{O}_K^{\times (N+1)})^a$, whence $\dim_K E_*[p^{-1}] = N + 1 > N$, a contradiction.

Replacing $S_m$ by $R_0^{\mathrm{perf}}/t_{\mathrm{diag}}^m R_0^{\mathrm{perf}} \cong \prod_{n \ge 1} (K_0/t^m K_0)$ and $\mathcal{O}_K$ by $K_0$, with $t \in \mathfrak{m}_{K_0}$ and fraction field $K_0[t^{-1}]$, applies on the right leg, showing that essential surjectivity fails for $\mathrm{AF\acute{E}t}(R, \mathfrak{m}_\partial) \to \mathrm{AF\acute{E}t}^{\wedge_{J_R}}(R, \mathfrak{m}_\partial)$ as well.
\end{remark}

\begin{remark}
\label{rem:counterexample-nontrivial}
On a perfect prism $\underline{A}$ as in Theorem~\ref{thm:unified-AFEt-tilting}, the torsion identities $R_0[\bar{\xi}^n] = R_0[\bar{\xi}]$ and $S_0[p^2] = S_0[p]$ from Lemma~\ref{lem:discrete-perfectoid-prism}\textup{(1)} show that the pro-systems of derived quotients $\{\mathrm{H}R_0/\bar{\xi}^n\}_{n \ge 1}$ and $\{\mathrm{H}S_0/p^m\}_{m \ge 1}$ are equivalent as pro-objects to $\{\mathrm{H}(R_0/I_{R_0}^n)\}_{n \ge 1}$ and $\{\mathrm{H}(S_0/p^m S_0)\}_{m \ge 1}$, respectively. Combined with dualizability of objects in $\mathrm{AF\acute{E}t}$, Lemma~\ref{lem:spherical-almost-lift}, Proposition~\ref{prop:E2-almost-lift}, and the completeness of $R_0$ and $S_0$, this implies that both completion functors $\mathrm{AF\acute{E}t}(R, \mathfrak{m}_\partial) \to \mathrm{AF\acute{E}t}^{\wedge_{J_R}}(R, \mathfrak{m}_\partial)$ and $\mathrm{AF\acute{E}t}^{\mathbb{E}_1}(S, \mathfrak{m}_\partial) \to \mathrm{AF\acute{E}t}^{\wedge_p, \mathbb{E}_1}(S, \mathfrak{m}_\partial)$ are always fully faithful, even when the radical hypotheses fail. Nevertheless, when $I_{R_0} \not\subset \sqrt{\bar{\mathfrak{m}}_{\partial, R}}$, neither the $I_{R_0}$-adic completion of the open torus nor the reduced quotient $R_0/\sqrt{I_{R_0}}$ can substitute for $\mathrm{AF\acute{E}t}^{\wedge_{J_R}}(R, \mathfrak{m}_\partial)$.

Take $p = 2$ and $P = \mathbb{N}$ with $T = [1]$ and $P_{\mathbb{Q}} = \mathbb{Q}_{\ge 0}$, and let
\[
  R_0 = \varprojlim_{n \ge 1} \left(\mathbb{F}_2[u^{1/2^\infty}, T^{\mathbb{Q}_{\ge 0}}] / (u^n)\right)
\]
be the $u$-adic completion of $\mathbb{F}_2[u^{1/2^\infty}, T^{\mathbb{Q}_{\ge 0}}]$, which is a discrete perfect $\mathbb{F}_2$-algebra. In $W(R_0)$, writing $q = 1 + [u]$, the element $\xi = [2]_q = 2 + [u]$ satisfies $\delta(\xi) = -1 - 2[u] \in W(R_0)^\times$ and is therefore distinguished, defining a perfect prism $\underline{A}$ with tilt $R = \mathrm{H}R_0$ and ideal $I_{R_0} = (\bar{\xi}) = (u) \subset R_0$. Here $\bar{\mathfrak{m}}_{\partial, R} = (T^{1/2^n})_{n \ge 0} \subset R_0$ lies in the kernel of the continuous projection $R_0 \to (\mathbb{F}_2[u^{1/2^\infty}])^\wedge_u$ sending $T^q \mapsto 0$ for all $q > 0$, so $I_{R_0} \not\subset \sqrt{\bar{\mathfrak{m}}_{\partial, R}}$.

Set $U_0 = R_0[T^{-1}]$, consider the Artin--Schreier cover $B_0 = U_0[Z]/(Z^2 - Z - uT^{-1}) \in \mathrm{F\acute{E}t}(U_0)$, and let $B_0^+$ be the integral closure of $R_0$ in $B_0$. Since $R_0$ is a discrete perfect $\mathbb{F}_2$-algebra in which $T$ is a nonzerodivisor and $(R_0^a)_* = R_0$, as verified modulo $u^n$ for each $n \ge 1$, anticipating Lemma~\ref{lem:almost-trace-extension}\textup{(1)} and the Frobenius conjugation argument in the proof of Lemma~\ref{lem:charp-perfect-boundary-purity}, which depend only on these properties of $(R_0, T)$, shows that $C = (B_0^+)^a$ belongs to $\mathrm{AF\acute{E}t}(R_0, \bar{\mathfrak{m}}_{\partial, R}) \simeq \mathrm{AF\acute{E}t}(R, \mathfrak{m}_{\partial, 2})$ with $C_*[T^{-1}] = B_0$.
\begin{enumerate}
  \item[\textup{(1)}] If $C \cong (R_0^a)^{\oplus 2}$ were trivial, then $B_0 = C_*[T^{-1}] \cong U_0 \times U_0$, so there would exist $f \in U_0$ solving $f^2 - f = uT^{-1}$. In the $u$-adic completion $\widehat{U}_0 = \varprojlim_{n \ge 1} (R_0/u^n R_0)[T^{-1}]$, the series $f_\infty = \sum_{m=0}^\infty u^{2^m} T^{-2^m} \in \widehat{U}_0$ satisfies $f_\infty^2 - f_\infty = uT^{-1}$. Since $\widehat{U}_0/\sqrt{u\widehat{U}_0} \cong \mathbb{F}_2[T^{\pm \mathbb{Q}}]$ is an integral domain with only idempotents $0$ and $1$, any idempotent $e = f - f_\infty$ in $\widehat{U}_0$ lies in $\{0, 1\}$, forcing $f \in \{f_\infty, 1 + f_\infty\}$ inside $\widehat{U}_0$. However, for each $m \ge 0$ the coefficient of $T^{-2^m}$ in both $f_\infty$ and $1 + f_\infty$ is $u^{2^m} \neq 0$, so the negative exponents of $T$ in $f$ are unbounded below and $f \notin U_0$, a contradiction. By full faithfulness of the completion functor, the image of $C$ in $\mathrm{AF\acute{E}t}^{\wedge_{J_R}}(R, \mathfrak{m}_{\partial, 2})$ remains nontrivial.
  \item[\textup{(2)}] On the open torus, for each $n \ge 1$ we have $u^{2^m} = 0$ in $(R_0/u^n R_0)[T^{-1}]$ whenever $2^m \ge n$, so the finite sum $f_n = \sum_{0 \le m < \log_2 n} u^{2^m} T^{-2^m} \in (R_0/u^n R_0)[T^{-1}]$ solves $f_n^2 - f_n = uT^{-1}$. Hence, $B_0 \otimes_{R_0} (R_0/u^n R_0) \cong (R_0/u^n R_0)[T^{-1}]^{\oplus 2}$ splits trivially for each $n \ge 1$, so $\mathrm{F\acute{E}t}(U_0) \to \varprojlim_n \mathrm{F\acute{E}t}((R_0/u^n R_0)[T^{-1}])$ fails to be full. Likewise, reducing modulo the nonnilpotent radical $\sqrt{I_{R_0}}$ to $D = R_0/\sqrt{I_{R_0}} \cong \mathbb{F}_2[T^{\mathbb{Q}_{\ge 0}}]$ collapses $C$: for each $k \ge 1$, the element
  \[
    Y_k = T^{1/2^{k+1}} \left(Z + \sum_{j=1}^k u^{1/2^j} T^{-1/2^j}\right) \;\in\; B_0
  \]
  satisfies $Y_k^2 - T^{1/2^{k+1}} Y_k = u^{1/2^k} \in R_0$, so $Y_k \in B_0^+$, together with $\mathrm{Tr}_{B_0/U_0}(Y_k) = T^{1/2^{k+1}}$ and $Y_k - T^{1/2^{k+2}} Y_{k+1} = u^{1/2^{k+1}} \in \sqrt{I_{R_0}}$. Modulo $\sqrt{I_{R_0}}$, the compatible images $\bar{Y}_k$ define an idempotent $\bar{e} \in (C \otimes_{R_0^a} D^a)_*$ with $T^{1/2^{k+1}} \bar{e} = \bar{Y}_k$ and $\mathrm{Tr}(\bar{e}) = 1$, so $\bar{e} \notin \{0, 1\}$, splitting $C \otimes_{R_0^a} D^a \cong D^a \times D^a$ in $\mathrm{AF\acute{E}t}(D, \bar{\mathfrak{m}}_{\partial, 2})$.
\end{enumerate}
\end{remark}

\section{\texorpdfstring{$\Lambda$}{Lambda}-prisms and the logarithmic Habiro ring}
\label{sec:global}

\subsection{Axioms and coherence of \texorpdfstring{$\Lambda$}{Lambda}-prisms}
\label{subsec:lambda-prism-axioms}

Let $\mathbb{N}_{\ge 1}^\times$ denote the multiplicative monoid of positive integers.

\begin{definition}
\label{def:global-lambda-prism}
Let $\mathcal{C} \in \mathrm{CAlg}(\mathrm{Pr}^{L,\mathrm{st}})$ have monoidal unit $\mathbb{1}$, and let $\{\mathbb{k}_p\}_p$ be a family of commutative algebras in $\mathcal{C}$, indexed by all primes $p$, such that $(\mathcal{C}, \mathbb{k}_p)$ is a prismatic base for each prime $p$.

\begin{enumerate}
  \item[\textup{(1)}] A \emph{$\Lambda$-prism} over $(\mathcal{C}, \{\mathbb{k}_p\}_p)$ is a tuple
  \[
    \left(A,\; \{\psi^n\}_{n \ge 1},\; \{j_p \colon I_p \to A^\wedge_p,\; u_p,\; \sigma_p\}_p\right)
  \]
  satisfying the following axioms:
  \begin{enumerate}
    \item[\textup{(a)}] The pair $(A, \{\psi^n\}_{n \ge 1})$ is an object of $\mathrm{Fun}(B\mathbb{N}_{\ge 1}^\times, \mathrm{CAlg}(\mathcal{C}))$ whose arithmetic fracture square is a pullback in $\mathrm{CAlg}(\mathcal{C})$:
    \[
      A \;\xrightarrow{\;\sim\;}\; A_{\mathbb{Q}} \times_{\widehat{A}_{\mathbb{Q}}} \widehat{A},
    \]
    where $\widehat{A} = \prod_p A^\wedge_p$.
    \item[\textup{(b)}] For each prime $p$, the $p$-adic completion $A^\wedge_p$ equipped with the induced endomorphism $\psi^p$ and $(j_p, u_p, \sigma_p)$ defines an object $(A^\wedge_p, \psi^p, j_p \colon I_p \to A^\wedge_p, u_p, \sigma_p) \in \mathrm{Prism}^{\mathrm{desc}}(\mathcal{C}, \mathbb{k}_p)$.
    \item[\textup{(c)}] For each pair of primes $\ell \neq p$, the commuting endomorphism $\psi^\ell \colon A^\wedge_p \to A^\wedge_p$ lifts to an endomorphism of $(A^\wedge_p, \psi^p, j_p, u_p, \sigma_p)$ in $\mathrm{Prism}^{\mathrm{desc}}(\mathcal{C}, \mathbb{k}_p)$.
  \end{enumerate}
  \item[\textup{(2)}] Given a sharp fs commutative monoid $P$ whose rational perfection $P_{\mathbb{Q}}$ is endowed with the $B\mathbb{N}_{\ge 1}^\times$-action $n \cdot y = ny$, a \emph{logarithmic $\Lambda$-prism} with chart $P_{\mathbb{Q}}$ consists of a $\Lambda$-prism as in \textup{(1)} together with a morphism $\mathbb{1}[P_{\mathbb{Q}}] \to A$ in $\mathrm{Fun}(B\mathbb{N}_{\ge 1}^\times, \mathrm{CAlg}(\mathcal{C}))$.
\end{enumerate}
\end{definition}

In part~\textup{(1)(c)}, Theorem~\ref{thm:desc-rigidity}\textup{(3)} implies that $(\psi^\ell)^*(I_p) \xrightarrow{\sim} I_p$; in part~\textup{(2)}, the chart induces a logarithmic chart $P \to P_{\mathbb{Q}} \to \Omega^\infty_{\mathcal{C}}(A^\wedge_p)$ with $e_p = 1$ in $\mathrm{LogPrism}^{\mathrm{desc}}(\mathcal{C}, \mathbb{k}_p)$ at each prime $p$.

\begin{remark}
\label{rem:lambda-coherence}
Axiom~\textup{(1)(c)} of Definition~\ref{def:global-lambda-prism} requires $\psi^\ell$ for each prime $\ell \neq p$ individually to admit a lift to $\mathrm{Prism}^{\mathrm{desc}}(\mathcal{C}, \mathbb{k}_p)$ rather than lifting the full $B\mathbb{N}_{(p)}^\times$-action on $(A^\wedge_p, \psi^p)$, where $\mathbb{N}_{(p)}^\times \subset \mathbb{N}_{\ge 1}^\times$ is the submonoid of positive integers prime to $p$. Let $U_{\mathrm{alg}} \colon \mathrm{Prism}^{\mathrm{desc}}(\mathcal{C}, \mathbb{k}_p) \to \mathrm{Fun}(B\mathbb{N}, \mathrm{CAlg}(\mathcal{C}))$ denote the forgetful functor. Over $\mathcal{C} = \mathcal{D}(\mathbb{Z})$, whenever $A^\wedge_p$ is discrete and $(p, d_p)$ forms a regular sequence on $\pi_0(A^\wedge_p)$ for a principal ideal $I_p = (d_p)$, as holds for ${A_{\mathrm{Hab}}}^\wedge_p$ below, both $A^\wedge_p$ and $A^\wedge_p/d_p$ are discrete and $p$ is a nonzerodivisor on $\pi_0(A^\wedge_p/d_p)$; hence, the vertical homotopy fiber of $U_{\mathrm{alg}}$ over any endomorphism admitting a lift is contractible, and the pointwise lifts of $\psi^\ell$ extend uniquely to a homotopy coherent $B\mathbb{N}_{(p)}^\times$-action in $\mathrm{Prism}^{\mathrm{desc}}(\mathcal{D}(\mathbb{Z}), \mathbb{F}_p)$. Over $\mathcal{C} = \mathrm{Sp}$, by contrast, higher stable stems $\pi_m(\mathbb{S}_p)$ with $m \ge 1$, starting with the Hopf element $\eta \in \pi_1(\mathbb{S}_2)$ at $p = 2$, contribute nontrivial homotopy to the vertical fibers of $U_{\mathrm{alg}}$, as analyzed in the proof of Lemma~\ref{lem:habiro-adams-lift}. Pointwise lifting suffices throughout this paper since $(A, \{\psi^n\}_{n \ge 1})$ carries a coherent $B\mathbb{N}_{\ge 1}^\times$-action in $\mathrm{CAlg}(\mathcal{C})$, while rigidity, perfection, and $\mathbb{E}_2$-quotients at each prime $p$ depend only on the prism $(A^\wedge_p, \psi^p, I_p)$ and individual compatibility with $\psi^\ell$.
\end{remark}

\subsection{Cyclotomic decomposition and the twisted parameter on the Habiro ring}
\label{subsec:habiro-decomp-prism}

Throughout the remainder of this section, we work in $\mathrm{Sp}$ with monoidal unit $\mathbb{S}$ and $\mathbb{k}_p = \mathrm{H}\mathbb{F}_p$ for each prime $p$, and fix a nontrivial sharp fs monoid $P$; the corresponding constructions and assertions below in this section, other than Theorem~\ref{thm:habiro-discrete-landing}, hold equally in $\mathcal{D}(\mathbb{Z})$ with $\mathcal{D}(\mathbb{Z})$, $\mathbb{Z}$, $\mathbb{Z}_p$, $\mathbb{F}_p$, $\mathrm{H}R_m$, and $\mathrm{H}W(-)$ in place of $\mathrm{Sp}$, $\mathbb{S}$, $\mathbb{S}_p$, $\mathrm{H}\mathbb{F}_p$, $\mathbb{S}_m$, and $\mathbb{S}W(-)$. Write $\mathbb{S}[q] = \mathbb{S}[\mathbb{N}]$ for the flat polynomial algebra on a generator $q = [1]$. Extending the cyclotomic completion of \cite{Hab04}, define the power series algebra $A_{\mathrm{pow}}$ and the \emph{logarithmic Habiro ring} $A_{\mathrm{Hab}}$ by
\[
  A_{\mathrm{pow}} \;=\; \varprojlim_{n \ge 1} \mathbb{S}[P_{\mathbb{Q}}][q]/\left((q - 1)^n\right), \qquad
  A_{\mathrm{Hab}} \;=\; \varprojlim_{n \ge 1} \mathbb{S}[P_{\mathbb{Q}}][q]/\left((q;q)_n\right),
\]
where $(q;q)_n = \prod_{k=1}^n (1 - q^k)$. As verified in Lemma~\ref{lem:habiro-loc-splitting}\textup{(1)} below and its analogue for $q - 1$, these objects are constructed via the symmetric monoidal Bousfield localizations $L_{\mathbb{S}[q]/(q-1)}$ and $L_{\mathrm{Hab}}$ in $\mathrm{Mod}_{\mathbb{S}[q]}(\mathrm{Sp})$, and are equipped with the $B\mathbb{N}_{\ge 1}^\times$-action $\psi^n(q) = q^n$ and $\psi^n([y]) = [ny]$ for $y \in P_{\mathbb{Q}}$. For any integer $n \ge 1$, write $[n]_T = \sum_{i=0}^{n-1} T^i$. For each prime $p$ and each positive integer $m$ with $p \nmid m$, let $R_m = \mathbb{Z}_p[x]/(\Phi_m(x))$ denote the finite \'etale $\mathbb{Z}_p$-algebra defined by the $m$-th cyclotomic polynomial $\Phi_m$, write $R_{m, \mathbb{F}_p} = R_m/pR_m$, and let $\mathbb{S}_m \in \mathrm{CAlg}(\mathrm{Sp})$ denote the unique connective finite \'etale lift of $R_m$ over $\mathbb{S}_p$ \cite[Thm.~7.5.0.6]{HA}, equipped with its unique Frobenius automorphism $\sigma_p \colon \mathbb{S}_m \to \mathbb{S}_m$ satisfying $\pi_0(\sigma_p)(x) = x^p$. Set $q_m = q x^{-1}$ and
\[
  A_{p, m} \;=\; \left(\mathbb{S}_m[P_{\mathbb{Q}}]\right)^\wedge_p[[q_m - 1]] \;=\; \varprojlim_{r \ge 1} \left(\left(\mathbb{S}_m[P_{\mathbb{Q}}]\right)^\wedge_p[q_m]/((q_m - 1)^r)\right).
\]

\begin{lemma}
\label{lem:habiro-loc-splitting}
Set $B = \mathbb{S}[P_{\mathbb{Q}}][q]$, let $\mathcal{I}_{\mathrm{Hab}} \subset \mathrm{Mod}_{\mathbb{S}[q]}(\mathrm{Sp})$ be the localizing tensor ideal generated by $C_k = \mathrm{cofib}((q;q)_k \colon \mathbb{S}[q] \to \mathbb{S}[q])$ for $k \ge 1$, and let $L_{\mathrm{Hab}}$ denote the corresponding symmetric monoidal Bousfield localization.
\begin{enumerate}
  \item[\textup{(1)}] The canonical morphism $B \to A_{\mathrm{Hab}}$ identifies $A_{\mathrm{Hab}} \simeq L_{\mathrm{Hab}}(B)$ in $\mathrm{Fun}(B\mathbb{N}_{\ge 1}^\times,\allowbreak \mathrm{CAlg}(\mathrm{Sp}))$.
  \item[\textup{(2)}] For any prime $p$, any $f, g \in \mathbb{Z}_p[q]$ generating the unit ideal in $\mathbb{Z}_p[q]$, and any $M \in \mathrm{Mod}_{\mathbb{S}_p[q]}(\mathrm{Sp})$, projection induces an equivalence $M/(fg) \to M/f \oplus M/g$ in $\mathrm{Mod}_{\mathbb{S}_p[q]}(\mathrm{Sp})$.
  \item[\textup{(3)}] For each prime $p$, projection induces an equivalence ${A_{\mathrm{Hab}}}^\wedge_p \to \prod_{p \nmid m} B^\wedge_{(p, \Phi_m(q))}$ in $\mathrm{CAlg}(\mathrm{Sp})$.
\end{enumerate}
\end{lemma}

\begin{proof}
For~\textup{(1)}, by Lemma~\ref{lem:square-zero-endomorphism}, $(q;q)_n^2$ acts nullhomotopically on $B/((q;q)_n)$, so each $B/((q;q)_n)$ and, hence, $A_{\mathrm{Hab}}$ is $\mathcal{I}_{\mathrm{Hab}}$-local. Conversely, writing $(q;q)_n = \pm \prod_{d=1}^n \Phi_d(q)^{\lfloor n/d \rfloor}$, the inequality $\lfloor (n+2k)/d \rfloor - \lfloor n/d \rfloor \ge \lfloor 2k/d \rfloor \ge 2\lfloor k/d \rfloor$ implies that $(q;q)_k^2$ divides both $(q;q)_{2k}$ and $\prod_{j=n+1}^{n+2k}(1 - q^j)$ for all $n, k \ge 1$. For $n \ge 2k$, the action of $(q;q)_n$ on $B \otimes_{\mathbb{S}[q]} C_k$ is therefore nullhomotopic, giving $(B/((q;q)_n)) \otimes_{\mathbb{S}[q]} C_k \simeq (B \otimes_{\mathbb{S}[q]} C_k) \oplus \Sigma(B \otimes_{\mathbb{S}[q]} C_k)$ with transition maps on the second summand nullhomotopic after $2k$ steps. Since $C_k$ is dualizable, passing to $\varprojlim_n$ gives $B \otimes_{\mathbb{S}[q]} C_k \xrightarrow{\sim} A_{\mathrm{Hab}} \otimes_{\mathbb{S}[q]} C_k$ for all $k \ge 1$. Thus, $A_{\mathrm{Hab}} \simeq L_{\mathrm{Hab}}(B)$ inherits an $\mathbb{E}_\infty$-algebra structure in $\mathrm{Sp}$. Since $(1 - q^k) \mid (1 - q^{rk})$ for all $r, k \ge 1$, the Adams endomorphisms $\psi^r$ preserve $\mathcal{I}_{\mathrm{Hab}}$ and lift $A_{\mathrm{Hab}}$ to $\mathrm{Fun}(B\mathbb{N}_{\ge 1}^\times, \mathrm{CAlg}(\mathrm{Sp}))$.

For~\textup{(2)}, choose $a, b \in \mathbb{Z}_p[q]$ with $af + bg = 1$. The composite $M \xrightarrow{f} M \xrightarrow{g} M$ induces a cofiber sequence $M/f \to M/(fg) \to M/g$ in $\mathrm{Mod}_{\mathbb{S}_p[q]}(\mathrm{Sp})$, where the first morphism is induced by $(\mathrm{id}_M, g)$ on $M \xrightarrow{f} M$ so that its composite with the projection $M/(fg) \to M/f$ is multiplication by $g$ on $M/f$. By Lemma~\ref{lem:square-zero-endomorphism}, $f^2 \simeq 0$ on $M/f$, so multiplication by $g = 1 - af$ is an equivalence on $M/f$. Hence, the projection morphism $M/(fg) \to M/f \oplus M/g$ fits into a morphism of cofiber sequences from $M/f \to M/(fg) \to M/g$ to $M/f \to M/f \oplus M/g \to M/g$ that is an equivalence on both outer terms, and is therefore an equivalence.

For~\textup{(3)}, for each $n \ge 1$, group the cyclotomic factors of $(q;q)_n$ by writing $d = p^e m$ with $p \nmid m$:
\[
  (q;q)_n \;=\; \pm \prod_{\substack{1 \le m \le n \\ p \nmid m}} F_{n, m}(q), \qquad
  F_{n, m}(q) \;=\; \prod_{e \ge 0} \Phi_{p^e m}(q)^{\lfloor n / (p^e m) \rfloor} \;\in\; \mathbb{Z}[q].
\]
For each $p \nmid m$ and $e \ge 0$, writing $c_0 = 1$ and $c_e = p^{e-1}(p - 1)$ for $e \ge 1$ for Euler's totient value at $p^e$, we have $\Phi_{p^e m}(q) \equiv \Phi_m(q)^{c_e} \pmod p$ in $\mathbb{F}_p[q]$, whence
\[
  F_{n, m}(q) \;\equiv\; \Phi_m(q)^{e_n(m)} \pmod p,
\]
where $e_n(m) = \sum_{e \ge 0} c_e \lfloor n / (p^e m) \rfloor$. If $m \neq m'$ satisfy $p \nmid m, m'$, then $q^{mm'} - 1$ is separable over $\mathbb{F}_p$, so $\Phi_m(q)$ and $\Phi_{m'}(q)$, and, hence, $F_{n,m}(q)$ and $F_{n,m'}(q)$, are coprime in $\mathbb{F}_p[q]$. By Nakayama's lemma applied to the finitely generated $\mathbb{Z}_p$-module $\mathbb{Z}_p[q]/(F_{n,m}(q), F_{n,m'}(q))$, the polynomials $F_{n,m}(q)$ and $F_{n,m'}(q)$ generate the unit ideal in $\mathbb{Z}_p[q]$.

Fix $a \ge 1$ and set $M_a = B/p^a \in \mathrm{Mod}_{\mathbb{S}_p[q]}(\mathrm{Sp})$. By induction on the pairwise coprime factors $F_{n,m}(q)$ using part~\textup{(2)}, we obtain equivalences $M_a/((q;q)_n) \to \prod_{1 \le m \le n,\, p \nmid m} M_a/(F_{n,m}(q))$. Passing to the inverse limit over $n \ge 1$, which commutes with arbitrary products in $\mathrm{Sp}$, gives
\[
  A_{\mathrm{Hab}}/p^a \;\simeq\; \varprojlim_{n \ge 1} \left(M_a/((q;q)_n)\right) \;\xrightarrow{\;\sim\;}\; \prod_{p \nmid m} \varprojlim_{n \ge m} \left(M_a/(F_{n,m}(q))\right).
\]
Fix $p \nmid m$. Since $p^{2a} \simeq 0$ on $M_a$ and $F_{n,m}(q)^2 \simeq 0$ on $M_a/(F_{n,m}(q))$ by Lemma~\ref{lem:square-zero-endomorphism}, the congruence $\Phi_m(q)^{e_n(m)} \equiv F_{n,m}(q) \pmod p$ implies that $(\Phi_m(q)^{e_n(m)})^{2a+1}$ acts nullhomotopically on $M_a/(F_{n,m}(q))$. Hence, each $M_a/(F_{n,m}(q))$, and therefore $Y_{a,m} = \varprojlim_{n \ge m} M_a/(F_{n,m}(q))$, is $\Phi_m(q)$-complete. Conversely, for any $r \ge 1$, whenever $n \ge 2mr$ the polynomial $F_{n,m}(q)$ is divisible by $\Phi_m(q)^{2r}$ from the $e = 0$ factor, so $F_{n,m}(q)$ acts nullhomotopically on $M_a \otimes_{\mathbb{S}[q]} (\mathbb{S}[q]/\Phi_m(q)^r)$; likewise, for $n' \ge n + 2mr$, the transition quotient $F_{n',m}(q)/F_{n,m}(q)$ is divisible by $\Phi_m(q)^{2r}$ and acts nullhomotopically on $\Sigma(M_a/\Phi_m(q)^r)$. By dualizability of $\mathbb{S}[q]/\Phi_m(q)^r$, we deduce $M_a/\Phi_m(q)^r \xrightarrow{\sim} Y_{a,m}/\Phi_m(q)^r$ for all $r \ge 1$, whence $Y_{a,m} \xrightarrow{\sim} \varprojlim_{r \ge 1} M_a/\Phi_m(q)^r \simeq (B/p^a)^\wedge_{\Phi_m(q)}$. Taking $\varprojlim_{a \ge 1}$ gives an equivalence in $\mathrm{Sp}$:
\[
  {A_{\mathrm{Hab}}}^\wedge_p \;\simeq\; \varprojlim_{a \ge 1} (A_{\mathrm{Hab}}/p^a) \;\xrightarrow{\;\sim\;}\; \prod_{p \nmid m} B^\wedge_{(p, \Phi_m(q))}.
\]
Since $(q;q)_{rm}$ is divisible by $\Phi_m(q)^r$ for each $r \ge 1$, any $\mathcal{I}_{\mathrm{Hab}}$-acyclic object is $\Phi_m(q)$-invertible, so each $B^\wedge_{(p, \Phi_m(q))}$ is $p$-complete and $\mathcal{I}_{\mathrm{Hab}}$-local. The universal property of $L_{\mathrm{Hab}}$ and $p$-adic completion therefore produces a morphism ${A_{\mathrm{Hab}}}^\wedge_p \to \prod_{p \nmid m} B^\wedge_{(p, \Phi_m(q))}$ in $\mathrm{CAlg}(\mathrm{Sp})$ whose underlying morphism in $\mathrm{Sp}$ is the equivalence above; since $\mathrm{CAlg}(\mathrm{Sp}) \to \mathrm{Sp}$ is conservative, this is an equivalence in $\mathrm{CAlg}(\mathrm{Sp})$.
\end{proof}

\begin{proposition}
\label{prop:habiro-decomp}
Fix a prime $p$.
\begin{enumerate}
  \item[\textup{(1)}] Natural projection induces an equivalence ${A_{\mathrm{Hab}}}^\wedge_p \to \prod_{p \nmid m} A_{p, m}$ in $\mathrm{CAlg}(\mathrm{Sp})$.
  \item[\textup{(2)}] The $p$-th Adams operation $\psi^p$ on ${A_{\mathrm{Hab}}}^\wedge_p$ preserves each factor $A_{p, m}$, acting as $\sigma_p$ on $\mathbb{S}_m$, multiplication by $p$ on $P_{\mathbb{Q}}$, and $q_m \mapsto q_m^p$.
  \item[\textup{(3)}] For each $p \nmid m$, we have $\Phi_{pm}(q) = u_m(q_m) \cdot [p]_{q_m}$ in $\pi_0(A_{p, m})$ for some $u_m(q_m) \in \pi_0(A_{p, m})^\times$ satisfying $u_m(1) = x^{p-1}\sigma_p(\Phi_m'(x))/\Phi_m'(x) \in R_m^\times$.
  \item[\textup{(4)}] The morphisms $\mathbb{S}[\mathbb{N}] \to A_{p, m}$ sending $[1] \mapsto q_m$ induce a product morphism $\varphi_u \colon \mathbb{S}[\mathbb{N}] \to {A_{\mathrm{Hab}}}^\wedge_p$ in $\mathrm{CAlg}(\mathrm{Sp})$ sending $[1]$ to $u = (q_m)_{p \nmid m} \in \pi_0({A_{\mathrm{Hab}}}^\wedge_p)$, whose base change along $[1] \mapsto 1$ is an equivalence in $\mathrm{CAlg}(\mathrm{Sp})$:
  \[
    {A_{\mathrm{Hab}}}^\wedge_p \otimes_{\mathbb{S}[\mathbb{N}]} \mathbb{S} \;\xrightarrow{\;\sim\;}\; \prod_{p \nmid m} \left(\mathbb{S}_m[P_{\mathbb{Q}}]\right)^\wedge_p.
  \]
\end{enumerate}
\end{proposition}

\begin{proof}
Set $B = \mathbb{S}[P_{\mathbb{Q}}][q]$. For~\textup{(1)}, by Lemma~\ref{lem:habiro-loc-splitting}\textup{(3)}, it suffices to identify $B^\wedge_{(p, \Phi_m(q))} \simeq A_{p,m}$ in $\mathrm{CAlg}(\mathrm{Sp})$ for each $p \nmid m$. Write $C_m = (\mathbb{S}[q])^\wedge_{(p, \Phi_m(q))} \in \mathrm{CAlg}(\mathrm{Sp})$. Since $\Phi_m(q)$ is monic, each $\mathbb{S}_p[q]/\Phi_m(q)^r$ is finite free over $\mathbb{S}_p$ with surjective transition maps on $\pi_0$, so Lemma~\ref{lem:connective-nakayama}\textup{(3)(b)} gives $C_m \in \mathcal{F}_p$ with $\pi_0(C_m) \cong \mathbb{Z}_p[q]^\wedge_{(p, \Phi_m(q))}$. Since $p \nmid m$, we have $\Phi_m'(x) \in R_m^\times$; by Hensel's lemma applied to $\pi_0(C_m) \twoheadrightarrow R_m$, the $p$-adic algebra $R_m$ lifts uniquely to a continuous $\mathbb{Z}_p$-algebra homomorphism $\iota_m \colon R_m \to \pi_0(C_m)$ sending $x$ to the unique root $\tilde{x} \in \pi_0(C_m)$ of $\Phi_m(T) = 0$ with $\tilde{x} \equiv q \pmod{\Phi_m(q)}$. Since $\mathbb{S}_m$ is connective finite \'etale over $\mathbb{S}_p$ and $C_m$ is Postnikov complete, $\iota_m$ lifts uniquely to a morphism $\tilde{\iota}_m \colon \mathbb{S}_m \to C_m$ in $\mathrm{CAlg}(\mathrm{Sp})$ \cite[Thm.~7.5.0.6]{HA}.

The group algebra $\mathbb{Z}_p[\mathbb{Z}/m\mathbb{Z}] \cong \prod_{d \mid m} R_d$ is finite \'etale over $\mathbb{Z}_p$, so $\mathbb{S}_p[\mathbb{Z}/m\mathbb{Z}] \simeq \prod_{d \mid m} \mathbb{S}_d$ in $\mathrm{CAlg}(\mathrm{Sp})$ \cite[Thm.~7.5.0.6]{HA}. Projecting onto the $d = m$ factor equips $\mathbb{S}_m$ with an $\mathbb{E}_\infty$-monoid map $\mathbb{Z}/m\mathbb{Z} \to \mathrm{GL}_1(\mathbb{S}_m)$ sending $1 \mapsto x$. Multiplying $\mathbb{N} \to \Omega^\infty_{\mathrm{Sp}}(C_m)$, $1 \mapsto q$, with $\mathbb{N} \to \mathbb{Z}/m\mathbb{Z} \to \mathrm{GL}_1(\mathbb{S}_m) \xrightarrow{(-)^{-1}} \mathrm{GL}_1(\mathbb{S}_m) \to \Omega^\infty_{\mathrm{Sp}}(C_m)$ in $\mathrm{CMon}(\mathcal{S})$ produces a morphism $\mathbb{S}_m[q_m] \to C_m$ in $\mathrm{CAlg}(\mathrm{Sp})$ sending $q_m \mapsto q \tilde{\iota}_m(x)^{-1}$, and, hence, a morphism $\mathbb{S}_m[P_{\mathbb{Q}}][q_m] \to B^\wedge_{(p, \Phi_m(q))}$ in $\mathrm{CAlg}(\mathrm{Sp})$. In $R_m[q_m]$, factoring $\Phi_m(T) = (T - x) H_m(T)$ with $H_m(x) = \Phi_m'(x) \in R_m^\times$ gives
\begin{equation}
\label{eq:Phi-m-factorization}
  \Phi_m(q) \;=\; \Phi_m(x q_m) \;=\; x (q_m - 1) H_m(x q_m).
\end{equation}
Since $x H_m(x q_m) \equiv x \Phi_m'(x) \in R_m^\times \pmod{(q_m - 1)}$, the element $x H_m(x q_m)$ is a unit in $\pi_0(B^\wedge_{(p, \Phi_m(q))})$, so $(\Phi_m(q)) = (q_m - 1)$ on $\pi_0(B^\wedge_{(p, \Phi_m(q))})$ and $(p, \Phi_m(q))$-completeness coincides with $(p, q_m - 1)$-completeness. Passing to $(p, q_m - 1)$-completions therefore gives a morphism
\[
  f_m \colon A_{p,m} \;\simeq\; \left(\mathbb{S}_m[P_{\mathbb{Q}}][q_m]\right)^{\!\wedge}_{(p, q_m - 1)} \longrightarrow B^\wedge_{(p, \Phi_m(q))}
\]
in $\mathrm{CAlg}(\mathrm{Sp})$ between $(p, q_m - 1)$-complete connective objects inducing the identity on $(A_{p,m}/(q_m - 1)) \otimes_{\mathbb{S}} \mathrm{H}\mathbb{F}_p \simeq \mathrm{H}R_{m, \mathbb{F}_p}[P_{\mathbb{Q}}]$. By Lemma~\ref{lem:connective-nakayama}\textup{(1)}, $f_m$ is an equivalence in $\mathrm{CAlg}(\mathrm{Sp})$.

For~\textup{(2)}, for each $p \nmid m$, the cyclotomic identity $\Phi_m(q^p) = \Phi_m(q)\Phi_{pm}(q)$ gives $\psi^p(\Phi_m(q)) \equiv \Phi_m(q)^p \pmod p$ in $\mathbb{Z}[q]$. Hence, $\psi^p$ on $B$ preserves $(p, \Phi_m(q))$-completeness and induces an endomorphism of each factor $B^\wedge_{(p, \Phi_m(q))} \simeq A_{p,m}$ compatible with the projection ${A_{\mathrm{Hab}}}^\wedge_p \to A_{p,m}$; thus, $\psi^p$ preserves each factor $A_{p,m}$.

On $\pi_0(A_{p,m}) \cong (R_m[P_{\mathbb{Q}}])^\wedge_p[[q_m - 1]]$, the image $\psi^p(x)$ of $x = \iota_m(x)$ satisfies $\Phi_m(\psi^p(x)) = \psi^p(\Phi_m(x)) = 0$ and, since $q = x q_m$,
\[
  \psi^p(x) \;\equiv\; \psi^p(q) \;=\; q^p \;=\; x^p q_m^p \;\equiv\; x^p \pmod{(q_m - 1)}.
\]
Since $x^p = \sigma_p(x) \in R_m$ also satisfies $\Phi_m(x^p) = 0$ and $\Phi_m'(x^p) = \sigma_p(\Phi_m'(x)) \in R_m^\times$, Hensel's lemma gives $\psi^p(x) = \sigma_p(x)$ in $\pi_0(A_{p,m})$. By uniqueness of $\mathbb{E}_\infty$-algebra lifts for the finite \'etale algebra $\mathbb{S}_m$ over $\mathbb{S}_p$ \cite[Thm.~7.5.0.6]{HA}, the restriction of $\psi^p$ to $\mathbb{S}_m \to A_{p,m}$ coincides with the automorphism $\sigma_p \colon \mathbb{S}_m \to \mathbb{S}_m$. Since $\mathbb{S}_p[\mathbb{Z}/m\mathbb{Z}] \simeq \prod_{d \mid m} \mathbb{S}_d$ is finite \'etale over $\mathbb{S}_p$, \cite[Thm.~7.5.0.6]{HA} also identifies $\sigma_p \circ \mathrm{pr}_m \simeq \mathrm{pr}_m \circ (\times p)_*$ in $\mathrm{CAlg}_{\mathbb{S}_p}(\mathrm{Sp})$, so $\mathrm{GL}_1(\sigma_p)$ intertwines $\mathbb{Z}/m\mathbb{Z} \to \mathrm{GL}_1(\mathbb{S}_m)$ with multiplication by $p$ in $\mathrm{CMon}(\mathcal{S})$. Hence, $\Omega^\infty_{\mathrm{Sp}}(\psi^p)$ acts on the chart $\mathbb{N} \to \Omega^\infty_{\mathrm{Sp}}(A_{p,m})$, $1 \mapsto q_m$, by multiplication by $p$, sending $q_m \mapsto q_m^p$, while $\psi^p$ acts by multiplication by $p$ on $P_{\mathbb{Q}}$ by definition.

For~\textup{(3)}, fix $p \nmid m$. Since the positive divisors of $pm$ partition into $\{d \mid m\}$ and $\{p d \mid d \mid m\}$, induction on $m$ from $\prod_{d \mid m} \Phi_d(q)\Phi_{pd}(q) = q^{pm} - 1 = \prod_{d \mid m} \Phi_d(q^p)$ gives $\Phi_m(q)\Phi_{pm}(q) = \Phi_m(q^p)$ in $\mathbb{Z}[q]$. Applying the automorphism $\sigma_p \colon R_m \to R_m$ coefficientwise to the factorization $\Phi_m(T) = (T - x) H_m(T)$ in $R_m[T]$ gives $\Phi_m(T) = (T - x^p) H_m^{\sigma_p}(T)$ in $R_m[T]$, where $H_m^{\sigma_p}(x^p) = \sigma_p(\Phi_m'(x)) \in R_m^\times$. Substituting $q = x q_m$ into $\Phi_m(q)\Phi_{pm}(q) = \Phi_m(q^p)$ and applying \eqref{eq:Phi-m-factorization} gives in $R_m[q_m]$:
\[
  x (q_m - 1) H_m(x q_m) \cdot \Phi_{pm}(x q_m) \;=\; x^p (q_m^p - 1) H_m^{\sigma_p}(x^p q_m^p) \;=\; x^p (q_m - 1) [p]_{q_m} H_m^{\sigma_p}(x^p q_m^p).
\]
Since $x \in R_m^\times$ and $q_m - 1$ is a nonzerodivisor in $R_m[q_m]$, canceling $x(q_m - 1)$ gives
\[
  H_m(x q_m) \cdot \Phi_{pm}(q) \;=\; x^{p-1} H_m^{\sigma_p}(x^p q_m^p) \cdot [p]_{q_m} \quad \text{in } R_m[q_m].
\]
Since $H_m(x) = \Phi_m'(x) \in R_m^\times$ and $H_m^{\sigma_p}(x^p) = \sigma_p(\Phi_m'(x)) \in R_m^\times$, both $H_m(x q_m)$ and $H_m^{\sigma_p}(x^p q_m^p)$ are units in $R_m[[q_m - 1]] \subset \pi_0(A_{p,m})$. Setting $u_m(q_m) = x^{p-1} H_m^{\sigma_p}(x^p q_m^p) H_m(x q_m)^{-1} \in \pi_0(A_{p,m})^\times$ therefore gives $\Phi_{pm}(q) = u_m(q_m) \cdot [p]_{q_m}$ with $u_m(1) = x^{p-1}\sigma_p(\Phi_m'(x))/\Phi_m'(x) \in R_m^\times$.

For~\textup{(4)}, precomposing the morphism $\mathbb{S}_m[q_m] \to A_{p, m}$ constructed in~\textup{(1)} with $\mathbb{S}[\mathbb{N}] \to \mathbb{S}_m[q_m]$, $[1] \mapsto q_m$, defines $\varphi_{u, m} \colon \mathbb{S}[\mathbb{N}] \to A_{p, m}$ in $\mathrm{CAlg}(\mathrm{Sp})$ for each $p \nmid m$. Since limits in $\mathrm{CAlg}(\mathrm{Sp})$ are created in $\mathrm{Sp}$, the family $\{\varphi_{u, m}\}_{p \nmid m}$ defines $\varphi_u \colon \mathbb{S}[\mathbb{N}] \to \prod_{p \nmid m} A_{p, m} \simeq {A_{\mathrm{Hab}}}^\wedge_p$ in $\mathrm{CAlg}(\mathrm{Sp})$ sending $[1] \mapsto u$. Since $\mathbb{S} \simeq \mathrm{cofib}([1] - 1 \colon \mathbb{S}[\mathbb{N}] \to \mathbb{S}[\mathbb{N}])$ is dualizable in $\mathrm{Mod}_{\mathbb{S}[\mathbb{N}]}(\mathrm{Sp})$, the functor $-\otimes_{\mathbb{S}[\mathbb{N}]} \mathbb{S}$ commutes with arbitrary products in $\mathrm{Sp}$; conservativity of $\mathrm{CAlg}(\mathrm{Sp}) \to \mathrm{Sp}$ therefore shows that the product projection ${A_{\mathrm{Hab}}}^\wedge_p \otimes_{\mathbb{S}[\mathbb{N}]} \mathbb{S} \to \prod_{p \nmid m} (A_{p, m}/(q_m - 1)) \simeq \prod_{p \nmid m} (\mathbb{S}_m[P_{\mathbb{Q}}])^\wedge_p$ is an equivalence in $\mathrm{CAlg}(\mathrm{Sp})$.
\end{proof}

Under Proposition~\ref{prop:habiro-decomp}\textup{(1)}, for each prime $p$ set $d_p = (\Phi_{pm}(q))_{p \nmid m} \in \pi_0({A_{\mathrm{Hab}}}^\wedge_p)$ and define the \emph{Habiro prism ideal} $j_p \colon I_{p, \mathrm{Hab}} = {A_{\mathrm{Hab}}}^\wedge_p \xrightarrow{\cdot d_p} {A_{\mathrm{Hab}}}^\wedge_p$, with perfection $A_{\mathrm{perf}, p} = (\varinjlim_{\psi^p} {A_{\mathrm{Hab}}}^\wedge_p)^\wedge_{(p, d_p)}$ and componentwise perfections $A_{p, m, \mathrm{perf}} = (\varinjlim_{\psi^p} A_{p, m})^\wedge_{(p, \Phi_{pm}(q))}$. Define
\[
  R_{\mathrm{Hab}, p} \;=\; \left(\varinjlim_{r \ge 0} \prod_{p \nmid m} R_{m, \mathbb{F}_p}[P_{\mathbb{Q}}][[q_m^{1/p^r} - 1]]\right)^{\!\wedge}_{d_p},
\]
which cuts out inside the product of componentwise tilts those families whose $p$-power root depth modulo $(q_m - 1)^N$ is uniformly bounded across $m$, and let $R_{\mathrm{pow}, p} = (\varinjlim_{r \ge 0} \mathbb{F}_p[P_{\mathbb{Q}}][[q^{1/p^r} - 1]])^\wedge_{[p]_q}$ and $A_{\mathrm{pow}, \mathrm{perf}, p} = (\varinjlim_{\psi^p} {A_{\mathrm{pow}}}^\wedge_p)^\wedge_{(p, [p]_q)}$ denote the $m = 1$ objects for $A_{\mathrm{pow}}$.

\begin{lemma}
\label{lem:habiro-distinguished-retract}
Fix a prime $p$, and set $A = {A_{\mathrm{Hab}}}^\wedge_p$, $A_\infty = \varinjlim_{\psi^p} A$, $u = (q_m)_{p \nmid m} \in \pi_0(A)$, and $u_{\mathrm{tot}} = (u_m(q_m))_{p \nmid m} \in \pi_0(A)^\times$.
\begin{enumerate}
  \item[\textup{(1)}] The algebra $A$ belongs to $\mathcal{F}_p$ with $\pi_0(A) \cong \prod_{p \nmid m} (R_m[P_{\mathbb{Q}}])^\wedge_p[[q_m - 1]]$ and $A \otimes_{\mathbb{S}} \mathrm{H}\mathbb{F}_p \simeq \mathrm{H}(\prod_{p \nmid m} R_{m, \mathbb{F}_p}[P_{\mathbb{Q}}][[q_m - 1]])$, is $(p, d_p)$-complete, satisfies $\mathrm{Thick}^\otimes(A_\infty/(p, d_p)) = \mathrm{Thick}^\otimes(A_\infty/(p, \psi^p(d_p)))$, and satisfies $\Omega^\infty_{\mathrm{Sp}}(\psi^p \otimes_{\mathbb{S}} \mathrm{id}_{\mathrm{H}\mathbb{F}_p}) \simeq \psi_p$.
  \item[\textup{(2)}] Setting $v_p = (\psi^p(u_m(q_m)))_{p \nmid m} \in \pi_0(A)^\times$ and $u_p = (\cdot v_p) \colon (\psi^p)^*(I_{p, \mathrm{Hab}}) \to A$, there exists $c_p \in (u - 1)\pi_0(A)$ satisfying $\psi^p(d_p) = p \cdot v_p + d_p \cdot c_p$ in $\pi_0(A)$, defining a distinguished homotopy $\sigma_p \colon \pi_A \circ (\psi^p)^*(j_p) \simeq \pi_A \circ p \circ u_p$.
  \item[\textup{(3)}] The perfection morphism $\eta_p \colon A \to A_{\mathrm{perf}, p}$ admits an $A$-linear retraction $\rho \colon A_{\mathrm{perf}, p} \to A$ in $\mathrm{Mod}_A(\mathrm{Sp})$, and is therefore a split monomorphism and $(p, d_p)$-completely descendable.
\end{enumerate}
\end{lemma}

\begin{proof}
For~\textup{(1)}, for each $p \nmid m$, the finite \'etale lift $\mathbb{S}_m$ is flat over $\mathbb{S}_p$, so $Y_m = \mathbb{S}_m[P_{\mathbb{Q}}]$ is $\mathbb{S}_p$-flat with $p$-torsion-free $\pi_0(Y_m) \cong R_m[P_{\mathbb{Q}}]$. Applying Lemma~\ref{lem:connective-nakayama}\textup{(3)} to $(Y_m)^\wedge_p$, to the sequential inverse limit $A_{p, m} = \varprojlim_{r \ge 1} (Y_m)^\wedge_p[q_m]/((q_m - 1)^r)$, and to the product $A \simeq \prod_{p \nmid m} A_{p, m}$ of Proposition~\ref{prop:habiro-decomp}\textup{(1)} shows that $A$ belongs to $\mathcal{F}_p$, with the stated $\pi_0(A)$ and $A \otimes_{\mathbb{S}} \mathrm{H}\mathbb{F}_p$.

Let $g(T) = \frac{(1+T)^p - 1 - T^p}{pT} \in \mathbb{Z}[T]$; then Proposition~\ref{prop:habiro-decomp}\textup{(3)} gives the uniform identity in $\pi_0(A)$:
\begin{equation}
\label{eq:habiro-uniform-g}
  u_{\mathrm{tot}}^{-1} d_p \;=\; (u - 1)^{p-1} \;+\; p \cdot g(u - 1).
\end{equation}
Since finite cofibers and limits commute with arbitrary products in $\mathrm{Sp}$, $A \simeq \prod_{p \nmid m} A_{p,m}$ is both $p$-complete and $(u - 1)$-complete, and, hence, $(p, u - 1)$-complete. By \eqref{eq:habiro-uniform-g} and Lemma~\ref{lem:square-zero-endomorphism}, $(u_{\mathrm{tot}}^{-1} d_p - (u-1)^{p-1})^2 \simeq 0$ on $A/p$, so $\mathrm{Thick}^\otimes(A/(p, d_p)) = \mathrm{Thick}^\otimes(A/(p, u - 1))$; thus, $A$ is $(p, d_p)$-complete. Similarly, on $A_\infty$, setting $v_p = (\psi^p(u_m(q_m)))_{p \nmid m} \in \pi_0(A)^\times$ gives $v_p^{-1} \psi^p(d_p) = (u_{\mathrm{tot}}^{-1} d_p)^p + p w$ for some $w \in \pi_0(A)$; as verified after Proposition~\ref{prop:concrete-prismatic-bases}, Lemma~\ref{lem:square-zero-endomorphism} shows that $(u_{\mathrm{tot}}^{-1} d_p)^{3p}$ acts nullhomotopically on $A_\infty/(p, \psi^p(d_p))$ and $(v_p^{-1}\psi^p(d_p))^3$ acts nullhomotopically on $A_\infty/(p, d_p)$, so $\mathrm{Thick}^\otimes(A_\infty/(p, d_p)) = \mathrm{Thick}^\otimes(A_\infty/(p, \psi^p(d_p)))$. On $A \otimes_{\mathbb{S}} \mathrm{H}\mathbb{F}_p \simeq \mathrm{H}(\prod_{p \nmid m} R_{m,\mathbb{F}_p}[P_{\mathbb{Q}}][[q_m - 1]])$, the endomorphism $\psi^p$ acts by $\sigma_p$ on $R_{m,\mathbb{F}_p}$, multiplication by $p$ on $P_{\mathbb{Q}}$, and $q_m \mapsto q_m^p$, matching $\psi_p$ on $\Omega^\infty_{\mathrm{Sp}}(A \otimes_{\mathbb{S}} \mathrm{H}\mathbb{F}_p)$.

For~\textup{(2)}, using the identity $[p]_{T^p} - p = [p]_T (T - 1) \sum_{j=1}^{p-1} [j]_{T^p}$ in $\mathbb{Z}[T]$ and Proposition~\ref{prop:habiro-decomp}\textup{(2)--(3)}, we obtain in $\pi_0(A)$:
\begin{equation}
\label{eq:habiro-distinguished}
  \psi^p(d_p) \;=\; p \cdot v_p \;+\; d_p \cdot c_p,
\end{equation}
where $c_p = \bigl(u_m(q_m)^{-1} \psi^p(u_m(q_m))(q_m - 1)\sum_{j=1}^{p-1}[j]_{q_m^p}\bigr)_{p \nmid m} \in (u - 1)\pi_0(A)$. In $\mathrm{Mod}_A(\mathrm{Sp})$, the cofiber sequence $A \xrightarrow{d_p} A \xrightarrow{\pi_A} A/d_p$ gives a canonical nullhomotopy of $\pi_A \circ d_p$, whence $\pi_A \circ (d_p \cdot c_p) \simeq (\pi_A \circ d_p) \circ c_p \simeq 0$ in $\mathrm{Map}_A(A, A/d_p)$. Combining this with \eqref{eq:habiro-distinguished} gives the distinguished homotopy $\sigma_p \colon \pi_A \circ (\psi^p)^*(j_p) \simeq \pi_A \circ p \circ u_p$.

For~\textup{(3)}, reindexing the $r$-th stage of $A_\infty$ by $(\sigma_p^{-r}, \times p^{-r}, q_m \mapsto q_m^{1/p^r})$ identifies $A_\infty \simeq \varinjlim_{r \ge 0} \prod_{p \nmid m} A_{p,m}^{(r)}$, where $A_{p,m}^{(r)} = B_m[[q_m^{1/p^r} - 1]]$ with $B_m = (\mathbb{S}_m[P_{\mathbb{Q}}])^\wedge_p$. From the $\mathbb{N}$-set decomposition $\frac{1}{p^r}\mathbb{N} = \bigsqcup_{j=0}^{p^r - 1} (\frac{j}{p^r} + \mathbb{N})$, we have $B_m[q_m^{1/p^r}] \simeq \bigoplus_{j=0}^{p^r - 1} B_m[q_m] \cdot q_m^{j/p^r}$ in $\mathrm{Mod}_{B_m[q_m]}(\mathrm{Sp})$. Setting $T_r = q_m^{1/p^r} - 1$, the relations $q_m - 1 = (1 + T_r)^{p^r} - 1 \in (T_r)$ and $T_r^{p^r} \equiv q_m - 1 \pmod p$ show that $(p, q_m - 1)$-completion coincides with $(p, T_r)$-completion on $B_m[q_m^{1/p^r}]$. Since $B_m$ is $p$-complete and $(p, q_m - 1)$-completion commutes with finite direct sums, we obtain an equivalence in $\mathrm{Mod}_{A_{p,m}}(\mathrm{Sp})$:
\[
  A_{p,m}^{(r)} \;\simeq\; \left(B_m[q_m^{1/p^r}]\right)^{\!\wedge}_{(p, T_r)} \;\simeq\; \left(B_m[q_m^{1/p^r}]\right)^{\!\wedge}_{(p, q_m - 1)} \;\simeq\; \bigoplus_{j=0}^{p^r - 1} A_{p,m} \cdot q_m^{j/p^r}.
\]
The transition map $A_{p,m}^{(r)} \to A_{p,m}^{(r+1)}$ sends $q_m^{j/p^r}$ to $q_m^{(pj)/p^{r+1}}$, preserving the $j = 0$ summand and mapping all $j > 0$ summands into $j' > 0$. Projection onto the $j = 0$ summand therefore defines compatible $A_{p,m}$-linear retractions $\rho_m^{(r)} \colon A_{p,m}^{(r)} \to A_{p,m}$. Taking products over $p \nmid m$ and the sequential colimit over $r$ gives an $A$-linear retraction $\rho_\infty \colon A_\infty \to A$. Since $A$ is $(p, d_p)$-complete, $\rho_\infty$ factors uniquely through $A_{\mathrm{perf}, p}$ to give an $A$-linear retraction $\rho \colon A_{\mathrm{perf}, p} \to A$ with $\rho \circ \eta_p \simeq \mathrm{id}_A$. Hence, $\eta_p$ is a split monomorphism and is $(p, d_p)$-completely descendable of index $1$.
\end{proof}

\begin{proposition}
\label{prop:habiro-perfection-tilt}
Fix a prime $p$. The ring $R_{\mathrm{Hab}, p}$ is a discrete perfect $\mathbb{F}_p$-algebra satisfying $A_{\mathrm{perf}, p} \xrightarrow{\sim} W_{\mathrm{H}\mathbb{F}_p}(\mathrm{H}R_{\mathrm{Hab}, p}) \simeq \mathbb{S}W(R_{\mathrm{Hab}, p})$, placing $(A_{\mathrm{perf}, p}, \phi, j_{\mathrm{perf}}, u_{\mathrm{perf}}, \sigma_{\mathrm{perf}})$ with its induced perfection data in $\mathrm{PerfPrism}^{\mathrm{str}}(\mathrm{Sp}, \mathrm{H}\mathbb{F}_p)$ and $({A_{\mathrm{Hab}}}^\wedge_p, \psi^p, j_p, u_p, \sigma_p)$ in $\mathrm{Prism}^{\mathrm{desc}}(\mathrm{Sp}, \mathrm{H}\mathbb{F}_p)$. In addition, the comparison morphism into the product of componentwise perfections is a strict inclusion on $\pi_0$:
\[
  \pi_0(A_{\mathrm{perf}, p}) \;\cong\; W(R_{\mathrm{Hab}, p}) \;\subsetneq\; \prod_{p \nmid m} \pi_0(A_{p, m, \mathrm{perf}}).
\]
\end{proposition}

\begin{proof}
Set $A = {A_{\mathrm{Hab}}}^\wedge_p$ and $A_\infty = \varinjlim_{\psi^p} A \simeq \varinjlim_{r \ge 0} \prod_{p \nmid m} A_{p,m}^{(r)}$ with $A_{p,m}^{(r)} = (\mathbb{S}_m[P_{\mathbb{Q}}])^\wedge_p[[q_m^{1/p^r} - 1]]$ as in the proof of Lemma~\ref{lem:habiro-distinguished-retract}\textup{(3)}. Since each $A_{p,m}^{(r)}$ is flat over $\mathbb{S}_p$ and $\pi_k(\mathbb{S}_p)$ is finitely presented over $\mathbb{Z}_p$, tensoring with $\pi_k(\mathbb{S}_p)$ commutes with both arbitrary products and filtered colimits, so $A_\infty$ is flat over $\mathbb{S}_p$ with $p$-torsion-free $\pi_0(A_\infty)$ and
\[
  \bar{A}_\infty \;=\; \pi_0(A_\infty)/p \;\cong\; \varinjlim_{r \ge 0} \prod_{p \nmid m} R_{m, \mathbb{F}_p}[P_{\mathbb{Q}}][[q_m^{1/p^r} - 1]].
\]
On each $R_{m, \mathbb{F}_p}[P_{\mathbb{Q}}][[q_m^{1/p^r} - 1]]$, the $p$-th power map $\varphi$ acts as $\sigma_p$ on $R_{m, \mathbb{F}_p}$, multiplication by $p$ on $P_{\mathbb{Q}}$, and $q_m^{1/p^r} \mapsto q_m^{1/p^{r-1}}$, so $\varphi$ is an automorphism of $\bar{A}_\infty$. On each factor, $\Phi_{pm}(q) \equiv u_m(q_m)(q_m^{1/p^r} - 1)^{p^r(p-1)} \pmod p$ is a nonzerodivisor, so $d_p$ is a nonzerodivisor on $\bar{A}_\infty$, on $\pi_0(A_\infty)/p^a$, and, hence, on each $\pi_k(A_\infty)$ since $\pi_k(\mathbb{S}_p)$ is filtered by copies of $\mathbb{F}_p$ for $k > 0$. Thus, $A_\infty/d_p^b$ is $\mathbb{S}_p$-flat with $p$-torsion-free $N_b = \pi_0(A_\infty)/d_p^b$ for each $b \ge 1$. By Lemma~\ref{lem:connective-nakayama}\textup{(3)(a)}, $(A_\infty/d_p^b)^\wedge_p \in \mathcal{F}_p$ with $\pi_0((A_\infty/d_p^b)^\wedge_p) \cong {N_b}^\wedge_p$. Since $N_b$ is $p$-torsion-free, $0 \to \ker(N_{b+1} \to N_b)/p^a \to N_{b+1}/p^a \to N_b/p^a \to 0$ is exact with surjective transition maps on the leftmost term as $a$ varies, so ${N_{b+1}}^\wedge_p \to {N_b}^\wedge_p$ is surjective for all $b \ge 1$. Lemma~\ref{lem:connective-nakayama}\textup{(3)(b)} therefore implies that $A_{\mathrm{perf}, p} = \varprojlim_b (A_\infty/d_p^b)^\wedge_p$ belongs to $\mathcal{F}_p$, with $\pi_0(A_{\mathrm{perf}, p}) \cong \varprojlim_b {N_b}^\wedge_p$ and
\[
  A_{\mathrm{perf}, p} \otimes_{\mathbb{S}} \mathrm{H}\mathbb{F}_p \;\simeq\; \mathrm{H}\!\left(\pi_0(A_{\mathrm{perf}, p})/p\right) \;\simeq\; \mathrm{H}\!\left(\varprojlim_{b \ge 1} \bar{A}_\infty/d_p^b\right) \;=\; \mathrm{H}R_{\mathrm{Hab}, p}.
\]
Since $\varphi(d_p) = \bar{v}_p \bar{u}_{\mathrm{tot}}^{-p} d_p^p$ in $\bar{A}_\infty$ with $\bar{v}_p, \bar{u}_{\mathrm{tot}} \in \bar{A}_\infty^\times$, the automorphism $\varphi$ of $\bar{A}_\infty$ maps $(d_p^b)$ isomorphically onto $(d_p^{pb})$, which is cofinal with $\{(d_p^b)\}_{b \ge 1}$; passing to $d_p$-adic completions shows that $R_{\mathrm{Hab}, p}$ is a discrete perfect $\mathbb{F}_p$-algebra.

Set $W_{\mathrm{Hab}} = W_{\mathrm{H}\mathbb{F}_p}(\mathrm{H}R_{\mathrm{Hab}, p}) \simeq \mathbb{S}W(R_{\mathrm{Hab}, p})$. By Proposition~\ref{prop:concrete-prismatic-bases}\textup{(2)}, we have $(L_{W_{\mathrm{Hab}}/\mathbb{S}}^{\mathbb{E}_\infty})^\wedge_p \simeq 0$. Since $A_{\mathrm{perf}, p}$ is connective and $p$-complete, the identity on $R_{\mathrm{Hab}, p}$ lifts uniquely to a morphism $f \colon W_{\mathrm{Hab}} \to A_{\mathrm{perf}, p}$ in $\mathrm{CAlg}(\mathrm{Sp})$ becoming an equivalence after $-\otimes_{\mathbb{S}} \mathrm{H}\mathbb{F}_p$, and, hence, an equivalence by Lemma~\ref{lem:connective-nakayama}\textup{(1)}. Discreteness of $\mathrm{End}_{\mathrm{CAlg}(\mathrm{Sp})}(W_{\mathrm{Hab}}) \cong \mathrm{End}_{\mathrm{CRing}}(R_{\mathrm{Hab}, p})$ ensures that $f$ is $\phi$-equivariant. Combined with Lemma~\ref{lem:habiro-distinguished-retract}, this places $(A_{\mathrm{perf}, p}, \phi, j_{\mathrm{perf}}, u_{\mathrm{perf}}, \sigma_{\mathrm{perf}})$ in $\mathrm{PerfPrism}^{\mathrm{str}}(\mathrm{Sp}, \mathrm{H}\mathbb{F}_p)$ and $(A, \psi^p, j_p, u_p, \sigma_p)$ in $\mathrm{Prism}^{\mathrm{desc}}(\mathrm{Sp}, \mathrm{H}\mathbb{F}_p)$.

To verify the strict inclusion $W(R_{\mathrm{Hab}, p}) \subsetneq \prod_{p \nmid m} \pi_0(A_{p, m, \mathrm{perf}})$, for each $p \nmid m$ write $R_{p, m, \mathrm{perf}} = \pi_0(A_{p, m, \mathrm{perf}})/p \cong\allowbreak (\varinjlim_{r \ge 0} R_{m, \mathbb{F}_p}[P_{\mathbb{Q}}][[q_m^{1/p^r} - 1]])^\wedge_{\Phi_{pm}(q)}$. For each $b \ge 1$ and $r \ge 0$, the map $R_{m, \mathbb{F}_p}[P_{\mathbb{Q}}][[q_m^{1/p^r} - 1]]/((q_m - 1)^{b(p-1)}) \to R_{m, \mathbb{F}_p}[P_{\mathbb{Q}}][q_m^{1/p^\infty}]/((q_m - 1)^{b(p-1)})$ is injective. Taking products over $p \nmid m$, filtered colimits over $r$, and inverse limits over $b$ shows that $R_{\mathrm{Hab}, p} \to \prod_{p \nmid m} R_{p,m,\mathrm{perf}}$ is injective; since both $W(R_{\mathrm{Hab}, p})$ and $\prod_{p \nmid m} W(R_{p,m,\mathrm{perf}}) \cong \prod_{p \nmid m} \pi_0(A_{p, m, \mathrm{perf}})$ are $p$-torsion-free and $p$-adically separated, the induced map on $\pi_0$ is injective. On the other hand, consider the element $z = (q_m^{1/p^m} - 1)_{p \nmid m} \in \prod_{p \nmid m} R_{p,m,\mathrm{perf}}$. Each element of $R_{\mathrm{Hab}, p}/d_p \cong \bar{A}_\infty/d_p$ lies in the image of $\prod_{p \nmid m} R_{m, \mathbb{F}_p}[P_{\mathbb{Q}}][[q_m^{1/p^r} - 1]]/((q_m - 1)^{p-1})$ for a single $r \ge 0$ independent of $m$. For any $m > r$ with $p \nmid m$, each element of that subring is a linear combination of $(q_m^{1/p^m} - 1)^{j p^{m-r}}$ with exponents divisible by $p^{m-r} \ge p$, whereas $q_m^{1/p^m} - 1$ has exponent $1 < p^m(p-1)$ and therefore does not belong to it. Hence, $z \notin R_{\mathrm{Hab}, p}$, and its Teichm\"uller lift $[z]$ lies in $(\prod_{p \nmid m} \pi_0(A_{p,m,\mathrm{perf}})) \setminus \pi_0(A_{\mathrm{perf}, p})$.
\end{proof}

\begin{lemma}
\label{lem:habiro-adams-lift}
For each pair of distinct primes $\ell \neq p$, the Adams operation $\psi^\ell$ on ${A_{\mathrm{Hab}}}^\wedge_p$ induces component transitions $A_{p, m'} \to A_{p, m'} \times A_{p, \ell m'}$ for $\ell \nmid m'$ and $A_{p, m'} \to A_{p, \ell m'}$ for $\ell \mid m'$, satisfies $\psi^\ell(d_p) = w_\ell \cdot d_p$ for some $w_\ell \in \pi_0({A_{\mathrm{Hab}}}^\wedge_p)^\times$, and lifts to an endomorphism of $({A_{\mathrm{Hab}}}^\wedge_p, \psi^p, j_p, u_p, \sigma_p)$ in $\mathrm{Prism}^{\mathrm{desc}}(\mathrm{Sp}, \mathrm{H}\mathbb{F}_p)$.
\end{lemma}

\begin{proof}
Set $A = {A_{\mathrm{Hab}}}^\wedge_p$. For any $p \nmid m'$, the cyclotomic polynomial satisfies $\Phi_{m'}(q^\ell) = \Phi_{m'}(q)\Phi_{\ell m'}(q)$ when $\ell \nmid m'$ and $\Phi_{m'}(q^\ell) = \Phi_{\ell m'}(q)$ when $\ell \mid m'$. Hence, under Proposition~\ref{prop:habiro-decomp}\textup{(1)}, $\psi^\ell$ induces the component transitions $A_{p, m'} \to A_{p, m'} \times A_{p, \ell m'}$ for $\ell \nmid m'$ and $A_{p, m'} \to A_{p, \ell m'}$ for $\ell \mid m'$. Since $\ell \mid pm'$ if and only if $\ell \mid m'$, we examine the image of $\Phi_{pm'}(q)$ on each target component as follows. When $\ell \nmid m'$, on $A_{p, m'} \to A_{p, m'}$ we have $\psi^\ell(\Phi_{pm'}(q)) = \Phi_{pm'}(q)\Phi_{\ell p m'}(q)$. Since $p \nmid \ell m'$, the polynomial $q^{\ell m'} - 1$ is separable over $\mathbb{F}_p$, so $\Phi_{\ell m'}(q)$ and $\Phi_{m'}(q)$ are coprime in $\mathbb{F}_p[q]$; as $\Phi_{\ell p m'}(q) \equiv \Phi_{\ell m'}(q)^{p-1} \pmod p$, the factor $\Phi_{\ell p m'}(q)$ reduces to a unit in $R_{m', \mathbb{F}_p} = \pi_0(A_{p, m'})/(p, q_{m'}-1)$, and, hence, lies in $\pi_0(A_{p, m'})^\times$. On $A_{p, m'} \to A_{p, \ell m'}$ for $\ell \nmid m'$, we have $\psi^\ell(\Phi_{pm'}(q)) = \Phi_{pm'}(q)\Phi_{p\ell m'}(q)$, and by the same coprimality of $\Phi_{m'}(q)$ and $\Phi_{\ell m'}(q)$ modulo $p$, the factor $\Phi_{pm'}(q) \equiv \Phi_{m'}(q)^{p-1} \pmod p$ is a unit in $R_{\ell m', \mathbb{F}_p}$ and, hence, in $\pi_0(A_{p, \ell m'})^\times$. On $A_{p, m'} \to A_{p, \ell m'}$ for $\ell \mid m'$, we have $\psi^\ell(\Phi_{pm'}(q)) = \Phi_{p\ell m'}(q)$. Therefore, $\psi^\ell(d_p) = w_\ell \cdot d_p$ for some $w_\ell \in \pi_0(A)^\times$, defining an equivalence $\alpha_\ell = (\cdot w_\ell) \colon (\psi^\ell)^*(I_{p,\mathrm{Hab}}) \to I_{p,\mathrm{Hab}}$ with $j_p \circ \alpha_\ell \simeq (\psi^\ell)^*(j_p)$.

Since $\psi^\ell \circ \psi^p = \psi^p \circ \psi^\ell$, applying $\psi^\ell$ to \eqref{eq:habiro-distinguished} and comparing with $\psi^p(w_\ell d_p) = \psi^p(w_\ell)(p v_p + d_p c_p)$ gives
\[
  p \cdot \left(\psi^\ell(v_p) - v_p \psi^p(w_\ell)\right) \;=\; d_p \cdot \left(\psi^p(w_\ell) c_p - w_\ell \psi^\ell(c_p)\right) \quad \text{in }\pi_0(A).
\]
Since $(p, d_p)$ is a regular sequence in $\pi_0(A)$, as $p$ is a nonzerodivisor on $\pi_0(A)$ and $d_p$ is a nonzerodivisor on $\pi_0(A)/p$, there exists a unique $e_\ell \in \pi_0(A)$ satisfying
\[
  \psi^\ell(v_p) - v_p \psi^p(w_\ell) \;=\; d_p e_\ell, \qquad w_\ell \psi^\ell(c_p) + p e_\ell \;=\; \psi^p(w_\ell) c_p.
\]
The first identity gives a homotopy $h_\ell \colon \pi_A \circ u_p \circ (\psi^p)^*(\alpha_\ell) \simeq \pi_A \circ (\psi^\ell)^*(u_p)$ via the canonical nullhomotopy $\nu_A$ of $\pi_A \circ j_p$ precomposed with $e_\ell$. Compatibility of $h_\ell$ with $\sigma_p$ and $(\psi^\ell)^*(\sigma_p)$ under postcomposition with $p$ requires a $2$-homotopy in $\mathrm{Map}_{\mathrm{Mod}_A(\mathrm{Sp})}(A, A/d_p) \simeq \Omega^\infty_{\mathrm{Sp}}(A/d_p)$ between $p_*(h_\ell)$ and the composite path determined by $\sigma_p$, $(\psi^\ell)^*(\sigma_p)$, and a chosen homotopy $\eta_\ell \colon j_p \circ \alpha_\ell \simeq (\psi^\ell)^*(j_p)$ in $\Omega^\infty_{\mathrm{Sp}}(A)$. Since both paths share the same endpoints, the obstruction to the existence of this $2$-homotopy lies in $\pi_1(A/d_p)$. Since $d_p$ is a nonzerodivisor on $\pi_0(A)$ and on $\pi_0(A)/p$, flatness of $A$ over $\mathbb{S}_p$ gives $\pi_1(A/d_p) \cong \pi_1(A)/d_p \pi_1(A) \cong \pi_1(\mathbb{S}_p) \otimes_{\mathbb{Z}_p} (\pi_0(A)/d_p)$. When $p$ is odd, $\pi_1(\mathbb{S}_p) = 0$, so $\pi_1(A/d_p) = 0$ and the $2$-homotopy exists automatically. When $p = 2$, we have $\pi_1(A) \cong (\pi_0(A)/2)\cdot \eta$ and $\pi_1(A/d_2) \cong (\pi_0(A)/(2, d_2))\cdot \eta$, where $\eta \in \pi_1(\mathbb{S})$ is the Hopf element. Replacing $\eta_\ell$ by $\eta_\ell + \beta \cdot \eta$ for $\beta \in \pi_0(A)/2$ leaves the endpoints of $h_\ell$ unchanged and shifts $\pi_A \circ (\psi^2)^*(\eta_\ell)$ by $\bar{\beta}^2 \cdot \eta \in \pi_1(A/d_2)$, since $\psi^2(\eta) = \eta$ and $\psi^2$ acts by squaring on $\pi_0(A)/2$. On the other hand, by construction of $\sigma_2$ from \eqref{eq:habiro-distinguished}, the homotopy $(\psi^\ell)^*(\sigma_2)$ annihilates the term $\psi^\ell(d_2)\psi^\ell(c_2)$ via $(\psi^\ell)^*(\nu_A) \circ \psi^\ell(c_2)$. Under the cofiber morphism $\bar{f}_{\alpha_\ell, \eta_\ell} \colon (\psi^\ell)^*(A/d_2) \to A/d_2$ determined by $\eta_\ell \colon d_2 \cdot w_\ell \simeq \psi^\ell(d_2)$, the nullhomotopy $\bar{f}_{\alpha_\ell, \eta_\ell} \circ (\psi^\ell)^*(\nu_A)$ concatenates $\pi_A \circ \eta_\ell^{-1}$ with $\nu_A \circ w_\ell$; precomposing with $\psi^\ell(c_2)$ shows that shifting $\eta_\ell$ by $\beta \cdot \eta$ changes $\bar{f}_{\alpha_\ell, \eta_\ell} \circ (\psi^\ell)^*(\sigma_2)$ by $-\overline{\psi^\ell(c_2)} \cdot \bar{\beta} \cdot \eta \in \pi_1(A/d_2)$. Since $c_2 \in (u - 1)\pi_0(A) \subset (2, d_2)\pi_0(A)$ by Lemma~\ref{lem:habiro-distinguished-retract}\textup{(2)} and $w_\ell \in \pi_0(A)^\times$, the second identity above implies $\psi^\ell(c_2) \in (2, d_2)\pi_0(A)$, so this variation vanishes in $\pi_1(A/d_2)$. Since $\pi_0(A)/(2, d_2) \cong \prod_{2 \nmid m} R_{m, \mathbb{F}_2}[P_{\mathbb{Q}}]$ is a perfect $\mathbb{F}_2$-algebra, the squaring map $\bar{\beta} \mapsto \bar{\beta}^2$ on $\pi_0(A)/(2, d_2)$ is surjective; choosing $\beta \in \pi_0(A)/2$ appropriately annihilates the obstruction in $\pi_1(A/d_2)$. Thus, $\psi^\ell$ lifts to an endomorphism in $\mathrm{Prism}^{\mathrm{desc}}(\mathrm{Sp}, \mathrm{H}\mathbb{F}_p)$.
\end{proof}

\begin{theorem}
\label{thm:habiro-prism}
\begin{enumerate}
  \item[\textup{(1)}] For each prime $p$, there exist distinguished data $(u_p, \sigma_p)$ making $({A_{\mathrm{Hab}}}^\wedge_p, \psi^p, j_p \colon I_{p, \mathrm{Hab}} \to {A_{\mathrm{Hab}}}^\wedge_p, u_p, \sigma_p)$ an object of $\mathrm{Prism}^{\mathrm{desc}}(\mathrm{Sp}, \mathrm{H}\mathbb{F}_p)$, and the perfection morphism $\eta_p \colon {A_{\mathrm{Hab}}}^\wedge_p \to A_{\mathrm{perf}, p}$ is a split monomorphism in $\mathrm{Mod}_{{A_{\mathrm{Hab}}}^\wedge_p}(\mathrm{Sp})$.
  \item[\textup{(2)}] For each prime $p$, the ring $R_{\mathrm{Hab}, p}$ is a discrete perfect $\mathbb{F}_p$-algebra satisfying $A_{\mathrm{perf}, p} \xrightarrow{\sim} W_{\mathrm{H}\mathbb{F}_p}(\mathrm{H}R_{\mathrm{Hab}, p}) \simeq \mathbb{S}W(R_{\mathrm{Hab}, p})$, and the comparison morphism into the product of componentwise perfections is a strict inclusion on $\pi_0$:
  \[
    \pi_0(A_{\mathrm{perf}, p}) \;\cong\; W(R_{\mathrm{Hab}, p}) \;\subsetneq\; \prod_{p \nmid m} \pi_0(A_{p, m, \mathrm{perf}}).
  \]
  \item[\textup{(3)}] For each pair of distinct primes $\ell \neq p$, the operation $\psi^\ell$ induces component transitions $A_{p, m'} \to A_{p, m'} \times A_{p, \ell m'}$ for $\ell \nmid m'$ and $A_{p, m'} \to A_{p, \ell m'}$ for $\ell \mid m'$, preserving $I_{p, \mathrm{Hab}}$ and $(u_p, \sigma_p)$ on each target component. Hence, $(A_{\mathrm{Hab}}, \{\psi^n\}_{n \ge 1}, \{I_{p, \mathrm{Hab}}\}_p; P_{\mathbb{Q}})$ is a logarithmic $\Lambda$-prism over $(\mathrm{Sp}, \{\mathrm{H}\mathbb{F}_p\}_p)$.
  \item[\textup{(4)}] The tuple $(A_{\mathrm{pow}}, \{\psi^n\}_{n \ge 1},\allowbreak \{([p]_q)\}_p;\allowbreak P_{\mathbb{Q}})$ is a logarithmic $\Lambda$-prism over $(\mathrm{Sp}, \{\mathrm{H}\mathbb{F}_p\}_p)$, and ${A_{\mathrm{pow}}}^\wedge_p \to A_{\mathrm{pow}, \mathrm{perf}, p} \simeq W_{\mathrm{H}\mathbb{F}_p}(\mathrm{H}R_{\mathrm{pow}, p})$ is a split monomorphism in $\mathrm{Mod}_{{A_{\mathrm{pow}}}^\wedge_p}(\mathrm{Sp})$.
\end{enumerate}
The same assertions hold over $(\mathcal{D}(\mathbb{Z}), \{\mathbb{F}_p\}_p)$ with $\mathbb{S}$, $\mathrm{H}\mathbb{F}_p$, $\mathbb{S}_m$, $\mathbb{S}W(R_{\mathrm{Hab}, p})$, and $\mathbb{S}W(R_{\mathrm{pow}, p})$ replaced by $\mathbb{Z}$, $\mathbb{F}_p$, $\mathrm{H}R_m$, $\mathrm{H}W(R_{\mathrm{Hab}, p})$, and $\mathrm{H}W(R_{\mathrm{pow}, p})$.
\end{theorem}

\begin{proof}
By Lemma~\ref{lem:habiro-loc-splitting}\textup{(1)}, $A_{\mathrm{Hab}}$ lies in $\mathrm{Fun}(B\mathbb{N}_{\ge 1}^\times, \mathrm{CAlg}(\mathrm{Sp}))$. Since $\mathbb{S}/p$ is dualizable, $\widehat{A}_{\mathrm{Hab}}/p \simeq \prod_{\ell} ({A_{\mathrm{Hab}}}^\wedge_\ell / p) \simeq {A_{\mathrm{Hab}}}^\wedge_p / p \xleftarrow{\sim} A_{\mathrm{Hab}}/p$ for each prime $p$; hence, $\mathrm{cofib}(A_{\mathrm{Hab}} \to \widehat{A}_{\mathrm{Hab}})$ is killed by $-\otimes_{\mathbb{S}} \mathbb{S}/p$ for all $p$, is therefore rational, and gives the arithmetic fracture pullback square of Definition~\ref{def:global-lambda-prism}\textup{(1)(a)}.

Parts~\textup{(1)} and~\textup{(2)} follow from Lemma~\ref{lem:habiro-distinguished-retract} and Proposition~\ref{prop:habiro-perfection-tilt}. Combining this with Lemma~\ref{lem:habiro-adams-lift} and the $B\mathbb{N}_{\ge 1}^\times$-equivariant chart $\mathbb{S}[P_{\mathbb{Q}}] \to A_{\mathrm{Hab}}$ proves~\textup{(3)}.

For~\textup{(4)}, replacing $\mathcal{I}_{\mathrm{Hab}}$ by $\mathrm{Thick}^\otimes(\mathbb{S}[q]/(q-1))$ exhibits $A_{\mathrm{pow}} \simeq L_{\mathbb{S}[q]/(q-1)}(\mathbb{S}[P_{\mathbb{Q}}][q])$ as a $B\mathbb{N}_{\ge 1}^\times$-algebra in $\mathrm{CAlg}(\mathrm{Sp})$ with ${A_{\mathrm{pow}}}^\wedge_p \simeq A_{p, 1}$. Since $\psi^p$ preserves $A_{p, 1}$, for each $\ell \neq p$ the component $A_{p, 1} \to A_{p, 1}$ of $\psi^\ell$ carries $[p]_q = \Phi_p(q)$ to $\Phi_p(q)\Phi_{\ell p}(q)$ with $\Phi_{\ell p}(q) \in \pi_0(A_{p, 1})^\times$, and $\pi_0(A_{2, 1})/(2, [2]_q) \cong \mathbb{F}_2[P_{\mathbb{Q}}]$ is a perfect $\mathbb{F}_2$-algebra, the arguments of Lemma~\ref{lem:habiro-distinguished-retract}, Proposition~\ref{prop:habiro-perfection-tilt}, and Lemma~\ref{lem:habiro-adams-lift} restrict to the $m = 1$ factor.

In $\mathcal{D}(\mathbb{Z})$, replacing $\mathbb{S}$, $\mathbb{S}_p$, $\mathbb{S}_m$, and $\mathrm{H}\mathbb{F}_p$ by $\mathbb{Z}$, $\mathbb{Z}_p$, $\mathrm{H}R_m$, and $\mathbb{F}_p$, we have $\pi_k(\mathbb{Z}_p) = 0$ for all $k \ge 1$ and in particular $\pi_1(A/d_p) = 0$ for all primes $p$, so all arguments in Lemma~\ref{lem:habiro-loc-splitting}, Proposition~\ref{prop:habiro-decomp}, Lemma~\ref{lem:habiro-distinguished-retract}, Proposition~\ref{prop:habiro-perfection-tilt}, Lemma~\ref{lem:habiro-adams-lift}, and \textup{(1)}--\textup{(4)} above apply verbatim.
\end{proof}

\subsection{Discreteness of spherical Habiro \texorpdfstring{$\mathbb{E}_2$}{E2}-quotients and dividing invariance}
\label{subsec:habiro-discrete-dividing}

Over $\mathrm{Sp}$ and over $\mathcal{D}(\mathbb{Z})$, for each prime $p$ define the $p$-complete free $\mathbb{E}_2$-quotients
\begin{align*}
  S_{p, \mathrm{Hab}} &= {A_{\mathrm{Hab}}}^\wedge_p /\!/_{\mathbb{E}_2}^\wedge I_{p, \mathrm{Hab}}, \qquad
  S_{p, \mathrm{pow}} = {A_{\mathrm{pow}}}^\wedge_p /\!/_{\mathbb{E}_2}^\wedge ([p]_q), \\
  S_{p, \mathrm{Hab}, \mathrm{perf}} &= A_{\mathrm{perf}, p} /\!/_{\mathbb{E}_2}^\wedge \left(I_{p, \mathrm{Hab}} \otimes_{{A_{\mathrm{Hab}}}^\wedge_p} A_{\mathrm{perf}, p}\right),
\end{align*}
and for each integer $m \ge 1$ with $p \nmid m$ set $S_{p, m} = ((\mathbb{Z}_p[q]/(\Phi_{pm}(q)))[P_{\mathbb{Q}}])^\wedge_p$, writing $\mathbb{Z}_p[\zeta_p] = \mathbb{Z}_p[q]/(\Phi_p(q))$ for $m = 1$.

\begin{theorem}
\label{thm:habiro-discrete-landing}
Over $\mathrm{Sp}$, for each prime $p$, the $\mathbb{E}_2$-ring spectra $S_{p, \mathrm{Hab}}$, $S_{p, \mathrm{Hab}, \mathrm{perf}}$, and $S_{p, \mathrm{pow}}$ are discrete, with equivalences in $\mathrm{Alg}_{\mathbb{E}_2}(\mathrm{Sp})$:
\begin{align*}
  S_{p, \mathrm{Hab}} & \;\xrightarrow{\;\sim\;}\; \mathrm{H}\!\left(\prod_{p \nmid m} S_{p, m}\right), \\
  S_{p, \mathrm{Hab}, \mathrm{perf}} & \;\xrightarrow{\;\sim\;}\; \mathrm{H}\!\left(W(R_{\mathrm{Hab}, p}) / d_p W(R_{\mathrm{Hab}, p})\right), \\
  S_{p, \mathrm{pow}} & \;\xrightarrow{\;\sim\;}\; \mathrm{H}\!\left(\left(\mathbb{Z}_p[\zeta_p][P_{\mathbb{Q}}]\right)^{\!\wedge}_p\right).
\end{align*}
\end{theorem}

\begin{proof}
Write $A = {A_{\mathrm{Hab}}}^\wedge_p \simeq \prod_{p \nmid m} A_{p, m}$ and $S = S_{p, \mathrm{Hab}} = A /\!/_{\mathbb{E}_2}^\wedge d_p$. By Proposition~\ref{prop:habiro-decomp}\textup{(4)}, the twisted parameter morphism $\varphi_u \colon \mathbb{S}[\mathbb{N}] \to A$ in $\mathrm{CAlg}(\mathrm{Sp})$ sends $[1]$ to $u \in \pi_0(A)$, and base change along the augmentation $\mathbb{S}[\mathbb{N}] \to \mathbb{S}$, $[1] \mapsto 1$, gives $X = A \otimes_{\mathbb{S}[\mathbb{N}]} \mathbb{S} \simeq \prod_{p \nmid m} (\mathbb{S}_m[P_{\mathbb{Q}}])^\wedge_p$ in $\mathrm{CAlg}(\mathrm{Sp})$. Since $\mathbb{S} \simeq \mathrm{cofib}(u - 1 \colon \mathbb{S}[\mathbb{N}] \to \mathbb{S}[\mathbb{N}])$ is dualizable over $\mathbb{S}[\mathbb{N}]$, the colimit-preserving symmetric monoidal functor $-\otimes_{\mathbb{S}[\mathbb{N}]} \mathbb{S}$ commutes with $p$-adic completion and with $p$-complete free $\mathbb{E}_2$-quotients. Under $A \to X$, the element $d_p$ maps to $v_0 \cdot p$, where $v_0 = (u_m(1))_{p \nmid m} \in \prod_{p \nmid m} R_m^\times \subset \pi_0(X)^\times$ is a unit by Proposition~\ref{prop:habiro-decomp}\textup{(3)}. By Lemma~\ref{lem:connective-nakayama}\textup{(3)}, $X$ belongs to $\mathcal{F}_p$ with $\pi_0(X) \cong \prod_{p \nmid m} (R_m[P_{\mathbb{Q}}])^\wedge_p$; combining base change from $\mathbb{S}_p$ with the Hopkins--Mahowald theorem $\mathbb{S}_p /\!/_{\mathbb{E}_2}^\wedge p \simeq \mathrm{H}\mathbb{F}_p$ \cite[Thm.~5.1]{ACB19} therefore gives
\[
  S/(u - 1) \;\simeq\; X /\!/_{\mathbb{E}_2}^\wedge (v_0 p) \;\simeq\; X /\!/_{\mathbb{E}_2}^\wedge p \;\simeq\; \left(X \otimes_{\mathbb{S}_p} \mathrm{H}\mathbb{F}_p\right)^{\!\wedge}_p \;\simeq\; \mathrm{H}\!\left(\prod_{p \nmid m} R_{m, \mathbb{F}_p}[P_{\mathbb{Q}}]\right).
\]

By definition of $S$, the morphism $d_p \colon A \to S$ is nullhomotopic in $\mathrm{Mod}_A(\mathrm{Sp})$; multiplying on the right by $S$ shows that $d_p \cdot \mathrm{id}_S \simeq 0$ in $\mathrm{End}_{\mathrm{Mod}_A(\mathrm{Sp})}(S)$. Applying the uniform identity \eqref{eq:habiro-uniform-g} on $S$ therefore gives
\[
  (u - 1)^{p-1} \cdot \mathrm{id}_S \;\simeq\; \left(-p \cdot g(u - 1)\right) \cdot \mathrm{id}_S.
\]
Consider the inverse limit $T = \varprojlim(\cdots \xrightarrow{u-1} S \xrightarrow{u-1} S)$ in $\mathrm{Mod}_A(\mathrm{Sp})$. Since $S$ is $p$-complete, $T$ is $p$-complete. On the other hand, multiplication by $u - 1$ is an equivalence on $T$, so $(u - 1)^{p-1} \simeq (-g(u-1)) \cdot p$ is an equivalence on $T$. Since $-g(u - 1)$ and $p$ commute as endomorphisms of $T$, multiplication by $p$ is an equivalence on $T$. Being both $p$-complete and $p$-invertible, $T$ vanishes. From the fiber sequence $T \to S \to \varprojlim_{n \ge 1} S/(u - 1)^n$, we deduce $S \xrightarrow{\sim} \varprojlim_{n \ge 1} S/(u - 1)^n$.

For each $n \ge 1$, the fiber sequence
\[
  S/(u - 1) \xrightarrow{\;\cdot (u-1)^n\;} S/(u - 1)^{n+1} \longrightarrow S/(u - 1)^n
\]
together with $S/(u - 1) \in \mathrm{Sp}_{[0,0]}$ established above implies by induction on $n$ that $S/(u - 1)^n \in \mathrm{Sp}_{[0,0]}$ and that $\pi_0(S/(u - 1)^{n+1}) \to \pi_0(S/(u - 1)^n)$ is surjective for all $n \ge 1$. Thus, $\varprojlim^1_n \pi_0(S/(u - 1)^n) = 0$, and Milnor's exact sequence shows that $S \simeq \varprojlim_n S/(u - 1)^n$ lies in $\mathrm{Sp}_{[0,0]}$.

To identify $\pi_0(S)$, set $\widetilde{Q} = A /\!/_{\mathbb{E}_2} d_p$ and $B_{m, 0} = (R_m[P_{\mathbb{Q}}])^\wedge_p$. As in the computation of $\pi_0$ in the proof of Theorem~\ref{thm:unified-tilting}\textup{(1)}, the algebra $\widetilde{Q}$ is connective with
\[
  \pi_0(\widetilde{Q}) \;\cong\; \pi_0(A)/d_p \pi_0(A) \;\cong\; \prod_{p \nmid m} B_{m, 0}[[q_m - 1]] / ([p]_{q_m}).
\]
For each $p \nmid m$, let $M_m = B_{m, 0}[q_m]/([p]_{q_m})$ and $N_m = B_{m, 0}[[q_m - 1]]/([p]_{q_m})$. Since $[p]_{q_m}$ is monic of degree $p - 1$, $M_m$ is free of rank $p - 1$ over $B_{m, 0}$, and, hence, $p$-torsion-free and $p$-adically separated and complete; similarly, $B_{m, 0}[[q_m - 1]]$ is derived $p$-complete and $[p]_{q_m} \equiv (q_m - 1)^{p-1} \pmod p$ is a nonzerodivisor modulo $p$, so $N_m$ is $p$-torsion-free and $p$-adically separated and complete. Since $M_m/p \cong (B_{m, 0}/p)[q_m - 1]/((q_m - 1)^{p-1}) \xrightarrow{\sim} (B_{m, 0}/p)[[q_m - 1]]/((q_m - 1)^{p-1}) \cong N_m/p$, the natural map $M_m \to N_m$ is an isomorphism. Since $\gcd(p, m) = 1$, choosing positive integers $a, b$ with $ap \equiv 1 \pmod m$ and $bm \equiv 1 \pmod p$ gives an isomorphism $\mathbb{Z}_p[q]/(\Phi_{pm}(q)) \to R_m[q_m]/([p]_{q_m})$ sending $q \mapsto x q_m$, with inverse $x \mapsto q^{ap}$ and $q_m \mapsto q^{bm}$, identifying $N_m \cong M_m \cong S_{p, m}$. Hence, $\pi_0(\widetilde{Q}) \cong \prod_{p \nmid m} S_{p, m}$ is $p$-torsion-free and $p$-adically separated and complete, so $\mathrm{H}\pi_0(\widetilde{Q})$ is $p$-complete in $\mathrm{Sp}$. Lemma~\ref{lem:connective-nakayama}\textup{(2)} gives $\pi_0(S) \cong \pi_0(\widetilde{Q}) \cong \prod_{p \nmid m} S_{p, m}$, and discreteness of $S$ gives the $\mathbb{E}_2$-ring equivalence $S_{p, \mathrm{Hab}} \to \mathrm{H}(\prod_{p \nmid m} S_{p, m})$.

For $S_{p, \mathrm{Hab}, \mathrm{perf}}$ and $S_{p, \mathrm{pow}}$, by Theorem~\ref{thm:habiro-prism}\textup{(2)} we have $A_{\mathrm{perf}, p} \simeq \mathbb{S}W(R_{\mathrm{Hab}, p})$ for the discrete perfect $\mathbb{F}_p$-algebra $R_{\mathrm{Hab}, p}$, and Proposition~\ref{prop:forgetful-rigidity}\textup{(1)(b)} ensures that $d_p$ is distinguished in $W(R_{\mathrm{Hab}, p})$. The perfectoid Hopkins--Mahowald theorem \cite[Thm.~1.13]{Mao23} gives $S_{p, \mathrm{Hab}, \mathrm{perf}} \simeq \mathbb{S}W(R_{\mathrm{Hab}, p}) /\!/_{\mathbb{E}_2}^\wedge d_p \xrightarrow{\sim} \mathrm{H}(W(R_{\mathrm{Hab}, p})/d_p W(R_{\mathrm{Hab}, p}))$. Projecting onto the $m = 1$ direct factor ${A_{\mathrm{Hab}}}^\wedge_p \to A_{p, 1} = {A_{\mathrm{pow}}}^\wedge_p$, which is a symmetric monoidal left adjoint $-\widehat{\otimes}_{{A_{\mathrm{Hab}}}^\wedge_p} {A_{\mathrm{pow}}}^\wedge_p$ sending $d_p$ to $[p]_q$, gives $S_{p, \mathrm{pow}} \simeq S_{p, \mathrm{Hab}} \widehat{\otimes}_{{A_{\mathrm{Hab}}}^\wedge_p} {A_{\mathrm{pow}}}^\wedge_p \simeq \mathrm{H}(S_{p, 1}) = \mathrm{H}((\mathbb{Z}_p[\zeta_p][P_{\mathbb{Q}}])^\wedge_p)$.
\end{proof}

Before analyzing pro-nilpotent almost finite \'etale covers of $S_{p, \mathrm{Hab}}$ and global Kummer purity in Section~\ref{sec:fracture}, we isolate a general trace comparison for discrete almost finite \'etale extensions across a nonzerodivisor contained in an idempotent ideal.

\begin{lemma}
\label{lem:almost-trace-extension}
Let $D$ be a commutative ring, $t \in D$ a nonzerodivisor with $U_0 = D[t^{-1}]$, and $\mathfrak{m}_0 \subset D$ an idempotent ideal containing $t$ such that $\mathfrak{m}_0 \otimes_D \mathfrak{m}_0$ is flat over $D$ and $(D^a)_* = D$, where $(-)_* = \mathrm{Hom}_D(\mathfrak{m}_0 \otimes_D \mathfrak{m}_0, -)$.
\begin{enumerate}
  \item[\textup{(1)}] For each $C \in \mathrm{AF\acute{E}t}(D, \mathfrak{m}_0)$, multiplication by $t$ is injective on $C_*$, giving an inclusion $C_* \to V = C_*[t^{-1}] \in \mathrm{F\acute{E}t}(U_0)$ with $\mathfrak{m}_0 C_* \subset D^+$, where $D^+ \subset V$ is the integral closure of $D$ in $V$. Whenever $\mathrm{Tr}_{V/U_0}(D^+) \subset D$, we have $C_* = ((D^+)^a)_*$ and $C \xrightarrow{\sim} (D^+)^a$; on the full subcategory of $\mathrm{AF\acute{E}t}(D, \mathfrak{m}_0)$ spanned by objects satisfying $\mathrm{Tr}_{V/U_0}(D^+) \subset D$, the functor $(-)_*[t^{-1}]$ is fully faithful.
  \item[\textup{(2)}] If each $V \in \mathrm{F\acute{E}t}(U_0)$ extends to an object $E \in \mathrm{F\acute{E}t}(D)$ with $E[t^{-1}] \cong V$ that is integrally closed in $V$, then both $(-)^a \colon \mathrm{F\acute{E}t}(D) \to \mathrm{AF\acute{E}t}(D, \mathfrak{m}_0)$ and $(-)_*[t^{-1}] \colon \mathrm{AF\acute{E}t}(D, \mathfrak{m}_0) \to \mathrm{F\acute{E}t}(U_0)$ are equivalences of categories.
\end{enumerate}
\end{lemma}

\begin{proof}
For any $a = \sum_j u_j v_j \in \mathfrak{m}_0^2 = \mathfrak{m}_0$ and any $\sum_i x_i \otimes y_i \in \ker(\mu_0 \colon \mathfrak{m}_0 \otimes_D \mathfrak{m}_0 \to \mathfrak{m}_0)$, moving $x_i \in D$ across $\otimes_D$ gives $a \sum_i (x_i \otimes y_i) = \sum_j u_j \otimes (v_j \sum_i x_i y_i) = 0$. In particular, $t$ annihilates $\ker(\mu_0)$, so for any $D$-module $M$ with $M[t] = 0$, we have $(M^a)_* \cong \mathrm{Hom}_D(\mathfrak{m}_0, M) \cong \{x \in M[t^{-1}] \mid \mathfrak{m}_0 x \subset M\}$ via $g \mapsto t^{-1} g(t)$.

For~\textup{(1)}, since $t$ is a nonzerodivisor on $D$, multiplication by $t$ is a monomorphism on $D^a$, on $C$ by flatness over $D^a$, and, hence, on $C_*$ by left exactness of $(-)_*$; thus, $C_* \hookrightarrow V = C_*[t^{-1}] \in \mathrm{F\acute{E}t}(U_0)$. For each $x \in C_*$ and $\varepsilon \in \mathfrak{m}_0$, almost finite projectivity of $C$ \cite[Section~2.4]{GR03} gives $D$-linear maps $u_\varepsilon \colon C_* \to ((D^a)_*)^{\oplus N_\varepsilon} = D^{\oplus N_\varepsilon}$ and $v_\varepsilon \colon D^{\oplus N_\varepsilon} \to C_*$ with $v_\varepsilon \circ u_\varepsilon = \varepsilon \cdot \mathrm{id}_{C_*}$, so multiplication by $\varepsilon x$ preserves $v_\varepsilon(D^{\oplus N_\varepsilon}) \subset C_*$ and $\varepsilon x \in D^+$ by Cayley--Hamilton. Thus, $\mathfrak{m}_0 C_* \subset D^+$ and $C_* \subset ((D^+)^a)_* = \{y \in V \mid \mathfrak{m}_0 y \subset D^+\}$. Assume $\mathrm{Tr}_{V/U_0}(D^+) \subset D$. For any $y \in ((D^+)^a)_*$, $x \in C_*$, and $\varepsilon_1, \varepsilon_2 \in \mathfrak{m}_0$, we have $(\varepsilon_1 x)(\varepsilon_2 y) \in D^+$ and, hence, $\varepsilon_1 \varepsilon_2 \mathrm{Tr}_{V/U_0}(xy) \in D$; since $\mathfrak{m}_0^2 = \mathfrak{m}_0$ and $(D^a)_* = D$, we obtain $\mathrm{Tr}_{V/U_0}(xy) \in D$. Nondegeneracy of $\mathrm{Tr}_{V/U_0}$ on $V$ defines an injective $D$-linear map $\tau \colon ((D^+)^a)_* \to \mathrm{Hom}_D(C_*, D)$. On the other hand, the almost trace isomorphism $C \to \mathrm{alHom}_{D^a}(C, D^a)$ \cite[Thm.~4.1.14]{GR03} agrees with $\mathrm{Tr}_{V/U_0}$ after inverting $t$ and, hence, on $C_*$, and induces under $(-)_*$ an isomorphism $C_* \to \mathrm{Hom}_D(C_*, (D^a)_*) = \mathrm{Hom}_D(C_*, D)$ factoring through $\tau$; injectivity of $\tau$ forces $C_* = ((D^+)^a)_*$ and $C \xrightarrow{\sim} (D^+)^a$. For any two such objects $C_1, C_2$, any $U_0$-algebra homomorphism $V_1 \to V_2$ maps $D_1^+$ into $D_2^+$ and, hence, $(C_1)_*$ into $(C_2)_*$, proving full faithfulness of $(-)_*[t^{-1}]$.

For~\textup{(2)}, if $E \in \mathrm{F\acute{E}t}(D)$ satisfies $E[t^{-1}] \cong V$ and is integrally closed in $V$, then $D^+ = E$ satisfies $\mathrm{Tr}_{V/U_0}(D^+) = \mathrm{Tr}_{E/D}(E) \subset D$, and finite projectivity of $E$ over $D$ together with $(D^a)_* = D$ gives $(E^a)_* = E$. Part~\textup{(1)} therefore shows that $(-)_*[t^{-1}] \colon \mathrm{AF\acute{E}t}(D, \mathfrak{m}_0) \to \mathrm{F\acute{E}t}(U_0)$ is fully faithful and essentially surjective via $(E^a)_*[t^{-1}] = E[t^{-1}] \cong V$, while $(-)^a \colon \mathrm{F\acute{E}t}(D) \to \mathrm{AF\acute{E}t}(D, \mathfrak{m}_0)$ is fully faithful via $(E^a)_* = E$ and essentially surjective via $C \xrightarrow{\sim} E^a$.
\end{proof}

\begin{lemma}
\label{lem:charp-perfect-boundary-purity}
Fix a prime $p$, let $P$ be a nontrivial sharp fs monoid, let $R_0$ be a discrete perfect $\mathbb{F}_p$-algebra, fix $x_{\mathrm{tot}} \in \mathrm{int}(P)$ with $t = [x_{\mathrm{tot}}]$, and set $U_0 = R_0[P^{\mathrm{gp}} \otimes_{\mathbb{Z}} \mathbb{Q}]$. Let $\Sigma$ be a finite rational polyhedral fan subdividing $\sigma_P$ with \v{C}ech poset $\mathcal{I} = \mathcal{P}_{\neq \emptyset}(\Sigma_{\max})$, let $Q$ denote either $P_{\mathbb{Q}}$ or $Q_{\tau_F, \mathbb{Q}}$ for any $F \in \mathcal{I}$, and set $D = R_0[Q]$ with boundary ideal $\bar{\mathfrak{m}}_{\partial, p} = (t^{1/p^k})_{k \ge 0} \subset D$. Then $D[t^{-1}] = U_0$, $(D^a)_* = D$, $D$ is integrally closed in $U_0$, and localization at $t$ induces an equivalence of categories
\[
  (-)_*[t^{-1}] \colon \mathrm{AF\acute{E}t}\!\left(D, \bar{\mathfrak{m}}_{\partial, p}\right) \;\xrightarrow{\;\sim\;}\; \mathrm{F\acute{E}t}(U_0).
\]
\end{lemma}

\begin{proof}
Since $Q \subset P^{\mathrm{gp}} \otimes_{\mathbb{Z}} \mathbb{Q}$ is uniquely $p$-divisible and $R_0$ is a perfect $\mathbb{F}_p$-algebra, $D$ is a discrete perfect $\mathbb{F}_p$-algebra in which $t$ is a nonzerodivisor, so $D \to D[t^{-1}]$ is injective. Since $\psi(x_{\mathrm{tot}}) > 0$ for each $\psi \in \sigma_P \setminus \{0\}$, each $u \in P^{\mathrm{gp}} \otimes_{\mathbb{Z}} \mathbb{Q}$ satisfies $u + N x_{\mathrm{tot}} \in Q$ for $N \gg 0$; hence, $D[t^{-1}] = U_0$ independently of $Q$.

To verify $(D^a)_* = D$ and integral closure of $D$ in $U_0$, suppose $a = \sum_u c_u [u] \in U_0$ with $c_u \in R_0$ satisfies $t^{1/p^k} a \in D$ for all $k \ge 0$. Letting $\tau$ denote $\sigma_P$ or $\tau_F$, each $u$ with $c_u \neq 0$ satisfies $\psi(u) + p^{-k}\psi(x_{\mathrm{tot}}) \ge 0$ for all $\psi \in \tau$ and all $k \ge 0$, whence $\psi(u) \ge 0$, so $u \in Q$ and $a \in D$. Thus, $(D^a)_* = D$. If $x \in U_0$ is integral over $D$, then $D[x]$ is a finitely generated $D$-module, so $t^N D[x] \subset D$ for some $N \ge 1$; in particular, $(t^{N/p^k} x)^{p^k} = t^N x^{p^k} \in D$ for each $k \ge 1$. Since $D$ is perfect and $U_0$ is reduced, this forces $t^{N/p^k} x \in D$ for all $k \ge 1$, whence $x \in (D^a)_* = D$.

Let $B \in \mathrm{F\acute{E}t}(U_0)$ and let $B^+ \subset B$ be the integral closure of $D$ in $B$. Since $B$ is finite \'etale over the perfect $\mathbb{F}_p$-algebra $U_0$, the relative Frobenius of $B/U_0$ is an isomorphism, so $B$ is perfect; if $x \in B$ satisfies $x^p \in B^+$, then $x$ is integral over $D$ and, hence, $x \in B^+$, so $B^+$ is also a perfect $\mathbb{F}_p$-algebra with $B^+[t^{-1}] = B$. For any $z \in B^+$, the trace $\mathrm{Tr}_{B/U_0}(z)$ lies in $D$: choosing a monic polynomial $f(T) \in D[T]$ with $f(z) = 0$ and a universal splitting algebra $R'$ that is free over $U_0$ for the characteristic polynomial $\chi(T) = \prod_{j=1}^M (T - \lambda_j)$ of the endomorphism $(m_z, 0)$ of $B \oplus B' \cong U_0^{\oplus M}$, where $m_z$ denotes multiplication by $z$, evaluating at each prime ideal of $U_0$ shows $\lambda_j f(\lambda_j) = 0$ in $R'_{\mathrm{red}}$; thus, each $\lambda_j$ is a root of the monic polynomial $T f(T) \in D[T]$ in $R'_{\mathrm{red}}$, and since $U_0$ is reduced and $U_0 \to R'_{\mathrm{red}}$ is injective, $\mathrm{Tr}_{B/U_0}(z) = \sum_{j=1}^M \lambda_j \in U_0$ is integral over $D$ and therefore belongs to $D$.

Choose $U_0$-linear maps $u \colon B \to U_0^{\oplus M}$ and $v \colon U_0^{\oplus M} \to B$ with $v \circ u = \mathrm{id}_B$. By nondegeneracy of $\mathrm{Tr}_{B/U_0}$, write $u(x) = (\mathrm{Tr}_{B/U_0}(y_i x))_{i=1}^M$ for elements $y_i \in B$, and let $b_i = v(e_i) \in B$. Choose $c \ge 1$ so that $t^c y_i, t^c b_i \in B^+$ for all $1 \le i \le M$. Then $U_0^{\mathrm{int}} \colon B^+ \to D^{\oplus M}$, $x \mapsto (\mathrm{Tr}_{B/U_0}(t^c y_i x))_i$, and $V_0^{\mathrm{int}} \colon D^{\oplus M} \to B^+$, $(a_i) \mapsto \sum_i a_i (t^c b_i)$, are $D$-linear with $V_0^{\mathrm{int}} \circ U_0^{\mathrm{int}} = t^{2c} \cdot \mathrm{id}_{B^+}$. Conjugating by the Frobenius automorphism $\varphi^k$ of the perfect rings $D$ and $B^+$ defines $D$-linear maps $U_k = \varphi^{-k} \circ U_0^{\mathrm{int}} \circ \varphi^k \colon B^+ \to D^{\oplus M}$ and $V_k = \varphi^{-k} \circ V_0^{\mathrm{int}} \circ \varphi^k \colon D^{\oplus M} \to B^+$ satisfying $V_k \circ U_k = t^{2c/p^k} \cdot \mathrm{id}_{B^+}$ for each $k \ge 1$. Hence, $(B^+)^a$ is almost finitely generated projective and in particular flat over $D^a$.

Since $(B^+)^a$ is flat over $D^a$ and $t$ is a nonzerodivisor in $D$, the localization map $(B^+)^a \otimes_{D^a} (B^+)^a \to (B \otimes_{U_0} B)^a$ is a monomorphism in $\mathrm{Mod}_D^{\mathrm{alm}}(\mathrm{Ab})$. Let $e = \sum_{j=1}^r \alpha_j \otimes \beta_j \in B \otimes_{U_0} B$ be the separability idempotent of $B/U_0$, and choose $d \ge 1$ such that $t^d \alpha_j, t^d \beta_j \in B^+$. Then $e_0 = \sum_j (t^d \alpha_j) \otimes (t^d \beta_j) \in B^+ \otimes_D B^+$ maps to $t^{2d} e$ in $B \otimes_{U_0} B$. Applying $\varphi^{-k} \otimes \varphi^{-k}$ produces elements $e_k \in B^+ \otimes_D B^+$ mapping to $t^{2d/p^k} e$ for all $k \ge 1$, since $e^p = e$ and $\varphi$ is an automorphism of $B \otimes_{U_0} B$ so that $\varphi(e) = e$. Thus, $e \in ((B^+)^a \otimes_{D^a} (B^+)^a)_*$, so $(B^+)^a$ is almost unramified over $D^a$ \cite[Prop.~3.1.4]{GR03}. Hence, $(B^+)^a \in \mathrm{AF\acute{E}t}(D, \bar{\mathfrak{m}}_{\partial, p})$ with $(B^+)^a_*[t^{-1}] = B$, proving essential surjectivity; since $\mathrm{Tr}_{B/U_0}(B^+) \subset D$ holds for all $B \in \mathrm{F\acute{E}t}(U_0)$, Lemma~\ref{lem:almost-trace-extension}\textup{(1)} shows that $(-)_*[t^{-1}] \colon \mathrm{AF\acute{E}t}(D, \bar{\mathfrak{m}}_{\partial, p}) \to \mathrm{F\acute{E}t}(U_0)$ is also fully faithful and, hence, an equivalence.
\end{proof}

Equipping ${A_{\mathrm{pow}}}^\wedge_p$ and ${A_{\mathrm{Hab}}}^\wedge_p$ with the boundary idempotent commutative Smith ideal $\mathfrak{m}_{\partial, p}$ of Proposition~\ref{prop:global-boundary-ideal}\textup{(3)}, define their pro-nilpotent almost finite \'etale $\infty$-categories via discrete quotients of $\tau_{\le 0}$ as in Definition~\ref{def:AFEt-categories}\textup{(3)}, and write $J_{R_{\mathrm{pow}, p}} = ([p]_q)$ and $J_{R_{\mathrm{Hab}, p}} = (d_p)$ on the tilts $\mathrm{H}R_{\mathrm{pow}, p}$ and $\mathrm{H}R_{\mathrm{Hab}, p}$ of $A_{\mathrm{pow}, \mathrm{perf}, p}$ and $A_{\mathrm{perf}, p}$.

\begin{proposition}
\label{prop:habiro-pronilp-wild}
Fix a prime $p$, and let $\Sigma$ be a finite rational polyhedral fan subdividing $\sigma_P$ with \v{C}ech poset $\mathcal{I} = \mathcal{P}_{\neq \emptyset}(\Sigma_{\max})$.
\begin{enumerate}
  \item[\textup{(1)}] Base change and reduction modulo $(p, [p]_q)$ and $(p, I_{p, \mathrm{Hab}})$ induce equivalences of $\infty$-categories
  \begin{align*}
    \mathrm{AF\acute{E}t}^{\wedge_p, \mathbb{E}_1}\!\left(S_{p, \mathrm{pow}}, \mathfrak{m}_{\partial, p}\right)
    &\;\xleftarrow{\;\sim\;}\; \mathrm{AF\acute{E}t}^{\wedge_{(p, [p]_q)}}\!\left({A_{\mathrm{pow}}}^\wedge_p, \mathfrak{m}_{\partial, p}\right)
    \;\xrightarrow{\;\sim\;}\; \mathrm{AF\acute{E}t}\!\left(\mathrm{H}\mathbb{F}_p[P_{\mathbb{Q}}], \mathfrak{m}_{\partial, p}\right), \\
    \mathrm{AF\acute{E}t}^{\wedge_p, \mathbb{E}_1}\!\left(S_{p, \mathrm{Hab}}, \mathfrak{m}_{\partial, p}\right)
    &\;\xleftarrow{\;\sim\;}\; \mathrm{AF\acute{E}t}^{\wedge_{(p, I_{p, \mathrm{Hab}})}}\!\left({A_{\mathrm{Hab}}}^\wedge_p, \mathfrak{m}_{\partial, p}\right) \\
    &\;\xrightarrow{\;\sim\;}\; \mathrm{AF\acute{E}t}\!\left(\mathrm{H}\!\left(\prod_{p \nmid m} R_{m, \mathbb{F}_p}[P_{\mathbb{Q}}]\right), \mathfrak{m}_{\partial, p}\right),
  \end{align*}
  and induce pro-nilpotent tilting equivalences on the perfections $A_{\mathrm{pow}, \mathrm{perf}, p}$ and $A_{\mathrm{perf}, p}$ with the categories $\mathrm{AF\acute{E}t}^{\wedge_{J_{R_{\mathrm{pow}, p}}}}(\mathrm{H}R_{\mathrm{pow}, p}, \mathfrak{m}_{\partial, p})$ and $\mathrm{AF\acute{E}t}^{\wedge_{J_{R_{\mathrm{Hab}, p}}}}(\mathrm{H}R_{\mathrm{Hab}, p}, \mathfrak{m}_{\partial, p})$, respectively.
  \item[\textup{(2)}] For any discrete perfect $\mathbb{F}_p$-algebra $R_0$, localization to the open torus and restriction along $X_\Sigma^{\mathbb{Q}}$ induce equivalences of $\infty$-categories
  \[
    \mathrm{AF\acute{E}t}\!\left(\mathrm{H}R_0[P_{\mathbb{Q}}], \mathfrak{m}_{\partial, p}\right) \;\xrightarrow{\;\sim\;}\; \mathrm{F\acute{E}t}\!\left(R_0[P^{\mathrm{gp}} \otimes_{\mathbb{Z}} \mathbb{Q}]\right) \;\xrightarrow{\;\sim\;}\; \varprojlim_{F \in \mathcal{I}} \mathrm{AF\acute{E}t}\!\left(\mathrm{H}R_0[Q_{\tau_F, \mathbb{Q}}], \mathfrak{m}_{\partial, p}\right).
  \]
  In particular, for $(A, I_p, S_p)$ equal to $(A_{\mathrm{pow}}, ([p]_q), S_{p, \mathrm{pow}})$ or $(A_{\mathrm{Hab}}, I_{p, \mathrm{Hab}}, S_{p, \mathrm{Hab}})$, the categories $\mathrm{AF\acute{E}t}^{\wedge_{(p, I_p)}}(A^\wedge_p, \mathfrak{m}_{\partial, p})$ and $\mathrm{AF\acute{E}t}^{\wedge_p, \mathbb{E}_1}(S_p, \mathfrak{m}_{\partial, p})$ satisfy dividing invariance along $X_\Sigma^{\mathbb{Q}}$.
\end{enumerate}
\end{proposition}

\begin{proof}
We prove~\textup{(1)} for the Habiro prism; the power series statement follows by restricting to the $m = 1$ factor ${A_{\mathrm{pow}}}^\wedge_p = A_{p, 1}$. Set $A = {A_{\mathrm{Hab}}}^\wedge_p$, $S = S_{p, \mathrm{Hab}} = A /\!/_{\mathbb{E}_2}^\wedge d_p$, $A_0 = \pi_0(A) \cong \prod_{p \nmid m} (R_m[P_{\mathbb{Q}}])^\wedge_p[[q_m - 1]]$, $I_A = d_p A_0$, and $R_{\mathrm{red}} = \prod_{p \nmid m} R_{m, \mathbb{F}_p}[P_{\mathbb{Q}}]$. The computation of $\pi_0(S)$ via $\widetilde{Q} \to \mathrm{H}\pi_0(\widetilde{Q})$ in the proof of Theorem~\ref{thm:habiro-discrete-landing} applies identically in both $\mathrm{Sp}$ and $\mathcal{D}(\mathbb{Z})$, giving $S_0 = \pi_0(S) \cong A_0/I_A \cong \prod_{p \nmid m} S_{p,m}$.

Let $u = (q_m)_{p \nmid m} \in A_0$. By the uniform identity \eqref{eq:habiro-uniform-g},
\[
  (u - 1)^{p-1} \;=\; u_{\mathrm{tot}}^{-1} d_p \;-\; p \cdot g(u - 1) \;\in\; (p, d_p) A_0.
\]
Hence, for each $a, b \ge 1$, the ideal $K_{a, b} = (p, u - 1)$ in the discrete ring $A_{a,b} = A_0/(p^a, d_p^b)$ satisfies $(u - 1)^{(p-1)(a+b-1)} \in (p, d_p)^{a+b-1} \subset (p^a, d_p^b)$, so $K_{a, b}$ is nilpotent in $A_{a,b}$ with quotient
\[
  A_{a, b} / K_{a, b} \;\cong\; A_0 / (p, u - 1) \;\cong\; \prod_{p \nmid m} R_{m, \mathbb{F}_p}[P_{\mathbb{Q}}] \;=\; R_{\mathrm{red}}.
\]
Similarly, on $S_0$ we have $(u - 1)^{p-1} = -p \cdot g(u - 1) \in p S_0$, so for each $a \ge 1$ the ideal $\overline{K}_a = (p, u - 1)$ in $S_a = S_0/p^a S_0$ satisfies $(u - 1)^{a(p-1)} = 0$, and, hence, is nilpotent with quotient $S_a/\overline{K}_a \cong R_{\mathrm{red}}$.

By Lemma~\ref{lem:spherical-almost-lift} and Proposition~\ref{prop:E2-almost-lift}\textup{(1)}, truncation $\pi_0^{\mathcal{A}}$ identifies $\mathrm{AF\acute{E}t}(\mathrm{H}A_{a,b}, \mathfrak{m}_{\partial, p})$ with $\mathrm{AF\acute{E}t}(A_{a,b}, \bar{\mathfrak{m}}_{\partial, p})$, $\mathrm{AF\acute{E}t}^{\mathbb{E}_1}(\mathrm{H}S_a, \mathfrak{m}_{\partial, p})$ with $\mathrm{AF\acute{E}t}(S_a, \bar{\mathfrak{m}}_{\partial, p})$, and $\mathrm{AF\acute{E}t}(\mathrm{H}R_{\mathrm{red}}, \mathfrak{m}_{\partial, p})$ with $\mathrm{AF\acute{E}t}(R_{\mathrm{red}}, \bar{\mathfrak{m}}_{\partial, p})$. By nilpotent invariance \cite[Section~3.2, Thm.~5.3.27]{GR03}, which requires no radical hypothesis on the nilpotent ideal, reduction modulo $K_{a,b}$ and $\overline{K}_a$ induces equivalences of categories
\[
  \mathrm{AF\acute{E}t}(S_a, \bar{\mathfrak{m}}_{\partial, p}) \;\xrightarrow{\;\sim\;}\; \mathrm{AF\acute{E}t}(R_{\mathrm{red}}, \bar{\mathfrak{m}}_{\partial, p}), \qquad
  \mathrm{AF\acute{E}t}(A_{a,b}, \bar{\mathfrak{m}}_{\partial, p}) \;\xrightarrow{\;\sim\;}\; \mathrm{AF\acute{E}t}(R_{\mathrm{red}}, \bar{\mathfrak{m}}_{\partial, p})
\]
for all $a, b \ge 1$, compatibly with the transition functors and the projections $A_{a,b} \to S_a$ for $b \ge 1$. Passing to inverse limits in $\mathrm{Cat}_\infty$ over $a, b \ge 1$ gives the equivalences for ${A_{\mathrm{Hab}}}^\wedge_p$ and $S_{p, \mathrm{Hab}}$. On the perfections $A_{\mathrm{pow}, \mathrm{perf}, p} \simeq W_{\mathrm{H}\mathbb{F}_p}(\mathrm{H}R_{\mathrm{pow}, p})$ and $A_{\mathrm{perf}, p} \simeq W_{\mathrm{H}\mathbb{F}_p}(\mathrm{H}R_{\mathrm{Hab}, p})$ from Theorem~\ref{thm:habiro-prism}\textup{(2)} and \textup{(4)}, the corresponding pro-nilpotent tilting equivalences follow from Theorem~\ref{thm:unified-AFEt-tilting}\textup{(1)}.

For~\textup{(2)}, let $R_0$ be any discrete perfect $\mathbb{F}_p$-algebra and set $U_0 = R_0[P^{\mathrm{gp}} \otimes_{\mathbb{Z}} \mathbb{Q}]$. Combining Lemma~\ref{lem:spherical-almost-lift} with Lemma~\ref{lem:charp-perfect-boundary-purity} for $Q = P_{\mathbb{Q}}$ gives $\mathrm{AF\acute{E}t}(\mathrm{H}R_0[P_{\mathbb{Q}}], \mathfrak{m}_{\partial, p}) \xrightarrow{\sim} \mathrm{F\acute{E}t}(U_0)$, and applying the same equivalences to $Q = Q_{\tau_F, \mathbb{Q}}$ for each $F \in \mathcal{I}$ identifies the \v{C}ech diagram $F \mapsto \mathrm{AF\acute{E}t}(\mathrm{H}R_0[Q_{\tau_F, \mathbb{Q}}], \mathfrak{m}_{\partial, p})$ with the constant diagram of value $\mathrm{F\acute{E}t}(U_0)$ over $\mathcal{I}$. Since $\mathcal{I}$ has a maximum element $\Sigma_{\max}$, its nerve is contractible, so $\mathrm{F\acute{E}t}(U_0) \xrightarrow{\sim} \varprojlim_{F \in \mathcal{I}} \mathrm{AF\acute{E}t}(\mathrm{H}R_0[Q_{\tau_F, \mathbb{Q}}], \mathfrak{m}_{\partial, p})$.

For $A_{\mathrm{pow}}$ and for $A_{\mathrm{Hab}}$ and each $F \in \mathcal{I}$, replacing $P_{\mathbb{Q}}$ by $Q_{\tau_F, \mathbb{Q}}$ gives the affine dividing charts ${A_{\tau_F}}^\wedge_p$ and $S_{p, \tau_F}$ to which the proof of part~\textup{(1)} applies. This identifies $\mathrm{AF\acute{E}t}^{\wedge_{(p, I_p)}}({A_{\tau_F}}^\wedge_p, \mathfrak{m}_{\partial, p})$ and $\mathrm{AF\acute{E}t}^{\wedge_p, \mathbb{E}_1}(S_{p, \tau_F}, \mathfrak{m}_{\partial, p})$ with $\mathrm{AF\acute{E}t}(\mathrm{H}R_0[Q_{\tau_F, \mathbb{Q}}], \mathfrak{m}_{\partial, p})$, where $R_0 = \mathbb{F}_p$ for $A_{\mathrm{pow}}$ and $R_0 = \prod_{p \nmid m} R_{m, \mathbb{F}_p}$ for $A_{\mathrm{Hab}}$. Passing to $\varprojlim_{F \in \mathcal{I}}$ gives dividing invariance along $X_\Sigma^{\mathbb{Q}}$ for both categories, including wildly ramified Artin--Schreier covers over $\mathrm{Spec}(U_0)$ such as $Z^p - Z = t^{-1}$.
\end{proof}

\section{Global Kummer purity, dividing invariance, and arithmetic fracture}
\label{sec:fracture}

\subsection{Global Kummer purity and dividing invariance}
\label{subsec:global-kummer-dividing}

Throughout this section, we work in $\mathrm{Sp}$ with monoidal unit $\mathbb{S}$; each definition, lemma, proposition, and theorem below holds equally for input algebras and module $\infty$-categories over $\mathcal{D}(\mathbb{Z})$ upon replacing the base $(\mathrm{Sp}, \mathbb{S})$ of the input setups by $(\mathcal{D}(\mathbb{Z}), \mathbb{Z})$, while the $K$-theoretic invariants $K^{\mathrm{f\acute{e}t}, \mathrm{alm}}$, $K_{\mathrm{MU}}^{\mathrm{f\acute{e}t}, \mathrm{alm}} = \mathrm{MU} \otimes_{\mathbb{S}} K^{\mathrm{f\acute{e}t}, \mathrm{alm}}$, and $E^{\mathrm{cont}}$ continue to take values in $\mathrm{Sp}$ and $\mathrm{Mod}_{\mathrm{MU}}(\mathrm{Sp})$.

For any nontrivial sharp fs monoid $P$, the group $P^{\mathrm{gp}}$ is finitely generated free abelian of rank $d = \mathrm{rk}(P^{\mathrm{gp}})$, and the dual cone $\sigma_P \subset \mathrm{Hom}(P^{\mathrm{gp}}, \mathbb{R})$ is a strictly convex rational polyhedral cone. By \cite[Section~1.5, Cor.~1.18]{Oda88} and \cite[Ch.~I, Thm.~11]{KKMS73}, $\sigma_P$ admits a finite regular rational polyhedral fan subdivision $\Sigma$ obtained by a sequence of star subdivisions, a lattice-theoretic construction independent of any base field. Since star subdivisions correspond to normalized blowups of monomial ideals defined over $\mathbb{Z}$ \cite[Ch.~I, Thm.~10]{KKMS73}, \cite[Ch.~II, Sections~1.8--1.9]{Ogu18}, gluing the monoid schemes $\mathrm{Spec}(\mathbb{Z}[\frac{1}{L} Q_\tau])$ for $\tau \in \Sigma$, where $Q_\tau = \tau^\vee \cap P^{\mathrm{gp}}$, defines a projective toric modification over $\mathrm{Spec}(\mathbb{Z}[\frac{1}{L} P])$ for each integer $L \ge 1$. For any commutative ring $R_0$, base changing from $\mathbb{Z}$ to $R_0$ gives a projective morphism $\pi_L \colon X_{\Sigma, L} = \bigcup_{\tau \in \Sigma} X_{\tau, L} \to X_L = \mathrm{Spec}(R_0[\frac{1}{L} P])$ with affine charts $X_{\tau, L} = \mathrm{Spec}(R_0[\frac{1}{L} Q_\tau])$.

\begin{proposition}
\label{prop:toric-fiber-simply-connected}
Let $R_0$ be a commutative ring, $P$ a nontrivial sharp fs monoid, $\Sigma$ a finite regular rational polyhedral fan subdividing $\sigma_P$ obtained by a sequence of star subdivisions, and $L \ge 1$ an integer. Then each reduced geometric fiber of the projective toric modification $\pi_L \colon X_{\Sigma, L} \to X_L$ is \'etale simply connected, and pullback induces an equivalence of categories
\[
  \pi_L^* \colon \mathrm{F\acute{E}t}(X_L) \;\xrightarrow{\;\sim\;}\; \mathrm{F\acute{E}t}(X_{\Sigma, L}).
\]
\end{proposition}

\begin{proof}
Since $\pi_L$ is proper and of finite presentation, proper base change for finite \'etale covers \cite[Exp.~XII, Cor.~5.5]{SGA4}, applied over the strict Henselizations of $X_L$ together with spreading out by finite presentation and \'etale descent, reduces the equivalence for $\pi_L^*$ to verifying that each reduced geometric fiber $Z = \pi_L^{-1}(\bar{s})_{\mathrm{red}}$ over a geometric point $\bar{s} \to X_L$, whose residue field $k(\bar{s})$ may have arbitrary characteristic, satisfies $\mathrm{F\acute{E}t}(Z) \simeq \mathrm{FinSet}^{\mathrm{op}}$.

If $\bar{s}$ lies in the torus orbit of a face $\gamma \preceq \sigma_P$, then when $\gamma = \{0\}$ the morphism $\pi_L$ is an isomorphism over $\bar{s}$ and $Z = \bar{s}$ satisfies $\mathrm{F\acute{E}t}(Z) \simeq \mathrm{FinSet}^{\mathrm{op}}$, while for $\gamma \neq \{0\}$ localizing along $\gamma$ identifies $Z$ with the reduced fiber over the closed torus orbit of the projective regular toric modification $X_{\Sigma|_{\bar{\gamma}}} \to X_{\bar{\gamma}}$ over $k(\bar{s})$ associated with the induced subdivision $\Sigma|_{\bar{\gamma}}$ of $\gamma$. Assuming $\gamma \neq \{0\}$ and replacing $\sigma_P$ by $\gamma$, we may assume $\bar{s}$ lies over the closed torus orbit of $\sigma_P$ with $\sigma_P \neq \{0\}$.

Writing $\mathrm{relint}(\tau)$ for the relative interior of a cone $\tau$, let $P_{\mathrm{int}} = \{\tau \in \Sigma \mid \mathrm{relint}(\tau) \subset \mathrm{int}(\sigma_P)\}$ and let $\mathcal{M} \subset P_{\mathrm{int}}$ be its subset of minimal elements. The irreducible components of $Z$ are the closed subvarieties $V(\mu)$ for $\mu \in \mathcal{M}$. For any nonempty subset $J \subset \mathcal{M}$, the intersection $\bigcap_{\mu \in J} V(\mu)$ is nonempty if and only if the cones in $J$ span a cone $\tau_J = \sum_{\mu \in J} \mu \in P_{\mathrm{int}}$, in which case $\bigcap_{\mu \in J} V(\mu) = V(\tau_J)$ is the base change to $k(\bar{s})$ of the projective regular toric scheme over $\mathbb{Z}$ associated with the star fan of $\tau_J$, and is therefore a smooth projective rational variety over $k(\bar{s})$. Since birational invariance of $\pi_1^{\mathrm{et}}$ holds for smooth proper varieties in all characteristics \cite[Exp.~X, Cor.~3.4]{SGA1}, we have $\mathrm{F\acute{E}t}(V(\tau_J)) \simeq \mathrm{FinSet}^{\mathrm{op}}$ for each simplex $J$ of the nerve $\mathcal{N}(\mathcal{M})$. By effective descent for the finite surjective closed cover $\coprod_{\mu \in \mathcal{M}} V(\mu) \to Z$ and topological invariance of $\mathrm{F\acute{E}t}$ \cite[Exp.~IX, Thm.~4.7 and Thm.~4.10]{SGA1}, writing $\mathrm{sd}(-)$ for the face poset of a simplicial complex and $\Pi_1(-)$ for the fundamental groupoid, we obtain
\[
  \mathrm{F\acute{E}t}(Z) \;\xrightarrow{\;\sim\;}\; \varprojlim_{J \in \mathrm{sd}(\mathcal{N}(\mathcal{M}))} \mathrm{F\acute{E}t}\!\left(V(\tau_J)\right) \;\simeq\; \mathrm{Fun}\!\left(\Pi_1(|\mathcal{N}(\mathcal{M})|),\; \mathrm{FinSet}^{\mathrm{op}}\right).
\]
For each $\tau \in P_{\mathrm{int}}$, the fiber of the poset map $\mathrm{sd}(\mathcal{N}(\mathcal{M})) \to P_{\mathrm{int}}$, $J \mapsto \tau_J$, over $P_{\mathrm{int}, \le \tau} = \{\tau' \in P_{\mathrm{int}} \mid \tau' \preceq \tau\}$ is the poset of all nonempty subsets of $\{\mu \in \mathcal{M} \mid \mu \preceq \tau\}$, which has a maximum element and is therefore contractible. By Quillen's Theorem~A, $|\mathcal{N}(\mathcal{M})| \simeq |P_{\mathrm{int}}|$. Intersecting $\sigma_P$ with a transverse hyperplane $H_1$ produces a compact convex polytope $\Delta = \sigma_P \cap H_1$ subdivided by the polytopal complex $\Sigma_1 = \{\tau \cap H_1 \mid \tau \in \Sigma \setminus \{0\}\}$, in whose first barycentric subdivision $|P_{\mathrm{int}}|$ is the full subcomplex complementary to the full boundary subcomplex $\mathrm{sd}(\partial \Sigma_1)$ and therefore a strong deformation retract of $|\Sigma_1| \setminus |\partial \Sigma_1| = \mathrm{int}(\Delta)$, which is contractible. Thus, $\mathrm{F\acute{E}t}(Z) \simeq \mathrm{FinSet}^{\mathrm{op}}$.
\end{proof}

\begin{theorem}
\label{thm:global-spherical-kummer}
Let $B \in \mathrm{CAlg}(\mathrm{Sp}_{\ge 0})$ have $R_0 = \pi_0(B)$ a regular Noetherian integral domain flat over $\mathbb{Z}$, let $P$ be a nontrivial sharp fs monoid, and set $A = B[P_{\mathbb{Q}}]$, $A_0 = \pi_0(A) \cong R_0[P_{\mathbb{Q}}]$, $\bar{\mathfrak{m}}_{\partial, \mathbb{Q}} = \mathrm{im}(\pi_0(\mathfrak{m}_{\partial, \mathbb{Q}}) \to A_0)$, and $U = \mathrm{Spec}(R_0[P^{\mathrm{gp}} \otimes_{\mathbb{Z}} \mathbb{Q}])$. Then base change and truncation induce equivalences of $\infty$-categories
\[
  \mathrm{F\acute{E}t}(A) \;\longrightarrow\; \mathrm{AF\acute{E}t}\!\left(A, \mathfrak{m}_{\partial, \mathbb{Q}}\right) \;\longrightarrow\; \mathrm{AF\acute{E}t}\!\left(A_0, \bar{\mathfrak{m}}_{\partial, \mathbb{Q}}\right) \;\longrightarrow\; \mathrm{F\acute{E}t}(U).
\]
In particular, each finite \'etale cover $V \to U$ extends uniquely to a finite \'etale $A_0$-algebra and lifts uniquely to an object of $\mathrm{F\acute{E}t}(A)$.
\end{theorem}

\begin{proof}
By \cite[Thm.~7.5.0.6]{HA} and Lemma~\ref{lem:spherical-almost-lift}, the vertical arrows in the commutative diagram
\[
\begin{array}{ccc}
  \mathrm{F\acute{E}t}(A) & \xrightarrow{\;(-)^a\;} & \mathrm{AF\acute{E}t}\!\left(A, \mathfrak{m}_{\partial, \mathbb{Q}}\right) \\
  \downarrow{\scriptstyle \pi_0} & & \downarrow{\scriptstyle \pi_0} \\
  \mathrm{F\acute{E}t}(A_0) & \xrightarrow{\;(-)^a\;} & \mathrm{AF\acute{E}t}\!\left(A_0, \bar{\mathfrak{m}}_{\partial, \mathbb{Q}}\right)
\end{array}
\]
are equivalences. It therefore suffices to show that both functors in the composite
\[
  \mathrm{F\acute{E}t}(A_0) \;\xrightarrow{\;(-)^a\;}\; \mathrm{AF\acute{E}t}\!\left(A_0, \bar{\mathfrak{m}}_{\partial, \mathbb{Q}}\right) \;\xrightarrow{\;(-)_*[t^{-1}]\;}\; \mathrm{F\acute{E}t}(U)
\]
are equivalences of ordinary categories, where $t = [x_{\mathrm{tot}}] \in A_0$ for $x_{\mathrm{tot}} \in \mathrm{int}(P)$.

Let $V \to U$ be a finite \'etale cover. Since $V \to U$ is of finite presentation and $P^{\mathrm{gp}} \otimes_{\mathbb{Z}} \mathbb{Q} = \varinjlim_{N} \frac{1}{N} P^{\mathrm{gp}}$, there exists $N \ge 1$ such that $V$ descends to a finite \'etale cover $V_N \to U_N = \mathrm{Spec}(R_0[\frac{1}{N} P^{\mathrm{gp}}])$. Choose a finite regular fan subdivision $\Sigma$ of $\sigma_P$ obtained by a sequence of star subdivisions, with associated projective toric modifications $\pi_L \colon X_{\Sigma, L} = \bigcup_{\tau \in \Sigma} X_{\tau, L} \to X_L$ over $R_0$. For each cone $\tau \in \Sigma$, regularity of $\tau$ gives $Q_\tau \cong \mathbb{N}^{r_\tau} \oplus \mathbb{Z}^{d - r_\tau}$; hence, for each $L \ge 1$, the ring $R_0[\frac{1}{L} Q_\tau]$ is smooth over $R_0$, and therefore regular Noetherian.

Fix $\tau \in \Sigma$ and consider $X_{\tau, N} = \mathrm{Spec}(R_0[\frac{1}{N} Q_\tau])$. The complement $X_{\tau, N} \setminus U_N$ is the strict normal crossings divisor $V(x_1 \cdots x_{r_\tau})$ in the monoid coordinates of $\frac{1}{N} Q_\tau$. Since $R_0$ is an integral domain flat over $\mathbb{Z}$, the residue field $\kappa(\eta_i)$ at the generic point $\eta_i$ of each irreducible component $D_i = V(x_i)$ has characteristic $0$. Hence, the normalization of $X_{\tau, N}$ in $V_N$ is tamely ramified at each $\eta_i$. Let $M_\tau \ge 1$ be the least common multiple of the ramification indices over $\eta_1, \dots, \eta_{r_\tau}$, set $M = \mathrm{lcm}_{\tau \in \Sigma} M_\tau$, which is finite since $\Sigma$ is finite, and put $L = N M$. Since $V_L \to U_L$ is already \'etale on $U_L$, which contains all codimension-$1$ points of positive residue characteristic, Abhyankar's lemma at $\eta_1, \dots, \eta_{r_\tau}$ in residue characteristic $0$ \cite[Exp.~XIII, Section~5]{SGA1} implies that the normalization $Y_{\tau, L} \to X_{\tau, L}$ of $X_{\tau, L}$ in $V_L = V_N \times_{U_N} U_L$ is \'etale at all points of codimension $\le 1$. Since $V_L \to U_L$ is finite \'etale and, hence, separable and $X_{\tau, L}$ is normal Noetherian, the morphism $Y_{\tau, L} \to X_{\tau, L}$ is finite. By Zariski--Nagata purity of the branch locus \cite[Exp.~X, Thm.~3.4]{SGA2}, each $Y_{\tau, L} \to X_{\tau, L}$ is finite \'etale. Since normalization commutes with open immersions, the covers $Y_{\tau, L}$ glue to a finite \'etale cover $Y_L \to X_{\Sigma, L}$ extending $V_L \to U_L$.

By Proposition~\ref{prop:toric-fiber-simply-connected}, pullback along $\pi_L \colon X_{\Sigma, L} \to X_L$ induces an equivalence $\mathrm{F\acute{E}t}(X_L) \to \mathrm{F\acute{E}t}(X_{\Sigma, L})$. Hence, $Y_L$ descends to a finite \'etale cover $W_L \to X_L$ extending $V_L \to U_L$, and base changing along $\mathrm{Spec}(A_0) \to X_L$ gives $W = W_L \otimes_{R_0[\frac{1}{L} P]} A_0 \in \mathrm{F\acute{E}t}(A_0)$ with $W[t^{-1}] \cong V$. For each multiple $L'$ of $L$, the base change $W_{L'} = W_L \otimes_{R_0[\frac{1}{L} P]} R_0[\frac{1}{L'} P]$ is finite \'etale over the normal Noetherian domain $R_0[\frac{1}{L'} P]$ and therefore normal \cite[Exp.~I, Prop.~9.5]{SGA1}, and, hence, integrally closed in $W_{L'}[t^{-1}]$; passing to the filtered colimit over $L'$ shows that $W$ is integrally closed in $V$.

As in the proof of Lemma~\ref{lem:charp-perfect-boundary-purity}, if $a = \sum_u c_u [u] \in A_0[t^{-1}]$ with $c_u \in R_0$ satisfies $t^{1/n} a \in A_0$ for all $n \ge 1$, then $\psi(u) + \frac{1}{n} \psi(x_{\mathrm{tot}}) \ge 0$ for all $n \ge 1$ and $\psi \in \sigma_P$, so $u \in P_{\mathbb{Q}}$ by Proposition~\ref{prop:rational-perfection}\textup{(1)} and $(A_0^a)_* = A_0$. Lemma~\ref{lem:almost-trace-extension}\textup{(2)} therefore implies that both $(-)^a \colon \mathrm{F\acute{E}t}(A_0) \to \mathrm{AF\acute{E}t}(A_0, \bar{\mathfrak{m}}_{\partial, \mathbb{Q}})$ and $(-)_*[t^{-1}] \colon \mathrm{AF\acute{E}t}(A_0, \bar{\mathfrak{m}}_{\partial, \mathbb{Q}}) \to \mathrm{F\acute{E}t}(U)$ are equivalences of categories.
\end{proof}

A morphism $f \colon A \to A'$ in $\mathrm{CAlg}(\mathrm{Sp}_{\ge 0})$ between almost setups $(A, \mathfrak{m})$ and $(A', \mathfrak{m}')$ is a \emph{compatible base change} if $(A/\mathfrak{m}) \otimes_A \mathfrak{m}' \simeq 0$, equivalently $\mathfrak{m} \otimes_A \mathfrak{m}' \xrightarrow{\sim} \mathfrak{m}'$, so that $-\otimes_A A'$ descends to a symmetric monoidal left adjoint $\mathrm{Mod}_A^{\mathrm{alm}}(\mathrm{Sp}) \to \mathrm{Mod}_{A'}^{\mathrm{alm}}(\mathrm{Sp})$; examples include $\mathfrak{m}' = \mathfrak{m} \otimes_A A'$ and localization to $(A^\circ, A^\circ)$.

\begin{lemma}
\label{lem:AFEt-disjunctive}
For any almost setup $(A, \mathfrak{m})$ in $\mathrm{Sp}$, the opposite $\infty$-category $\mathcal{X}(A, \mathfrak{m}) = \mathrm{AF\acute{E}t}(A, \mathfrak{m})^{\mathrm{op}}$ is disjunctive, meaning that it admits finite limits and universal disjoint finite coproducts, and any compatible base change $(A, \mathfrak{m}) \to (A', \mathfrak{m}')$ preserves finite limits and finite coproducts in $\mathcal{X}$.
\end{lemma}

\begin{proof}
By Lemma~\ref{lem:spherical-almost-lift}, $\mathrm{AF\acute{E}t}(A, \mathfrak{m}) \xrightarrow{\sim} \mathrm{AF\acute{E}t}(V, \mathfrak{m}_0)$ with $V = \pi_0(A)$. Finite products $C_1 \times C_2$, with empty product $0^a$, lie in $\mathrm{AF\acute{E}t}(V, \mathfrak{m}_0)$ and give universal disjoint finite coproducts in $\mathcal{X}(A, \mathfrak{m})$, since $-\otimes_{V^a} -$ distributes over finite products in $\mathrm{Mod}_V^{\mathrm{alm}}(\mathrm{Ab})$ and $C_1 \otimes_{C_1 \times C_2} C_2 \cong 0^a$. For any morphism $C_0 \to C_1$ in $\mathrm{AF\acute{E}t}(V, \mathfrak{m}_0)$, the almost separability idempotent of $C_0/V^a$ splits $C_0 \otimes_{V^a} C_0 \cong C_0 \times D'$; base changing along $C_0 \to C_1$ exhibits $C_1$ as a $C_0$-module direct summand of $C_0 \otimes_{V^a} C_1$, so $C_1$ is almost finitely generated projective and, hence, flat and dualizable over $C_0$, and similarly $C_1 \otimes_{C_0} C_1$ inherits a separability idempotent from $C_1 \otimes_{V^a} C_1$. Hence, for any $C_0 \to C_2$ in $\mathrm{AF\acute{E}t}(V, \mathfrak{m}_0)$, the relative tensor product $C_1 \otimes_{C_0} C_2$ is flat, dualizable, and separable over $C_2$ and, hence, over $V^a$, providing pullbacks in $\mathcal{X}(A, \mathfrak{m})$, with terminal object $V^a$. Any compatible base change $(A, \mathfrak{m}) \to (A', \mathfrak{m}')$ preserves the initial object, relative tensor products, and finite products in $\mathrm{AF\acute{E}t}$, and, hence, preserves finite limits and finite coproducts on $\mathcal{X}$.
\end{proof}

For any almost setup $(A, \mathfrak{m})$ in $\mathrm{Sp}$, Lemma~\ref{lem:AFEt-disjunctive} together with \cite[Sections~3--4]{Bar17} and \cite[App.~C]{BH21} implies that the effective Burnside $\infty$-category
\[
  \mathrm{Span}\!\left(\mathrm{AF\acute{E}t}(A, \mathfrak{m})^{\mathrm{op}}\right) \;\in\; \mathrm{CAlg}(\mathrm{Cat}_\infty)
\]
is a symmetric monoidal semiadditive $\infty$-category, functorially in compatible base changes $(A, \mathfrak{m}) \to (A', \mathfrak{m}')$. Its tensor product is induced by fiber products in $\mathcal{X}(A, \mathfrak{m})$, corresponding to relative tensor products in $\mathrm{AF\acute{E}t}(A, \mathfrak{m})$, and its biproducts are given by finite coproducts in $\mathcal{X}(A, \mathfrak{m})$. We define the \emph{almost finite \'etale $K$-theory} spectrum $K^{\mathrm{f\acute{e}t}, \mathrm{alm}}(A, \mathfrak{m})$ and its $\mathrm{MU}$-module spectrum $K_{\mathrm{MU}}^{\mathrm{f\acute{e}t}, \mathrm{alm}}(A, \mathfrak{m})$ by
\begin{align*}
  K^{\mathrm{f\acute{e}t}, \mathrm{alm}}(A, \mathfrak{m}) &\;=\; K\!\left(\mathrm{Span}\!\left(\mathrm{AF\acute{E}t}(A, \mathfrak{m})^{\mathrm{op}}\right)\right) \;\in\; \mathrm{CAlg}(\mathrm{Sp}), \\
  K_{\mathrm{MU}}^{\mathrm{f\acute{e}t}, \mathrm{alm}}(A, \mathfrak{m}) &\;=\; \mathrm{MU} \otimes_{\mathbb{S}} K^{\mathrm{f\acute{e}t}, \mathrm{alm}}(A, \mathfrak{m}) \;\in\; \mathrm{CAlg}\!\left(\mathrm{Mod}_{\mathrm{MU}}(\mathrm{Sp})\right),
\end{align*}
where $K(\mathrm{Span}(-))$ denotes the algebraic $K$-theory of the symmetric monoidal semiadditive $\infty$-category $\mathrm{Span}(-)$, or equivalently the group completion of the core $\mathbb{E}_\infty$-semiring space $(\mathrm{AF\acute{E}t}(A, \mathfrak{m})^{\mathrm{op}, \simeq}, \sqcup, \times)$. When $\mathfrak{m} = A$, we write $K^{\mathrm{f\acute{e}t}}(A) = K(\mathrm{Span}(\mathrm{F\acute{E}t}(A)^{\mathrm{op}}))$ and $K_{\mathrm{MU}}^{\mathrm{f\acute{e}t}}(A) = \mathrm{MU} \otimes_{\mathbb{S}} K^{\mathrm{f\acute{e}t}}(A)$. Since $\mathrm{AF\acute{E}t}(A, \mathfrak{m})^{\mathrm{op}}$ consists of almost finite \'etale algebras, $K_{\mathrm{MU}}^{\mathrm{f\acute{e}t}, \mathrm{alm}}(A, \mathfrak{m})$ is the finite \'etale specialization in relative dimension $0$ of $\mathrm{MU}$-linear invariants.

For $B \in \mathrm{CAlg}(\mathrm{Sp}_{\ge 0})$, a nontrivial sharp fs monoid $P$ with $x_{\mathrm{tot}} \in \mathrm{int}(P)$ and $t = [x_{\mathrm{tot}}]$, and $A = B[P_{\mathbb{Q}}]$ equipped with $\mathfrak{m}_{\partial, \mathbb{Q}}$ of Proposition~\ref{prop:global-boundary-ideal}, set $A^\circ = A[t^{-1}] \simeq B[P^{\mathrm{gp}} \otimes_{\mathbb{Z}} \mathbb{Q}]$. Given a finite rational polyhedral fan $\Sigma$ subdividing $\sigma_P$ with \v{C}ech poset $\mathcal{I}$ as in Proposition~\ref{prop:dividing-descent-O}, set $A_{\tau_F} = B[Q_{\tau_F, \mathbb{Q}}]$ and $\mathfrak{m}_{\partial, \tau_F} = \mathfrak{m}_{\partial, \mathbb{Q}} \otimes_A A_{\tau_F}$ for each $F \in \mathcal{I}$.

\begin{theorem}
\label{thm:global-dividing-invariance}
Let $B \in \mathrm{CAlg}(\mathrm{Sp}_{\ge 0})$ have $\pi_0(B)$ a regular Noetherian integral domain flat over $\mathbb{Z}$, let $P$ be a nontrivial sharp fs monoid with $A = B[P_{\mathbb{Q}}]$, and $\Sigma$ a finite rational polyhedral fan subdividing $\sigma_P$.
\begin{enumerate}
  \item[\textup{(1)}] For each $F \in \mathcal{I}$, base change, the localization $(-)^a$, and localization at $t$ induce equivalences of $\infty$-categories
  \begin{align*}
    \mathrm{F\acute{E}t}(A) &\;\xrightarrow{\;\sim\;}\; \mathrm{F\acute{E}t}(A_{\tau_F}) \;\xrightarrow{\;\sim\;}\; \mathrm{AF\acute{E}t}(A_{\tau_F}, \mathfrak{m}_{\partial, \tau_F}) \;\xrightarrow{\;\sim\;}\; \mathrm{F\acute{E}t}(A^\circ), \\
    \mathrm{F\acute{E}t}(A) &\;\xrightarrow{\;\sim\;}\; \mathrm{AF\acute{E}t}(A, \mathfrak{m}_{\partial, \mathbb{Q}}) \;\xrightarrow{\;\sim\;}\; \mathrm{AF\acute{E}t}(A_{\tau_F}, \mathfrak{m}_{\partial, \tau_F}),
  \end{align*}
  and passing to the \v{C}ech limit over the dividing cover $X_\Sigma^{\mathbb{Q}}$ gives equivalences in $\mathrm{Cat}_\infty$:
  \[
    \mathrm{AF\acute{E}t}(A, \mathfrak{m}_{\partial, \mathbb{Q}}) \;\xrightarrow{\;\sim\;}\; \varprojlim_{F \in \mathcal{I}} \mathrm{AF\acute{E}t}(A_{\tau_F}, \mathfrak{m}_{\partial, \tau_F}), \qquad
    \mathrm{F\acute{E}t}(A) \;\xrightarrow{\;\sim\;}\; \varprojlim_{F \in \mathcal{I}} \mathrm{F\acute{E}t}(A_{\tau_F}).
  \]
  \item[\textup{(2)}] Passing to effective Burnside $\infty$-categories gives equivalences in $\mathrm{CAlg}(\mathrm{Cat}_\infty)$:
  \[
    \mathrm{Span}\!\left(\mathrm{AF\acute{E}t}(A, \mathfrak{m}_{\partial, \mathbb{Q}})^{\mathrm{op}}\right)
    \;\xrightarrow{\;\sim\;}\; \varprojlim_{F \in \mathcal{I}} \mathrm{Span}\!\left(\mathrm{AF\acute{E}t}(A_{\tau_F}, \mathfrak{m}_{\partial, \tau_F})^{\mathrm{op}}\right)
    \;\xrightarrow{\;\sim\;}\; \mathrm{Span}\!\left(\mathrm{F\acute{E}t}(A^\circ)^{\mathrm{op}}\right).
  \]
  In particular, for any functor $E \colon \mathrm{CAlg}(\mathrm{Cat}_\infty) \to \mathcal{E}$ into an $\infty$-category $\mathcal{E}$ admitting finite limits, the invariant $E(\mathrm{Span}(\mathrm{AF\acute{E}t}(-, \mathfrak{m}_{\partial, \mathbb{Q}})^{\mathrm{op}}))$ satisfies dividing descent along $X_\Sigma^{\mathbb{Q}}$ and is independent of the choice of finite rational polyhedral subdivision $\Sigma$.
  \item[\textup{(3)}] Restriction along $X_\Sigma^{\mathbb{Q}}$ and localization at $t$ induce equivalences in $\mathrm{CAlg}(\mathrm{Sp})$ and $\mathrm{CAlg}(\mathrm{Mod}_{\mathrm{MU}}(\mathrm{Sp}))$:
  \begin{align*}
    K^{\mathrm{f\acute{e}t}, \mathrm{alm}}(A, \mathfrak{m}_{\partial, \mathbb{Q}}) &\;\xrightarrow{\;\sim\;}\; \varprojlim_{F \in \mathcal{I}} K^{\mathrm{f\acute{e}t}, \mathrm{alm}}(A_{\tau_F}, \mathfrak{m}_{\partial, \tau_F}) \;\xrightarrow{\;\sim\;}\; K^{\mathrm{f\acute{e}t}}(A^\circ), \\
    K_{\mathrm{MU}}^{\mathrm{f\acute{e}t}, \mathrm{alm}}(A, \mathfrak{m}_{\partial, \mathbb{Q}}) &\;\xrightarrow{\;\sim\;}\; \varprojlim_{F \in \mathcal{I}} K_{\mathrm{MU}}^{\mathrm{f\acute{e}t}, \mathrm{alm}}(A_{\tau_F}, \mathfrak{m}_{\partial, \tau_F}) \;\xrightarrow{\;\sim\;}\; K_{\mathrm{MU}}^{\mathrm{f\acute{e}t}}(A^\circ),
  \end{align*}
  and the same equivalences hold with $\mathrm{AF\acute{E}t}$ replaced by $\mathrm{F\acute{E}t}$, namely for $K^{\mathrm{f\acute{e}t}}$ and $K_{\mathrm{MU}}^{\mathrm{f\acute{e}t}}$.
\end{enumerate}
\end{theorem}

\begin{proof}
For~\textup{(1)}, write $R_0 = \pi_0(B)$, fix $F \in \mathcal{I}$, and set $D_F = \pi_0(A_{\tau_F}) \cong R_0[Q_{\tau_F, \mathbb{Q}}]$ and $U_0 = \pi_0(A^\circ) \cong R_0[P^{\mathrm{gp}} \otimes_{\mathbb{Z}} \mathbb{Q}]$. By Proposition~\ref{prop:global-boundary-ideal}\textup{(1)--(2)}, choosing the cofinal sequence $\{1/n!\}_{n \ge 1} \subset \mathbb{Q}_{>0}$ expresses $\mathfrak{m}_{\partial, P, \mathbb{Q}} \simeq \varinjlim_{n \ge 1} \mathbb{S}[P_{\mathbb{Q}}] \cdot t^{1/n!}$ as a sequential colimit of free modules of rank $1$; base changing to $A_{\tau_F}$ shows that $(A_{\tau_F}, \mathfrak{m}_{\partial, \tau_F})$ satisfies the hypothesis of Lemma~\ref{lem:almost-postnikov-cospan}\textup{(1)}, with $\bar{\mathfrak{m}}_{\partial, F} = \mathrm{im}(\pi_0(\mathfrak{m}_{\partial, \tau_F}) \to D_F) = (t^{1/n})_{n \ge 1} \subset D_F$. Since $\psi(x_{\mathrm{tot}}) > 0$ for all $\psi \in \sigma_P \setminus \{0\}$, each $u \in P^{\mathrm{gp}} \otimes_{\mathbb{Z}} \mathbb{Q}$ satisfies $u + N x_{\mathrm{tot}} \in P_{\mathbb{Q}} \subset Q_{\tau_F, \mathbb{Q}}$ for $N \gg 0$, so $A_{\tau_F}[t^{-1}] \simeq A^\circ$ and $D_F[t^{-1}] = U_0$. When $\tau_F = \{0\}$, we have $Q_{\tau_F, \mathbb{Q}} = P^{\mathrm{gp}} \otimes_{\mathbb{Z}} \mathbb{Q}$, $A_{\tau_F} = A^\circ$, and $\mathfrak{m}_{\partial, \tau_F} \xrightarrow{\sim} A^\circ$, so the equivalences for the chart $F$ follow from Theorem~\ref{thm:global-spherical-kummer}.

By Lemma~\ref{lem:spherical-almost-lift}, truncation $\pi_0^{\mathcal{A}}$ identifies $\mathrm{F\acute{E}t}(A_{\tau_F})$ with $\mathrm{F\acute{E}t}(D_F)$, $\mathrm{AF\acute{E}t}(A_{\tau_F}, \mathfrak{m}_{\partial, \tau_F})$ with $\mathrm{AF\acute{E}t}(D_F, \bar{\mathfrak{m}}_{\partial, F})$, and $\mathrm{F\acute{E}t}(A^\circ)$ with $\mathrm{F\acute{E}t}(U_0)$. As in the proof of Lemma~\ref{lem:charp-perfect-boundary-purity}, $\psi(u) + \frac{1}{n}\psi(x_{\mathrm{tot}}) \ge 0$ for all $\psi \in \tau_F$ and $n \ge 1$ forces $\psi(u) \ge 0$, giving $(D_F^a)_* = D_F$. To verify normality, write $M = P^{\mathrm{gp}} \cong \mathbb{Z}^d$ and $Q_{\tau_F} = \{u \in M \mid \psi(u) \ge 0 \text{ for all } \psi \in \tau_F\}$, so that $D_F = \varinjlim_{N \ge 1} R_0[\frac{1}{N} Q_{\tau_F}]$. For any $N \ge 1$, let $\psi_1, \dots, \psi_r \in \mathrm{Hom}(\frac{1}{N} M, \mathbb{Z})$ be the primitive extremal ray generators of $\tau_F$. For each $1 \le i \le r$, surjectivity of $\psi_i \colon \frac{1}{N} M \to \mathbb{Z}$ gives a splitting $Q_i = \{u \in \frac{1}{N} M \mid \psi_i(u) \ge 0\} \cong \mathbb{Z}^{d-1} \oplus \mathbb{N}$, so $R_0[Q_i] \cong R_0[T_1^{\pm 1}, \dots, T_{d-1}^{\pm 1}, T_d]$ is a normal integral domain since $R_0$ is regular Noetherian and, hence, normal. Inside $R_0[\frac{1}{N} M]$, the subring $R_0[\frac{1}{N} Q_{\tau_F}]$ equals $\bigcap_{i=1}^r R_0[Q_i]$ when $r \ge 1$ and $R_0[\frac{1}{N} M]$ itself when $r = 0$, so in both cases it is an intersection of normal subrings sharing the same fraction field and is therefore a normal Noetherian integral domain. Passing to the filtered union over $N \ge 1$ shows that $D_F$ is a normal integral domain.

Consider the composite of functors
\[
  \mathrm{F\acute{E}t}(R_0[P_{\mathbb{Q}}])
  \xrightarrow{\;-\otimes D_F\;} \mathrm{F\acute{E}t}(D_F)
  \xrightarrow{\;(-)^a\;} \mathrm{AF\acute{E}t}(D_F, \bar{\mathfrak{m}}_{\partial, F})
  \xrightarrow{\;(-)_*[t^{-1}]\;} \mathrm{F\acute{E}t}(U_0).
\]
By Theorem~\ref{thm:global-spherical-kummer}, the composite is an equivalence of categories, so each $V \in \mathrm{F\acute{E}t}(U_0)$ has the form $E[t^{-1}]$ for some $E \in \mathrm{F\acute{E}t}(D_F)$. Descending $E$ to a finite \'etale algebra over the normal Noetherian domain $R_0[\frac{1}{N} Q_{\tau_F}]$ for some $N \ge 1$ and passing to the filtered colimit over multiples of $N$ as in the proof of Theorem~\ref{thm:global-spherical-kummer} shows via \cite[Exp.~I, Prop.~9.5]{SGA1} that $E$ is integrally closed in $V$. Lemma~\ref{lem:almost-trace-extension}\textup{(2)}, Theorem~\ref{thm:global-spherical-kummer}, and Lemma~\ref{lem:spherical-almost-lift} therefore give the chartwise equivalences in~\textup{(1)}. Since each transition and restriction morphism in the \v{C}ech diagram $F \mapsto \mathrm{AF\acute{E}t}(A_{\tau_F}, \mathfrak{m}_{\partial, \tau_F})$ on $\mathcal{I}$ is an equivalence and $\mathcal{I}$ has terminal element $\Sigma_{\max}$ with $|N(\mathcal{I})| \simeq *$, passing to limits over $\mathcal{I}$ gives $\mathrm{AF\acute{E}t}(A, \mathfrak{m}_{\partial, \mathbb{Q}}) \xrightarrow{\sim} \varprojlim_{F \in \mathcal{I}} \mathrm{AF\acute{E}t}(A_{\tau_F}, \mathfrak{m}_{\partial, \tau_F})$, and similarly for $\mathrm{F\acute{E}t}$.

For~\textup{(2)} and \textup{(3)}, let $E \colon \mathrm{CAlg}(\mathrm{Cat}_\infty) \to \mathcal{E}$ be any functor into an $\infty$-category $\mathcal{E}$ admitting finite limits. Applying $\mathrm{Span}((-)^{\mathrm{op}})$ via Lemma~\ref{lem:AFEt-disjunctive} and then $E$ to the pointwise equivalences of~\textup{(1)} over the contractible poset $\mathcal{I}$ gives~\textup{(2)}, and taking $E = K(-)$ and $E = \mathrm{MU} \otimes_{\mathbb{S}} K(-)$ for $\mathrm{AF\acute{E}t}$ and $\mathrm{F\acute{E}t}$ gives~\textup{(3)}.
\end{proof}

\subsection{Arithmetic fracture and continuous \texorpdfstring{$K$}{K}-theory}
\label{subsec:arithmetic-fracture}

\begin{definition}
\label{def:unif-product-AFEt}
Let $P$ be a sharp fs monoid, fix $x_{\mathrm{tot}} \in \mathrm{int}(P)$ with $t = [x_{\mathrm{tot}}] \in \mathbb{S}[P_{\mathbb{Q}}]$ and coherent roots $\{t^q\}_{q \in \mathbb{Q}_{\ge 0}}$, taking $x_{\mathrm{tot}} = 0$ and $t^q = 1$ when $P = \{0\}$ as in Remark~\ref{rem:trivial-monoid}, and equip any $A \in \mathrm{CAlg}_{\mathbb{S}[P_{\mathbb{Q}}]}(\mathrm{Sp}_{\ge 0})$ and $\widehat{A} = \prod_p A^\wedge_p$ with the base-changed boundary ideals $\mathfrak{m}_{\partial, \mathbb{Q}}$, $\mathfrak{m}_{\widehat{A}} = \mathfrak{m}_{\partial, \mathbb{Q}} \otimes_A \widehat{A}$, and $\mathfrak{m}_{\partial, p}$ of Proposition~\ref{prop:global-boundary-ideal}. Write $R_p = \pi_0(A^\wedge_p)$ and let $t_p^q \in R_p$ be the image of $t^q$. We define
\[
  \prod_{p}^{\mathrm{unif}} \mathrm{AF\acute{E}t}(A^\wedge_p, \mathfrak{m}_{\partial, p}) \;\subset\; \prod_{p} \mathrm{AF\acute{E}t}(A^\wedge_p, \mathfrak{m}_{\partial, p})
\]
to be the full subcategory spanned by those families $(B_p)_p$ indexed by all primes $p$ with uniform projective retract ranks: for each integer $n \ge 1$, there exists an integer $N(n) \ge 0$, independent of $p$, such that for each prime $p$ there exist $R_p^a$-module morphisms
\[
  u_{p,n} \colon \pi_0(B_p) \longrightarrow (R_p^a)^{\oplus N(n)}, \qquad v_{p,n} \colon (R_p^a)^{\oplus N(n)} \longrightarrow \pi_0(B_p)
\]
in $\mathrm{Mod}_{R_p}^{\mathrm{alm}}(\mathrm{Ab})$ satisfying $v_{p,n} \circ u_{p,n} = t_p^{1/n} \cdot \mathrm{id}_{\pi_0(B_p)}$.
\end{definition}

\begin{lemma}
\label{lem:unif-product-AFEt}
For any sharp fs monoid $P$ and any $A \in \mathrm{CAlg}_{\mathbb{S}[P_{\mathbb{Q}}]}(\mathrm{Sp}_{\ge 0})$, base change along the projections $\widehat{A} \to A^\wedge_p$ induces an equivalence of $\infty$-categories
\[
  \Phi \colon \mathrm{AF\acute{E}t}(\widehat{A}, \mathfrak{m}_{\widehat{A}}) \;\xrightarrow{\;\sim\;}\; \prod_{p}^{\mathrm{unif}} \mathrm{AF\acute{E}t}(A^\wedge_p, \mathfrak{m}_{\partial, p}).
\]
\end{lemma}

\begin{proof}
Since homotopy groups commute with arbitrary products in $\mathrm{Sp}$, the algebra $\widehat{A}$ is connective with $\widehat{R} = \pi_0(\widehat{A}) \cong \prod_p R_p$. By Lemma~\ref{lem:spherical-almost-lift}, the vertical arrows in the commutative diagram
\[
\begin{array}{ccc}
  \mathrm{AF\acute{E}t}(\widehat{A}, \mathfrak{m}_{\widehat{A}}) & \xrightarrow{\;\;\Phi\;\;} & \prod_{p}^{\mathrm{unif}} \mathrm{AF\acute{E}t}(A^\wedge_p, \mathfrak{m}_{\partial, p}) \\
  \downarrow{\scriptstyle \pi_0} & & \downarrow{\scriptstyle \prod_p \pi_0} \\
  \mathrm{AF\acute{E}t}(\widehat{R}, \widehat{\mathfrak{m}}) & \xrightarrow{\;\;\Phi_0\;\;} & \prod_{p}^{\mathrm{unif}} \mathrm{AF\acute{E}t}(R_p, \bar{\mathfrak{m}}_{\partial, p})
\end{array}
\]
are equivalences of $\infty$-categories, where $\widehat{\mathfrak{m}} = (t^{1/n})_{n \ge 1} \subset \widehat{R}$ and $\bar{\mathfrak{m}}_{\partial, p} = (t_p^{1/n})_{n \ge 1} \subset R_p$, with flat idempotent thickening $\widetilde{\widehat{\mathfrak{m}}} = \varinjlim_{q \in (\mathbb{Q}_{>0},\ge)} \widehat{R}$. It therefore suffices to show that $\Phi_0$ is an equivalence of ordinary categories.

For any family $(M_p)_p$ with $M_p \in \mathrm{Mod}_{R_p}^{\mathrm{alm}}(\mathrm{Ab})$, set $M = (\prod_p (M_p)_*)^a \in \mathrm{Mod}_{\widehat{R}}^{\mathrm{alm}}(\mathrm{Ab})$. Since $\mathrm{Hom}(-, \prod_p)$ and inverse limits commute with arbitrary products, the right adjoint $(-)_* = \mathrm{Hom}_{\widehat{R}}(\widetilde{\widehat{\mathfrak{m}}}, -)$ satisfies
\[
  M_* \;=\; \mathrm{Hom}_{\widehat{R}}\!\left(\varinjlim_{q \in (\mathbb{Q}_{>0},\ge)} \widehat{R},\; \prod_{p} (M_p)_*\right)
  \;\cong\; \prod_{p} \mathrm{Hom}_{R_p}\!\left(\varinjlim_{q \in (\mathbb{Q}_{>0},\ge)} R_p,\; (M_p)_*\right)
  \;\cong\; \prod_{p} (M_p)_*,
\]
where the last isomorphism uses the idempotence $((M_p)_*^a)_* \cong (M_p)_*$. In particular, $(\widehat{R}^a)_* \cong \prod_p (R_p^a)_*$.

If $B \in \mathrm{AF\acute{E}t}(\widehat{R}, \widehat{\mathfrak{m}})$, then $B$ is almost finitely generated projective over $\widehat{R}^a$ \cite[Section~2.4]{GR03}: for each $n \ge 1$ there exist $N(n) \ge 0$ and $\widehat{R}^a$-module morphisms $U_n \colon B \to (\widehat{R}^a)^{\oplus N(n)}$ and $V_n \colon (\widehat{R}^a)^{\oplus N(n)} \to B$ such that $V_n \circ U_n = t^{1/n} \cdot \mathrm{id}_B$. Base change along $\widehat{R}^a \to R_p^a$ produces retracts with the same rank $N(n)$ for all primes $p$, so $\Phi_0$ lands in $\prod_p^{\mathrm{unif}} \mathrm{AF\acute{E}t}(R_p, \bar{\mathfrak{m}}_{\partial, p})$.

We construct a quasi-inverse functor $\Gamma \colon \prod_p^{\mathrm{unif}} \mathrm{AF\acute{E}t}(R_p, \bar{\mathfrak{m}}_{\partial, p}) \to \mathrm{AF\acute{E}t}(\widehat{R}, \widehat{\mathfrak{m}})$ by
\[
  \Gamma\!\left((B_p)_p\right) \;=\; \left(\prod_{p} (B_p)_*\right)^{\!a}.
\]
To verify that $B = \Gamma((B_p)_p)$ belongs to $\mathrm{AF\acute{E}t}(\widehat{R}, \widehat{\mathfrak{m}})$, fix $n \ge 1$ and let $(u_{p,n}, v_{p,n})$ be uniform retract data of rank $N(n)$. Since $N(n)$ is finite and independent of $p$, taking products of $(u_{p,n})_*$ and $(v_{p,n})_*$ over all primes $p$ and applying $(-)^a$ gives $\widehat{R}^a$-module morphisms
\[
  U_n^a \colon B \longrightarrow F_n \;=\; (\widehat{R}^a)^{\oplus N(n)}, \qquad V_n^a \colon F_n \longrightarrow B
\]
satisfying $V_n^a \circ U_n^a = t^{1/n} \cdot \mathrm{id}_B$. Hence, $B$ is almost finitely generated projective over $\widehat{R}^a$.

Set $Q = (\prod_p (B_p \otimes_{R_p^a} B_p)_*)^a$ and consider the $\widehat{R}^a$-algebra morphism $\Psi \colon B \otimes_{\widehat{R}^a} B \to Q$. Taking products of $(u_{p,n} \otimes u_{p,n})_*$ and $(v_{p,n} \otimes v_{p,n})_*$ over all primes $p$ and identifying $(\prod_p ((R_p^a)_*)^{\oplus N(n)^2})^a \cong F_n \otimes_{\widehat{R}^a} F_n$, we obtain morphisms $\widetilde{U}_n \colon Q \to F_n \otimes_{\widehat{R}^a} F_n$ and $\widetilde{V}_n \colon F_n \otimes_{\widehat{R}^a} F_n \to Q$ satisfying
\[
  \widetilde{V}_n \circ \widetilde{U}_n = t^{2/n} \cdot \mathrm{id}_Q, \qquad \widetilde{U}_n \circ \Psi = U_n^a \otimes U_n^a, \qquad \Psi \circ (V_n^a \otimes V_n^a) = \widetilde{V}_n.
\]
Setting $W_n = (V_n^a \otimes V_n^a) \circ \widetilde{U}_n \colon Q \to B \otimes_{\widehat{R}^a} B$, we compute
\[
  W_n \circ \Psi \;=\; (V_n^a \otimes V_n^a) \circ (U_n^a \otimes U_n^a) \;=\; t^{2/n} \cdot \mathrm{id}_{B \otimes_{\widehat{R}^a} B}, \qquad \Psi \circ W_n \;=\; \widetilde{V}_n \circ \widetilde{U}_n \;=\; t^{2/n} \cdot \mathrm{id}_Q.
\]
Thus, $t^{2/n}$ annihilates both $\ker(\Psi)$ and $\mathrm{coker}(\Psi)$ for each $n \ge 1$, so $\Psi$ is an isomorphism in $\mathrm{Mod}_{\widehat{R}}^{\mathrm{alm}}(\mathrm{Ab})$. Applying $(-)_*$ gives an $\widehat{R}$-algebra isomorphism $(B \otimes_{\widehat{R}^a} B)_* \to \prod_p (B_p \otimes_{R_p^a} B_p)_*$. By \cite[Prop.~3.1.4]{GR03}, each $B_p$ admits a unique almost separability idempotent $e_p \in (B_p \otimes_{R_p^a} B_p)_*$; the tuple $(e_p)_p$ therefore defines an element $e \in (B \otimes_{\widehat{R}^a} B)_*$ satisfying $e^2 = e$, $\mu_*(e) = 1$, and $(x \otimes 1 - 1 \otimes x)e = 0$ for all $x \in B_*$. Thus, $B$ is almost unramified over $\widehat{R}^a$, so $B \in \mathrm{AF\acute{E}t}(\widehat{R}, \widehat{\mathfrak{m}})$.

We verify that the natural counit $\Phi_0 \circ \Gamma \Rightarrow \mathrm{id}$ and unit $\eta \colon \mathrm{id} \Rightarrow \Gamma \circ \Phi_0$ are isomorphisms. For each prime $p$, the central idempotent $\varepsilon_p \in \widehat{R}$ supported at $p$ identifies $R_p = \varepsilon_p \widehat{R}$ as a direct summand of $\widehat{R}$, whence $(\prod_q (B_q)_*) \otimes_{\widehat{R}} R_p \cong \varepsilon_p (\prod_q (B_q)_*) = (B_p)_*$ and applying $(-)^a$ gives $\Gamma((B_q)_q) \otimes_{\widehat{R}^a} R_p^a \xrightarrow{\sim} B_p$. Conversely, for any $B \in \mathrm{AF\acute{E}t}(\widehat{R}, \widehat{\mathfrak{m}})$ with $B_p = B \otimes_{\widehat{R}^a} R_p^a$, let $Q' = \Gamma(\Phi_0(B)) = (\prod_p (B_p)_*)^a$. Repeating the construction of $W_n$ above with retract data $(U_n, V_n)$ of rank $N(n)$ for $B$ and their base changes $(u_{p,n}, v_{p,n})$ gives $W'_n = V_n \circ \widetilde{U}'_n \colon Q' \to B$ satisfying $W'_n \circ \eta_B = t^{1/n} \cdot \mathrm{id}_B$ and $\eta_B \circ W'_n = t^{1/n} \cdot \mathrm{id}_{Q'}$ for each $n \ge 1$. Hence, $\eta_B$ is an isomorphism.
\end{proof}

For any sharp fs monoid $P$ and any $A \in \mathrm{CAlg}_{\mathbb{S}[P_{\mathbb{Q}}]}(\mathrm{Sp}_{\ge 0})$, consider its arithmetic fracture pullback square $A \xrightarrow{\sim} A_{\mathbb{Q}} \times_{\widehat{A}_{\mathbb{Q}}} \widehat{A}$. Base changing $\mathfrak{m}_{\partial, \mathbb{Q}} \to A$ defines almost setups on $A$, $A_{\mathbb{Q}}$, $\widehat{A}$, and $\widehat{A}_{\mathbb{Q}}$, whose almost module $\infty$-categories we denote by $\mathcal{A}, \mathcal{A}_{\mathbb{Q}}, \widehat{\mathcal{A}}, \widehat{\mathcal{A}}_{\mathbb{Q}}$, respectively.

\begin{proposition}
\label{prop:almost-arithmetic-fracture}
Let $P$ be a sharp fs monoid and $A \in \mathrm{CAlg}_{\mathbb{S}[P_{\mathbb{Q}}]}(\mathrm{Sp}_{\ge 0})$.
\begin{enumerate}
  \item[\textup{(1)}] Base change induces a symmetric monoidal equivalence of presentable stable $\infty$-categories $G \colon \mathcal{A} \to \mathcal{A}_{\mathbb{Q}} \times_{\widehat{\mathcal{A}}_{\mathbb{Q}}} \widehat{\mathcal{A}}$.
  \item[\textup{(2)}] Under the induced equivalence $\mathrm{CAlg}_{A^a}(\mathcal{A}) \to \mathrm{CAlg}_{A_{\mathbb{Q}}^a}(\mathcal{A}_{\mathbb{Q}}) \times_{\mathrm{CAlg}_{\widehat{A}_{\mathbb{Q}}^a}(\widehat{\mathcal{A}}_{\mathbb{Q}})} \mathrm{CAlg}_{\widehat{A}^a}(\widehat{\mathcal{A}})$, an algebra $C \in \mathrm{CAlg}_{A^a}(\mathcal{A})$ belongs to $\mathrm{AF\acute{E}t}(A, \mathfrak{m}_{\partial, \mathbb{Q}})$ if and only if $C_{\mathbb{Q}} \in \mathrm{AF\acute{E}t}(A_{\mathbb{Q}}, \mathfrak{m}_{\partial, \mathbb{Q}})$ and $C \otimes_{A^a} \widehat{A}^a \in \mathrm{AF\acute{E}t}(\widehat{A}, \mathfrak{m}_{\partial, \mathbb{Q}})$.
\end{enumerate}
\end{proposition}

\begin{proof}
As in the proof of Theorem~\ref{thm:habiro-prism}, dualizability of $\mathbb{S}/p$ implies that $Q_A = \mathrm{cofib}(A \to \widehat{A})$ satisfies $Q_A \otimes_{\mathbb{S}} \mathbb{S}/p \simeq 0$ for each prime $p$ and is therefore rational; applying the exact symmetric monoidal localization $(-)^a$ shows that $Q_A^a = \mathrm{cofib}(A^a \to \widehat{A}^a)$ is rational and $A^a \otimes_{\mathbb{S}} \mathbb{S}/p \xrightarrow{\sim} \widehat{A}^a \otimes_{\mathbb{S}} \mathbb{S}/p$ for all primes $p$.

For~\textup{(1)}, the symmetric monoidal functor $G \colon \mathcal{A} \to \mathcal{A}_{\mathbb{Q}} \times_{\widehat{\mathcal{A}}_{\mathbb{Q}}} \widehat{\mathcal{A}}$ admits a right adjoint $R(M_1, M_2, \alpha) = M_1 \times_{(M_2)_{\mathbb{Q}}} M_2$, where the map $M_1 \to (M_2)_{\mathbb{Q}}$ is the composite $M_1 \to M_1 \otimes_{A_{\mathbb{Q}}^a} \widehat{A}_{\mathbb{Q}}^a \xrightarrow{\alpha} (M_2)_{\mathbb{Q}}$. For any $M \in \mathcal{A}$, tensoring $A^a \to \widehat{A}^a \to Q_A^a$ with $M$ shows that $\mathrm{cofib}(M \to M \otimes_{A^a} \widehat{A}^a) \simeq M \otimes_{A^a} Q_A^a$ is rational, so $\mathrm{cofib}(M \to M \otimes_{A^a} \widehat{A}^a) \xrightarrow{\sim} \mathrm{cofib}(M_{\mathbb{Q}} \to (M \otimes_{A^a} \widehat{A}^a)_{\mathbb{Q}})$; thus, the unit $M \to R(G(M))$ is an equivalence. For the counit, let $(M_1, M_2, \alpha) \in \mathcal{A}_{\mathbb{Q}} \times_{\widehat{\mathcal{A}}_{\mathbb{Q}}} \widehat{\mathcal{A}}$ and set $M = M_1 \times_{(M_2)_{\mathbb{Q}}} M_2$. Since $\mathrm{fib}(M \to M_1) \simeq \mathrm{fib}(M_2 \to (M_2)_{\mathbb{Q}})$ is killed by $-\otimes_{\mathbb{S}} \mathbb{S}_{\mathbb{Q}}$, we obtain $M_{\mathbb{Q}} \xrightarrow{\sim} M_1$. Similarly, $\mathrm{fib}(M \to M_2) \simeq \mathrm{fib}(M_1 \to (M_2)_{\mathbb{Q}})$ is rational, so $M \otimes_{\mathbb{S}} \mathbb{S}/p \xrightarrow{\sim} M_2 \otimes_{\mathbb{S}} \mathbb{S}/p$ for each prime $p$. Consider the second counit component $\beta \colon M \otimes_{A^a} \widehat{A}^a \to M_2$ in $\widehat{\mathcal{A}}$. After $-\otimes_{\mathbb{S}} \mathbb{S}_{\mathbb{Q}}$, the map $\beta_{\mathbb{Q}}$ identifies with $M_{\mathbb{Q}} \otimes_{A_{\mathbb{Q}}^a} \widehat{A}_{\mathbb{Q}}^a \xrightarrow{\sim} M_1 \otimes_{A_{\mathbb{Q}}^a} \widehat{A}_{\mathbb{Q}}^a \xrightarrow{\alpha} (M_2)_{\mathbb{Q}}$, an equivalence. For each prime $p$, the equivalence $A^a \otimes_{\mathbb{S}} \mathbb{S}/p \to \widehat{A}^a \otimes_{\mathbb{S}} \mathbb{S}/p$ implies that $M \otimes_{\mathbb{S}} \mathbb{S}/p \to (M \otimes_{A^a} \widehat{A}^a) \otimes_{\mathbb{S}} \mathbb{S}/p$ is an equivalence; composing with $\beta \otimes_{\mathbb{S}} \mathbb{S}/p$ gives the equivalence $M \otimes_{\mathbb{S}} \mathbb{S}/p \to M_2 \otimes_{\mathbb{S}} \mathbb{S}/p$, so $\beta \otimes_{\mathbb{S}} \mathbb{S}/p$ is an equivalence. Hence, $\mathrm{cofib}(\beta)$ is killed by $-\otimes_{\mathbb{S}} \mathbb{S}/p$ for all $p$, and is therefore rational, and is also killed by $-\otimes_{\mathbb{S}} \mathbb{S}_{\mathbb{Q}}$, whence $\mathrm{cofib}(\beta) \simeq 0$. Thus, $G(R(M_1, M_2, \alpha)) \xrightarrow{\sim} (M_1, M_2, \alpha)$, and $G$ is a symmetric monoidal equivalence.

For~\textup{(2)}, passing to $\mathrm{CAlg}(-)$ on~\textup{(1)} gives the equivalence on commutative algebras. The ``only if'' direction holds since base change preserves all defining conditions of $\mathrm{AF\acute{E}t}$. Conversely, assume $C_1 = C_{\mathbb{Q}} \in \mathrm{AF\acute{E}t}(A_{\mathbb{Q}}, \mathfrak{m}_{\partial, \mathbb{Q}})$ and $C_2 = C \otimes_{A^a} \widehat{A}^a \in \mathrm{AF\acute{E}t}(\widehat{A}, \mathfrak{m}_{\partial, \mathbb{Q}})$, and set $C_{12} = (C_2)_{\mathbb{Q}}$.

For dualizability, since $C_1$ and $C_2$ are dualizable in $\mathcal{A}_{\mathbb{Q}}$ and $\widehat{\mathcal{A}}$, their duals $C_1^\vee, C_2^\vee$ glue via the equivalence $(\alpha^\vee)^{-1} \colon C_1^\vee \otimes_{A_{\mathbb{Q}}^a} \widehat{A}_{\mathbb{Q}}^a \to C_{12}^\vee$ to an object $C' = C_1^\vee \times_{C_{12}^\vee} C_2^\vee \in \mathcal{A}$ equipped with glued evaluation and coevaluation morphisms satisfying the triangle identities, as verified after applying the symmetric monoidal equivalence $G$. Hence, $C$ is dualizable in $\mathcal{A}$.

For separability, since $G$ is a symmetric monoidal equivalence, it induces an equivalence
\[
  \mathrm{Mod}_{C \otimes_{A^a} C}(\mathcal{A}) \;\xrightarrow{\;\sim\;}\; \mathrm{Mod}_{C_1 \otimes_{A_{\mathbb{Q}}^a} C_1}(\mathcal{A}_{\mathbb{Q}}) \times_{\mathrm{Mod}_{C_{12} \otimes_{\widehat{A}_{\mathbb{Q}}^a} C_{12}}(\widehat{\mathcal{A}}_{\mathbb{Q}})} \mathrm{Mod}_{C_2 \otimes_{\widehat{A}^a} C_2}(\widehat{\mathcal{A}}).
\]
By Lemma~\ref{lem:spherical-almost-lift} and Lemma~\ref{lem:almost-separability-dualizability}, $C_{12} \otimes_{\widehat{A}_{\mathbb{Q}}^a} C_{12} \simeq C_{12} \times D'_{12}$, so the space of bimodule sections of $\mu_{C_{12}}$ identifies with $\mathrm{Map}_{\mathrm{Mod}_{C_{12} \times D'_{12}}(\widehat{\mathcal{A}}_{\mathbb{Q}})}(C_{12}, D'_{12}) \simeq *$; hence, the separability sections for $C_1$ and $C_2$ agree canonically over $C_{12}$ and glue to a section of $\mu_C$ in $\mathrm{Mod}_{C \otimes_{A^a} C}(\mathcal{A})$.

For connectivity, from $C \simeq C_1 \times_{C_{12}} C_2$ and connectivity of $C_1, C_2, C_{12}$, we have $\pi_k(C) = 0$ for $k \le -2$ and an exact sequence $\pi_0(C_1) \oplus \pi_0(C_2) \to \pi_0(C_{12}) \to \pi_{-1}(C) \to 0$ in $\mathcal{A}_{[0,0]}$. Applying the exact left adjoint $(-)_! \colon \mathcal{A}_{[0,0]} \to \mathrm{Mod}_{\pi_0(A)}(\mathrm{Ab})$, which preserves all colimits and satisfies $(\pi_0(C_1))_! \otimes_{\pi_0(A)} \pi_0(\widehat{A}) \xrightarrow{\sim} (\pi_0(C_{12}))_!$ and $(\pi_0(C_{12}))_! \cong (\pi_0(C_2))_! \otimes_{\mathbb{Z}} \mathbb{Q}$, any element $z \in (\pi_0(C_{12}))_!$ can be written as $z = \sum_{i=1}^r \alpha_!(x_i) \cdot \hat{a}_i$ with $x_i \in (\pi_0(C_1))_!$ and $\hat{a}_i \in \pi_0(\widehat{A})$. Choose a single integer $N \ge 1$ such that $N \alpha_!(x_i) = \iota_2(y_i)$ for some $y_i \in (\pi_0(C_2))_!$ for each $1 \le i \le r$. Since $A$ is connective, $\pi_{-1}(A) = 0$, so $\pi_0(A_{\mathbb{Q}}) \oplus \pi_0(\widehat{A}) \to \pi_0(\widehat{A}_{\mathbb{Q}})$ is surjective; write $\hat{a}_i/N = b_i + \hat{c}_i$ with $b_i \in \pi_0(A_{\mathbb{Q}})$ and $\hat{c}_i \in \pi_0(\widehat{A})$. Then
\[
  z \;=\; \sum_{i=1}^r \alpha_!(N b_i \cdot x_i) \;+\; \sum_{i=1}^r \iota_2(\hat{c}_i \cdot y_i)
\]
lies in the image of $(\pi_0(C_1))_! \oplus (\pi_0(C_2))_! \to (\pi_0(C_{12}))_!$. Applying $(-)^a$ gives $\pi_{-1}(C) = 0$, so $C$ is connective.

For flatness, let $M \in \mathcal{A}_{[0,0]}$ and set $X = C \otimes_{A^a} M \in \mathcal{A}_{\ge 0}$. For each prime $p$, the equivalence $A^a \otimes_{\mathbb{S}} \mathbb{S}/p \to \widehat{A}^a \otimes_{\mathbb{S}} \mathbb{S}/p$ identifies $\widehat{A}^a \otimes_{A^a} (M \otimes_{\mathbb{S}} \mathbb{S}/p)$ with $M \otimes_{\mathbb{S}} \mathbb{S}/p$ as objects of $\mathcal{A}$, so $\widehat{A}^a \otimes_{A^a} (M \otimes_{\mathbb{S}} \mathbb{S}/p)$ has homotopy concentrated in degrees $[0,1]$. Since $C_2$ is flat over $\widehat{A}^a$, the tensor product
\[
  X \otimes_{\mathbb{S}} \mathbb{S}/p \;\simeq\; C_2 \otimes_{\widehat{A}^a} \left(\widehat{A}^a \otimes_{A^a} M \otimes_{\mathbb{S}} \mathbb{S}/p\right)
\]
also has homotopy concentrated in degrees $[0,1]$. For each $k \ge 1$, the universal coefficient exact sequence $0 \to \pi_{k+1}(X)/p \to \pi_{k+1}(X \otimes_{\mathbb{S}} \mathbb{S}/p) \to \pi_k(X)[p] \to 0$ therefore gives $\pi_k(X)[p] = 0$ for all primes $p$. Hence, $\pi_k(X) \to \pi_k(X) \otimes_{\mathbb{Z}} \mathbb{Q} \cong \pi_k(C_1 \otimes_{A_{\mathbb{Q}}^a} M_{\mathbb{Q}})$ is a monomorphism in $\mathcal{A}_{[0,0]}$. Since $C_1$ is flat over $A_{\mathbb{Q}}^a$, we have $\pi_k(C_1 \otimes_{A_{\mathbb{Q}}^a} M_{\mathbb{Q}}) = 0$, whence $\pi_k(X) = 0$ for all $k \ge 1$. Thus, $C$ is flat over $A^a$, so $C \in \mathrm{AF\acute{E}t}(A, \mathfrak{m}_{\partial, \mathbb{Q}})$.
\end{proof}

\begin{lemma}
\label{lem:gassmann-fracture-obstruction}
Let $P$ be a sharp fs monoid and $A = \mathbb{S}[P_{\mathbb{Q}}]$.
\begin{enumerate}
  \item[\textup{(1)}] We have $\mathrm{AF\acute{E}t}(A, \mathfrak{m}_{\partial, \mathbb{Q}}) \simeq \mathrm{FinSet}^{\mathrm{op}}$ and $\mathrm{AF\acute{E}t}(A_{\mathbb{Q}}, \mathfrak{m}_{\partial, \mathbb{Q}}) \simeq \mathrm{F\acute{E}t}(\mathbb{Q})$.
  \item[\textup{(2)}] There exist nonisomorphic connected objects $X_1, X_2 \in \mathrm{AF\acute{E}t}(A_{\mathbb{Q}}, \mathfrak{m}_{\partial, \mathbb{Q}})$ whose base changes to $\widehat{A}_{\mathbb{Q}}$ are isomorphic in $\mathrm{AF\acute{E}t}(\widehat{A}_{\mathbb{Q}}, \mathfrak{m}_{\partial, \mathbb{Q}})$.
\end{enumerate}
\end{lemma}

\begin{proof}
For~\textup{(1)}, when $P = \{0\}$, Remark~\ref{rem:trivial-monoid}, \cite[Thm.~7.5.0.6]{HA}, and Minkowski's theorem give $\mathrm{AF\acute{E}t}(A, \mathfrak{m}_{\partial, \mathbb{Q}}) = \mathrm{F\acute{E}t}(\mathbb{S}) \simeq \mathrm{F\acute{E}t}(\mathbb{Z}) \simeq \mathrm{FinSet}^{\mathrm{op}}$ and $\mathrm{AF\acute{E}t}(A_{\mathbb{Q}}, \mathfrak{m}_{\partial, \mathbb{Q}}) = \mathrm{F\acute{E}t}(\mathbb{S}_{\mathbb{Q}}) \simeq \mathrm{F\acute{E}t}(\mathbb{Q})$. Assume $P$ is nontrivial; Theorem~\ref{thm:global-spherical-kummer} then gives $\mathrm{AF\acute{E}t}(A, \mathfrak{m}_{\partial, \mathbb{Q}}) \simeq \mathrm{F\acute{E}t}(\mathbb{Z}[P^{\mathrm{gp}} \otimes_{\mathbb{Z}} \mathbb{Q}])$ and $\mathrm{AF\acute{E}t}(A_{\mathbb{Q}}, \mathfrak{m}_{\partial, \mathbb{Q}}) \simeq \mathrm{F\acute{E}t}(\mathbb{Q}[P^{\mathrm{gp}} \otimes_{\mathbb{Z}} \mathbb{Q}])$. Pulling back along the unit section $[u] \mapsto 1$ gives a retraction to base change $\mathrm{F\acute{E}t}(\mathbb{Q}) \to \mathrm{F\acute{E}t}(\mathbb{Q}[P^{\mathrm{gp}} \otimes_{\mathbb{Z}} \mathbb{Q}])$. Any connected finite \'etale cover $V \to \mathrm{Spec}(\mathbb{Q}[P^{\mathrm{gp}} \otimes_{\mathbb{Z}} \mathbb{Q}])$ descends to a connected finite \'etale cover $V_0 \to \mathrm{Spec}(\mathbb{Q}[\frac{1}{N} P^{\mathrm{gp}}]) \cong \mathbb{G}_{m,\mathbb{Q}}^d$; since any finite \'etale cover of $\mathbb{G}_{m,\overline{\mathbb{Q}}}^d$ is Kummer, after replacing $N$ by a multiple $NM$, the cover $V_0$ becomes geometrically trivial over $\overline{\mathbb{Q}}$ and therefore arises by base change from $V_0 \times_{\mathbb{G}_{m,\mathbb{Q}}^d, 1} \mathrm{Spec}(\mathbb{Q}) \in \mathrm{F\acute{E}t}(\mathbb{Q})$, proving $\mathrm{F\acute{E}t}(\mathbb{Q}) \xrightarrow{\sim} \mathrm{F\acute{E}t}(\mathbb{Q}[P^{\mathrm{gp}} \otimes_{\mathbb{Z}} \mathbb{Q}])$. Over $\mathbb{Z}$, any connected finite \'etale cover $V \to \mathrm{Spec}(\mathbb{Z}[P^{\mathrm{gp}} \otimes_{\mathbb{Z}} \mathbb{Q}])$ descends to $V_0 \to \mathrm{Spec}(\mathbb{Z}[\frac{1}{N} P^{\mathrm{gp}}]) \cong \mathbb{G}_{m,\mathbb{Z}}^d$; after replacing $N$ by a multiple $NM$, its generic fiber $V_{0,\mathbb{Q}}$ arises by base change from $W_{\mathbb{Q}} = V_{0,\mathbb{Q}} \times_{\mathbb{G}_{m,\mathbb{Q}}^d, 1} \mathrm{Spec}(\mathbb{Q})$. Letting $W = V_0 \times_{\mathbb{G}_{m,\mathbb{Z}}^d, 1} \mathrm{Spec}(\mathbb{Z}) \in \mathrm{F\acute{E}t}(\mathbb{Z})$, both $V_0$ and $W \times_{\mathrm{Spec}(\mathbb{Z})} \mathbb{G}_{m,\mathbb{Z}}^d$ are normal schemes finite over the normal integral scheme $\mathbb{G}_{m,\mathbb{Z}}^d$ with the same generic fiber $V_{0,\mathbb{Q}}$, and therefore coincide by uniqueness of normalization. Minkowski's theorem $\mathrm{F\acute{E}t}(\mathbb{Z}) \simeq \mathrm{FinSet}^{\mathrm{op}}$ then gives $\mathrm{AF\acute{E}t}(A, \mathfrak{m}_{\partial, \mathbb{Q}}) \simeq \mathrm{FinSet}^{\mathrm{op}}$.

For~\textup{(2)}, choose a pair $(K_1, K_2)$ of nonisomorphic number fields that are everywhere locally isomorphic, meaning $K_1 \otimes_{\mathbb{Q}} \mathbb{Q}_p \cong K_2 \otimes_{\mathbb{Q}} \mathbb{Q}_p$ for each prime $p$, such as the radical extensions of degree $8$ of \cite[Thm.~2]{Kom76}; see also \cite[Thm.~1]{Per77}. For each prime $p$, the ring $\mathcal{O}_{K_i} \otimes_{\mathbb{Z}} \mathbb{Z}_p$ is the integral closure of $\mathbb{Z}_p$ in $K_i \otimes_{\mathbb{Q}} \mathbb{Q}_p$, so any $\mathbb{Q}_p$-algebra isomorphism $K_1 \otimes_{\mathbb{Q}} \mathbb{Q}_p \to K_2 \otimes_{\mathbb{Q}} \mathbb{Q}_p$ restricts to a $\mathbb{Z}_p$-algebra isomorphism $\mathcal{O}_{K_1} \otimes_{\mathbb{Z}} \mathbb{Z}_p \to \mathcal{O}_{K_2} \otimes_{\mathbb{Z}} \mathbb{Z}_p$. Since each $\mathcal{O}_{K_i}$ is finite free over $\mathbb{Z}$, taking the product over all primes $p$ gives an isomorphism $\mathcal{O}_{K_1} \otimes_{\mathbb{Z}} \widehat{\mathbb{Z}} \to \mathcal{O}_{K_2} \otimes_{\mathbb{Z}} \widehat{\mathbb{Z}}$; tensoring with $\mathbb{Q}$ gives $K_1 \otimes_{\mathbb{Q}} \widehat{\mathbb{Z}}_{\mathbb{Q}} \xrightarrow{\sim} K_2 \otimes_{\mathbb{Q}} \widehat{\mathbb{Z}}_{\mathbb{Q}}$. Identifying $\mathbb{S}_{\mathbb{Q}} \simeq \mathrm{H}\mathbb{Q}$, set $X_i = (\mathrm{H}K_i \otimes_{\mathrm{H}\mathbb{Q}} A_{\mathbb{Q}})^a \in \mathrm{AF\acute{E}t}(A_{\mathbb{Q}}, \mathfrak{m}_{\partial, \mathbb{Q}})$ for $i = 1, 2$. Since $\pi_k(\mathbb{S})$ is finite for each $k \ge 1$ and homotopy groups commute with products in $\mathrm{Sp}$, we have $(\prod_p \mathbb{S}_p)_{\mathbb{Q}} \simeq \mathrm{H}\widehat{\mathbb{Z}}_{\mathbb{Q}}$, inducing a morphism $\mathrm{H}\widehat{\mathbb{Z}}_{\mathbb{Q}} \to \widehat{A}_{\mathbb{Q}}$ in $\mathrm{CAlg}(\mathrm{Sp})$. Base change along $\mathrm{H}\widehat{\mathbb{Z}}_{\mathbb{Q}} \to \widehat{A}_{\mathbb{Q}}$ produces an isomorphism between the base changes of $X_1$ and $X_2$ to $\widehat{A}_{\mathbb{Q}}$, whereas under $\mathrm{AF\acute{E}t}(A_{\mathbb{Q}}, \mathfrak{m}_{\partial, \mathbb{Q}}) \simeq \mathrm{F\acute{E}t}(\mathbb{Q})$ of~\textup{(1)}, $X_1$ and $X_2$ correspond to $\mathrm{Spec}(K_1)$ and $\mathrm{Spec}(K_2)$ and are therefore nonisomorphic connected objects.
\end{proof}

Following \cite[Sections~1 and~4]{Efi24}, write $\mathrm{Cat}_{\mathrm{st}}^{\mathrm{dual}}$ for the $\infty$-category of dualizable presentable stable $\infty$-categories with colimit-preserving functors whose right adjoints also preserve colimits; a continuous localizing invariant $E^{\mathrm{cont}} \colon \mathrm{Cat}_{\mathrm{st}}^{\mathrm{dual}} \to \mathrm{Sp}$, such as continuous nonconnective $K$-theory $\mathbb{K}^{\mathrm{cont}}$, is a functor sending each Verdier sequence $\mathcal{K} \to \mathcal{E} \to \mathcal{Q}$ in $\mathrm{Cat}_{\mathrm{st}}^{\mathrm{dual}}$ to a fiber sequence of spectra.

\begin{theorem}
\label{thm:three-tier-arithmetic-fracture}
Let $P$ be a sharp fs monoid and $A \in \mathrm{CAlg}_{\mathbb{S}[P_{\mathbb{Q}}]}(\mathrm{Sp}_{\ge 0})$.
\begin{enumerate}
  \item[\textup{(1)}] Base change induces a symmetric monoidal equivalence of presentable stable $\infty$-categories
  \[
    G \colon \mathcal{A} \;\xrightarrow{\;\sim\;}\; \mathcal{A}_{\mathbb{Q}} \times_{\widehat{\mathcal{A}}_{\mathbb{Q}}} \widehat{\mathcal{A}},
  \]
  and restricts to pullback equivalences of $\infty$-categories
  \begin{align*}
    \mathrm{AF\acute{E}t}\!\left(A, \mathfrak{m}_{\partial, \mathbb{Q}}\right)
    &\;\xrightarrow{\;\sim\;}\; \mathrm{AF\acute{E}t}\!\left(A_{\mathbb{Q}}, \mathfrak{m}_{\partial, \mathbb{Q}}\right) \times_{\mathrm{AF\acute{E}t}(\widehat{A}_{\mathbb{Q}}, \mathfrak{m}_{\partial, \mathbb{Q}})} \mathrm{AF\acute{E}t}\!\left(\widehat{A}, \mathfrak{m}_{\partial, \mathbb{Q}}\right) \\
    &\;\xrightarrow{\;\sim\;}\; \mathrm{AF\acute{E}t}\!\left(A_{\mathbb{Q}}, \mathfrak{m}_{\partial, \mathbb{Q}}\right) \times_{\mathrm{AF\acute{E}t}(\widehat{A}_{\mathbb{Q}}, \mathfrak{m}_{\partial, \mathbb{Q}})} \prod_{p}^{\mathrm{unif}} \mathrm{AF\acute{E}t}\!\left(A^\wedge_p, \mathfrak{m}_{\partial, p}\right).
  \end{align*}
  \item[\textup{(2)}] For $A = \mathbb{S}[P_{\mathbb{Q}}]$ and for both $E = K^{\mathrm{f\acute{e}t}, \mathrm{alm}}$ and $E = K_{\mathrm{MU}}^{\mathrm{f\acute{e}t}, \mathrm{alm}}$, the comparison morphism of spectra
  \[
    E\!\left(A, \mathfrak{m}_{\partial, \mathbb{Q}}\right) \longrightarrow E\!\left(A_{\mathbb{Q}}, \mathfrak{m}_{\partial, \mathbb{Q}}\right) \times_{E(\widehat{A}_{\mathbb{Q}}, \mathfrak{m}_{\partial, \mathbb{Q}})} E\!\left(\widehat{A}, \mathfrak{m}_{\partial, \mathbb{Q}}\right)
  \]
  is not surjective on $\pi_0$, and in particular is not an equivalence.
  \item[\textup{(3)}] Any continuous localizing invariant $E^{\mathrm{cont}} \colon \mathrm{Cat}_{\mathrm{st}}^{\mathrm{dual}} \to \mathrm{Sp}$ sends the square of part~\textup{(1)} to a pullback square of spectra; in particular, continuous nonconnective $K$-theory $\mathbb{K}^{\mathrm{cont}}$ gives an equivalence
  \[
    \mathbb{K}^{\mathrm{cont}}(\mathcal{A}) \;\xrightarrow{\;\sim\;}\; \mathbb{K}^{\mathrm{cont}}(\mathcal{A}_{\mathbb{Q}}) \times_{\mathbb{K}^{\mathrm{cont}}(\widehat{\mathcal{A}}_{\mathbb{Q}})} \mathbb{K}^{\mathrm{cont}}(\widehat{\mathcal{A}}).
  \]
\end{enumerate}
\end{theorem}

\begin{proof}
Part~\textup{(1)} follows by combining Proposition~\ref{prop:almost-arithmetic-fracture} with the equivalence $\mathrm{AF\acute{E}t}(\widehat{A}, \mathfrak{m}_{\partial, \mathbb{Q}}) \to \prod_p^{\mathrm{unif}} \mathrm{AF\acute{E}t}(A^\wedge_p, \mathfrak{m}_{\partial, p})$ given by Lemma~\ref{lem:unif-product-AFEt}, Proposition~\ref{prop:global-boundary-ideal}\textup{(3)}, and Remark~\ref{rem:trivial-monoid}.

For~\textup{(2)}, let $A = \mathbb{S}[P_{\mathbb{Q}}]$. Since $\pi_0(\mathrm{MU}) \cong \mathbb{Z}$, Lemma~\ref{lem:gassmann-fracture-obstruction}\textup{(1)} gives $\pi_0 E(A, \mathfrak{m}_{\partial, \mathbb{Q}}) \cong \mathbb{Z} \cdot [A^a]$ and identifies $\pi_0 E(A_{\mathbb{Q}}, \mathfrak{m}_{\partial, \mathbb{Q}}) \cong K_0(\mathrm{F\acute{E}t}(\mathbb{Q}))$ with the free abelian group on isomorphism classes of connected finite \'etale $\mathbb{Q}$-schemes for both $E = K^{\mathrm{f\acute{e}t}, \mathrm{alm}}$ and $E = K_{\mathrm{MU}}^{\mathrm{f\acute{e}t}, \mathrm{alm}}$. Taking the nonisomorphic connected objects $X_1, X_2 \in \mathrm{AF\acute{E}t}(A_{\mathbb{Q}}, \mathfrak{m}_{\partial, \mathbb{Q}})$ of Lemma~\ref{lem:gassmann-fracture-obstruction}\textup{(2)}, the virtual class
\[
  \delta \;=\; [X_1] - [X_2] \;\in\; \pi_0 E(A_{\mathbb{Q}}, \mathfrak{m}_{\partial, \mathbb{Q}})
\]
is nonzero and maps to $0$ in $\pi_0 E(\widehat{A}_{\mathbb{Q}}, \mathfrak{m}_{\partial, \mathbb{Q}})$. Writing $E_\partial(B) = E(B, \mathfrak{m}_{\partial, \mathbb{Q}})$, by the Mayer--Vietoris sequence of a pullback of spectra, the pair $(\delta, 0) \in \pi_0 E_\partial(A_{\mathbb{Q}}) \times_{\pi_0 E_\partial(\widehat{A}_{\mathbb{Q}})} \pi_0 E_\partial(\widehat{A})$ lifts to a class in $\pi_0(E_\partial(A_{\mathbb{Q}}) \times_{E_\partial(\widehat{A}_{\mathbb{Q}})} E_\partial(\widehat{A}))$. However, the image of $\pi_0 E_\partial(A)$ in $\pi_0 E_\partial(A_{\mathbb{Q}}) \oplus \pi_0 E_\partial(\widehat{A})$ is $\mathbb{Z} \cdot ([A_{\mathbb{Q}}^a], [\widehat{A}^a])$, whose second component is zero only for the zero class. Hence, the comparison map is not surjective on $\pi_0$.

For~\textup{(3)}, for each $B \in \{A, A_{\mathbb{Q}}, \widehat{A}, \widehat{A}_{\mathbb{Q}}\}$ with boundary ideal $\mathfrak{m}_B = \mathfrak{m}_{\partial, \mathbb{Q}} \otimes_{\mathbb{S}[P_{\mathbb{Q}}]} B$, the module $\infty$-category $\mathrm{Mod}_B(\mathrm{Sp})$ is compactly generated, and $-\otimes_B (B/\mathfrak{m}_B) \colon \mathrm{Mod}_B(\mathrm{Sp}) \to \mathrm{Mod}_{B/\mathfrak{m}_B}(\mathrm{Sp})$ is a smashing localization since $B/\mathfrak{m}_B$ is an idempotent $B$-algebra. By Lemma~\ref{lem:almost-postnikov-cospan}\textup{(1)(a)}, the fully faithful left adjoint $(-)_! \colon \mathrm{Mod}_B^{\mathrm{alm}}(\mathrm{Sp}) \to \mathrm{Mod}_B(\mathrm{Sp})$ identifies each of $\mathcal{A}, \mathcal{A}_{\mathbb{Q}}, \widehat{\mathcal{A}}, \widehat{\mathcal{A}}_{\mathbb{Q}}$ with $\ker(-\otimes_B (B/\mathfrak{m}_B))$, whose right adjoint $(-)^a$ preserves all colimits; hence, each belongs to $\mathrm{Cat}_{\mathrm{st}}^{\mathrm{dual}}$ \cite[Section~1]{Efi24}. By the projection formula for $A \to \widehat{A}$ and $A_{\mathbb{Q}} \to \widehat{A}_{\mathbb{Q}}$, restriction of scalars preserves $\ker(-\otimes_B (B/\mathfrak{m}_B))$ and commutes with all colimits, so the base change functors $-\otimes_{A^a} \widehat{A}^a \colon \mathcal{A} \to \widehat{\mathcal{A}}$ and $-\otimes_{A_{\mathbb{Q}}^a} \widehat{A}_{\mathbb{Q}}^a \colon \mathcal{A}_{\mathbb{Q}} \to \widehat{\mathcal{A}}_{\mathbb{Q}}$ are morphisms in $\mathrm{Cat}_{\mathrm{st}}^{\mathrm{dual}}$. Rationalization $-\otimes_{\mathbb{S}} \mathbb{S}_{\mathbb{Q}}$ is a smashing localization on both $\mathcal{A}$ and $\widehat{\mathcal{A}}$, fitting into a morphism of Verdier sequences in $\mathrm{Cat}_{\mathrm{st}}^{\mathrm{dual}}$:
\[
\begin{array}{ccccc}
  \mathcal{A}^{\mathrm{tors}} & \longrightarrow & \mathcal{A} & \longrightarrow & \mathcal{A}_{\mathbb{Q}} \\
  \downarrow{\scriptstyle F^{\mathrm{tors}}} & & \downarrow{\scriptstyle -\otimes_{A^a} \widehat{A}^a} & & \downarrow{\scriptstyle -\otimes_{A_{\mathbb{Q}}^a} \widehat{A}_{\mathbb{Q}}^a} \\
  \widehat{\mathcal{A}}^{\mathrm{tors}} & \longrightarrow & \widehat{\mathcal{A}} & \longrightarrow & \widehat{\mathcal{A}}_{\mathbb{Q}},
\end{array}
\]
where $\mathcal{A}^{\mathrm{tors}} = \ker(-\otimes_{\mathbb{S}} \mathbb{S}_{\mathbb{Q}} \colon \mathcal{A} \to \mathcal{A}_{\mathbb{Q}})$ and $\widehat{\mathcal{A}}^{\mathrm{tors}} = \ker(-\otimes_{\mathbb{S}} \mathbb{S}_{\mathbb{Q}} \colon \widehat{\mathcal{A}} \to \widehat{\mathcal{A}}_{\mathbb{Q}})$. Taking fibers of the right projections in the equivalence $\mathcal{A} \to \mathcal{A}_{\mathbb{Q}} \times_{\widehat{\mathcal{A}}_{\mathbb{Q}}} \widehat{\mathcal{A}}$ of part~\textup{(1)} shows that $F^{\mathrm{tors}} \colon \mathcal{A}^{\mathrm{tors}} \to \widehat{\mathcal{A}}^{\mathrm{tors}}$ is an equivalence in $\mathrm{Cat}_{\mathrm{st}}^{\mathrm{dual}}$. Applying any continuous localizing invariant $E^{\mathrm{cont}} \colon \mathrm{Cat}_{\mathrm{st}}^{\mathrm{dual}} \to \mathrm{Sp}$ sends both rows to fiber sequences of spectra with an equivalence on the left terms, giving a pullback square of spectra for $E^{\mathrm{cont}}$ and in particular for $\mathbb{K}^{\mathrm{cont}}$.
\end{proof}

\section*{Acknowledgments and declaration of generative AI usage}
The author used Google Gemini 4 Carbon to assist in exploring proof strategies, checking technical details of intermediate lemmas, and refining the clarity and logical flow of the English exposition. All mathematical ideas, definitions, main theorems, and proof architectures were conceived entirely by the author. All AI-assisted arguments and calculations were independently verified line by line by the author, who assumes sole responsibility for the mathematical accuracy and content of this publication.
\bibliographystyle{amsalpha}
\bibliography{bibkato}

\end{document}